\documentclass[11pt,a4paper]{article}
\usepackage[T1]{fontenc}
\usepackage{lmodern}
\usepackage[margin=27mm]{geometry}
\usepackage{mathtools,amssymb,amsthm}
\usepackage{graphicx,microtype}
\usepackage[round,authoryear]{natbib}
\IfFileExists{xurl.sty}{\usepackage{xurl}}{\usepackage{url}}
\usepackage[unicode,hidelinks,hypertexnames=false]{hyperref}
\usepackage{thmtools,thm-restate}
\usepackage[capitalize,nameinlink,noabbrev]{cleveref}
\usepackage{authblk}
\usepackage{etoolbox}

\AtBeginEnvironment{thebibliography}{%
  \let\originalbibitem\bibitem
  \renewcommand{\bibitem}[2][]{%
    \originalbibitem[#1]{#2}%
    \textbf{[\citealp{#2}]}\enspace\ignorespaces
  }%
}
\makeatletter
\@ifundefined{newcounteralias}{}{%
    \renewcommand\thmt@autorefsetup{%
        \@xa\def\csname\thmt@envname autorefname\@xa
        \endcsname\@xa{\thmt@thmname}%
    }%
}
\makeatother

\declaretheorem[name=Theorem]{theorem}
\declaretheorem[name=Lemma,sibling=theorem]{lemma}
\declaretheorem[name=Proposition,sibling=theorem]{proposition}

\declaretheorem[name=Lemma,numberwithin=section]{prooflemma}
\crefname{prooflemma}{Lemma}{Lemmas}
\Crefname{prooflemma}{Lemma}{Lemmas}

\makeatletter
\patchcmd{\@maketitle}{\vskip 2em}{\vskip -1em}{}{}
\makeatother
\renewenvironment{abstract}
  {\par\small\setlength{\abovedisplayskip}{5pt plus 2pt minus 1pt}%
   \setlength{\belowdisplayskip}{5pt plus 2pt minus 1pt}%
   \begin{center}\bfseries\abstractname\end{center}\noindent}
  {\par}
\newenvironment{keywords}
  {\par\smallskip\noindent\small\textit{Keywords.}\enspace}
  {\par\normalsize}

\title{Optimal Last-Iterate Learning Rates for Stochastic Subgradient and Proximal Point Methods with Constant Stepsizes}

\author[1]{Tommaso Cesari}
\author[2]{Roberto Colomboni}

\affil[1]{School of Electrical Engineering and Computer Science, University of Ottawa, Ottawa, Canada\\
\texttt{tcesari@uottawa.ca}}

\affil[2]{School of Mathematics, University of Bristol, Bristol, United Kingdom\\
\texttt{roberto.colomboni@bristol.ac.uk}}

\date{}

\hypersetup{
  pdftitle={Optimal Last-Iterate Learning Rates for Stochastic Subgradient and Proximal Point Methods with Constant Stepsizes},
  pdfauthor={Tommaso Cesari, Roberto Colomboni}
}

\newcommand{\cA}{\mathcal{A}}

\newcommand{\cE}{\mathcal{E}}
\newcommand{\cF}{\mathcal{F}}

\newcommand{\cH}{\mathcal{H}}

\newcommand{\cQ}{\mathcal{Q}}

\newcommand{\cZ}{\mathcal{Z}}

\newcommand{\E}{\mathbb{E}}

\newcommand{\I}{\mathbb{I}}

\newcommand{\Pb}{\mathbb{P}}
\newcommand{\bbR}{\mathbb{R}}

\newcommand{\lrb}[1]{\left(#1\right)}
\newcommand{\brb}[1]{\bigl(#1\bigr)}
\newcommand{\Brb}[1]{\Bigl(#1\Bigr)}

\newcommand{\lsb}[1]{\left[#1\right]}
\newcommand{\bsb}[1]{\bigl[#1\bigr]}

\newcommand{\lcb}[1]{\left\{#1\right\}}
\newcommand{\bcb}[1]{\bigl\{#1\bigr\}}

\newcommand{\lce}[1]{\left\lceil#1\right\rceil}

\newcommand{\lfl}[1]{\left\lfloor#1\right\rfloor}

\newcommand{\labs}[1]{\left\lvert#1\right\rvert}

\newcommand{\lno}[1]{\left\lVert#1\right\rVert}

\newcommand{\lan}[1]{\left\langle#1\right\rangle}

\DeclareMathOperator*{\argmin}{argmin}
\DeclareMathOperator*{\argmax}{argmax}

\newcommand{\dif}{\mathrm{d}}

\newcommand{\eps}{\varepsilon}

\newcommand{\ceq}{\coloneqq}

\let\top\intercal
\providecommand{\doi}[1]{\href{https://doi.org/#1}{\nolinkurl{doi:#1}}}
\newcommand{\PP}{\mathbb P}
\newcommand{\R}{\mathbb R}
\newcommand{\tr}{\operatorname{tr}}

\newcommand{\co}{\operatorname{cone}}
\newcommand{\cov}{\operatorname{Cov}}
\newcommand{\prox}{\operatorname{prox}}
\newcommand{\dist}{\operatorname{dist}}

\allowdisplaybreaks[2]

\begin{document}
\maketitle
\vspace{-2.3em}

\begin{abstract}
Consider a statistical learning problem $(\cH,\cZ,\ell)$, where $\cH$ is the hypothesis space, $\cZ$ is the sample space, and $\ell:\cH\times\cZ\to\bbR$ is the loss.
Given $n$ i.i.d.\ observations $Z_1,\ldots,Z_n$ from an unknown law $\mu$, the learner seeks to minimize the population risk $R_\mu(h)\ceq\int_{\cZ}\ell(h,z)\,\dif\mu(z)$.
We assume that $\cH\subseteq\bbR^d$ is nonempty, closed, and convex, that $\ell(\cdot,z)$ is convex and $G$-Lipschitz for every $z\in\cZ$, and that $R_\mu$ is finite on $\cH$ and attains its minimum.

In this setting, a natural approach is to adapt the proximal point method \citep{martinet,rockprox} by processing the observations one at a time.
Following \citet{asi}, the learner can take a proximal step on a convex lower approximation of each newly observed loss, starting from a deterministic $W_0\in\cH$ and computing
\[
    W_t
\ceq
    \argmin_{h\in\cH}\lcb{M_t(h)+\frac{\lno{h-W_{t-1}}^2}{2\eta}},
    \qquad t=1,\ldots,n,
\]
where $\eta>0$ is a constant stepsize and $M_t$ is a lower semicontinuous convex function constructed using only the observations seen so far and possibly additional randomness independent of the sample.
We study all choices of $M_1,\ldots,M_n$ for which, almost surely,
\[
    \ell(W_{t-1},Z_t)-G\lno{h-W_{t-1}}
\le
    M_t(h)\le\ell(h,Z_t),
    \text{ for every $t\in\{1,\ldots,n\}$ and $h\in\cH$.}
\]
For this family of methods, we analyze the \emph{excess risk} $\Delta_\mu(h)\ceq R_\mu(h)-\inf_{h'\in\cH}R_\mu(h')$ of the \emph{last} and \emph{averaged} iterates.
Our main result gives matching upper and lower bounds on the worst-case excess risk of the last iterate over this family for every constant stepsize.
Optimizing the constant stepsize yields the rates
\[
    DG\sqrt{\frac{\min\{d,1+\ln n\}}{n}}
    \qquad\text{and}\qquad
    DG\min\left\{1,\sqrt{\frac{\min\{d,1+\ln n\}+\ln(1/\delta)}{n}}\right\}
\]
in expectation and at any prescribed confidence level $1-\delta$, with $\delta\in(0,1/8]$, respectively, up to universal multiplicative constants, where $D$ is an upper bound on the distance from $W_0$ to the set of population risk minimizers.
We also establish the statistical minimax rates for the averaged iterate, obtained by replacing $\min\{d,1+\ln n\}$ by $1$ in both expressions.

As a corollary of our results, we obtain, to the best of our knowledge, the first minimax-optimal last-iterate guarantees in every fixed dimension with constant stepsizes for both the \emph{projected stochastic subgradient method} and the \emph{stochastic proximal point method}.
The former attains the worst-case last-iterate rates of the family for every admissible choice of supporting vectors.
Notably, for the projected stochastic subgradient method, our results reveal a separation between statistical learning with convex $G$-Lipschitz sample losses and stochastic optimization with convex $G$-Lipschitz objectives and unbiased stochastic subgradient oracles whose noise norm is almost surely bounded by $G$ (in the latter setting, the last iterate cannot attain the optimal worst-case expected rate of order $DG/\sqrt n$, even in dimension two and after optimizing the constant stepsize; see \citealp[Theorem~1]{oracle}).
\end{abstract}

\begin{keywords}
Statistical learning, stochastic convex optimization, last iterate,
constant stepsizes, projected stochastic subgradient method,
stochastic proximal point
\end{keywords}

\section{Declaration on the use of AI}

This work is the product of extensive collaboration between the authors and large language models, particularly successive versions of ChatGPT.

Over the course of more than a year, these tools helped us clarify our ideas, develop mathematical intuition, explore conjectures, search for counterexamples, devise and refine proofs, and prepare the manuscript.

The authors take full responsibility for the mathematical claims and all other content of the manuscript.

\paragraph{Formal verification.}
The mathematical results and proofs in this version have been
formalized in Lean~4. The formalization, documentation of its
correspondence with the manuscript, and instructions for reproducing
the verification are available at
\url{https://github.com/robertocolomboni/last-iterate-lean-v2}.

\clearpage

\section{The statistical learning problem}\label{sec:problem}

We use the general learning setting of \citet{vapniklearning} in the formulation of \citet[Section~2]{general-learning}. A \emph{statistical learning problem} is (specified by) a triple $(\cH,\cZ,\ell)$, where $\cH$ is the hypothesis space, $\cZ$ is the sample space, and $\ell:\cH\times\cZ\to\bbR$ is the loss.
We assume that both spaces are measurable and that $\ell$ is jointly measurable.

The learner observes an i.i.d.\ sample $Z_1,\ldots,Z_n$ drawn from an unknown probability law $\mu$ on $\cZ$.
Based on these observations, the learner is asked to return a possibly randomized hypothesis $\widehat h_n\in\cH$ that performs well on future observations drawn from the same probability law $\mu$.
The performance of a hypothesis $h\in\cH$ is measured by its \emph{population risk}
\begin{equation}
    R_\mu(h)
\ceq
    \int_{\cZ}\ell(h,z)\,\dif\mu(z),
\end{equation}
which in this discussion we assume well defined for every $h \in \cH$.
The learner seeks a hypothesis $\widehat h_n\in\cH$ with small \emph{excess risk} $\Delta_\mu(\widehat h_n)$ defined, for each $h \in \cH$, by
\begin{equation}
    \Delta_\mu(h)
\ceq
    R_\mu(h)-R_\mu^\star,
\label{risk}
\end{equation}
where $R_\mu^\star\ceq\inf_{h\in\cH}R_\mu(h)$.

We write $\Pb$ and $\E$ for probability and expectation over the sample and any internal randomness used by the learner.

We are interested in two types of statistical guarantees.
The first concerns the \emph{expected} excess risk $\E\lsb{\Delta_\mu(\widehat h_n)}$.
The second is a \emph{probably approximately correct} (PAC) guarantee: for a prescribed confidence parameter $\delta\in(0,1)$, we seek the smallest $\eps\ge0$ such that
\[
    \Pb\lsb{\Delta_\mu(\widehat h_n)>\eps}
\le
    \delta.
\]

\paragraph{Convex learning problems.}
In this paper, we focus on statistical learning problems with additional geometric structure.
We assume that $\cH$ is a \emph{nonempty closed convex} subset of $\bbR^d$, equipped with its Borel $\sigma$-algebra, and that, for every $z\in\cZ$, the map $h\mapsto\ell(h,z)$ is \emph{convex} and \emph{$G$-Lipschitz}.
The Lipschitz condition, which can be restated as $\ell$ being $G$-Lipschitz in the first variable uniformly in the second, means that
\[
    \labs{\ell(h,z)-\ell(h',z)}
\le
    G\lno{h-h'},
\qquad
    \textrm{for every }h,h'\in\cH,\,z\in\cZ.
\]
We further assume that $R_\mu(h)$ is well defined and finite for every $h\in\cH$,\footnote{Since $\ell$ is $G$-Lipschitz in the first variable uniformly in the second, it suffices to require that $R_\mu(h_\circ)$ be well-defined and finite for some $h_\circ\in\cH$. Indeed, for every $h\in\cH$ and $z\in\cZ$,
\[
    \labs{\ell(h,z)}
\le
    \labs{\ell(h_\circ,z)}+G\lno{h-h_\circ}.
\]} and that $R_\mu$ attains its minimum on $\cH$.

Under these assumptions, the population risk $R_\mu$ is convex and $G$-Lipschitz.
Although the learner cannot generally evaluate $R_\mu$, since $\mu$ is unknown, each observation $Z_t$ provides a convex $G$-Lipschitz function $\ell(\cdot,Z_t)$ whose pointwise expectation is $R_\mu$.

There are two natural ways to exploit these functions.
One is to aggregate them into a single convex $G$-Lipschitz objective, the \emph{empirical risk} $\widehat R_n(h)\ceq \frac{1}{n}\sum_{t=1}^n\ell(h,Z_t)$,
and minimize it, leading to the \emph{empirical risk minimization} (ERM) paradigm.
Another is to use the observed functions directly in the updates of an iterative optimization method, without first constructing an empirical objective.
In this paper, we investigate the latter approach based on the \emph{proximal point method}.

\section{A one-pass learning paradigm}\label{sec:paradigm}

In the proximal point method, each step minimizes the objective penalized by the squared distance from the current iterate. \citet[equation~(4)]{martinet} analyzed this iteration for convex minimization while \citet{rockprox} developed the method for finding zeros of maximal monotone operators.

The same principle can be applied to the sequence of observed losses $\ell(\cdot,Z_1),\ldots,\ell(\cdot,Z_n)$, and the most direct approach is to take a proximal step on each observed loss itself.
However, since computing this step may be expensive, an alternative method can be to replace the observed loss with an affine supporting function at the current iterate, a choice that leads to the projected stochastic subgradient method.

Both choices are instances of the \emph{approximate proximal point} (aProx) framework of \citet[equation~(4)]{asi}, which builds on the earlier work of \citet{duchiruan} and \citet{davis}.
The idea is to take a proximal step on a convex \emph{lower} approximation of the observed loss that agrees with the loss at the current iterate.

In this paper, we allow these lower approximations $M_t$ to depend on the entire history of observations $Z_1,\ldots,Z_t$ and on the learner's internal randomness.
Formally, let $\cF_0$ be the $\sigma$-algebra generated by the learner's internal randomness, assumed independent of the sample, and define
\[
    \cF_t\ceq\cF_0\vee\sigma(Z_1,\ldots,Z_t),
    \qquad t=1,\ldots,n.
\]

Starting from a deterministic hypothesis $W_0\in\cH$, at each time $t=1,\ldots,n$ the learner observes $Z_t$, constructs a random lower semicontinuous convex approximation $M_t:\cH\to\bbR$ of $\ell(\cdot,Z_t)$, and computes
\begin{equation}
    W_t
\ceq
    \argmin_{h\in\cH}
    \lcb{M_t(h)+\frac{\lno{h-W_{t-1}}^2}{2\eta}},
\label{update}
\end{equation}
where $\eta>0$ is a constant stepsize.
We assume that $M_t$ is jointly measurable with respect to $\cF_t$ and the Borel $\sigma$-algebra on $\cH$.

Following Condition~(C.ii) of \citet{asi}, we require these approximations to agree with the observed loss at $W_{t-1}$.
We also control how quickly each approximation can decrease away from that point, using the same uniform Lipschitz bound $G$ as for the observed losses.
More precisely, we require that, almost surely,
\begin{equation}
    \ell(W_{t-1},Z_t)-G\lno{h-W_{t-1}}
\le
    M_t(h)\le\ell(h,Z_t),
\qquad
    \textrm{for every }h\in\cH.
\label{model}
\end{equation}
Since $M_t(W_{t-1})=\ell(W_{t-1},Z_t)$, the lower bound in \eqref{model} controls how much $M_t$ can decrease relative to its value at $W_{t-1}$, without requiring $M_t$ to be Lipschitz on $\cH$.
In particular, we notice \eqref{model} holds whenever $M_t$ lies between the observed loss $\ell(\cdot,Z_t)$ and an affine supporting function of that loss at $W_{t-1}$ whose slope has norm at most $G$.
We remark that a similar one-sided Lipschitz condition was imposed by \citet[Assumption~(B4), equation~(4.2)]{davis}, who allowed a random coefficient with finite second moment in place of $G$.

Notice that, since $\cH$ is nonempty, closed, and convex, extending the objective in \eqref{update} by $+\infty$ outside $\cH$ yields a proper, lower semicontinuous, and $1/\eta$-strongly convex function on $\bbR^d$.
By \citet[Theorem~5.25(a)]{beck}, it follows that the minimizer in \eqref{update} exists and is unique.
Furthermore, it is easy to see that $W_t$ is $\cF_t$-measurable.\footnote{Fix a countable dense subset of the relative interior of $\cH$.
The infimum of any finite lower semicontinuous convex function on $\cH$ coincides with its infimum over this subset.
An induction argument then gives a sequence of $\cF_t$-measurable approximate minimizers of the objective in \eqref{update}, which converge to $W_t$ by strong convexity.}

We stress that the lower bound in \eqref{model} does not follow only from requiring that $M_t$ is a convex lower approximation that agrees with the observed loss at $W_{t-1}$ and, in fact, in Appendix~\ref{app:boundary}, we show that omitting this condition can prevent the learner from attaining vanishing excess risk, even on an interval.

Let $D$ be an upper bound on the distance from $W_0$ to the set of population risk minimizers, that is,
\[
    \inf\lcb{\lno{W_0-h}:h\in\cH,\ R_\mu(h)=R_\mu^\star}
\le
    D.
\]
We will formulate our guarantees in terms of $D$ and $G$, without imposing a bound on the diameter of $\cH$.
When upper bounds on these quantities are known, the learner can use them to tune $\eta$.
Throughout, we assume $D,G>0$, since the remaining cases admit trivial solutions.

\paragraph{Two extreme instances: stochastic proximal point and projected stochastic subgradient.}
\label{par:SPM-SSM}
Two natural extreme choices for $M_t$ satisfying \eqref{model} are the observed loss itself and one of its affine supporting functions at $W_{t-1}$ with slope of norm at most $G$.
The first choice
\[
    M_t(h)
\ceq
    \ell(h,Z_t)
\]
leads to the stochastic proximal point method studied by \citet{ryu}, upon extending the loss by $+\infty$ outside $\cH$.
\citet[pp.~11--12]{patrascu} also formulate this update in the setting of stochastic constraints (which includes our setting by taking a deterministic constraint set and extending the loss to a convex $G$-Lipschitz function on $\bbR^d$), but their convergence analysis deals with an update that first takes an unconstrained proximal step and then projects onto the sampled constraint set.
For this alternative method, \citet[Theorem~5]{patrascu} obtain expectation guarantees for the weighted average of the iterates in the convex Lipschitz setting, while, under differentiability and additional strong convexity assumptions, they also establish a last-iterate guarantee, bounding the expected squared distance of the last iterate to the minimizer by a geometrically decreasing term plus a residual term \citep[Theorem~10]{patrascu}.

For the second choice, let $G_t$ be an $\cF_t$-measurable supporting vector of $\ell(\cdot,Z_t)$ at $W_{t-1}$ with $\lno{G_t}\le G$ and set
\[
    M_t(h)
\ceq
    \ell(W_{t-1},Z_t)+\lan{G_t,h-W_{t-1}}.
\]
This gives the projected stochastic subgradient method.
Indeed, since
\begin{align*}
    M_t(h)+\frac{\lno{h-W_{t-1}}^2}{2\eta}
&=
    \ell(W_{t-1},Z_t)
    +\lan{G_t,h-W_{t-1}}
    +\frac{\lno{h-W_{t-1}}^2}{2\eta}
\\
&=
    \ell(W_{t-1},Z_t)
    +\frac{\lno{h-W_{t-1}+\eta G_t}^2}{2\eta}
    -\frac{\eta}{2}\lno{G_t}^2,
\end{align*}
and the first and last terms on the right-hand side are independent
of $h$, \eqref{update} reduces to
\[
    W_t
=
    \argmin_{h\in\cH}\lno{h-(W_{t-1}-\eta G_t)}^2
=
    \Pi_{\cH}(W_{t-1}-\eta G_t),
\]
where $\Pi_{\cH}$ denotes the Euclidean projection onto $\cH$.

Intermediate choices can allow the learner to keep more information about the observed loss than an affine supporting function while keeping the proximal subproblem computationally manageable.
We discuss several such choices from the literature in Section~\ref{sec:methods}.

\subsection{A common inequality for all updates}

Although the computational properties of these methods may differ considerably, their statistical analysis has a common starting point.
\citet[Lemmas~3.3--3.4 in the preprint]{asi} derive a one-step inequality with a remainder involving the squared norm of a sample subgradient at the current iterate.
The following lemma derives an analogous inequality with remainder $\eta^2G^2$ directly from \eqref{model}, without assuming that $M_t$ is subdifferentiable throughout $\cH$.
Importantly for our subsequent analysis, the inequality holds almost surely simultaneously for all comparison hypotheses.
This allows us to use comparison hypotheses that depend on future observations.

\begin{restatable}[One-step inequality]{lemma}{onestep}
\label[lemma]{models}
Almost surely, for every $t=1,\ldots,n$ and every $u\in\cH$,
the update \eqref{update} satisfies
\begin{equation}
    2\eta\brb{\ell(W_{t-1},Z_t)-\ell(u,Z_t)}
\le
    \lno{W_{t-1}-u}^2-\lno{W_t-u}^2+\eta^2G^2.
\label{step}
\end{equation}
\end{restatable}
We defer the proof of \cref{models} to Appendix~\ref{app:one-step}.

Notice that if we take $u=W_{t-1}$ in \eqref{step}, we obtain
\[
    0
\le
    -\lno{W_t-W_{t-1}}^2+\eta^2G^2,
\]
and hence
\[
    \lno{W_t-W_{t-1}}\le\eta G.
\]
Furthermore, by the Lipschitz continuity of $R_\mu$ and
the definition of $D$,
\begin{align*}
    \Delta_\mu(W_0)
&\le
    G\cdot \inf\lcb{\lno{W_0-h}:h\in\cH,\ R_\mu(h)=R_\mu^\star}
\le
    DG.
\end{align*}
Consequently, for every $t=0,\ldots,n$, almost surely,
\begin{align}
    \Delta_\mu(W_t)
\le
    \Delta_\mu(W_0)+G\lno{W_t-W_0}
\le
    DG+G\sum_{s=1}^t\lno{W_s-W_{s-1}}
\le
    DG+t\eta G^2.
\label{eq:deterministic-risk-bound}
\end{align}

\subsection{Learning by averaging the iterates}

So far, we have specified how the learner constructs a sequence of hypotheses $W_0,\ldots,W_n$.
We still need to specify which hypothesis it returns after observing the entire sample.
A natural choice, suggested by \eqref{step}, is to return the averaged iterate
\[
    \overline W_n
\ceq
    \frac1n\sum_{t=0}^{n-1}W_t.
\]
The advantage of averaging $W_0,\ldots,W_{n-1}$ is that the left-hand side of \eqref{step} evaluates the performance of $W_{t-1}$ on the newly observed example $Z_t$.
Since $W_{t-1}$ was constructed before observing $Z_t$, these two random variables are independent.
Consequently, the loss of $W_{t-1}$ on $Z_t$ provides an unbiased estimate of its population risk, conditional on the observations available before time $t$.
Taking expectations in \eqref{step} and summing over $t$ therefore gives a bound on the average population risk of $W_0,\ldots,W_{n-1}$.
Then, leveraging the convexity of $R_\mu$, we see that the same bound applies also to the population risk of their average.

We remark that expectation bounds for averaged iterates were already available in the literature for families of updates that include both the projected stochastic subgradient and the stochastic proximal point methods.
For constant stepsizes, \citet[Proposition~4 in the preprint]{asi} obtain an expectation bound of the same form as that in \cref{avg}, under a uniform bound on the second moments of the norms of the sample subgradients.
On the other hand, we notice that while their assumptions allow for sample subgradients of unbounded norm, they require $M_t$ to be subdifferentiable throughout $\cH$, which we do not assume.

By exploiting Lipschitz continuity to control the change in risk from one iterate to the next, \citet[Lemma~4.2 and Theorem~4.4, equation~(4.17)]{davis} obtain a related expectation bound for a stepsize-weighted average of $W_1,\ldots,W_n$.
We stress that, in our setting, Lipschitz continuity also allows us to transfer our guarantees to the average of $W_1,\ldots,W_n$.
Indeed, taking $u\ceq W_{t-1}$ in \eqref{step} yields $\lno{W_t-W_{t-1}}\le\eta G$, and hence
\[
    \labs{
        R_\mu\lrb{\frac1n\sum_{t=1}^n W_t}
        -R_\mu(\overline W_n)
    }
\le
    \frac{G}{n}\lno{W_n-W_0}
\le
    \frac{G}{n}\sum_{t=1}^n\lno{W_t-W_{t-1}}
\le
    \eta G^2.
\]
Thus, up to constant factors, both guarantees in \cref{avg} hold for either choice of averaged iterate.

High-probability bounds were also available for the averaged iterate of the projected stochastic subgradient method.
In particular, \citet[Theorem~3.1]{liu-hp} obtain the optimal high-probability rate on a possibly unbounded domain, under a history-independent unbiased stochastic subgradient oracle with sub-Gaussian noise and with a constant stepsize chosen as a function of the desired confidence level.

Here, in the following proposition, we establish both expectation and high-probability guarantees for the averaged iterate of any adapted sequence satisfying \eqref{step}, even when $\cH$ is unbounded.
For the high-probability guarantee, we adapt the bounded-loss online-to-batch argument of \citet[Proposition~1 and Corollary~2]{onlinebatch}: although the loss differences need not be uniformly bounded when $\cH$ is unbounded, controlling with high probability the maximal distance of the iterates from a population minimizer allows us to apply the same concentration argument.

\begin{restatable}[Average-iterate guarantees]{proposition}{averageiterate}
\label[proposition]{avg}
For any adapted sequence of hypotheses satisfying
\eqref{step}, we have
\[
    \E\lsb{\Delta_\mu(\overline W_n)}
\le
    \frac{D^2}{2n\eta}+\frac{\eta G^2}{2}.
\]
Furthermore, for every $\delta\in(0,1)$, we have
\[
    \Pb\lsb{
        \Delta_\mu(\overline W_n)
        \le C\lrb{
            \frac{D^2}{n\eta}
            +\eta G^2\ln(e/\delta)
        }
    }
\ge
    1-\delta,
\]
where $C$ is a universal constant.
\end{restatable}
We defer the proof of \cref{avg} to Appendix~\ref{app:average}.

\paragraph{Tuning the stepsize.}
The two terms appearing in the expectation bound have opposite dependences on $\eta$.
The first decreases as $\eta$ increases, while the second increases.
Balancing them leads to the choice $\eta_0\ceq D/(G\sqrt n)$, which we refer to as the standard constant stepsize.
With $\eta\ceq \eta_0$, we obtain
\begin{align*}
    \E\lsb{\Delta_\mu(\overline W_n)}
\le
    \frac{D^2}{2n}\frac{G\sqrt n}{D}
    +\frac{DG}{2\sqrt n}
=
    \frac{DG}{\sqrt n}.
\end{align*}
Similarly, for a prescribed confidence level $1-\delta$, choosing $\eta\ceq D/(G\sqrt{n\ln(e/\delta)})$ yields
\[
    \Delta_\mu(\overline W_n)
\le
    2CDG\sqrt{\frac{\ln(e/\delta)}{n}}
\]
with probability at least $1-\delta$.
Furthermore, if $\ln(e/\delta)\ge n$, the deterministic bound on the population excess risk yields
\begin{align*}
    \Delta_\mu(\overline W_n)
\le
    \frac1n\sum_{t=0}^{n-1}\Delta_\mu(W_t)
\le
    DG+n\eta G^2
=
    DG\lrb{1+\sqrt{\frac{n}{\ln(e/\delta)}}}
\le
    2DG.
\end{align*}
Combining the two bounds, with probability at least
$1-\delta$,
\[
    \Delta_\mu(\overline W_n)
\le
    C'DG\min\lcb{1,\sqrt{\frac{\ln(e/\delta)}{n}}},
\]
for a universal constant $C'$.

The expectation rate is minimax optimal, independently of the dimension, as is the PAC rate for every $\delta\in(0,1/8]$, by the classical statistical lower bounds recalled in Appendix~\ref{sharp:affine}.

\paragraph{Confidence-independent tuning.}
Notice that the stepsize used to obtain the optimal PAC guarantee depends on $\delta$.
In general, this dependence cannot be avoided if the algorithm is run on the original hypothesis space.
Indeed, even in dimension one with affine sample losses, no constant stepsize chosen independently of probability law $\mu$, the sample, and the desired confidence level can attain the minimax PAC rate simultaneously at every confidence level.
This remains true even if $D$ is known and the stepsize is randomized (see \cref{prop:average-confidence}).

If $D$ is known, however, this limitation can be overcome by running the algorithm on the restricted hypothesis space $\cH\cap\overline B(W_0,D)$.
Indeed, this set contains a population risk minimizer $u$, so restricting the hypothesis space does not change the minimal population risk.
Furthermore, every iterate satisfies $\lno{W_t-u}\le2D$.
Therefore, the martingale concentration argument provided in \cref{app:average} can be applied directly, without stopping the trajectory.
Choosing $\eta\ceq\eta_0$ then gives a single learning algorithm that attains the minimax rate in expectation and the minimax PAC rate for every $\delta\in(0,1/8]$.
In particular, no restriction of the hypothesis space is needed if its diameter is already at most $2D$.

These results establish the statistical optimality of the learning paradigm described above when the learner returns the averaged iterate, and also raise a natural question: is averaging necessary to attain the minimax rates, or can we instead return the hypothesis $W_n$ computed after observing the final example?
If the same rates are attainable by returning the last iterate, can they also be attained simultaneously at every confidence level with a constant stepsize chosen independently of $\delta$?
We address these questions in the next section.

\section{Learning by returning the last iterate}
\label{sec:results}

The argument underlying \cref{avg} controls the sum of the excess risks of the hypotheses $W_0,\ldots,W_{n-1}$.
However, controlling this sum does not necessarily give a satisfactory bound on the excess risk of any given hypothesis along the trajectory, and it is therefore not clear whether returning $W_n$ can provide the same statistical guarantees as returning $\overline W_n$.

The last iterate question has been studied for the stochastic subgradient method in the more general setting of stochastic optimization.
In this setting, the learner seeks to minimize an unknown convex objective to which it has access only through a stochastic subgradient oracle.
At each iteration, the distribution of the vector returned by the oracle may depend on the entire history of the interaction, provided that its conditional expectation given this history and the current query is a subgradient of the objective at the queried point.

For constant stepsizes, \citet[Theorems~3.1 and~3.3]{liuzhou} obtained last-iterate bounds even on unbounded domains, assuming uniformly bounded second moments of the oracle noise for the expectation bound and conditionally sub-Gaussian oracle noise for the high-probability bound.
For convex Lipschitz objectives, optimizing the constant stepsize in their bounds yields rates of order $\sqrt{\ln(n)/n}$ in expectation and $\sqrt{\ln(n)\ln(e/\delta)/n}$ in high probability, for fixed initial distance, Lipschitz constant, and noise level.

For the constant stepsize $\eta=\Theta(n^{-1/2})$, \citet[Open Problem~1]{koren} asked for the expected last-iterate convergence rate in fixed dimension, conjecturing the optimal order $n^{-1/2}$.
However, \citet[Theorem~1]{oracle} showed that, even in dimension two and with uniformly bounded stochastic subgradients, the best achievable worst-case rate in expectation over all constant stepsizes is of order $\sqrt{\ln n/(n\ln\ln n)}$, which is \emph{strictly worse} than $1/\sqrt n$.
Furthermore, Appendix~F.5 of their paper shows that the lower bound persists even when the distribution of the vector returned by the oracle depends only on the current query and not on the history of the interaction.

For the stochastic subgradient method, we remark that the statistical learning setting we deal with in this paper is a special case of the stochastic optimization setting discussed above, but the converse is not true, even if we restrict our attention to stochastic oracles whose response distributions depend only on the current query and not on the history of the interaction.
To see this, consider the objective $F\equiv0$ on $[-1,1]$ and an oracle that, when queried at $w$, returns
\[
    g(w,\xi)=\xi\cdot\I\lcb{w<0},
\]
where $\xi$ is drawn independently and uniformly from $\{-1,1\}$ at each query.
Clearly, this oracle is unbiased at every $w\in[-1,1]$.
Suppose that there exists a random convex loss function $\ell(\cdot,Z)$ such that, for every $w\in[-1,1]$, there is a random subgradient $g_Z(w)\in\partial\ell(w,Z)$ having the same distribution as $g(w,\xi)$.
By monotonicity of the subdifferential, we must have
\[
    g_Z(-1/2)
\le
    g_Z(1/2)
\]
almost surely.
However, this is impossible, since $g_Z(1/2)$ is zero almost surely, whereas $g_Z(-1/2)$ equals one with probability $1/2$.

We remark that this example only serves to establish that the statistical learning setting is a strict special case of the more general stochastic optimization setting (after all, since $F\equiv0$, every hypothesis is optimal, and hence this example cannot yield any nontrivial lower bound on the convergence rate).
However, the additional structure of the statistical learning setting also rules out certain pathological behaviors of the last iterate that can arise in the more general setting.
In fact, while the lower bound of \citet{oracle} precludes the optimal worst-case rate for constant stepsizes in the more general stochastic optimization setting, we will show that this rate is attainable in our setting in every fixed dimension with a suitable constant stepsize: as explained in Appendix~\ref{app:select}, our proof crucially exploits the convexity of each individual sample loss to relate its values and subgradients at different hypotheses.

\subsection{Last-iterate guarantees}

By \cref{models}, every learning method defined by \eqref{update} and satisfying \eqref{model} generates a sequence of hypotheses satisfying the one-step inequality \eqref{step}.
Our main result applies more generally to any adapted sequence of hypotheses satisfying this inequality.
How well can we guarantee that the last iterate performs if all we know about the method is that it satisfies \eqref{step}?
We first give a bound that holds for every such method.
In Section~\ref{sec:dimension} we show that this bound gives the sharp worst-case rates over the entire family after optimizing the constant stepsize.

\begin{restatable}[Last-iterate guarantees]{theorem}{lastiterate}
\label[theorem]{main}
Let $Z_1,\ldots,Z_n$ be i.i.d.\ with law $\mu$. On a nonempty closed
convex set $\cH\subseteq\R^d$, let the jointly measurable sample losses
be convex and $G$-Lipschitz, with finite population risk $R_\mu$ attaining
its minimum. Let $W_0\in\cH$ be deterministic and within distance $D$ of the
minimizer set. For $t=1,\ldots,n$, let $W_t\in\cH$ be measurable with
respect to $Z_1,\ldots,Z_t$ and independent initial randomization.
Assume that for a fixed $\eta>0$, almost surely for every $t$ and $u\in\cH$,
\[
 2\eta(\ell(W_{t-1},Z_t)-\ell(u,Z_t))
 \le\|W_{t-1}-u\|^2-\|W_t-u\|^2+\eta^2G^2 .
\]
Write $\Delta_\mu(w)=R_\mu(w)-\min_{\cH}R_\mu$.
There exists a universal constant $C$ such that
\begin{equation}
    \E\lsb{\Delta_\mu(W_n)}
\le
    C\lrb{
        \frac{D^2}{n\eta}
        +\eta G^2\min\lcb{d,1+\ln n}
    }.
\label{main:expected}
\end{equation}
Furthermore, for every $\delta\in(0,1)$, with probability at least $1-\delta$,
\begin{equation}
    \Delta_\mu(W_n)
\le
    C\lrb{
        \frac{D^2}{n\eta}
        +\eta G^2\lrb{\min\lcb{d,1+\ln n}+\ln(1/\delta)}
    }.
\label{main:pac}
\end{equation}
\end{restatable}

The proof of \cref{main} is given in Appendix~\ref{app:main-proof}.
We prove the high-probability bound directly on possibly unbounded domains and deduce the expectation bound by integration.
One of the main difficulties in the proof is that we need to compare the last iterate with earlier iterates along directions that depend on the entire sample.
To this end, we establish a probabilistic result for partial sums of i.i.d.\ random vectors that holds simultaneously in all directions (\cref{sign:theorem}), which constitutes one of the main technical contributions of this paper and may be of independent interest.

\subsection{Minimax optimality}
\label{sec:minimax}
We now establish the minimax optimality of our guarantees for the averaged iterate and, in every fixed dimension, for the last iterate.

For every $d\ge1$ and $D,G>0$, let $\mathfrak C_d(D,G)$ denote the class of instances consisting of a convex learning problem $(\cH,\cZ,\ell)$, a deterministic initial hypothesis $W_0\in\cH$, and a probability law $\mu$ on $\cZ$ satisfying the assumptions above with parameters $D$ and $G$.

A learning algorithm $A$ is given the learning problem, the initial hypothesis, and the bounds $D$ and $G$, but not the underlying law $\mu$.
After observing an i.i.d.\ sample of size $n$, it returns a possibly randomized hypothesis $\widehat h_{A,n}\in\cH$.

We denote by $\cE_n(A)$ the worst-case expected excess risk of $A$ over $\mathfrak C_d(D,G)$.
Similarly, for every $\delta\in(0,1)$, we denote by $\cQ_{n,\delta}(A)$ the worst-case value, over the same class, of
\[
    \inf\lcb{
        r\ge0:
        \Pb\lsb{\Delta_\mu(\widehat h_{A,n})\le r}
        \ge1-\delta
    }.
\]

Information-theoretic lower bounds for stochastic convex optimization were developed, for example, by \citet{agarwal-oracle}.
In our setting, however, the learner observes the sample itself rather than just the responses of a stochastic oracle.
A classical application of Le Cam's two-point method \citep[Theorem~2.2]{tsybakov}, which we recall in Appendix~\ref{sharp:affine}, together with the upper bounds in \cref{avg}, establishes the minimax rates
\[
    \inf_A\cE_n(A)
    \asymp
    \frac{DG}{\sqrt n}
\]
and, for every $\delta\in(0,1/8]$,
\[
    \inf_A\cQ_{n,\delta}(A)
    \asymp
    DG\min\lcb{1,\sqrt{\frac{\ln(e/\delta)}{n}}}.
\]
Here the infima are taken over all learning algorithms, and the comparison constants are universal.
In fact, both lower bounds already hold for the single statistical learning problem $(\cH,\cZ,\ell)$ defined by $\cH\ceq[-D,D]$, $\cZ\ceq\lcb{-1,1}$, and $\ell(h,z)\ceq Gzh$, with initial hypothesis $W_0\ceq0$, which can be embedded in any dimension $d\ge1$.
Thus, even when the only unknown quantity is the probability law $\mu$, no learning algorithm can improve these rates in general.
Adding the constant $DG$ to the loss makes it nonnegative without changing the excess risk, showing that the minimax rates remain unchanged when restricting $\mathfrak C_d(D,G)$ to instances with nonnegative sample losses.

We have already seen that, by suitably tuning the constant stepsize, the averaged iterate attains both minimax rates.
Our results show that, in every fixed dimension, averaging is not necessary to attain these rates.
Indeed, by \eqref{main:expected}, the standard constant stepsize $\eta_0$ allows the last iterate to attain the minimax rate in expectation, up to a constant depending only on $d$.
Similarly, at any prescribed confidence level $1-\delta$, with $\delta\in(0,1/8]$, the last iterate attains the corresponding minimax rate, up to a constant depending only on $d$, by choosing
\[
    \eta\ceq\frac{D}{G\sqrt{n\ln(e/\delta)}}.
\]
This follows from \eqref{main:pac} when $\ln(e/\delta)\le n$, and from the deterministic bound $\Delta_\mu(W_n)\le DG+n\eta G^2$ otherwise.

\paragraph{Implications for the projected stochastic subgradient and stochastic proximal point methods.}
As discussed in \cref{par:SPM-SSM}, both the projected stochastic subgradient method and the stochastic proximal point method fall within our framework and therefore inherit the last-iterate guarantees established above.
To the best of our knowledge, these are the first optimal last-iterate guarantees with a constant stepsize for either method, except for the expectation guarantee for the projected stochastic subgradient method in dimension one.

For the projected stochastic subgradient method, optimal last-iterate rates in expectation and with high probability were already known, but required suitably designed decreasing stepsizes, see \citet[Theorem~1 of the full preprint]{jain} and \citet[Theorems~3.4--3.5 of the revised preprint]{liuzhou}.
Our results show that, in the statistical learning setting and in every fixed dimension, varying the stepsize throughout the run is not necessary to attain these rates.
In fact, a suitably tuned constant stepsize can yield a strictly better worst-case rate than the classical decreasing schedule with stepsizes proportional to $1/\sqrt t$, for which the expected excess risk of the last iterate can be of order $(\ln n)/\sqrt n$ even in one-dimensional statistical learning problems \citep[Theorem~2]{anytime}.

For the stochastic proximal point method, on the other hand, our results directly improve the guarantees previously available for constant stepsizes.
Even in the more specific setting of uniformly sampled finite sums, \citet[Corollary~4.3 of the revised preprint]{vaidyan} obtained an expected last-iterate bound of order $(\ln n)/\sqrt n$ with a constant stepsize and noted that an optimal last-iterate rate under mere convexity was unknown to them.
Our results remove this logarithmic factor in every fixed dimension and, in addition, establish optimal high-probability guarantees.

\subsection{Sharpness for every constant stepsize}
\label{sec:sharpness}
We have established that our methods are minimax optimal in every fixed dimension when the constant stepsize is suitably chosen.
We now ask a more specific question: are our last-iterate bounds sharp for every choice of the constant stepsize?

For a given constant stepsize $\eta>0$, let $\cA_\eta$ be the family of learning algorithms that construct an adapted sequence of hypotheses satisfying \eqref{step} and return the last iterate.
In this subsection we fix an arbitrary $A_\eta\in\cA_\eta$ and allow the comparison constants to depend on the dimension.
We write $a\asymp_d b$ when the two quantities coincide up to positive multiplicative constants depending only on $d$.

\begin{restatable}[Sharpness of the last-iterate guarantees]
{theorem}{lastiteratesharpness}
\label[theorem]{thm:sharp}
For every constant stepsize $\eta>0$ and every learning algorithm $A_\eta$ that constructs an adapted sequence of hypotheses satisfying \eqref{step} and returns the last iterate,
\[
    \cE_n(A_\eta)
\asymp_d
    \min\lcb{DG,\frac{D^2}{n\eta}}+\eta G^2.
\]
Furthermore, for every $\delta\in(0,1/8]$,
\[
    \cQ_{n,\delta}(A_\eta)
\asymp_d
    \min\lcb{DG,\frac{D^2}{n\eta}}
    +\eta G^2\min\lcb{n,\ln(e/\delta)}.
\]
Both characterizations remain valid when the worst cases are taken only over instances with nonnegative sample losses, even if $A_\eta$ is defined only on this restricted class.
\end{restatable}

There are two different mechanisms behind these lower bounds, both of which can be illustrated using nonnegative sample losses on the half-line.

The first concerns the cost of choosing a stepsize that is too small.
Even in the absence of randomness, such a choice may prevent the iterates from approaching the population risk minimizer sufficiently quickly.
This gives rise to the term
\[
    \min\lcb{DG,\frac{D^2}{n\eta}}.
\]

The second concerns the sensitivity of the last iterate to unfavorable observations.
Since the last observation is unfavorable with constant probability in our construction, it can force the iterate to move away from the population risk minimizer, giving rise to the term $\eta G^2$ in expectation.
More generally, a sequence of $k$ consecutive unfavorable observations at the end of the sample can force the excess risk of the last iterate to be at least $k\eta G^2/2$ with probability $4^{-k}$.
Choosing $k$ of the order of $\min\lcb{n,\ln(e/\delta)}$ gives rise to the term $\eta G^2\min\lcb{n,\ln(e/\delta)}$ in the lower bound for the upper quantiles.\footnote{A run of $k$ unfavorable observations at the end of the sample also gives a negative answer to a question raised by \citet[Section~7]{harvey}.
For the projected stochastic subgradient method with $\eta_t=1/\sqrt t$, the $O((\ln n+\sqrt{\ln(1/\delta)})/\sqrt n)$ high-probability bound they suggest for the last iterate in the Lipschitz case fails even for i.i.d.\ affine losses on $[0,1]$ (see Appendix~\ref{sharp:smallsection}).}

Importantly, neither construction relies on a particular choice of the approximation $M_t$: the lower bounds follow from the one-step inequality \eqref{step} alone.

The upper bounds follow by combining \cref{main} with the deterministic estimate $\Delta_\mu(W_n)\le DG+n\eta G^2$ established in \eqref{eq:deterministic-risk-bound}.
We give the proof in Appendix~\ref{sharp:smallsection}.

\subsection{Dependence on dimension}\label{sec:dimension}

The characterization in \cref{thm:sharp} determines the dependence of the worst-case expected excess risk and the worst-case upper quantiles on all parameters except the dimension $d$.
This is an important difference between our guarantees for the last iterate and those for the averaged iterate, since the latter attain the minimax rates with universal constants.
It is therefore natural to ask whether the dependence on dimension in our last-iterate guarantees is an artifact of our analysis or an inherent limitation of returning the last iterate.
Here, we investigate this question both in expectation and in high probability.

We first seek the best guarantee that holds uniformly over $\cA_\eta$.
For instance, in expectation we are interested in
\[
    \inf_{\eta>0}\ \sup_{A\in\cA_\eta}\cE_n(A).
\]
Recall that $\cE_n(A)$ already takes the supremum over the instances in $\mathfrak C_d(D,G)$.
Thus we choose a single constant stepsize and ask how large the expected excess risk can be as we vary both the method and the learning problem.
This differs from the statistical minimax question in Section~\ref{sec:minimax}, where the learner is free to choose the algorithm as well.

Let us first consider the deterministic projected subgradient method.
For one-Lipschitz convex objectives on the Euclidean unit ball, \citet[Theorems~3.6 and~3.11]{liulu} established worst-case lower bounds of order $(\ln d)/\sqrt n$ for every $1\le d\le n$, for the constant stepsize $\eta \ceq 1/\sqrt n$.
These results show that a dependence on dimension is unavoidable for the standard constant stepsize, but leave open whether it can be reduced by choosing the constant stepsize differently.

For every constant stepsize $\eta>0$, \citet[Theorem~3.4]{zamani-glineur} established a dimension-independent upper bound of order
\[
    \frac{D^2}{n\eta}+\eta G^2(1+\ln n).
\]
While the standard constant stepsize gives a bound of order $DG(1+\ln n)/\sqrt n$, choosing $\eta\asymp\eta_0/\sqrt{1+\ln n}$ yields the improved rate $DG\sqrt{(1+\ln n)/n}$.
They established its optimality over constant stepsizes when the dimension is unrestricted, through worst-case instances in dimension $n+1$ \citep[Theorems~3.6--3.7]{zamani-glineur}.

More recently, \citet[Theorem~3]{det} established a dimension-dependent upper bound of order $D^2/(n\eta)+\eta G^2d$ for every constant stepsize $\eta>0$.
Combining their upper bound with that of \citet{zamani-glineur} gives a bound of order
\[
    \frac{D^2}{n\eta}+\eta G^2\min\lcb{d,1+\ln n}.
\]
Moreover, the lower-bound constructions of \citet[Theorem~8 and proof of Theorem~4]{det} show that the worst-case last-iterate error is at least of order
\[
    \eta G^2\min\lcb{d,1+\ln n}
\]
for every constant stepsize $\eta>0$, every dimension $d\ge1$, and every horizon $n\ge2$, with universal comparison constants.
Thus, choosing $\eta\asymp\eta_0/\sqrt{\min\lcb{d,1+\ln n}}$ yields the rate
\[
    DG\sqrt{\frac{\min\lcb{d,1+\ln n}}{n}},
\]
which, by the matching lower bound of \citet[Theorem~4]{det}, is optimal over all constant stepsizes.
Here, the worst case is taken over both convex objectives and admissible subgradient oracles.

Since the deterministic subgradient method is a special case of our stochastic subgradient method in which all observations determine the same loss function, these lower bounds also apply to our statistical learning setting.
Thus, even after optimizing the constant stepsize, the rate $DG/\sqrt n$ cannot be attained with a dimension-independent constant if the guarantee is required to hold uniformly over all admissible choices of supporting vectors of norm at most $G$.

How close can we get to these lower bounds in our statistical learning setting?

We can match them. In fact, the projected stochastic subgradient method (SsGM) alone accounts for the worst-case rates of the entire family, even if we fix the rule for choosing supporting vectors in advance.

Write
\[
 B_\eta=\min\{DG,D^2/(n\eta)\},\qquad t=\min\{n,\ln(1/\delta)\}.
\]
Here $\asymp$ denotes equality up to universal multiplicative constants.

\begin{theorem}[Sharp worst-case guarantees over the family]\leavevmode\phantomsection\label[theorem]{rev-rates}\ignorespaces
For every $n,d\ge1$, $D,G>0$ and $\delta\in(0,1)$,
\begin{align*}
 \inf_{\eta>0}\ \sup_{A\in\cA_\eta}\cE_n(A)
 &\asymp DG\sqrt{\frac{\min\{d,1+\ln n\}}{n}},\\
 \inf_{\eta>0}\ \sup_{A\in\cA_\eta}\cQ_{n,\delta}(A)
 &\asymp DG\min\left\{1,\sqrt{\frac{\min\{d,1+\ln n\}+\ln(1/\delta)}{n}}\right\}.
\end{align*}
More precisely, for every constant stepsize $\eta>0$,
\begin{align*}
 \sup_{A\in\cA_\eta}\cE_n(A)
   &\asymp B_\eta+\eta G^2\min\{d,1+\ln n\},\\
 \sup_{A\in\cA_\eta}\cQ_{n,\delta}(A)
   &\asymp B_\eta+\eta G^2\big(\min\{d,1+\ln n\}+t\big).
\end{align*}

All these comparisons remain valid up to universal factors if we restrict $\cA_\eta$ to the methods defined by \eqref{update} and \eqref{model}, or even to SsGM with any given admissible rule for choosing supporting vectors.
They also hold if we restrict the instances to nonnegative sample losses.
For SsGM, these lower bounds already hold for differentiable sample losses on $\R^d$.
The subgradient is then unique, so the lower bounds do not rely on an adversarial choice of subgradients.
In fact, the sample losses in these examples can be chosen to be nonnegative and $C^\infty$.
\end{theorem}
\begin{proof}
For $n\eta G\le D$, \eqref{eq:deterministic-risk-bound} gives the upper bound $2DG$.
For $n\eta G>D$, combine \cref{main} with the deterministic bound $2n\eta G^2$.

For the reverse inequalities, it suffices to prove the lower bounds for SsGM with an arbitrary admissible choice of supporting vectors.
Indeed, every such method satisfies \eqref{model} and hence belongs to $\cA_\eta$ by \cref{models}.
\Cref{mx-fixed} in Appendix~\ref{mx-classes} gives these lower bounds. In particular, the examples that force the dependence on dimension have unique gradients along the trajectory.

For the optimized bounds, $B_\eta=DG$ when $\eta\le D/(nG)$. For larger stepsizes apply the arithmetic-geometric mean inequality. The matching upper bounds follow by taking, respectively,
\[
 \eta_{\rm E}=\frac{\eta_0}{\sqrt{\min\{d,1+\ln n\}}},\qquad
 \eta_\delta=\frac{\eta_0}{\sqrt{\min\{d,1+\ln n\}+t}}.
\]
\end{proof}

Compared with the statistical minimax rates of Section~\ref{sec:minimax}, the cost of returning the last iterate in the worst case over this family is therefore of order
\[
 \sqrt{\min\{d,1+\ln n\}}
 \qquad\text{and}\qquad
 \sqrt{\frac{\min\{d,1+\ln n\}+t}{1+t}},
\]
in expectation and at confidence level $1-\delta$, $\delta\in(0,1/8]$, respectively.
In particular, once $\ln(1/\delta)\ge\min\{d,1+\ln n\}$, the prescribed tuning is statistically optimal in every dimension.
At the standard constant stepsize $\eta_0$, the worst-case expected excess risk over the family is of order $DG\min\{d,1+\ln n\}/\sqrt n$.

For comparison, a characterization analogous to that of \cref{thm:sharp}, but with a precise dependence on dimension, is available in expectation for the projected stochastic subgradient method in the more general stochastic optimization setting.
In this comparison the objective is $G$-Lipschitz, and both the conditional mean of the oracle response (a supporting vector relative to the feasible set) and the centered oracle noise have norm at most $G$ almost surely. With these conventions, \citet[Theorem~1, $p=\infty$]{oracle} showed that, for $d\ge2$, the worst-case expected last-iterate error after $n$ updates (terminal index $n+1$ in their notation) is of order
\[
    \min\lcb{DG,\frac{D^2}{n\eta}}+\eta G^2b_{d,n},
    \qquad
    b_{d,n}
\ceq
    \max\lcb{
        1,
        \frac{\ln n}{\ln\brb{e+(\ln n)/d}}
    },
\]
with universal comparison constants, for every constant stepsize $\eta>0$.
The standard constant stepsize therefore gives a worst-case error of order $DGb_{d,n}/\sqrt n$, whereas choosing $\eta\asymp\eta_0/\sqrt{b_{d,n}}$ yields the optimal worst-case rate $DG\sqrt{b_{d,n}/n}$ over all constant stepsizes.

In every fixed dimension $d\ge2$, we have $b_{d,n}\asymp\ln n/\ln\ln n$ as $n\to\infty$.
Consequently, unlike in the deterministic setting and in our statistical learning setting, in the general stochastic optimization setting the last iterate cannot attain the optimal $n^{-1/2}$ rate, even after optimizing the constant stepsize.
In dimension one, instead, the standard constant stepsize attains the optimal rate $DG/\sqrt n$ in all three settings.
In particular, our expectation guarantee for the projected stochastic subgradient method in dimension one already follows from the case $p=\infty$ of \citet[Theorem~1]{oracle}.

When $d$ is at least a constant multiple of $1+\ln n$, the optimal worst-case rates of the projected subgradient method over constant stepsizes coincide, up to universal constants, in all three settings.
For $2\le d=o(\ln n)$, on the other hand, the ratio of $b_{d,n}$ to $\min\{d,1+\ln n\}$ diverges.
Thus, after optimizing the constant stepsize, the deterministic and statistical learning rates coincide up to universal factors in every dimension, and both improve on the general oracle rate throughout this range.

The upper bounds in \cref{rev-rates} apply to every method in $\cA_\eta$.
For an individual method, however, the dependence on dimension could be smaller.
For instance, the deterministic proximal point method provides no obstruction to a dimension-independent guarantee for the stochastic proximal point method.
Indeed, for every constant stepsize $\eta>0$, the deterministic proximal point method satisfies
\[
    \Delta_\mu(W_n)
\le
    \frac{D^2}{4n\eta}
\]
independently of the dimension \citep[Theorem~4.1]{taylor-ppa}.
It is therefore natural to ask whether this advantage over the subgradient method persists in the stochastic setting.
More precisely, does the expected excess risk of the last iterate of the stochastic proximal point method satisfy
\[
    \E\lsb{\Delta_\mu(W_n)}
\le
    C\lrb{\frac{D^2}{n\eta}+\eta G^2}
\]
for a universal constant $C$ independent of the dimension and for every constant stepsize $\eta>0$?
Any counterexample to this bound would necessarily involve random loss functions.

\subsection{Can the constant stepsize be chosen independently of the confidence level?}

Recall that, by restricting the hypothesis space to $\cH\cap\overline B(W_0,D)$, we were able to use the standard constant stepsize $\eta_0$ and obtain minimax-optimal PAC guarantees for the averaged iterate at every confidence level.
By \cref{thm:sharp}, the same choice does not provide such guarantees for the last iterate on the original hypothesis space.
Unlike for the averaged iterate, however, restricting the hypothesis space does not overcome this limitation.

Indeed, for both the projected stochastic subgradient method and the stochastic proximal point method, no constant stepsize chosen independently of $\mu$, the sample, and $\delta$ allows the last iterate to attain the minimax PAC rate simultaneously at every confidence level, even on bounded domains.
More precisely, on domains of diameter at most $2D$, the optimal multiplicative cost of choosing the stepsize independently of the confidence level is of order $(\ln n)^{1/4}$ if we restrict attention to $\delta\in[1/n,1/8]$, and of order $n^{1/6}$ if we consider all $\delta\in(0,1/8]$, up to constants depending only on $d$.
The lower bounds hold even if the stepsize is randomized, already in dimension one with affine sample losses.
We give the precise statement and its proof in \cref{prop:constant-confidence} in Appendix~\ref{app:constant-confidence}.

\section{Further instances of the learning framework}\label{sec:methods}

We now examine three further instances of our learning framework.
For each method, we show that the corresponding approximation satisfies \eqref{model} and discuss how our results improve upon the guarantees previously available for that method.
Throughout this section, minimax optimality in each fixed dimension refers to the rates established for the class $\mathfrak C_d(D,G)$, which remain unchanged when restricting attention to instances with nonnegative sample losses.

For the first two constructions, given an $\cF_t$-measurable supporting vector $G_t$ of $\ell(\cdot,Z_t)$ at $W_{t-1}$ satisfying $\lno{G_t}\le G$, we denote the corresponding affine supporting function by
\[
    L_t(h)
\ceq
    \ell(W_{t-1},Z_t)+\lan{G_t,h-W_{t-1}}.
\]

\subsection{Truncated approximations}

Suppose that, in addition to a supporting vector of the observed loss, the learner knows a measurable function $c:\cZ\to\bbR$ that lower-bounds the sample losses, in the sense that
\[
    c(z)
\le
    \inf_{h\in\cH}\ell(h,z)
\qquad
    \text{for all }z\in\cZ.
\]
For example, when the loss is nonnegative, one can always take $c(z)=0$.

Rather than using the affine approximation $L_t$, which may predict loss values smaller than this lower bound, the learner can use the approximation
\[
    M_t(h)
\ceq
    \max\lcb{L_t(h),c(Z_t)}.
\]
When each sample loss is bounded below on $\cH$, taking $c(z)\ceq \inf_{h\in\cH}\ell(h,z)$ gives the truncated approximation of \citet[Equation~(8)]{asi}.
By construction, $M_t$ is convex and continuous, and satisfies $L_t(h)\le M_t(h)\le\ell(h,Z_t)$ for every $h\in\cH$.
It therefore satisfies \eqref{model}.

The resulting update is particularly simple when the unconstrained minimizer is feasible.
If $G_t=0$, the approximation $M_t$ is constant and hence $W_t=W_{t-1}$.
If $G_t\ne0$, the unconstrained minimizer of the objective in \eqref{update} is
\begin{equation}
    W_{t-1}
    -
    \min\lcb{
        \eta,
        \frac{\ell(W_{t-1},Z_t)-c(Z_t)}{\lno{G_t}^2}
    }G_t.
\label{eq:truncated-update}
\end{equation}

To see this, notice that $M_t(h)$ depends on $h$ only through $\lan{G_t,h-W_{t-1}}$.
Any displacement orthogonal to $G_t$ leaves the value of $M_t$ unchanged while increasing the quadratic penalty.
Moreover, moving in the direction of $G_t$ cannot decrease $M_t$.
The unconstrained problem therefore reduces to minimizing, over $\alpha\ge0$,
\[
    \max\lcb{
        \ell(W_{t-1},Z_t)-\alpha\lno{G_t}^2,
        c(Z_t)
    }
    +\frac{\alpha^2\lno{G_t}^2}{2\eta}.
\]
If the affine approximation evaluated at $W_{t-1}-\eta G_t$ is at least $c(Z_t)$, the minimizing value of $\alpha$ is $\eta$.
Otherwise, the minimum is attained at the point where the affine approximation reaches $c(Z_t)$.

If the point in \eqref{eq:truncated-update} belongs to $\cH$, it is also the solution of the constrained problem \eqref{update}.
Otherwise, the constrained problem must be solved separately.

Whenever the unconstrained update is feasible, the truncated approximation method reduces to a stochastic subgradient method with an adaptive stepsize bounded above by $\eta$.
In particular, for $\cH=\bbR^d$, differentiable sample losses that are bounded below, and $c(z)=\inf_{h\in\cH}\ell(h,z)$, we recover the stochastic gradient method with capped stochastic Polyak stepsizes ($\mathrm{SPS}_{\max}$) of \citet[Equation~(3)]{loizou-sps}, with their scaling parameter set to one.
\citet[Section~3]{orvieto-sps} extend this stepsize rule to the case where $c(z)$ is only a lower bound on the sample loss, as we allow here.
Although the stepsizes of these methods may vary from one iteration to the next when viewed as stochastic gradient methods, we see that they fall within our framework with a constant proximal stepsize $\eta$.

Consequently, by \cref{main}, with a suitably tuned constant proximal stepsize $\eta$, the truncated approximation method attains the minimax rates in every fixed dimension when it returns its last iterate, both in expectation and with high probability.
To the best of our knowledge, these are the first such guarantees.
For convex Lipschitz sample losses, the guarantees obtained by \citet[Theorem~3]{orabona-dorazio-polyak} for $\mathrm{SPS}_{\max}$ concern the averaged iterate and include a residual term that need not vanish as the sample size grows.
For the last iterate, \citet[Propositions~2--3 in the preprint]{asi} establish convergence guarantees for truncated approximations under additional shared-minimizer and growth assumptions that we do not require.

\subsection{Bundle approximations}

Another way to obtain a more accurate approximation of the observed loss is to construct supporting affine functions at several hypotheses, rather than only at $W_{t-1}$.

Suppose that, after observing $Z_t$, the learner constructs a finite collection of supporting affine functions $L_{t,1},\ldots,L_{t,k_t}$ of $\ell(\cdot,Z_t)$, one of which is the supporting function $L_t$ at $W_{t-1}$.
The learner can then set
\[
    M_t(h)
\ceq
    \max_{1\le j\le k_t}L_{t,j}(h).
\]
By construction, $M_t$ is convex and continuous, and satisfies $L_t(h)\le M_t(h)\le\ell(h,Z_t)$ for every $h\in\cH$.
It therefore satisfies \eqref{model}.

\citet[Equation~(9)]{asi} construct such approximations iteratively, adding a supporting affine function of the observed loss at the solution of each successive proximal subproblem.
This allows the learner to refine the approximation by performing additional computations without collecting additional observations.

While the expected excess risk guarantee for the averaged iterate already follows from \citet[Proposition~4 in the preprint]{asi}, our results show that, with a suitably tuned constant stepsize, stochastic bundle methods attain the minimax rates in every fixed dimension when they return their last iterate, both in expectation and with high probability.
To the best of our knowledge, these are the first such guarantees.

\subsection{Partial linearization}

Suppose now that the loss can be decomposed as
\[
    \ell(h,z)=f(h,z)+r(h),
\]
where $f(\cdot,z)$ and $r$ are convex and Lipschitz on $\cH$, with constants $G_f$ and $G_r$, respectively.
In particular, $\ell(\cdot,z)$ is $G$-Lipschitz with $G=G_f+G_r$.

Such a decomposition arises naturally in regularized learning problems, where $f(h,z)$ measures the performance of hypothesis $h$ on example $z$, while $r(h)$ penalizes the choice of $h$ independently of the observed example.
In this case, the population risk is the regularized risk
\[
    R_\mu(h)
=
    \int_{\cZ}f(h,z)\,\dif\mu(z)+r(h).
\]

If the learner can efficiently compute proximal steps on $r$, it may be convenient to approximate $f(\cdot,Z_t)$ while retaining $r$ exactly.
This approach is studied, for example, by \citet[Section~4.2]{davis}.

Let $G_t^f$ be an $\cF_t$-measurable supporting vector of $f(\cdot,Z_t)$ at $W_{t-1}$ satisfying $\lno{G_t^f}\le G_f$.
We consider the approximation
\[
    M_t(h)
\ceq
    f(W_{t-1},Z_t)
    +\lan{G_t^f,h-W_{t-1}}
    +r(h).
\]
By the supporting inequality for $f$, we have $M_t(h)\le\ell(h,Z_t)$.
Moreover,
\begin{align*}
    M_t(h)
&\ge
    f(W_{t-1},Z_t)-G_f\lno{h-W_{t-1}}
    +r(W_{t-1})-G_r\lno{h-W_{t-1}}
\\
&=
    \ell(W_{t-1},Z_t)-G\lno{h-W_{t-1}}.
\end{align*}
Therefore, this approximation satisfies \eqref{model}.

The corresponding update can be written as
\begin{align*}
    W_t
&=
    \argmin_{h\in\cH}
    \lcb{
        \lan{G_t^f,h-W_{t-1}}
        +r(h)
        +\frac{\lno{h-W_{t-1}}^2}{2\eta}
    }
\\
&=
    \argmin_{h\in\cH}
    \lcb{
        r(h)
        +\frac{\lno{h-(W_{t-1}-\eta G_t^f)}^2}{2\eta}
    }
\\
&=
    \operatorname{prox}_{\eta r_{\cH}}
    \lrb{W_{t-1}-\eta G_t^f},
\end{align*}
where $r_{\cH}$ denotes the extension of $r$ to $\bbR^d$ obtained by setting it equal to $+\infty$ outside $\cH$.
This is the stochastic proximal subgradient method.

Optimal last-iterate rates in expectation and with high probability were obtained by \citet[Theorems~3.4--3.5 of the revised preprint]{liuzhou} for composite stochastic mirror descent using linearly decreasing stepsizes.
Our results show that, in the statistical learning setting and in every fixed dimension, these rates can be attained in the Euclidean case without varying the stepsize throughout the run.
To the best of our knowledge, these are the first such guarantees for the general stochastic proximal subgradient method with a constant stepsize.

\paragraph{Dependence on dimension.}
The worst-case rates in \cref{rev-rates} remain sharp for each of the three classes considered in this section.
This holds even when the truncation level is the exact minimum of the observed loss, when the bundle consists of two supporting planes, or when the regularizer in the partial linearization is smooth and nonconstant.
In the last two cases the worst case is taken over the choice of the bundle or the decomposition, respectively.
We give the constructions in Appendix~\ref{mx-classes}.

\section{Specialization to specific learning problems}
\label{sec:specific-problems}

So far, we have studied the performance of different learning algorithms over the class $\mathfrak C_d(D,G)$ introduced in \cref{sec:minimax}.
We now investigate whether their minimax optimality is preserved when restricting attention to more specific classes of learning problems.
Although our upper bounds continue to hold on these subclasses, the corresponding minimax rates may be faster.

We illustrate this distinction by considering the projected stochastic subgradient method and the stochastic proximal point method in two classical supervised learning problems: binary classification with the hinge loss and linear regression with the squared loss.
For the former, we show that our last-iterate guarantees remain minimax optimal in every fixed dimension when $DG\le2$ or $d\ge2$ and, in particular, obtain, to the best of our knowledge, new guarantees for the passive-aggressive algorithm PA-I introduced by \citet{pa}.
For the latter, we show that, even in a simple one-dimensional regression problem, neither method can attain the minimax rate in expectation when returning its last iterate with a constant stepsize.

\subsection{Binary classification with the hinge loss.}
Let $\cH\subseteq\bbR^d$ be a nonempty closed convex hypothesis space, and consider the sample space
\[
    \cZ
\ceq
    \lcb{x\in\bbR^d:\lno{x}\le G}
    \times\lcb{-1,1}.
\]
A hypothesis $h\in\cH$ assigns a score $\lan{h,x}$ to a feature vector $x$.
We evaluate its performance through the hinge loss
\[
    \ell\brb{h,(x,y)}
\ceq
    \brb{1-y\lan{h,x}}_+.
\]
Since the positive-part function is convex and one-Lipschitz, the loss is convex and $G$-Lipschitz in the hypothesis variable.
Assume that the population hinge risk attains its minimum on $\cH$ and that the distance from $W_0$ to the set of its minimizers is at most $D$.

Writing $Z_t=(X_t,Y_t)$, one possible choice of supporting vector is
\[
    G_t
\ceq 
    -Y_tX_t\I\bcb{Y_t\lan{W_{t-1},X_t}<1}.
\]
The projected stochastic subgradient update therefore becomes
\[
    W_t
=
    \Pi_{\cH}\Brb{
        W_{t-1}+\eta Y_tX_t
        \I\bcb{Y_t\lan{W_{t-1},X_t}<1}
    }.
\]
For this method on the unconstrained domain $\cH=\bbR^d$, with initialization $W_0=0$, \citet[Theorem~5.3]{zhang-stograd} obtained an expected last-iterate bound containing a term of order $\eta G^2\ln(n+1)$.
In every fixed dimension, \cref{main} removes this logarithmic factor and extends the guarantee to arbitrary closed convex hypothesis spaces.

The stochastic proximal point method instead computes
\[
    W_t
=
    \argmin_{h\in\cH}
    \lcb{
        \brb{1-Y_t\lan{h,X_t}}_+
        +\frac{\lno{h-W_{t-1}}^2}{2\eta}
    }.
\]
Since the hinge loss is the maximum of an affine function and zero, whenever $\ell(W_{t-1},Z_t)>0$, the truncated approximation constructed using the supporting vector $G_t$ above and $c(Z_t)=0$ coincides with the observed loss itself.
When $\ell(W_{t-1},Z_t)=0$, both the truncated and the exact proximal updates leave the iterate unchanged.
Thus, the truncated and exact proximal updates coincide for the hinge loss.

If $X_t\ne0$ and the unconstrained solution is feasible, the update is therefore
\[
    W_t
=
    W_{t-1}
    +Y_tX_t\min\lcb{
        \eta,
        \frac{\ell(W_{t-1},Z_t)}{\lno{X_t}^2}
    }.
\]
When $X_t=0$, the observed loss is constant and the iterate remains unchanged.

On the unconstrained domain $\cH=\bbR^d$, this recovers the PA-I algorithm of \citet[Equations~(6) and~(8)]{pa}, with our stepsize $\eta$ playing the role of their aggressiveness parameter.
The constrained version of PA-I is obtained by imposing $h\in\cH$ in the corresponding proximal subproblem.

Our results therefore provide last-iterate guarantees for PA-I and its constrained version, both in expectation and with high probability, with a suitably tuned constant aggressiveness parameter $\eta$ and without assuming linear separability.
To the best of our knowledge, these are the first guarantees of this kind.
Indeed, \citet{pa} bound the cumulative loss incurred by the algorithm along the online trajectory, rather than the population risk of the last hypothesis.
\citet[Theorem~3]{lu-pa} obtain statistical guarantees for a weighted average of hypotheses retained along the trajectory, assuming that the loss is convex and bounded from above.

The statistical lower bounds in Appendix~\ref{sec:hinge-lower} show that, when $DG\le2$ or $d\ge2$, the minimax rates over the subclass of $\mathfrak C_d(D,G)$ consisting of hinge-loss learning problems coincide, up to universal constants, with those over the entire class $\mathfrak C_d(D,G)$.
Consequently, whenever $DG\le 2$ or $d\ge 2$, any learning method satisfying \eqref{step} and returning its last iterate with a suitably tuned constant stepsize attains the minimax rates over this subclass, up to constants depending only on $d$.

\subsection{Linear regression with the squared loss.}
Consider now the sample space
\[
    \cZ
\ceq
    \lcb{x\in\bbR^d:\lno{x}\le L}\times[-B,B]
\]
and a nonempty closed convex hypothesis space $\cH\subseteq\bbR^d$.
Each hypothesis $h\in\cH$ predicts the response associated with a feature vector $x$ by $\lan{h,x}$.
We evaluate the prediction through the squared loss
\[
    \ell\brb{h,(x,y)}
\ceq
    \frac12\brb{\lan{h,x}-y}^2.
\]

Unlike the hinge loss, the squared loss is not generally Lipschitz on the whole of $\bbR^d$.
Suppose, however, that the hypothesis space satisfies
\[
    \sup_{h\in\cH}\lno{h}\le S.
\]
Since
\[
    \nabla_h\ell\brb{h,(x,y)}
=
    \brb{\lan{h,x}-y}x,
\]
we have
\begin{align*}
    \lno{\nabla_h\ell\brb{h,(x,y)}}
=
    \labs{\lan{h,x}-y}\lno{x}
\le
    \brb{\lno{h}\lno{x}+\labs{y}}\lno{x}
\le
    (LS+B)L.
\end{align*}
Thus, the sample losses are convex and $G$-Lipschitz on $\cH$, with $G=L(LS+B)$.

Writing again $Z_t=(X_t,Y_t)$, the projected stochastic gradient update is
\[
    W_t
=
    \Pi_{\cH}\Brb{
        W_{t-1}
        -\eta\brb{\lan{W_{t-1},X_t}-Y_t}X_t
    }.
\]
This is the least-mean-squares update of \citet{widrowhoff}, followed by projection.

For comparison, consider the exact proximal step on the squared loss.
Its unconstrained minimizer, denoted by $\widetilde W_t$, satisfies the first-order optimality condition
\[
    \widetilde W_t-W_{t-1}
=
    -\eta\lrb{\lan{\widetilde W_t,X_t}-Y_t}X_t.
\]
Taking the inner product with $X_t$ and rearranging, we obtain
\[
    (1+\eta\lno{X_t}^2)
    \lrb{\lan{\widetilde W_t,X_t}-Y_t}
=
    \lan{W_{t-1},X_t}-Y_t.
\]
Substituting this identity into the optimality condition gives
\[
    \widetilde W_t
=
    W_{t-1}
    -
    \frac{\eta}{1+\eta\lno{X_t}^2}
    \brb{\lan{W_{t-1},X_t}-Y_t}X_t.
\]
This recovers the implicit squared-loss update of \citet[Section~3.1]{kulis}.

Notice that, before imposing the constraint $h\in\cH$, the implicit and explicit updates move in the same direction, but the former uses the effective stepsize $\eta/(1+\eta\lno{X_t}^2)$ instead of $\eta$.

Whenever $\widetilde W_t$ belongs to $\cH$, it is also the constrained proximal update.
Otherwise, the constrained update is the projection of $\widetilde W_t$ onto $\cH$ in the metric induced by the positive definite matrix $I+\eta X_tX_t^\top$.

Both methods attain the minimax-optimal last-iterate rates over the general class of convex Lipschitz learning problems in every fixed dimension.
However, for bounded linear regression with the squared loss, faster statistical rates are attainable.
Indeed, \citet[Corollary~2]{square-koren-levy} show that a regularized empirical risk minimizer attains an expected excess risk of order $1/n$ in dimension one.
The matching statistical lower bound follows from \citet[Theorem~3]{square-shamir}.

This raises the question of whether a suitable choice of the constant stepsize allows either of our two methods to attain this faster rate when returning its last iterate.
For the stochastic gradient method, \citet[Theorem~4.3]{square-wu} establish a last-iterate lower bound that covers constant stepsizes under their least-squares assumptions.
We investigate this question for both the stochastic gradient and the stochastic proximal point methods on the simple one-dimensional regression problem defined by
\[
    \cH=[-1,1],
    \qquad
    \cZ=[-1,1]^2,
    \qquad
    W_0=1.
\]
We characterize the worst-case expected excess risk of the last iterate of both methods for every choice of the constant stepsize $\eta>0$:
\[
    \sup_\mu\E\lsb{\Delta_\mu(W_n)}
\asymp
    \min\lcb{1,\frac{1}{n\eta}}
    +
    \min\lcb{1,\eta},
\]
where the supremum is over all probability laws on $\cZ$ and the comparison constants are numerical.
The first term reflects the cost of choosing a stepsize that is too small, while the second reflects the cost of choosing one that is too large.
For each choice of $n$ and $\eta$, the same two probability laws establish the lower bounds for both methods.

Consequently, even when the constant stepsize is chosen optimally as a function of $n$, the worst-case expected excess risk of the last iterate of either method is of order $1/\sqrt n$, whereas the statistical minimax rate for this learning problem is $1/n$.

The same characterization holds for both methods when they return the averaged iterate $\overline W_n$.
For the precise statement and proof, see \cref{prop:squared-last} in Appendix~\ref{app:squared-last}.

Averaging can yield faster rates in least-squares problems under different assumptions.
For example, \citet[Theorem~1]{bach-averaged} show that averaging the iterates of constant-stepsize stochastic gradient descent can yield a rate of order $1/n$ for unconstrained least squares under their moment assumptions and stepsize restriction.

\clearpage
\phantomsection
\addcontentsline{toc}{section}{References}
\bibliographystyle{plainnat}
\bibliography{references}

\clearpage

\appendix

\section*{Guide to the appendices}
\phantomsection\label{app:guide}\pdfbookmark[1]{Guide to the appendices}{appendix-guide}

The factor $\min\{d,1+\ln n\}$ in \cref{main} comes from combining two high-probability bounds.
The first, proved in \cref{aux:horizon}, gives the term $1+\ln n$ in every dimension.
For the term $d$, it suffices to control the excess risk at a single confidence level in each dimension.
Indeed, embedding the hypothesis space in a higher dimension by appending zero coordinates preserves both the one-step inequality and the excess risk.
This allows us to apply \cref{aux:diagonal} in a suitably chosen dimension to obtain the desired bound for every $\delta\in(0,1)$.

The main task is therefore to prove \cref{aux:diagonal}.
At each time $t$, we forecast the terminal risk by taking $n-t$ proximal steps on the population risk starting from $W_t$.
These steps are used only in the analysis.
At time $n$ the forecast coincides with the risk of the last iterate.
To bound its increase, we count crossings of successively higher risk levels.
Appendix~\ref{hp-end} (p.~\pageref{hp-end}) combines the resulting estimates to complete the proof.

\medskip
\noindent\textbf{Main proof and its inputs}
\begin{description}
\item[\ref{app:main-proof}.] Proof of \cref{main} from \cref{aux:horizon,aux:diagonal}, including the passage from the high-probability bound to the expectation bound by integration.\nobreak\hfill\mbox{\quad p.~\pageref{app:main-proof}}
\item[\ref{app:preliminaries}.] Derivation of the one-step inequality, control of the maximal distance from a population minimizer, and guarantees for the averaged iterate.\nobreak\hfill\mbox{\quad p.~\pageref{app:preliminaries}}
\item[\ref{rev-c}.] Motion under population proximal steps, tracking by the stochastic iterates, and bounds on the variation of the forecast over a suffix of the sample.\nobreak\hfill\mbox{\quad p.~\pageref{rev-c}}
\item[\ref{rev-d}.] The simultaneous sign bound for nested partial sums (\cref{sign:theorem}), its proof and sharpness, a geometric count of directions, and the choice of sample subgradients.\nobreak\hfill\mbox{\quad p.~\pageref{rev-d}}
\item[\ref{rev-e}.] Comparison of trajectories driven by a common Gaussian sequence, the slope bound at a fixed forecast level (\cref{slope2}), and the pairing of successive record increases.\nobreak\hfill\mbox{\quad p.~\pageref{rev-e}}
\item[\ref{rev-f}.] A geometric test for both long and short intervals. We use \cref{affine-forecast} and Gaussian measure to count accurate predictions of a projection of the terminal point.\nobreak\hfill\mbox{\quad p.~\pageref{rev-f}}
\item[\ref{rev-g}.] Probability bounds for skipped levels and for comparisons based on overlapping observations. We combine the counts and control the final suffix to prove \cref{aux:diagonal}.\nobreak\hfill\mbox{\quad p.~\pageref{rev-g}}
\end{description}

\medskip
\noindent\textbf{Limitations, lower bounds, and confidence-independent tuning}
\begin{description}
\item[\ref{app:learning-algorithms}.] Why a slope bound is needed even when the approximation touches the sample loss, and sharp rates for both outputs in bounded scalar regression (\cref{prop:squared-last}).\nobreak\hfill\mbox{\quad p.~\pageref{app:learning-algorithms}}
\item[\ref{app:sharpness}.] Statistical lower bounds for the general class and for hinge loss, followed by the proof of \cref{thm:sharp} for every method satisfying \eqref{step}. The construction for SsGM in \cref{mx-fixed} gives the matching lower bounds in \cref{rev-rates}. \Cref{prop:average-confidence,prop:constant-confidence} address confidence-independent tuning for the averaged and last iterates, respectively.\nobreak\hfill\mbox{\quad p.~\pageref{app:sharpness}}
\end{description}

\clearpage

\section{Proof of the main theorem}\label{app:main-proof}\label{init:localization}
\lastiterate*
\begin{proof}
For $G=0$ the excess risk vanishes. Take $G>0$ and fix $p\ge1$.
We first need a bound independent of dimension.
By \cref{aux:horizon}, except with probability $e^{-p}$ the excess risk is at most
\[
 C\left(\frac{D^2}{n\eta}+\eta G^2(1+\ln n+p)\right).
\]
To replace $1+\ln n$ by $d$, it suffices to prove a more restricted
claim. Whenever $D\le\eta G\sqrt{nd}$ and $d$ is sufficiently large,
we need a bound $C\eta G^2d$ with failure probability at most
$C'e^{-cd}$. We state this claim in \cref{aux:diagonal}.

Indeed, set $A=D/(\eta G\sqrt n)$ and
$d'=\lceil C_0(d+A^2+p)\rceil$. Embed the domain isometrically as
$\cH\times\{0\}^{d'-d}$ and set $\ell'((w,0),z)=\ell(w,z)$ there.
All hypotheses and the excess risk are preserved. Since $A^2\le d'$,
\cref{aux:diagonal} in dimension $d'$ gives
\[
 \PP\left\{\Delta_\mu(W_n)>
 C_2\left(\frac{D^2}{n\eta}+\eta G^2(d+p)\right)\right\}\le e^{-p}
\]
by taking $C_0$ large enough. Choose the smaller of the two deterministic
thresholds before observing the sample. Setting $p=\ln(e/\delta)$ proves
\eqref{main:pac}, since $\min\{d,1+\ln n\}\ge1$. Integrating the tail
over $p\ge1$ gives \eqref{main:expected}.
\end{proof}

\begin{prooflemma}[A bound independent of dimension]\label{aux:horizon}
Let the sample losses be convex and $G$-Lipschitz ($G>0$) on a nonempty closed
convex domain, with finite population risk minimized at $w^\star$.
For an i.i.d.\ sample of size $n$, let $W_t$ be adapted to the observations
through $t$ and independent initial randomness. Assume \eqref{step} holds
simultaneously for all comparators at a fixed $\eta>0$ and
$\|W_0-w^\star\|\le D$. For every $p\ge0$,
\begin{equation}\label{general-tail}
 \PP\!\left\{\Delta_\mu(W_n)>
 \frac{D^2}{2(n+1)\eta}+\eta G^2(1+(1+\ln n)/2+4p)\right\}\le e^{-p}.
\end{equation}
\end{prooflemma}
\begin{proof}
Temporarily set $\eta=G=1$ by scaling points by $1/(\eta G)$ and
losses by $1/(\eta G^2)$. Write $F$ for the population loss.
With $k=n+1-t$ let
$M_t=\min_v\{F(v)+\|W_t-v\|^2/(2k)\}$ on the domain,
$v_t$ its minimizer and $A_t=\|W_t-v_t\|^2/k$.
For $t<n$ write $\ell$ for the next sample loss. The one-step inequality gives
\[
 2[\ell(W_t)-\ell(v_t)]\le
 \|W_t-v_t\|^2-\|W_{t+1}-v_t\|^2+1 .
\]
Test the next envelope at $v_t$ and use
$F(W_t)-F(v_t)\ge A_t$. Thus
\[
 M_{t+1}-M_t\le\frac{1-A_t}{2(k-1)}
 +\frac{F(W_t)-F(v_t)-\ell(W_t)+\ell(v_t)}{k-1}.
\]
The centered term has conditional range length at most
$2\sqrt{kA_t}/(k-1)$. Writing $\E_t$ for conditional expectation through step $t$, Hoeffding's lemma gives
$\ln\E_t\exp((M_{t+1}-M_t)/4)\le(2-A_t)/(16(k-1))$.
Iterate the conditional bound, use $F(W_n)\le M_n+1/2$ by
Lipschitz continuity and test $M_0$ at $w^\star$. Markov's inequality
and $\sum_{j=1}^n 1/j\le1+\ln n$ give \eqref{general-tail} after
restoring units. Integration gives
$\E\Delta_\mu(W_n)\le D^2/(2(n+1)\eta)+\eta G^2(5+(1+\ln n)/2)$.
\end{proof}

\begin{prooflemma}[A bound at one confidence level per dimension]\label{aux:diagonal}
Let $Z_1,\ldots,Z_n$ be i.i.d.\ with law $\mu$ and let the sample losses
be convex and $G$-Lipschitz ($G>0$) on a nonempty closed convex set
$\cH\subseteq\R^d$, with finite population risk minimized at $w^\star$.
Let the iterates be adapted to the observations and independent initial
randomness, with deterministic $W_0$ and constant $\eta>0$ satisfying
\eqref{step} for all comparators. There are universal $C_0,C_1,c_1,d_0>0$
such that, if $\|W_0-w^\star\|\le\eta G\sqrt{nd}$ and $d\ge d_0$, then
\[
 \PP\{R_\mu(W_n)-R_\mu(w^\star)>C_0\eta G^2 d\}\le C_1e^{-c_1d}.
\]
\end{prooflemma}

\noindent
Here is the reduction used in the proof. Set $X_i=W_i/(\eta G)$,
$f(v)=\Delta_\mu(\eta G v)/(\eta G^2)$ and
$V_i=f((\prox_f)^{n-i}X_i)$, with the constraint included in the
proximal map. In particular $V_n=f(X_n)$. We bound the largest $V_i$
before a final suffix of length $k$ with $\ln k=O(d)$. The variation
estimate in \cref{aux:variation} then controls the suffix. To bound
the earlier maximum, we count crossings of successively higher levels.
\Cref{slope2} controls crossings with large slope. At the other crossings
we use \cref{sign:theorem} for comparisons with small forecast variation
and \cref{affine-forecast} for the remaining comparisons.
The proof assembling these estimates is in \cref{hp-end}.
\noindent\textbf{Standard inequalities.}
We use martingale concentration, Gaussian concentration and the Gaussian
Poincar\'e inequality. All logarithms are natural unless a base
is specified. Positive numerical constants may vary between displays.
\clearpage

\section{The one-step inequality and the average-iterate benchmark}\label{app:preliminaries}
We first establish the one-step inequality used throughout the paper and then bound the maximum distance of the iterates from a population minimizer.
These estimates yield \Cref{avg} on possibly unbounded domains.

\subsection{The one-step inequality}\label{app:one-step}
\onestep*

\begin{proof}
Fix a realization on which \eqref{model} holds for every $t$ and
$h\in\cH$, and fix $t\in\{1,\ldots,n\}$.

The function
\[
    h\mapsto M_t(h)+\frac{\lno{h-W_{t-1}}^2}{2\eta},
\]
extended by $+\infty$ outside $\cH$, is proper, lower semicontinuous,
and $1/\eta$-strongly convex, and its minimizer is $W_t$.
Therefore, by \citet[Theorem~5.25(b)]{beck}, for every $u\in\cH$,
\begin{equation}
    M_t(u)+\frac{\lno{u-W_{t-1}}^2}{2\eta}
\ge
    M_t(W_t)+\frac{\lno{W_t-W_{t-1}}^2}{2\eta}
    +\frac{\lno{u-W_t}^2}{2\eta}.
\label{eq:one-step-auxiliary}
\end{equation}
Rearranging gives
\begin{equation}
    2\eta\brb{M_t(W_t)-M_t(u)}
\le
    \lno{W_{t-1}-u}^2
    -\lno{W_t-u}^2
    -\lno{W_t-W_{t-1}}^2.
\label{eq:one-step-auxiliary-bis}
\end{equation}

Using the lower bound in \eqref{model} with $h=W_t$ and
the upper bound with $h=u$, we obtain
\[
    \ell(W_{t-1},Z_t)
\le
    M_t(W_t)+G\lno{W_t-W_{t-1}},
    \qquad
    M_t(u)\le\ell(u,Z_t).
\]
Consequently,
\begin{align*}
    2\eta\brb{\ell(W_{t-1},Z_t)-\ell(u,Z_t)}
&\le
    2\eta\brb{M_t(W_t)-M_t(u)}
    +2\eta G\lno{W_t-W_{t-1}}
\\
&\le
    \lno{W_{t-1}-u}^2-\lno{W_t-u}^2
    +
    2\eta G\lno{W_t-W_{t-1}}
    -\lno{W_t-W_{t-1}}^2
\\
&\le
    \lno{W_{t-1}-u}^2-\lno{W_t-u}^2+\eta^2G^2,
\end{align*}
where the second inequality follows from
\eqref{eq:one-step-auxiliary-bis}, and the last follows from
$2ab-b^2\le a^2$ with $a=\eta G$ and
$b=\lno{W_t-W_{t-1}}$.
\end{proof}

\subsection{An excursion estimate}\label{init:excursion}

\begin{prooflemma}[Excursion of the trajectory]\label{aux:excursion}
In the setting of \Cref{main}, let $w^\star\in\cH$ be a population risk minimizer with $\lno{W_0-w^\star}\le D$.
There exist universal constants $c,C>0$ such that, for every $a\ge2$,
\[
 \Pb\lsb{\max_{0\le t\le n}\lno{W_t-w^\star}>D+a\eta G\sqrt n}
 \le C\exp(-ca^2).
\]
\end{prooflemma}
\begin{proof}[Proof of \Cref{aux:excursion}]
Fix a minimizer $w^\star$ with $\lno{W_0-w^\star}\le D$. We use the original units of \eqref{step} and write $\Delta=\Delta_\mu$. We prove the bound
\begin{equation}
 \Pb\lsb{\max_{0\le t\le n}\lno{W_t-w^\star}>D+a\eta G\sqrt n}
 \le C\exp(-ca^2).
 \label{eq:trajectory-excursion}
\end{equation}
The estimate depends only on the initial distance and applies on any nonempty closed convex domain. To prove it, set
\[
 R_t=\lno{W_t-w^\star},\qquad
 \xi_{t+1}=\Delta(W_t)-\brb{\ell(W_t,Z_{t+1})-\ell(w^\star,Z_{t+1})}.
\]
Conditional on $\cF_t$, the random variable $\xi_{t+1}$ has mean zero and satisfies $\labs{\xi_{t+1}}\le 2GR_t$ by the sample Lipschitz bound.
Taking $u=w^\star$ in \eqref{step} and using $\Delta(W_t)\ge0$ gives
\[
 R_{t+1}^2\le R_t^2+\eta^2G^2+2\eta\xi_{t+1}.
\]
For $a\ge2$ put $L_a=D+a\eta G\sqrt n$ and let $\tau$ be the first time index $t\le n$ with $R_t>L_a$, setting $\tau=n+1$ if there is no such time index.
The variables $2\eta\xi_{t+1}\I\lcb{\tau>t}$ are martingale differences of absolute value at most $4\eta GL_a$.
On $\tau\le n$, their sum over $0\le t<n$ exceeds
\[
    L_a^2-D^2-n\eta^2G^2
\ge
    c \cdot a \cdot\eta \cdot G \cdot\sqrt n \cdot L_a
\]
for a numerical constant $c>0$.
Azuma's inequality \citep{azuma} therefore gives \eqref{eq:trajectory-excursion}.
By the triangle inequality, for $r_a=2D+a\eta G\sqrt n$ we have
\[
 \Pb\lsb{\max_{0\le t\le n}\lno{W_t-W_0}>r_a}\le C\exp(-ca^2).
\]

\end{proof}

\subsection{The averaged iterate}\label{app:average}
We prove the expectation and high-probability guarantees in \cref{avg}.
For the latter, we adapt the online-to-batch argument of \citet[Proposition~1 and Corollary~2]{onlinebatch}, using \eqref{eq:trajectory-excursion} to control the loss differences when the hypothesis space is unbounded.

\averageiterate*

\begin{proof}
Since the set of population risk minimizers is nonempty
and closed, we can fix a minimizer $u\in\cH$ such that
$\lno{W_0-u}\le D$.
For each $t=1,\ldots,n$, define the random variable
\[
    B_t
\ceq
    \ell(W_{t-1},Z_t)-\ell(u,Z_t).
\]
By the $G$-Lipschitz continuity of the sample losses,
\[
    \labs{B_t}\le G\lno{W_{t-1}-u}.
\]
In particular, the bound $\lno{W_t-W_{t-1}}\le\eta G$ obtained by setting $u=W_{t-1}$ in \eqref{step} ensures that $B_t$
is integrable.

Applying \eqref{step} with comparison hypothesis $u$
and summing over $t=1,\ldots,n$, we obtain
\begin{align*}
    2\eta\sum_{t=1}^n B_t
&\le
    \sum_{t=1}^n\brb{
        \lno{W_{t-1}-u}^2-\lno{W_t-u}^2
    }
    +n\eta^2G^2
\\
&=
    \lno{W_0-u}^2-\lno{W_n-u}^2+n\eta^2G^2
\\
&\le
    D^2+n\eta^2G^2.
\end{align*}
Dividing by $2n\eta$ yields
\begin{equation}
    \frac1n\sum_{t=1}^n B_t
\le
    \frac{D^2}{2n\eta}+\frac{\eta G^2}{2}.
\label{eq:average-observed-loss}
\end{equation}

On the other hand, $W_{t-1}$ is $\cF_{t-1}$-measurable
and $Z_t$ is independent of $\cF_{t-1}$ with law $\mu$.
Therefore,
\begin{align*}
    \E\lsb{B_t\mid\cF_{t-1}}
=
    \int_{\cZ}
        \brb{\ell(W_{t-1},z)-\ell(u,z)}
    \,\dif\mu(z)
=
    R_\mu(W_{t-1})-R_\mu(u)
=
    \Delta_\mu(W_{t-1}).
\end{align*}
Moreover, by the convexity of $R_\mu$,
\begin{align*}
    \Delta_\mu(\overline W_n)
=
    R_\mu\lrb{\frac1n\sum_{t=1}^n W_{t-1}}
    -R_\mu^\star
\le
    \frac1n\sum_{t=1}^n
    \brb{R_\mu(W_{t-1})-R_\mu^\star}
=
    \frac1n\sum_{t=1}^n\Delta_\mu(W_{t-1}).
\end{align*}

\paragraph{Guarantee in expectation.}
Taking expectations and using the tower property of
conditional expectation, we obtain
\begin{align*}
    \E\lsb{\Delta_\mu(\overline W_n)}
\le
    \frac1n\sum_{t=1}^n
    \E\lsb{\Delta_\mu(W_{t-1})}
=
    \frac1n\sum_{t=1}^n
    \E\bsb{\E\lsb{B_t\mid\cF_{t-1}}}
=
    \E\lsb{\frac1n\sum_{t=1}^n B_t}
\le
    \frac{D^2}{2n\eta}+\frac{\eta G^2}{2},
\end{align*}
where the last inequality follows from
\eqref{eq:average-observed-loss}.

\paragraph{PAC guarantee.}
To obtain a guarantee in probability rather than in
expectation, we need to control the difference between
$B_t$ and its conditional expectation.
Indeed, using \eqref{eq:average-observed-loss}, we obtain
\begin{align*}
    \Delta_\mu(\overline W_n)
&\le
    \frac1n\sum_{t=1}^n\Delta_\mu(W_{t-1})
\\
&=
    \frac1n\sum_{t=1}^n B_t
    +\frac1n\sum_{t=1}^n
    \brb{\Delta_\mu(W_{t-1})-B_t}
\\
&\le
    \frac{D^2}{2n\eta}+\frac{\eta G^2}{2}
    +\frac1n\sum_{t=1}^n
    \brb{\Delta_\mu(W_{t-1})-B_t}.
\end{align*}
The random variables in the last sum form a martingale
difference sequence with respect to $(\cF_t)_{t=0}^n$.

We would like to apply a concentration inequality to
this sum.
However, the conditional range of its $t$-th summand
depends on the distance between $W_{t-1}$ and $u$, which
is not deterministically bounded by $D$.
We address this difficulty by first obtaining a bound
in probability on the entire trajectory.

By \eqref{eq:trajectory-excursion}, with probability at
least $1-\delta/2$, we have
\[
    \max_{0\le t\le n}\lno{W_t-u}\le R,
\]
where
\[
    R\ceq D+C_1\eta G\sqrt{n\ln(e/\delta)}
\]
for a sufficiently large universal constant $C_1$.

Let $\tau$ denote the first time $t$ at which
$\lno{W_t-u}>R$, and set $\tau=+\infty$ if there is no
such time.
For every $t=1,\ldots,n$, define
\[
    X_t
\ceq
    \I\lcb{\tau>t-1}
    \brb{\Delta_\mu(W_{t-1})-B_t}.
\]
Since $\tau$ is a stopping time, the event
$\lcb{\tau>t-1}$ is $\cF_{t-1}$-measurable.
Consequently,
\begin{align*}
    \E\lsb{X_t\mid\cF_{t-1}}
=
    \I\lcb{\tau>t-1}
    \brb{
        \Delta_\mu(W_{t-1})
        -\E\lsb{B_t\mid\cF_{t-1}}
    }
=0.
\end{align*}

Furthermore, on the event $\lcb{\tau>t-1}$, we have
\[
    \labs{B_t}
\le
    G\lno{W_{t-1}-u}
\le
    GR.
\]
Since $\Delta_\mu(W_{t-1})$ is $\cF_{t-1}$-measurable,
the conditional range of $X_t$ has length at most $2GR$.
On the complementary event, $X_t=0$.

By the conditional version of Hoeffding's lemma
\citep[equation~(4.16)]{hoeffding}, for every $\lambda>0$,
\[
    \E\lsb{\exp(\lambda X_t)\mid\cF_{t-1}}
\le
    \exp\lrb{\frac{\lambda^2G^2R^2}{2}}.
\]
Iteration gives
$\E\lsb{\exp(\lambda\sum_{t=1}^n X_t)}
\le\exp(n\lambda^2G^2R^2/2)$.
Applying Markov's inequality with $\lambda=a/(nG^2R^2)$ bounds
$\Pb\lsb{\sum_{t=1}^nX_t>a}$ by $\exp\lrb{-a^2/(2nG^2R^2)}$ for every $a>0$.
In particular, with probability at least $1-\delta/2$,
\[
    \sum_{t=1}^n X_t
\le
    GR\sqrt{2n\ln(2/\delta)}.
\]

On the event $\lcb{\tau>n}$, none of the summands has
been truncated, so that
\[
    \sum_{t=1}^n X_t
=
    \sum_{t=1}^n
    \brb{\Delta_\mu(W_{t-1})-B_t}.
\]
Since $\Pb[\tau>n]\ge1-\delta/2$, by a union bound,
with probability at least $1-\delta$,
\[
    \Delta_\mu(\overline W_n)
\le
    \frac{D^2}{2n\eta}
    +\frac{\eta G^2}{2}
    +GR\sqrt{\frac{2\ln(2/\delta)}{n}}.
\]

Substituting the definition of $R$ and using
$\ln(2/\delta)\le\ln(e/\delta)$, we obtain
\begin{align*}
    \Delta_\mu(\overline W_n)
\le
    \frac{D^2}{2n\eta}
    +\frac{\eta G^2}{2}
    +\sqrt2 DG\sqrt{\frac{\ln(e/\delta)}{n}}
    +\sqrt2 C_1\eta G^2\ln(e/\delta).
\end{align*}
Finally, notice that
\begin{align*}
    DG\sqrt{\frac{\ln(e/\delta)}{n}}
=
    \frac{D}{\sqrt{n\eta}}
    G\sqrt{\eta\ln(e/\delta)}
\le
    \frac{D^2}{2n\eta}
    +\frac{\eta G^2\ln(e/\delta)}{2}.
\end{align*}
Since $\ln(e/\delta)\ge1$, we conclude that
\[
    \Delta_\mu(\overline W_n)
\le
    C\lrb{
        \frac{D^2}{n\eta}
        +\eta G^2\ln(e/\delta)
    }
\]
for a sufficiently large universal constant $C$.
\end{proof}

\section{Tracking a forecast of the terminal risk}
\label{rev-c}
Use $X_i=W_i/(\eta G)$ and rescale the domain by the same factor.
Replace each loss by $\ell(\eta G\,\cdot,Z)/(\eta G^2)$, subtracting a
constant so the population risk $f$ has minimum zero. The rescaled losses
are convex and one-Lipschitz. The sequence is adapted to the i.i.d.\
observations and independent initial randomization. With $\ell$ denoting
the rescaled loss, \eqref{step} gives, for $0\le i<n$,
\begin{equation}
 2[\ell(X_i,Z_{i+1})-\ell(w,Z_{i+1})]
 \le \|X_i-w\|^2-\|X_{i+1}-w\|^2+1 \qquad(w\in\mathcal H).
 \label{normalized-step}
\end{equation}
Set $A=D/(\eta G\sqrt n)$ in original units.
For $j>0$ define
\[
 U_j w=\argmin_{v\in\mathcal H}
 \{j f(v)+\|v-w\|^2/2\},\quad T=U_1,\quad r_j(w)=\|w-U_jw\|.
\]
Write $s_f(w)$ for the least norm of a subgradient of $f$ extended
by $+\infty$ off the rescaled domain $\mathcal H$. Both $U_j$ and
$I-U_j$ are nonexpansive by monotonicity of the subdifferential. Thus $r_j$
is one-Lipschitz and $r_j(w)\le j s_f(w)$. A convex one-Lipschitz
extension $\inf_{v\in\mathcal H}(f(v)+\|w-v\|)$ gives $s_f\le1$.
The residual is nondecreasing in $j$ by comparison of two proximal
minima, and $s_f$ is nonincreasing along a proximal orbit.

For any time $s<n$ write $N=n-s$, $q_s=T^N X_s$, $q_n=X_n$,
$V_s=f(q_s)$, $\rho_s=r_N(X_s)/\sqrt N$ and
$\sigma_s=\sqrt N s_f(T^{\lfloor N/2\rfloor}X_s)$.
Then $\rho_0\le A$ and $|V_{s+1}-V_s|\le2$ by nonexpansiveness.
Integer times and lags known at a stopping time can be handled on the
countably many cells where they take fixed values. We write $\E_s$,
$\PP_s$ and $\|\cdot\|_{p\mid s}$ for conditional expectation, probability
and $L^p$ norm.

\subsection{Population motion}\label{popmove}
\begin{prooflemma}[Motion under repeated proximal steps]\label{aux:motion}
For a convex one-Lipschitz $f$ on a closed convex domain let
$z_i=(\prox_f)^i z$, $r_k=\|z-\prox_{kf}z\|$ and $s_f$ be the
least constrained subgradient norm. For each integer $k\ge1$,
$\|z_i-z\|\le3r_k$ for $i\le k$ and
$s_f(z_k)\le\|z_k-z_{k-1}\|\le3r_k/k$.
For every feasible $w$ and $i\ge0$,
\begin{equation}\label{popdescent}
 2(f(z_{i+1})-f(w))\le \|z_i-w\|^2-\|z_{i+1}-w\|^2-\|z_i-z_{i+1}\|^2 .
\end{equation}
\end{prooflemma}
\begin{proof}
The support $z_i-z_{i+1}$ at $z_{i+1}$ proves \eqref{popdescent}.
Taking $z=X_0$, $w$ a minimizer and summing gives $V_0\le A^2/2$.
For $r=r_k(z)$ the orbit starting at $U_k z$ has steps of length at most
$r/k$. Comparing the two orbits gives $\|z_i-U_kz\|\le2r$ and
$\|z_i-z\|\le3r$ for $i\le k$. If $k\ge2$ set $j=\lfloor k/2\rfloor$.
Descent gives $f(z_j)\le f(U_kz)+r^2/(2j)$ and the support at $U_kz$
gives $f(z_k)\ge f(U_kz)-2r^2/k$. Each intervening decrease is at least
$\|z_k-z_{k-1}\|^2$ by the support inequality and decreasing step lengths.
It follows also for $k=1$ that $s_f(z_k)\le\|z_k-z_{k-1}\|\le3r/k$.
\end{proof}

\subsection{Tracking}\label{poptrack}
We next compare a random trajectory with its deterministic continuation.
\begin{prooflemma}[Conditional tracking]\label{aux:tracking}
Let $X_i$ satisfy \eqref{normalized-step} for adapted iterates
and i.i.d.\ convex one-Lipschitz losses with finite mean $f$. Let
$s<n$ be a stopping time and $1\le k\le n-s$ known at $s$. Put
$E(s,k)=\max_{0\le i\le k}\|X_{s+i}-(\prox_f)^iX_s\|$. Then
\[
 \PP_s\{E(s,k)\ge a\sqrt k\}\le Ce^{-ca^2}\quad(a\ge4),\qquad
 \|E(s,k)\|_{p\mid s}\le C\sqrt{kp}\quad(p\ge2).
\]
\end{prooflemma}
\begin{proof}
Writing $w=X_{s+i}$, $q=T^iX_s$ and $q'=Tq$, the sample comparison at
$q'$ and population descent against $w$ give
\[
 \|X_{s+i+1}-q'\|^2\le \|w-q\|^2+1+
 2[f(w)-f(q')-\ell(w,Z_{s+i+1})+\ell(q',Z_{s+i+1})].
\]
The last term is conditionally centered, bounded by $4(\|w-q\|+1)$
in absolute value. Stop at distance $a\sqrt k$, $a\ge4$. At an exit
the martingale reaches $(a^2-1)k$ or more, so Azuma's inequality gives
$\PP_s\{E(s,k)\ge a\sqrt k\}\le Ce^{-ca^2}$ and
$\|E(s,k)\|_{p\mid s}\le C\sqrt{kp}$ for $p\ge2$.
\end{proof}

\subsection{Suffix bounds}\label{popsuffix}
\begin{prooflemma}[Motion over a suffix]\label{aux:suffix}
Let $X_i$ be an adapted sequence satisfying \eqref{normalized-step}
for i.i.d.\ convex one-Lipschitz losses of finite mean $f$. At a stopping
time $s<n$ let $N=n-s$, $r_j(v)=\|v-\prox_{jf}v\|$,
$\rho_s=r_N(X_s)/\sqrt N$ and
$\sigma_s=\sqrt N\,s_f((\prox_f)^{\lfloor N/2\rfloor}X_s)$, where $s_f$
is the least constrained subgradient norm.
Set $\beta=\ln2/\ln36$. For $1\le j\le N$ known at $s$ and $p\ge2$, each of
\[
 r_j(X_{n-j}),\quad r_j(X_n),\quad
 \max_{n-j\le i\le n}\|X_i-X_{n-j}\|
\]
has conditional $L^p$ norm at most $C\sqrt j[\sqrt p+(j/N)^\beta\rho_s]$.
If $j\le N/2$, one may replace $(j/N)^\beta\rho_s$ by
$(2j/N)^\beta\sigma_s$.
\end{prooflemma}
\begin{proof}
For $u-s\ge36k$ compare $X_u$ to the $36k$-step orbit from
$X_{u-36k}$. The slope bound at the end, tracking and residual
Lipschitzness bound $\|r_k(X_u)/\sqrt k\|_{p\mid s}$ by $C\sqrt p$
plus half the same quantity at $(u-36k,36k)$. Starting at $(n-j,j)$,
after $l$ such recursions the final scale $k=36^l j$ satisfies
$k\le N\le38k$. There $r_k(X_u)\le r_N(X_s)+\|X_u-X_s\|$.
Use the motion and tracking bounds and $2^{-l}\le(38j/N)^\beta$.
A fresh motion and tracking estimate on the last $j$ steps gives the
other two assertions. Restarting at the midpoint replaces the term
$(j/N)^\beta\rho_s$ by $(2j/N)^\beta\sigma_s$ for $j\le N/2$,
since the residual there in square-root units is bounded by
$\sigma_s+C E(s,N)/\sqrt N$.
\end{proof}

\subsection{Forecast variation}\label{popvar}
\begin{prooflemma}[Conditional variation of the forecast]\label{aux:variation}
Let $X_i$ be adapted and satisfy \eqref{normalized-step} for i.i.d.\
convex one-Lipschitz losses with finite mean $f$. Write $T=\prox_f$,
$V_i=f(T^{n-i}X_i)$, and let $s<n$ be a stopping time. Put $N=n-s$,
$\rho_s=\|X_s-\prox_{Nf}X_s\|/\sqrt N$ and
$\sigma_s=\sqrt N\,s_f(T^{\lfloor N/2\rfloor}X_s)$, with $s_f$ the least
constrained subgradient norm. For $1\le j\le N$ known at $s$, and
either $R_s=\rho_s$ or $R_s=\sigma_s$,
\[
 \left\|\max_{s\le i\le n-j}|V_i-V_s|\right\|_{p\mid s}
       \le C(1+\ln(N/j)+p+\sqrt p\,R_s)\quad(p\ge2).
\]
\end{prooflemma}
\begin{proof}
For the first version partition the lags from $N$ down to $j$ by
$K'=\max\{j,\lceil K/256\rceil\}$, proceeding directly to $j$
if $K<512$. With $e_i=E(n-K,K-K')/\sqrt K$ on a block, forecast
positions stay within $\sqrt K e_i$ of its first forecast. The residual
of the intervening state at its current lag is bounded by
$\sqrt K(4\rho_{n-K}+e_i)$, using orbit motion and residual Lipschitzness.
Testing the two forecast supports thus bounds variation on this block by
$C(\rho_{n-K} e_i+e_i^2)$ since $K/K'\le512$.
At a nonfinal endpoint use the slope after $K-K'$ steps to obtain
\[
 \rho_{n-K'}\le \sqrt{K/K'}\,e_i+
        \frac{3\sqrt{KK'}}{K-K'}\rho_{n-K}
 \le16e_i+\rho_{n-K}/2.
\]
Unrolling from index zero gives total variation of the successive block
comparisons bounded by $C(\sum_i e_i^2+\rho_s\sum_i2^{-i} e_i)$.
The conditional exponential moment of $c e_i^2$ is bounded at each
block start. Iteration and integration give $\|\sum_i e_i^2\|_{p\mid s}
\le C(1+\ln(N/j)+p)$, and conditional Minkowski controls the second term.
For the slope version compare first up to the midpoint. Writing
$e=E(s,N)/\sqrt N$, the midpoint continuations from each intervening state
are within $\sqrt N e$ of the original midpoint. Their residuals at the
remaining lag are at most $\sqrt N(\sigma_s+e)$, so comparing terminal
supports costs $C(\sigma_s e+e^2)$. Apply the first version from that midpoint.
\end{proof}

For deterministic $1\le k\le n$, apply \cref{aux:variation} at $s=n-k$
with $j=1$, use $|V_n-V_{n-1}|\le2$, and apply \cref{aux:suffix}
at $s=0$ to $r_k(X_{n-k})$. Since $\rho_0\le A$ and $\beta=\ln2/\ln36$,
this gives for $p\ge2$
\begin{equation}\label{popsufvar}
 \|(V_n-V_{n-k})_+\|_p\le C(1+\ln k+p+\sqrt p\,(k/n)^\beta A).
\end{equation}
This is the estimate used on the final suffix in \cref{hp-end}.

\section{Simultaneous signs, cone geometry and supporting vectors}\label{rev-d}

In the trajectory comparison, each observation gives rise to a finite vector of centered loss values and supporting slopes.
The direction in which that vector
will be tested depends on the terminal point.
The following result lets us
choose the direction after observing all the vectors.
The number of time indices required depends on the number of coordinates.
The increments need only have a finite first moment.

\subsection{The simultaneous statement}\label{sign:statement}

\begin{theorem}[A one-sided bound for nested partial sums in every direction]\phantomsection\label[theorem]{sign:theorem}
There are numerical constants $c,C,\alpha>0$ and an integer $Q\ge8$ with
the following property.
Let $X_1,X_2,\ldots$ be independent copies of a
centered integrable vector in $\bbR^q$.
Put $S_j=\sum_{a=1}^jX_a$,
$S_0=0$, and $b_X(v)=\operatorname*{ess\,sup}\lan{v,X_1}$.
Fix $t\ge1$,
$r\ge C(q+1)$, and integer time indices $tQ^{i-1}\le k_i<2tQ^{i-1}$ for
$1\le i\le r$.
With probability at least $1-\exp(-cr)$,
\[
 \#\lcb{i:\lan{v,S_{k_i}}\ge-b_X(v)}\ \ge\ \alpha r
 \qquad\text{for all }v\text{ with }b_X(v)<\infty .
\]
The statement holds conditionally if the time indices are sampled independently
of the vectors.
It also applies to suffix sums by reversing a fresh
finite sequence of independent observations.
\end{theorem}

\phantomsection\label{sign:mainproof}

\begin{proof}[Proof of \Cref{sign:theorem}]
\leavevmode\par
\paragraph{Remove degenerate directions and split into blocks.}
For $j\ge1$ and $v\in\bbR^q$, define $a_j(v)=\E\lsb{\labs{\lan{v,S_j}}}$.
We will use its growth and one-sided fluctuation estimates in \Cref{aux:sign-scalar}, and the uniform bounds on independent blocks in \Cref{sign:products,sign:rows}. Let $K,\gamma,p$ be the constants in \Cref{aux:sign-scalar} and let $\gamma_1,c_1,C_1$ be those in \Cref{sign:rows} for this choice of $\gamma,p$.
Restrict to the effective linear span of $X_1$.
Its orthogonal complement
annihilates all samples simultaneously almost surely.
Nonzero tested
directions now have $a_1(v)>0$ and $b_X(v)>0$ by centeredness.
Normalize
them by $b_X(v)=1$.
Let $k_0=0$, $s_i=k_i-k_{i-1}$ and
$Y_i=S_{k_i}-S_{k_{i-1}}$.
These rows are independent. For each $i$ define
\[
 A_i(v)=\E\lsb{\labs{\lan{v,Y_i}}}=a_{s_i}(v),\qquad
 L_i(v)=\frac{\labs{\lan{v,Y_i}}}{A_i(v)}.
\]
The block lengths $s_i$ increase. The denominators are positive for the nondegenerate directions under consideration.
Since $k_{i-1}/k_i\le2/Q$,
\Cref{aux:sign-scalar}, specifically \eqref{sign:growth}, and the triangle inequality give
$a_{k_i}(v)/2\le A_i(v)\le a_{k_i}(v)$ for sufficiently large $Q$.

\paragraph{Control the contribution of older blocks.}
By \Cref{sign:products}, with $C_0=1+3\ln2$, with probability at least $1-e^{-r}$ we have $\sum_i\ln\max\{1,L_i(v)\}\le C_0r$ simultaneously in these directions. On this event, call index $j$ exceptional
for $v$ if some $i<j$ has $L_i(v)>Q^{(j-i)/4}$.
Its number of
exceptional indices is bounded by
$4\sum_i\ln\max\brb{1,L_i(v)}/\ln Q\le4C_0r/\ln Q$.
At a remaining index, the total contribution of all earlier rows obeys
\[
 \labs{\lan{v,S_{k_{j-1}}}}
 \le K\sqrt2\,a_{k_j}(v)\sum_{h\ge1}Q^{-h/4}.
\]
Indeed $A_i\le a_{k_i}\le K\sqrt{2}Q^{(i-j)/2}a_{k_j}$ by
\eqref{sign:growth}.
Fix $Q$ large enough that the last display is at
most $\gamma_1a_{k_j}/4$ and that at most $pr/16$ indices are exceptional.

\paragraph{Directions with large mean absolute projection.}
Fix the midpoint $h=\lce{r/2}$. First consider the deterministic set of
directions $v$ with $b_X(v)=1$ and $A_h(v)\ge1$. The block lengths
increase, so $A_j(v)\ge1$ for every $j\ge h$. By \eqref{sign:win},
the independent rows $Y_h,\ldots,Y_r$ satisfy the hypotheses of
\Cref{sign:rows} on this entire set. There are $m=r-h+1\ge r/2$
such rows. Thus, except on an event of probability at most
$e^{-c_1m}$, every such direction satisfies
$\lan{v,Y_j}\ge\gamma_1 A_j(v)$ at least $pm/4\ge pr/8$ times.
After discarding its exceptional indices, the direction still has at
least $pr/16$ indices at which
\[
 \lan{v,S_{k_j}}
 \ge \gamma_1 A_j(v)-\gamma_1 a_{k_j}(v)/4\ge0 .
\]

\paragraph{Directions with small mean absolute projection.}
Now consider any normalized direction with $A_h(v)<1$. Then
$a_{k_h}(v)\le2A_h(v)<2$. For every $j\le\lfl{h/2}$ we have
$h-j\ge r/4$, so the geometric spacing and \eqref{sign:growth} give
\[
 a_{k_j}(v)\le K\sqrt{2}\,Q^{-(h-j)/2}a_{k_h}(v)
              \le 2K\sqrt{2}\,Q^{-r/8}.
\]
On the same event of \Cref{sign:products}, $L_i(v)\le e^{C_0r}$
for every $i$. Since $A_i(v)\le a_{k_j}(v)$ for $i\le j$,
\[
 \labs{\lan{v,S_{k_j}}}
 \le \sum_{i=1}^j L_i(v)A_i(v)
 \le r e^{C_0r}a_{k_j}(v)\le1
\]
for all these $j$ after increasing the numerical $Q$ and the minimum
$r$ if necessary. This gives at least $\lfl{h/2}\ge r/8$ indices
at which $\lan{v,S_{k_j}}\ge-1$.

\paragraph{Combine the simultaneous events.}
The two events used above have total failure probability at most
$e^{-r}+e^{-c_1r/2}\le e^{-cr}$ for a numerical $c>0$ and
sufficiently large $r$. Taking $\alpha=\min\lcb{p/16,1/8}$ and
rescaling $v$ gives the assertion.
The zero effective span is immediate.
\end{proof}

\paragraph{Relation to scalar and Brownian sign estimates.}

For a fixed direction $v$ and a fixed time index $k$, let $b=b_X(v)$ be the
essential supremum of $\lan{v,X_1}$, with $0<b<\infty$.
The independent nonnegative variables $1-\lan{v,X_i}/b$ have mean one.
Applying \citet{feige} gives $\Pb\lsb{\lan{v,S_k}>-b}\ge 1/13$.
The sharp scalar bound is $(k/(k+1))^k\ge 1/e$
\citep{fu-feige,nie-feige}.

For standard Brownian motion in $\bbR^q$ and a fixed ratio $K>1$,
\citet[Corollary~9 of the preprint]{tikhomirov-youssef} show that the
convex hull of the positions at $r\ge Cq$ positive time indices with successive
ratios at least $K$ contains the origin in its interior with probability
at least $1-Ce^{-cr}$, where $c,C$ may depend on $K$.
Their bound also gives a positive fraction of positive projections in
every nonzero direction. Indeed, deleting $\lfloor\alpha r\rfloor$
time indices preserves geometric separation. A union bound over the
$\binom{r}{\lfloor\alpha r\rfloor}$ deletions proves the claim for
sufficiently small $\alpha>0$ and sufficiently large $r/q$.
For general centered integrable increments, we use the one-sided
threshold $-b_X(v)$. We count the time indices meeting this threshold
simultaneously in all directions with $b_X(v)<\infty$ by comparing
each partial sum with its most recent block of increments.

\subsection{Scalar growth and one-sided fluctuations}\label{sign:inputs}\label{sign:scalarproof}

\begin{prooflemma}[Growth and one-sided fluctuations]\label{aux:sign-scalar}
Let $X_1,X_2,\ldots$ be independent copies of a centered integrable vector in $\bbR^q$. Put $S_j=\sum_{a=1}^jX_a$, $b_X(v)=\operatorname*{ess\,sup}\lan{v,X_1}$, and $a_j(v)=\E\lsb{\labs{\lan{v,S_j}}}$.
Then $a_j(v)$ is nondecreasing in $j$.
There are numerical $K,\gamma,p>0$,
with $\gamma,p<1$, such that
\begin{align}
 a_m(v)&\le K\sqrt{m/n}\,a_n(v) &&(1\le m\le n),\label{sign:growth}\\
 \Pb\lsb{\lan{v,S_n}\ge\gamma a_n(v)}
 &\ge p &&\brb{b_X(v)=1,\ a_n(v)\ge1}.\label{sign:win}
\end{align}
\end{prooflemma}

\begin{proof}[Proof of \Cref{aux:sign-scalar}]
Monotonicity follows from conditional Jensen.
For \eqref{sign:growth}, let $h=\lfl{n/m}$ and take $h$ independent
scalar blocks $B_i$ of length $m$.
Write $D_i=B_i-B'_i$ using an
independent copy.
The $D_i$ are symmetric.
Introducing independent random
signs, applying the $L^1$ Khintchine inequality (one may take
$c=1/\sqrt{2}$ by \citealp{szarek}), and then Cauchy--Schwarz
gives
\[
 2a_n(v)\ \ge\ \E\lsb{\labs{\sum_iD_i}}
 \ \ge\ c\E\lsb{\lrb{\sum_iD_i^2}^{1/2}}
 \ \ge\ c h^{-1/2}\sum_i\E\lsb{\labs{D_i}}
 \ \ge\ c\sqrt h\,a_m(v).
\]
The last inequality uses $\E\lsb{B'_i}=0$ and Jensen.

For \eqref{sign:win}, put $U_j=\lan{v,S_j}$ and $a=a_n(v)$.
The maximal inequality of \citet{doob} for the nonnegative submartingale $(U_j)_+$
gives $\Pb\lsb{\max_{j\le n}U_j>a}\le1/2$ since
$\E\lsb{(U_n)_+}=a/2$.
At the first crossing of any level the overshoot
is at most one, since $b_X(v)=1$.
Conditional on that crossing, the
probability of gaining more than $a$ over the remaining time indices is at most
$1/2$, by independence and the same inequality for a fresh sequence.
Induction gives $\Pb\lsb{\max_{j\le n} U_j>h(a+1)}\le2^{-h}$ for
integers $h\ge1$.
Integrating yields
$\lno{(U_n)_+}_2\le C(a+1)\le2Ca$.
The Paley--Zygmund inequality applied to $(U_n)_+$ at the threshold $(1/2)\E\lsb{(U_n)_+}=a/4$ proves
\eqref{sign:win} with $\gamma=1/4$ and numerical $p>0$.
\end{proof}

\subsection{The product estimate}\label{sign:productsproof}
The proof starts with Auerbach's basis theorem for a finite-dimensional
normed space.
We recall its maximal-determinant proof
(see \citealp{taylorauerbach}) and apply it in the space of symmetric tensors.
There, a single linear functional represents the product of several
projections in a common direction.

\begin{lemma}[Products of normalized projections]\phantomsection\label[lemma]{sign:products}
For independent integrable $Y_i\in\bbR^q$, $1\le i\le r$, put
$A_i(v)=\E\lsb{\labs{\lan{v,Y_i}}}$ and
$L_i(v)=\labs{\lan{v,Y_i}}/A_i(v)$ whenever $A_i(v)>0$.
If $r\ge q$, then outside probability $e^{-r}$,
\[
  \sum_{i=1}^r\ln\max\lcb{1,L_i(v)}\le C_0r
\]
simultaneously in all directions with positive denominators, where
$C_0=1+3\log2$.
\end{lemma}

\begin{proof}[Proof of \Cref{sign:products}]
First let $T$ be any integrable random vector in a Euclidean space of
dimension $m$.
On the orthogonal complement of the null space of the
seminorm $a(w)=\E\lsb{\labs{\lan{w,T}}}$, it is a norm.
The null
space is annihilated by $T$ simultaneously almost surely, as is seen by
testing a basis.
Take a basis of maximal absolute determinant in the unit
ball of the resulting norm.
By replacing one column in the determinant,
each point in the ball has coordinates of modulus at most one in this
basis.
Thus $\E\lsb{\sup_{a(w)>0}\labs{\lan{w,T}}/a(w)}\le m$,
also in the zero-dimensional case with an empty supremum taken as zero.

For $I\subseteq\lcb{1,\ldots,r}$ of size $s>0$, let $T$ be the projection
of $\bigotimes_{i\in I}Y_i$ onto the symmetric tensors of order $s$.
Its dimension is $\binom{q+s-1}{s}$ and independence ensures
integrability.
Testing against $v^{\otimes s}$ gives
$\labs{\lan{v^{\otimes s},T}}=\prod_{i\in I}\labs{\lan{v,Y_i}}$
with expectation $\prod_{i\in I}A_i(v)$.
The preceding inequality
therefore bounds $\E\lsb{\sup_v\prod_{i\in I}L_i(v)}$ by
$\binom{q+s-1}{s}$.
Bound $\prod_i\max(1,L_i)$ by the sum over all
subset products, including the empty product.
The expectation of its
supremum is at most $2^r\binom{q+r}{r}\le2^{3r}$.
Markov's
inequality finishes the proof.
Each ratio is continuous where defined,
so its supremum can be computed on a countable dense subset.
\end{proof}

\subsection{The positive-projection estimate}\label{sign:rowsproof}
A uniform small-ball estimate turns a lower bound on a single success
probability into a lower bound on the empirical fraction of successes.
For i.i.d.\ observations, \citet[Theorem~5.3]{mendelsonsmallball} obtains
such a bound for the absolute values of functions in an $L^2$-normalized
class, using its Rademacher complexity.
For linear projections, the proof of Lemma~4.2 in \citet[Appendix~B.3 of the preprint]{asi} uses a VC bound to count observations with $\labs{\lan{a_i,v}}\ge c\lno{v}_2$ simultaneously for all $v$.
Our rows may have different laws.
We need a positive projection in each counted row, at a threshold set by
that row's own mean absolute projection.
We adapt the double-sample argument of \citet[Lemma~2 and the proof of Theorem~2]{vapnikchervonenkis}.
They permute a pooled i.i.d.\ sample. Here we take an independent copy
of each row and exchange the two members of each pair. These swaps
preserve the joint law even when different rows have different laws.

\begin{lemma}[Positive projections of independent vectors]\phantomsection\label[lemma]{sign:rows}
Suppose $Y_1,\ldots,Y_m$ are independent and integrable in $\bbR^q$, and fix $0<p,\gamma<1$.
Put $A_i(v)=\E\lsb{\labs{\lan{v,Y_i}}}$. Let $V$ be a deterministic set of directions such that $A_i(v)>0$ and
$\Pb\lsb{\lan{v,Y_i}\ge\gamma A_i(v)}\ge p$ for every
$v\in V$ and every $i$.
There are $\gamma_1,c_1,C_1>0$ depending only on
$p,\gamma$ such that, for $m\ge C_1(q+1)$, outside probability
$e^{-c_1m}$ each $v\in V$ satisfies
$\lan{v,Y_i}\ge\gamma_1 A_i(v)$ in at least $pm/4$ rows.
\end{lemma}

\begin{proof}[Proof of \Cref{sign:rows}]
Take an integer $M$ with $(1-p)^M\le p/32$, put $B=16M/p$,
$\theta=\gamma/B$, and $\gamma_1=\theta\gamma$.
To each row attach $M$
independent copies $Y'_{i\ell}$ of $Y_i$, all independent across rows.
Write $H_i(v)=\max_{\ell\le M}\labs{\lan{v,Y'_{i\ell}}}$.
The
augmented row passes a test when $\lan{v,Y_i}\ge\theta H_i(v)$.
For fixed $v$,
\[
 \Pb\lsb{H_i(v)<\gamma A_i(v)}\le(1-p)^M,\qquad
 \Pb\lsb{H_i(v)>BA_i(v)}\le M/B .
\]
Hence it passes with probability at least $15p/16$.

We claim that, except on probability $e^{-c'm}$, every $v\in V$ passes
at least $pm/2$ tests.
If the claim fails, select a failing direction
from a fixed countable dense subset of $V$.
Failure of a required count
of weak inequalities is relatively open.
In an independent copy of the
augmented array this direction passes at least $3pm/4$ rows with
conditional probability at least $1/2$ by Hoeffding's inequality \citep[Theorem~2]{hoeffding} for
large enough $m$.
Thus it suffices to bound the probability that the
pass fractions in the two arrays differ by at least $p/4$ for some $v$.
Randomly exchange paired rows of the arrays by independent fair coins.
The joint law is unchanged, including for nonidentically distributed
rows.
Before exchanging, the tests on both arrays involve $4Mm$
homogeneous linear inequalities.
Their sign patterns, including ties,
number at most $(CMm/q)^{2q}$ for $m\ge q\ge1$.
Indeed the span of each
face is obtained by intersecting at most $q$ hyperplanes, allowing at
most $\sum_{j=0}^q\binom{4Mm}{j}$ choices.
The number of regions inside
a given span is at most the same sum by the classical recurrence for
the number of regions (see \citealp[Theorem~1 and its proof]{cover}).
For each pattern the discrepancy after exchange is an
average of independent signed numbers of modulus at most one.
Hoeffding
and the union bound now give the claim because
$4(CMm/q)^{2q}e^{-cp^2m}\le e^{-c'm}$ for sufficiently large $m/(q+1)$.

Finally, if an original direction fails at threshold $\gamma_1 A_i$,
select the first failing direction before drawing the copies.
This is
again possible by continuity of $A_i$.
Conditionally at that direction
the expected number of rows with $H_i<\gamma A_i$ is at most $pm/32$.
With probability at least $3/4$ there are at most $pm/8$ such rows.
In every other row passing the augmented test implies $\lan{v,Y_i}\ge\gamma_1 A_i(v)$.
If this inequality held at fewer than $pm/4$ indices, fewer than $pm/2$ augmented tests could pass.
This proves the lemma after adjusting $c_1$.
\end{proof}

\subsection{Why linearly many time indices are necessary}\label{sign:sharpness}

The assumption $r\ge C(q+1)$ in \cref{sign:theorem} requires the number of selected time indices to grow at least
linearly with the dimension $q$.
We now show that this dependence on $q$ cannot be improved in general, even when the increments are bounded.

Fix $1\le r\le q$, take the increments uniform on the Euclidean unit
ball of $\bbR^q$, and let $k_i=tQ^{i-1}$ for integer $t$.
Then
\[
 \lim_{t\to\infty}\Pb\lsb{\exists\, v,\ \lno{v}=1:\
   \lan{v,S_{k_i}}<-b_X(v)\ \text{for every }1\le i\le r}=1.
\]
Indeed, the $r-1$ increments $S_{k_i}-S_{k_{i-1}}$, $2\le i\le r$,
have a common orthogonal unit vector $u$.
Choose $u$ measurably from
these increments, for instance by normalizing the first nonzero
projection of a coordinate vector onto their orthogonal complement.
Then $u$ is independent of $S_t$, and
$\lan{u,S_{k_i}}=\lan{u,S_t}$ at every selected
time index.
By rotational invariance, $\lan{u,S_t}$ has the law of
the first coordinate of $S_t$.
The scalar central limit theorem gives
$\Pb\lsb{\labs{\lan{u,S_t}}>1}\to1$ since the first coordinate
of an increment has positive variance.
On this event one can orient $u$
so that all the projections are strictly below $-1$.
As $b_X(v)=1$ for
every unit $v$, this proves the claim.
Thus the order $r\asymp q$ is
necessary even for bounded increments.

\subsection{A deterministic count of directions}\label{conecount}
\begin{prooflemma}[Counting directions]\label{aux:cones}
For unit vectors $u_1,\ldots,u_m\in\R^d$ let $C_i$ be the positive
hull of $u_1,\ldots,u_i$, $C_0=\{0\}$. If
$\|\Pi_{C_{i-1}}u_i\|\le1/(4\sqrt d)$ for each $i$, then $m\le4d$.
\end{prooflemma}
\begin{proof}
Track the sum of squared distances of the $2d$ signed basis vectors to
$C_i$, initially $2d$. For each coordinate choose its sign so the
pairing $a_j$ with $u_i$ is nonnegative. The old projection $p_j$ of this
signed vector has norm at most one, hence $p_j\cdot u_i\le1/(4\sqrt d)$.
The new hull contains $p_j+a_j u_i$. The decrease is at least
$a_j^2-a_j/(2\sqrt d)$, and the opposite signs do not increase. Sum to
obtain at least $1/2$ per vector.
\end{proof}

\subsection{Selecting sample supports}\label{app:select}
Let $H$ be bounded, closed and convex and let each loss on $H$ be
one-Lipschitz. Denote the population loss by $F$ and its extension
by $+\infty$ off $H$ by $F_H$. Put
$s_F(x)=\min\{\|g\|:g\in\partial F_H(x)\}$.
\citet[Section~2, equation~(7)]{ioffe-tikhomirov} give a finite-dimensional subdifferentiation formula for convex integral functionals, including a normal-cone term.
We use the version in \citet[equation~(20)]{rockafellar-wets}.
The proof below gives the short argument for Lipschitz losses, separates off the normal cone at the boundary of $H$, and chooses finitely many anchors so that the sample subgradient can be fixed before the comparison starts.

\begin{lemma}[A sample subgradient whose mean controls the population risk]
\phantomsection\label[lemma]{panel:tangent}
Let $H\subseteq\R^d$ be nonempty, bounded, closed and convex.
Let $\ell(\cdot,Z)$ be convex and one-Lipschitz with finite mean
$F$ on $H$, $Z\sim\mu$, and let $s_F$ be the least subgradient norm
of $F$ extended by $+\infty$ off $H$. At each fixed $a\in H$ there
is a measurable support $h_a(Z)$ of the sample loss at $a$, of norm
at most one, with
$\E h_a(Z)\cdot(w-a)\ge-s_F(a)\|w-a\|$ for all $w\in H$.
For every $\eps>0$ there is a finite list of deterministic anchors
and measurable sample subgradients at those anchors with the following
property.
Given any $v_0\in H$, one can choose an anchor $v_1$ from the list
measurably in $v_0$, with $\lno{v_0-v_1}\le\eps$.
At $v_1$ the selected subgradient $h(Z)$ has norm at most one.
Its mean $g=\int h(z)\,\dif \mu(z)$ satisfies
\[
 F(w)\ge M(w)\ceq F(v_1)+\lan{g,w-v_1}
 \ge F(v_0)-s_F(v_0)\lno{w-v_0}-3\eps\qquad(w\in H).
\]
\end{lemma}

\phantomsection\label{panel:tangentproof}

\begin{proof}[Proof of \Cref{panel:tangent}]
Fix $w_{\mathrm{ref}}\in H$ and put $L_Z(w)=\ell(w,Z)-\ell(w_{\mathrm{ref}},Z)$.
Since $H$ is compact and the normalized losses vanish at $w_{\mathrm{ref}}$
and are one-Lipschitz, they are uniformly bounded and equicontinuous.
By Arzel\`a--Ascoli their closure in the uniform norm is compact.
Write $\nu$ for the law of $L_Z$ under $Z\sim \mu$.
The map into this function space is measurable since evaluations on a
countable dense subset generate the Borel sets.
For each sample use the extension of \citet{mcshane} and \citet{whitney}.
The extension $\widetilde L(y)=\inf_{v\in H}\lcb{L(v)+\lno{y-v}}$ agrees with
$L$ on $H$, is convex by partial minimization, and is globally one-Lipschitz.
It is continuous jointly in $(y,L)$.

Fix a deterministic $a\in H$.
The measurable selections $s(L)\in\partial\widetilde L(a)$ form a
nonempty weakly compact convex subset of $L^2(\nu;\bbR^d)$.
Indeed, these sets of subgradients have nonempty compact sections and a
closed graph, and the pointwise constraints define a norm-closed bounded
convex set of selections.
The integrals of the selections fill
$\partial\widehat F(a)$, where $\widehat F(y)=F(w_{\mathrm{ref}})+\int\widetilde L(y)\,\dif\nu(L)$.
This function agrees with $F$ on $H$.
To see this, test both compact convex sets in a direction $v$.
A measurable maximizer of $\lan{s(L),v}$ exists by the measurable maximum theorem \citep[Theorem~18.19]{measurable-maximum}.
Its integral in that
direction equals the mean directional derivative of $\widetilde L$.
This equals the directional derivative of $\widehat F$ by dominated
convergence, hence equals the support function of $\partial\widehat F(a)$.
Write $N_H(a)=\lcb{v:\lan{v,w-a}\le0\text{ for all }w\in H}$ for the normal cone.
The subgradient sum rule \citep[Theorem~23.8]{convex-analysis} applies since $\widehat F$ is finite everywhere.
Adding the convex indicator of $H$ gives $\partial F_H(a)=\partial\widehat F(a)+N_H(a)$.
Write a minimum-norm member as $g+n_a$, where $n_a\in N_H(a)$.
Since $0\in N_H(a)$ we have $s_F(a)\le1$.
The normal inequality
$\lan{n_a,w-a}\le0$ yields
$\lan{g,w-a}\ge-s_F(a)\lno{w-a}$ for every $w\in H$.

To pass to a random anchor, observe that
$\lcb{\brb{a,s_F(a)}:a\in H}$ is contained in the compact set
$H\times[0,1]$ and is therefore totally bounded.
Choose finitely many points
of this graph so that each $\brb{v_0,s_F(v_0)}$ is within $\eps$ in the
first coordinate and $\eps/(1+\operatorname{diam}H)$ in the second
of one of them.
Pick the first such point $\brb{v_1,s_F(v_1)}$.
The choice is
measurable since $s_F$ is lower semicontinuous by the closed graph of the
subdifferential and the uniform bound on its minimum-norm members.
At each of these finitely many anchors $a$, fix a measurable selection $s_a(L)$ with mean equal to the vector $g$ from the decomposition above.
For the chosen anchor $v_1$, the sample slope in the statement is $h(Z)\ceq s_{v_1}(L_Z)$.
Lipschitz continuity of $F$, $\lno{w-v_1}\le\operatorname{diam}H$, and
$\lno{w-v_1}\le\lno{w-v_0}+\eps$ give the displayed lower bound.
The upper bound is the sample supporting inequality integrated at $v_1$.
The point $v_1$ used for a comparison is known before its samples arrive.
We can therefore condition on that choice without a union bound over the finite list.
\end{proof}
\clearpage

\section{Forecast levels and comparisons along the path}\label{rev-e}
We now begin the proof of \cref{aux:diagonal}. A comparison will be
useful only when the population forecast has a small slope at its
midpoint. We first bound the probability of visiting a fixed risk level
with a large slope, uniformly over all eligible times. We then specify
which levels to test and how to count comparisons at the other visits.

\paragraph{Geometry of the argument.}
Let $x$ be the terminal point and $K$ a sublevel of the population
risk. The useful cone consists of directions $q$ with
$q\cdot(x-y)\ge0$ for all $y\in K$. It shrinks when the
record level increases. A fundamental difficulty is that its
vertex $x$ is unknown when an observation is made.

A raw comparison at a remaining lag $j$ produces a chord
$v=(x-X_{n-j})/\sqrt j$ and a direction $Y$ in the earlier cone.
Up to a small error, $v+Y$ is a centered Gaussian score.
The chord has nonnegative product with the later cone.
These two signs restrict which values of $x$ can be compatible
with several scores. An early probe with a strict inequality
allows us to replace the unknown vertex by an observed one
in the quantities used for the probability estimate.

\paragraph{A common geometric test.}
For each comparison, we predict a projection of $x$ from an observed
anchor. A delayed observation imposes a new constraint on supporting
directions. \Cref{affine-forecast} maps the directions satisfying
this constraint into directions that would have yielded an accurate
prediction at the anchor. The map preserves at least half their Gaussian
measure. We can therefore count successful comparisons by adding the
increases in negative log Gaussian measure.

Write $B$ for a dyadic scale proportional to the logarithm of the ratio
of remaining times. On long intervals \cref{predict} makes a
successful prediction on a batch of probes cost at least $cB^{51/40}$
out of a budget of $O(dB)$ per scale. All short intervals share a budget
of $O(d\log d)$. Here we first control the large singular directions of
the noise using Gaussian projections of rank at most $d^{0.00002}$.
The change of metric in \cref{met-mixed} preserves the pairing
between chords and test directions and leaves a score of small operator
norm. Gaussian concentration then makes a single accurate prediction
cost at least $c d^{0.00001}$. Section~\ref{mask-epochs} accounts for
choices of the metric and the center of a quadratic penalty made after
observing the trajectory.

\paragraph{Scope of the time indices.}
We use ordinary chronological time and call $n-i$ the lag
of time $i$. The prefix at $i$ includes $X_i$ and ends before
observation $i+1$. The i.i.d.\ hypothesis means the future
sample is independent of this history, including any independent
randomization available to the learner. All uses of \eqref{step} are on
its simultaneous event for all comparators.

\paragraph{Noise at a minimizer.}
In the original units let $w_*$ minimize $R_\mu$. A supporting vector
$a(Z)$ at $w_*$ satisfies
$\ell(w,Z)\ge\ell(w_*,Z)+a(Z)\cdot(w-w_*)$ for every feasible $w$.
We shall choose one measurably so that
\begin{equation}
 \|a(Z)\|\le G,\qquad \E a(Z)\cdot(w-w_*)\ge0\quad (w\in\mathcal H).
 \label{A}
\end{equation}
The existence argument is given below. Put $\Sigma=\cov(a(Z))/G^2$,
so $\tr\Sigma\le1$. This choice is used only in the analysis.

\paragraph{Normalization.}
Throughout, lag and sample indices are integers. Write
$X_i=W_i/(\eta G)$ and divide the losses by $\eta G^2$ in these coordinates.
Translate the population minimum to zero and write $f$ for the resulting risk.
Write $\mathcal H$ for the rescaled domain, $w_*$ for the rescaled
minimizer, $\ell$ for the rescaled losses and $a$ for the original
support divided by $G$. In these units \eqref{normalized-step} holds.
In particular the steps have length at most one. Write $x=X_n$,
$A=D/(\eta G\sqrt n)$ and $m=d+1$. Constants are numerical.
We take the constant in any lower
bound on a cutoff sufficiently large after fixing the other constants.

\subsection{One common random vector for nonlinear losses}
To obtain \eqref{A}, restrict the normalized domain to its intersection
with the closed unit ball about $w_*$. The fixed-anchor assertion of
\cref{panel:tangent} at this minimizer gives a measurable support of
norm at most one with nonnegative mean pairing, since $s_f(w_*)=0$
on the restricted domain. Both supporting inequalities extend to the
whole domain by applying them on segments starting at $w_*$ and using
convexity. Rescaling gives \eqref{A} in the original units.

Write $\xi=\E a-a$ in normalized units. The random functions
\[
 B_Z(w)=\ell(w,Z)-\ell(w_*,Z)-a(Z)\cdot(w-w_*)
\]
are nonnegative, $2$-Lipschitz, and satisfy $\E B_Z(w)\le f(w)$.
In particular for arbitrary $v,w\in\mathcal H$, writing $\Sigma=\cov(a)$ in these units,
\begin{equation}
 \operatorname{Var}(\ell(v,Z)-\ell(w,Z))
 \le 2(v-w)^\top\Sigma(v-w)+4\|v-w\|\,[f(v)+f(w)] .  \label{var}
\end{equation}
The expectation of the square of a difference of the $B$'s is bounded by
its uniform absolute bound times the expectation of their sum.

Our comparisons will use one point fixed before a suffix and another
chosen after observing it. The following uniform bound allows that choice.

\begin{lemma}[Uniform comparison]\label{bennett}
Let $B_Z$ be a jointly measurable nonnegative random function on a
subset of $\R^d$, with $2$-Lipschitz sample paths. On a deterministic
set $K_L$ suppose $\E B_Z(v)\le L$ for every $v\in K_L$, $L\ge1$.
Let $P_j$ average $j$ independent copies and $P$ denote expectation.
For each fixed $w\in K_L$ and $t\ge1$, with probability at least $1-Ce^{-t}$,
\begin{equation}
 |(P_j-P)(B(v)-B(w))|
 \le C\left(1+L(d+t)\|v-w\|/j\right)\quad(v\in K_L).   \label{ben}
\end{equation}
\end{lemma}
\begin{proof}
Two points in $K_L$ at distance at most $r$ give an increment bounded by $2r$
with second moment at most $4Lr$. Bennett's inequality for its centered
empirical average at threshold $a>0$ has upper bound
$2\exp[-c(ja/r)\log(1+a/L)]$ for the two tails.
At radius $R=2^k j/[L(d+t)]$ for $k=0,1,\ldots$, use nets of
$K_L\cap\overline B(w,R)$ at mesh $2^{-l}R$, $l\ge1$, with at most
$(1+2^{l+1})^d$ points. Link each point to a parent at distance at most
$2^{1-l}R$, starting at $w$. For the edge threshold $a=C_0 2^k2^{-l/4}$
the exponent is at least
\[
 c C_0(d+t)2^{3l/4}\log(1+2^{k-l/4})
 \ge c' C_0(d+t)(1+k+l).
\]
Here $L\log(1+s/L)\ge\log(1+s)$, and the last bound follows by splitting
at $k=l/2$. A union bound and summation over the ancestors give
$C2^k$ throughout the ball by continuity. Take the smallest admissible $k$.
For a random $w$ known before the samples, the bound holds conditionally,
by independence and separability.
\end{proof}

\subsection{Forecasts and forced paths}
Until the discussion of Gaussian scores, let $T=\prox_f$
with the constraint included, $r_k(z)=\|z-\prox_{kf}z\|$,
and $s_f$ denote the minimum norm of a supporting vector including the
normal cone. For lag $N=n-s$ put
\[
 q_s=T^N X_s,\quad V_s=f(q_s),\quad
 \rho_s=r_N(X_s)/\sqrt N,\qquad
 \sigma_s=\sqrt N\,s_f(T^{\lfloor N/2\rfloor}X_s).
\]
Take $q_n=x$, $V_n=f(x)$. We use Appendix~\ref{rev-c}. In particular, the
proximal descent inequality \eqref{popdescent}\ will be applied repeatedly.
The estimates apply here with $\rho_0\le A$, $V_0\le A^2/2$,
by comparing to a nearest minimizer. No diameter enters these proofs.
In particular the forecast jumps are bounded by two. By Appendix A we can work under
$A^2\le d$ for the dimension bound and take $d$ sufficiently large.
Put
\[
 N_0=\max\{1,\lfloor n/(1+A)^8\rfloor\},\qquad
 k_*=\lceil C_* m^{60}\rceil .
\]

The next two lemmas are used to control the slope at visits to a specified
forecast level, with no dimension factor in the tail estimate. First we
condition on a future event and convert its log probability into the energy
of an auxiliary forced proximal trajectory. We then approximate trajectories
of different lengths by using the same Gaussian vectors on a common time grid.
The Gaussian variables are only part of the proof.

\begin{lemma}[Forced comparison on a rare event]\label{entropy}
Use relative times $0,\ldots,K$ after an initial history. Suppose the
next $K$ observations are i.i.d.\ independently of that history and
$X_0,\ldots,X_K$ are adapted and satisfy \eqref{normalized-step} with
convex one-Lipschitz sample losses on a closed convex subset of $\R^d$.
Let $f$ be their finite population risk with minimum zero at $w_*$.
Fix a measurable sample support $a(Z)$ at $w_*$ with $\|a(Z)\|\le1$
and $\E a(Z)\cdot(w-w_*)\ge0$ for every feasible $w$.
Put $x_0=X_0$, $T=\prox_f$, $q=T^K x_0$, $\xi=\E a-a$ and
$M=\cov(a)+I/d$. Suppose that
\[
 \|x_0-q\|/\sqrt K\le C K^{1/40},\qquad f(q)\le K^{1/8}.
\]
For $E\in\mathcal F_K$ put $p=\PP(E\mid\mathcal F_0)$.
On $\{p>0,\ \mathcal I=\log(1/p)\le K^{1/20}\}$ there are
$\mathcal F_i$-measurable controls $u_i$, $0\le i<K$, such that for
$Y_0=x_0$, $Y_{i+1}=T(Y_i+u_i)$ the following hold jointly with
probability at least $1/2$ conditional on the initial history and $E$:
\[
 \sum_{i<K}u_i^\top M^{-1}u_i\le C_1 \mathcal I,\qquad
 \max_{i\le K}\|X_i-Y_i\|\le C_1\sqrt K .
\]
Equivalently, conditionally on that history, the intersection of $E$
with the two displayed bounds has probability at least $p/2$.
The constant $C_1$ depends only on the displayed initial constant $C$.
\end{lemma}

\begin{proof}
Write $P$ for the original law. Throughout the proof $\E_Q$ denotes
expectation given the initial history and $E$, i.e.\
$\E_Q U=\E_P[\mathbf1_E U\mid\mathcal F_0]/p$ on the indicated set.
Write $\E_{Q,i}$ for the analogous operation at time $i$.
For the natural filtration including the learner's initial randomization,
let $L_i=P(E\mid\mathcal F_i)/p$, $R_i=L_{i+1}/L_i$ on
$\{L_i>0\}$ and $R_i=1$ elsewhere.
This is a one-step conditional density, so for any bounded next-step
quantity $U$, $\E_{Q,i}U=\E_{P,i}(R_i U)$, $Q$-almost surely.
Put $b_i=\sqrt{R_i}-1$ and $h_i=\E_{P,i}b_i^2$. The inequality
$(\sqrt t-1)^2\le t\log t-t+1$ and telescoping $\log L_i$ under $Q$ give
\[
 0\le h_i\le2,\qquad \E_Q\sum_{i<K}h_i\le\mathcal I .
\]
All statements are conditional-expectation identities, so no regular
conditional law on the sample space is needed.

The decomposition $R_i-1=2b_i+b_i^2$ suggests the predictable controls
\[
 u_i=2\E_{P,i}(b_i\xi_{i+1}).
\]
Cauchy--Schwarz gives $(v\cdot u_i)^2\le4h_i v^\top\cov(a)v$ for
every $v$, hence $u_i^\top M^{-1}u_i\le4h_i$ and $\|u_i\|\le 2\sqrt{h_i}$.
We will use the linear term of the decomposition to cancel the linear
part of a sample loss.

Write $H_0=1+f(q)+\|x_0-q\|^2/K+\mathcal I$.
For $R\ge 6$ let $\tau$ be the first $i$ with $\|X_i-Y_i\|>R\sqrt K$,
or $K$ if there is no such $i$. We claim
\begin{equation}
 \E_Q\sum_{i<\tau}\big(f(X_i)+f(Y_{i+1})\big)
             \le C K(H_0+R^2).                         \label{sumrisk}
\end{equation}
Indeed the unforced orbit stays within $\|x_0-q\|$ of $q$ by
\eqref{popdescent}. Nonexpansiveness bounds the distance of $Y_i$ from
that orbit by $\sum_{j<i}\|u_j\|$. In particular
$\E_Q\max_{i\le K}\|Y_i-q\|^2\le C K H_0$.
Sum \eqref{popdescent} for $Y$ with comparator $q$ and shifted input.
The extra terms are at most
$\max_i\|Y_i-q\|\sum_i\|u_i\|+\frac12\sum_i\|u_i\|^2$, of expectation
at most $C K H_0$. For $X$ sum the sample inequality with comparator $q$.
The conditional bias of the sample difference is at most
$C\sqrt{h_i}\|X_i-q\|$ by the decomposition and $h_i\le2$.
Before stopping, $\|X_i-q\|\le R\sqrt K+\|Y_i-q\|$.
Cauchy--Schwarz bounds the expected sum of these biases by
$C K\sqrt{\mathcal I(H_0+R^2)}$. This proves \eqref{sumrisk}.

Put $D_i=X_i-Y_{i+1}$ and
$U_i=f(X_i)-f(Y_{i+1})-\ell(X_i,Z_{i+1})+\ell(Y_{i+1},Z_{i+1})$.
The sample inequality and the support
$Y_i+u_i-Y_{i+1}\in\partial f(Y_{i+1})$ imply
\[
 \|X_{i+1}-Y_{i+1}\|^2
 \le\|X_i-Y_i\|^2+1+2(U_i-u_i\cdot D_i).
\]
As $U_i$ is conditionally centered under $P$,
\[
 \E_{Q,i}U_i-u_i\cdot D_i
 =2\E_{P,i}[b_i(U_i-\xi_{i+1}\cdot D_i)]+\E_{P,i}[b_i^2 U_i].
\]
In the expansion
$\ell(w,Z)-\ell(w_*,Z)=a(Z)\cdot(w-w_*)+B_Z(w)$,
$U_i-\xi_{i+1}\cdot D_i$ is the centered negative difference of
the two remainders. By nonnegativity, $\E B_Z(w)\le f(w)$ and
the $2$-Lipschitz bound, this difference
has conditional second moment at most
$2\|D_i\|(f(X_i)+f(Y_{i+1}))$. Also $|U_i|\le2\|D_i\|$ and,
for $i<\tau$,
$\|D_i\|\le R\sqrt K+1+2\sqrt 2\le 2R\sqrt K$, since
$\|Y_{i+1}-Y_i\|\le1+\|u_i\|$, $\|u_i\|\le2\sqrt 2$ and $R\ge6$.
Summing in expectation and using Cauchy--Schwarz and \eqref{sumrisk} gives
\[
 \E_Q\|X_\tau-Y_\tau\|^2
 \le K+C\sqrt{\mathcal I R K^{3/2}(H_0+R^2)}
                 +CR\sqrt K\,\mathcal I .
\]
Since $H_0\le C K^{1/8}$ and $\mathcal I\le K^{1/20}$, a sufficiently
large fixed $R$ makes this at most $R^2K/4$. The exit probability
is at most $1/4$. The expected control energy is at most $4\mathcal I$,
so it exceeds $16\mathcal I$ with probability at most $1/4$, also
when $\mathcal I=0$. This proves the joint assertion.
\end{proof}

The preceding lemma produces a forced path for a single lag. We now
need to compare paths with very different lags. The next lemma uses
the same number of Gaussian vectors for every lag in a group.

\begin{lemma}[A common Gaussian family of forced paths]\label{cloud}
Let $f$ be convex and one-Lipschitz on a nonempty closed convex subset
of $\R^d$, $W$ a point in that set, and $T=\prox_f$ with the constraint
included. Let $\Omega=\Sigma+I/d$, $\Sigma\succeq0$, $\tr\Sigma\le1$.
Fix $C_0>0$, $0<\delta<1$, $B,r\ge1$, $K$ a positive integer and
$q=T^K W$. Suppose
\[
 \|W-q\|\le r\sqrt K,\quad
 Y_0=W,\qquad Y_{i+1}=T(Y_i+u_i),\qquad
 \sum_{i<K}u_i^\top\Omega^{-1}u_i\le C_0 B^2r^2 .
\]
The $u_i$ are deterministic. For constants depending only on
$\delta,C_0$, let $M=\lceil C_\delta B^2\rceil$ and assume
$K\ge C'_\delta B^4$. Choose $m_0$ as the smallest integer at least
$\gamma K/B^2$ congruent to $K$ modulo $M$, with $\gamma>0$ small.
Put $m=(K-m_0)/M$, $t_j=m_0+jm$ and $I_j=\{t_{j-1},\ldots,t_j-1\}$.
For independent $G_j\sim N(0,\Omega)$ define
\[
 Z_0=T^{m_0}W,\qquad
 Z_j=\prox_{mf}(Z_{j-1}+\lambda r\sqrt m\,G_j),\quad 1\le j\le M .
\]
With suitable $\gamma,C_\delta,C'_\delta,\lambda>0$, the following
hold jointly with probability at least $\exp(-C''_\delta B^2)$:
\begin{align*}
 &\max_{1\le j\le M}\max_{i\in I_j}\|Z_j-Y_{i+1}\|
           \le\delta r\sqrt K,\qquad \|Z_0-q\|\le r\sqrt K,\\
 &\sum_{j=1}^M\left(\|G_j\|^2+
          \frac{\|Z_j-Z_{j-1}\|^2}{mr^2}\right)\le C''_\delta B^2,
 \qquad \max_{0\le j\le M}f(Z_j)\le f(q)+C''_\delta B^2r^2 .
\end{align*}
Only the block lengths depend on $K$ in the choice of the grid and
the Gaussian input. The size condition on $K$ holds for large $K$
if $B^2r^2\le C K^{1/20}$.
\end{lemma}

\begin{proof}
Take $\gamma<10^{-4}$ and $C'_\delta$ large enough that
$m_0\le2\gamma K/B^2$ and $m\ge1$. Write $U_j=\sum_{i\in I_j}u_i$.
First replace the initial $m_0$ controls by zero, obtaining a path
$\widetilde Y$ with $\widetilde Y_{m_0}=Z_0$. Nonexpansiveness and
$\|\Omega\|_{\rm op}\le2$ give
\[
 \max_i\|Y_i-\widetilde Y_i\|
 \le\sum_{i<m_0}\|u_i\|\le C\sqrt\gamma\,r\sqrt K .
\]
Let $V_0=Z_0$ and $V_j=\prox_{mf}(V_{j-1}+U_j)$.
We record an energy estimate for both grids. By \eqref{popdescent}
against $q$ and monotonicity of the orbit values,
$\|Z_0-q\|\le r\sqrt K$ and $f(Z_0)-f(q)\le Kr^2/(2m_0)$.
The last step of the unforced orbit supplies a support at $q$
of norm at most $C r/\sqrt K$. Indeed the step lengths decrease,
and summing descent against $q$ bounds the sum of the first $K$
orbit excesses over $f(q)$ by $Kr^2/2$, whereas the sum dominates
$K(K-1)/2$ times the last squared step length.

For a sequence of steps $y'=\prox_{hf}(y+v)$ starting at $Z_0$,
of length $h=1$ or $m$ and total time at most $K$, let $E_v=\sum\|v\|^2/h$ and $E_y=\sum\|y'-y\|^2/h$.
The support $(v-y'+y)/h$ at $y'$ gives
$E_y\le 2(f(Z_0)-f(y_{\rm end}))+E_v$. The support at $q$ and
$\|y_{\rm end}-q\|\le r\sqrt K+\sqrt{K E_y}$ imply, by absorption,
\begin{equation}
 E_y\le C\big((1+K/m_0)r^2+E_v\big),\qquad
 \max f(y)\le f(Z_0)+E_v/2.                         \label{grid-energy}
\end{equation}
For $\widetilde Y$ after $m_0$ and for $V$ we have $E_v\le CB^2r^2$
by Cauchy--Schwarz. Put $E_*=(B^2+K/m_0)r^2$.
For the corresponding supports $g_i$ at $\widetilde Y_{i+1}$
and $\bar g_j$ at $V_j$ we thus have
$\sum_{i\ge m_0}\|g_i\|^2+\sum_j m\|\bar g_j\|^2\le CE_*$.

Write $D_j=\widetilde Y_{t_j}-V_j$. The controls cancel in
$D_j-D_{j-1}=\sum_{i\in I_j}(\bar g_j-g_i)$.
Monotonicity of the subdifferential therefore gives
\[
 \|D_j\|^2-\|D_{j-1}\|^2
 \le 2\sum_{i\in I_j}
  (\widetilde Y_{t_j}-\widetilde Y_{i+1})\cdot(\bar g_j-g_i).
\]
The sum over all blocks of the squared first factors is at most
$C m^2 E_*$ by Cauchy--Schwarz on each block. The sum of the squared
second factors is at most $C E_*$. Thus $\max_j\|D_j\|^2\le Cm E_*$
since $D_0=0$. Within any block the squared displacement is also
at most $Cm E_*$. The squared approximation error for the original
path, divided by $Kr^2$, is bounded by
$C(\gamma+(1+\gamma^{-1})/C_\delta)$. Choose $\gamma$ small and
then $C_\delta$ large to make this at most $\delta^2/4$.

Finally shift each Gaussian by $a_j=U_j/(\lambda r\sqrt m)$.
The total squared shift in the $\Omega^{-1}$ metric is at most
$C_0B^2/\lambda^2$. Under the shifted law nonexpansiveness gives
\[
 \E_{j-1}\|Z_j-V_j\|^2
 \le\|Z_{j-1}-V_{j-1}\|^2+2\lambda^2r^2m .
\]
Stopping at the first distance greater than $\delta r\sqrt K/2$
bounds its crossing probability by $8\lambda^2/\delta^2$.
Choose $\lambda$ to make this at most $1/4$. By Markov's inequality
$\sum_j\|G_j\|^2\le C'' B^2$ except with shifted probability at most
$1/4$, since under this law
$\E\sum_j\|G_j\|^2=M\tr\Omega+\sum_j\|a_j\|^2=O(B^2)$. Apply \eqref{grid-energy} to $Z$ on
this event. The shifted density relative to the original product law
has second moment $\exp(\sum_j a_j^\top\Omega^{-1}a_j)$, so
Cauchy--Schwarz gives the claimed probability under the original law.
\end{proof}

\subsection{A dimension-independent slope estimate}\label{slopesection}

The reason for using a common grid is that the forcing cancels exactly
when testing two paths against the same vector. We isolate the resulting
finite-dimensional counting argument.

\begin{prooflemma}[Counting paths under common forcing]\leavevmode\phantomsection\label[prooflemma]{aux:paths}\ignorespaces
Let $P,M\ge1$ be integers, $B\ge1$, and let $d_{i,l}$, $1\le i\le P$,
$0\le l\le M$, be vectors in a Euclidean space. For common vectors
$u_l$, $1\le l\le M$, define
$\Delta d_{i,l}=d_{i,l}-d_{i,l-1}$ and $b_{i,l}=u_l-M\Delta d_{i,l}$.
Suppose
\[
 \|d_{i,0}\|\le1.01,\qquad
 \max_l\|d_{i,l}\|^2+M\sum_{l=1}^M\|\Delta d_{i,l}\|^2\le C_0 B^2 .
\]
If $M^{-1}\sum_{l=1}^M b_{i,l}\cdot d_{i,l}\ge .70$ for each $i$
and $M^{-1}\sum_{l=1}^M b_{j,l}\cdot d_{i,l}\le .02$ whenever $i<j$,
then $P\le\exp(CB^2)$ with $C$ depending only on $C_0$.
\end{prooflemma}
\begin{proof}
Set $A_{ji}=\sum_l\Delta d_{j,l}\cdot d_{i,l}$. Cancellation gives
$A_{ji}-A_{ii}\ge .66$ for $i<j$. Define
$e_i=\|d_{i,M}\|^2-\|d_{i,0}\|^2+\sum_l\|\Delta d_{i,l}\|^2$.
Discrete summation by parts gives $2A_{ii}=e_i$ and
\[
 A_{ji}+A_{ij}=[d_j\cdot d_i]_0^M+
                    \sum_l\Delta d_{j,l}\cdot\Delta d_{i,l}.
\]
Consequently, dropping the nonnegative terminal squared distance
and the sum of squared differences of increments,
\[
 A_{ji}-A_{ij}\ge1.32+\tfrac12(e_i-e_j)
                        -\tfrac12\|d_{i,0}-d_{j,0}\|^2 .
\]

We give finite matrix bounds for the two kernels used to sum this
inequality. Let $K_{ij}=1/(i-j)$ off the diagonal and $K_{ii}=0$.
For $D_{ii}=\sum_{k\ne i}1/(k-i)$ and $D$ diagonal, partial fractions give
$K^\top K=DK-KD+R$, where $R_{ij}=2/(i-j)^2$ for $i\ne j$ and
$R_{ii}=\sum_{k\ne i}(k-i)^{-2}$. The absolute row sums of $R$ are
bounded by a numerical constant. The projection onto the top eigenspace
of $K^\top K=-K^2$ commutes with $K$. Multiplying by this projection
and taking traces cancels the commutator, proving $\|K\|_{\rm op}\le C$.
For the symmetric kernel set $a_0=2$, $a_k=1/k$ for $1\le k\le P$
and extend by the tangent line of $1/t$ at $P$ truncated at zero.
The resulting finite-support sequence is convex, so
\[
 a_k=\sum_{h\ge1}(a_{h-1}-2a_h+a_{h+1})(h-k)_+ .
\]
The matrices with entries $(h-|i-j|)_+$ are Gram matrices of indicators
of $h$ consecutive integers starting at $i$. Thus $(a_{|i-j|})$ is
positive semidefinite and
$\sum_{i<j}d_{i,0}\cdot d_{j,0}/(j-i)\ge-\sum_i\|d_{i,0}\|^2$.

Multiply the bound on $A_{ji}-A_{ij}$ by $1/(j-i)$ and sum over $i<j$.
Since $K$ is skew-symmetric, the left side is
$\sum_{l,i,j}K_{ji}\Delta d_{j,l}\cdot d_{i,l}$. By Cauchy--Schwarz
its absolute value is at most
\[
 \|K\|_{\rm op}
 \left(M\sum_{j,l}\|\Delta d_{j,l}\|^2\right)^{1/2}
 \left(M^{-1}\sum_{i,l}\|d_{i,l}\|^2\right)^{1/2}\le CPB^2 .
\]
Here and below the sums over $l$ run from $1$ to $M$.
The terms in $e_i-e_j$
cost at most $CPB^2$ since the coefficient of $e_i$ is
$(H_{P-i}-H_{i-1})/2$, where $H_k$ is the $k$th harmonic number
and $H_0=0$. The sum of their absolute values is $O(P)$ by symmetry
and $\sum_{i\le P/2}(1+\log(P/i))=O(P)$.
The initial distances cost at most $1.01^2P\log P+CP$ by the symmetric
kernel bound. Since $\sum_{i<j}1/(j-i)=P\log P+O(P)$ and $1.32>1.01^2$,
we obtain $P\le\exp(CB^2)$, trivially also for $P\le1$.
\end{proof}

To control skipped levels we need a bound uniform over all visits to
one risk interval. We will also need it after a random time at which
the process can have a large slope. The conditional assertion below
specifies the only estimate required at the new entry time.

\begin{lemma}[A slope estimate at a fixed forecast level]\leavevmode\phantomsection\label[lemma]{slope2}\ignorespaces
Let $X_0,\ldots,X_n$ be adapted iterates satisfying \eqref{normalized-step}
for i.i.d.\ convex one-Lipschitz losses on a nonempty closed convex
subset of $\R^d$. Let the finite population risk $f$ have minimum zero
at $w_*$, put $T=\prox_f$, and let $s_f$ be the least constrained
subgradient norm. For $N(i)=n-i>0$ put
\[
 q_i=T^{N(i)}X_i,\qquad V_i=f(q_i),\qquad
 \sigma_i=\sqrt{N(i)}\,s_f(T^{\lfloor N(i)/2\rfloor}X_i).
\]
Suppose $\|X_0-w_*\|\le A\sqrt n$, $A\le d$ and
$N_0=\max\{1,\lfloor n/(1+A)^8\rfloor\}$.
For $k_*\ge C_*(d+1)^{60}$, $0\le l\le(d+1)^4$ and $z\ge0$,
\[
 \PP\{\exists i:\ k_*\le n-i\le N_0,\
              l\le V_i\le l+2,\ \sigma_i\ge z\}\le C e^{-c z^2}.
\]
More generally let $s$ be a stopping time and $\nu\le n-s$ a positive
integer known at $s$. The same bound holds conditionally at $s$ with
$\nu$ in place of $N_0$ if for every $u\ge1$,
\begin{equation}
 \PP_s\{\|X_{n-\nu}-q_{n-\nu}\|>u\sqrt\nu\}
                      \le C_0 e^{-c_0u^2}.             \label{slope-entry}
\end{equation}
The constants in this version may also depend on $C_0,c_0$.
\end{lemma}

\begin{proof}
Use a single measurable support at $w_*$ with nonnegative mean pairing,
as obtained from \cref{panel:tangent} by restricting to a ball.
Write $z=100r$ with $r$ above a numerical constant, increasing $C$ to
cover smaller $z$. It suffices to treat $N_0\ge k_*$. Use
\[
 R_i=\|X_i-q_i\|/\sqrt{n-i}.
\]
The bound $\rho_i\le2R_i$ follows by comparing the
population orbit with $u=\prox_{(n-i)f}X_i$ by \eqref{popdescent}\ and applying the
support at $u$ to $q_i$. Also $R_i\le 3\rho_i$ by \cref{aux:motion}.
By \cref{aux:suffix}, the probability that $R_{n-N_0}>r$ is at most
$Ce^{-cr^2}$, since $(N_0/n)^\beta A\le C$.
For the conditional version set $N_0=\nu$ and use \eqref{slope-entry}
instead. Every later opportunity occurs after the conditioning time.
All probability and expectation bounds below then hold conditionally
by the tower property, on each cell of the known entry lag.

\paragraph{Opportunities.}
Partition the integer lags in $[k_*,N_0]$ into bins of ratio $1.01$,
using half-open geometric intervals. In each bin take the first time $a$
in chronological order with $R_a\le r$, if any. These are stopping times.
Write $K=n-a$, $W=X_a$, $q=T^K W$, and $p$ for the conditional probability at this prefix of the event $E$ that
some $s\ge a$ has $n-s\ge k_*$, $V_s\in[l,l+2]$, $\sigma_s\ge100r$,
and $R_i>r$ for all
$i$ in $[a+\lceil .02K\rceil,s)$.
This event covers the desired visits by taking the bin of the last time with
$R_i\le r$ up to the visit. If $p=0$ disregard the opportunity.

Writing $\mathcal I=\log(1/p)$, we first prove
\begin{equation}
 \mathcal I\ge c_1 r^2,\qquad |f(q)-l|\le C(r^2+\mathcal I).
 \label{cost-range}
\end{equation}
We justify them before counting the opportunities. Conditionally at $a$,
the tracking error through lag $K$ around the unforced orbit is at most
$.001r\sqrt K$ except with probability $Ce^{-cr^2}$, by \cref{aux:tracking}.
The orbit from $W$ stays within $r\sqrt K$ of $q$, by \eqref{popdescent}\ with
comparator $q$. For any $i$ up to $.8K$ steps after $a$, the residual
$R_i$ is therefore at most $3r$ on this event. By proximal descent,
the midpoint slope at such $i$ satisfies $\sigma_i\le C R_i$
(for instance $\sigma_i\le 13 R_i$ for large lags by
$s_f(T^h X_i)\le3r_h(X_i)/h$, $r_h(X_i)\le r_{n-i}(X_i)$,
and $\rho_i\le2R_i$).
Thus an early high-slope visit is excluded.
At $i=a+\lfloor .8 K\rfloor$, a sharper orbit estimate gives
$R_i<r$. Indeed on the unforced orbit $Z_j=T^j W$,
\[
 s_f(Z_h)\le \frac{\|W-q\|}{\sqrt{h(h-1)}}
 \quad\hbox{for }h=\lfloor .8K\rfloor .
\]
To see this, sum \eqref{popdescent}\ against $q$, and use
$f(Z_j)-f(q)\ge(h-j)s_f(Z_h)^2$ for $1\le j\le h$.
The remaining orbit displacement is at most
$(K-h)s_f(Z_h)$, and the error from replacing $Z_h,q$ by $X_i,q_i$
is at most twice the tracking error. This excludes a long run as well,
proving the first inequality in \eqref{cost-range}. Terms with
$\mathcal I>K^{1/20}$ now have total probability at most
$\sum_{K\ge k_*}\exp(-K^{1/20}/2-c_1 r^2/2)\le Ce^{-cr^2}$.
For every other prefix $r\le C K^{1/40}$.

For the second inequality, the probability of staying above $r$ through
lag $\lceil K/256^J\rceil$, for $J\ge1$ with that lag at least $k_*$,
is at most $C\exp(-c J r^2)$. Indeed on the successive lags
$K_j=\lceil K/256^j\rceil$ the recursion used in \cref{aux:variation},
gives $\rho_{a+K-K_j}\le C e_j+\tfrac12\rho_{a+K-K_{j-1}}$,
where $e_j$ are the tracking errors divided by $\sqrt{K_{j-1}}$,
with uniformly bounded conditional exponential moments of $c e_j^2$.
The coefficient bound follows directly from \cref{aux:motion}\ over the
$K_{j-1}-K_j$ unforced steps and residual Lipschitzness.
Summing the recursion and using $R\le3\rho$ shows that
$\sum e_j^2\ge c Jr^2$ for $J$ above a numerical constant, since
$\rho_a\le2r$. For a bounded number of blocks use the $.8K$ estimate
above. Iterating the exponential moments gives the assertion.
Accordingly, with $J=\lceil C(1+\mathcal I/r^2)\rceil$ large enough,
the conditional probability of a visit in $E$ at a lag smaller than
$\max\{k_*,\lceil K/256^J\rceil\}$ is less than $p/4$.
Up to this cutoff, \cref{aux:variation} with moment order $C(1+\mathcal I)$ gives
forecast variation at most $C(J+1+\mathcal I+r\sqrt{1+\mathcal I})$ except with probability
less than $p/4$. This proves \eqref{cost-range} and, for the retained
prefixes, $f(q)\le K^{1/8}$.

\paragraph{Grouping, and the paths to be counted.}
Group the remaining opportunities according to
$\mathcal I/r^2\in[c_1 2^j,c_1 2^{j+1})$, $j\ge0$. Denote
$B^2=1+c_1 2^{j+1}$. Within a group separate $f(q)$ into bins of
width $.001r^2$, writing $L$ for the upper endpoint of a bin.
By \eqref{cost-range} there are at most $CB^2$ such bins.
All counts below refer to one fixed group and bin.
We may also impose $\|x-q\|\le C_0\sqrt K$ in the expected count,
losing a factor at most two by \cref{aux:tracking}, because every test made
so far on the prefix, including the value of $p$, is known at $a$.
Fix a realization of these retained prefixes. Let $x_0$ be the projection
of $x$ onto $\{f\le L\}$. For every retained prefix
\[
 \|q-x_0\|\le 2 C_0\sqrt K.
\]
Split the original lag bins into residue classes of period
$\lceil C\log(2B)\rceil$ so that successive retained lags decrease by a
factor at least $C_2 B^8$, with a sufficiently large fixed $C_2$.
Within each class set aside the largest lag, denoted $K_0$.
Its forecast has a support of norm at most $6r/\sqrt{K_0}$.
It follows that for each of the remaining lags $K$,
\begin{equation}
 f(w)\ge L-.005 r^2 \quad\text{if }w\in\mathcal H,\quad
       \|w-x_0\|\le C_3 B r\sqrt K .
 \label{shared-floor}
\end{equation}
The constant $C_3$ can be any fixed large number, chosen
before $C_2$. Indeed the support costs at most
$12C_0 r+6 C_3 B r^2\sqrt{K/K_0}$, plus the bin width.
We take $r$ sufficiently large throughout.

For each remaining lag, \cref{entropy} supplies an actual
realization of $E$ within $C\sqrt K$ of a forced proximal path
of energy at most $CB^2 r^2$ in the metric
$\Omega^{-1}$, $\Omega=\cov(a(Z))+I/d$ in normalized units.
For this realization choose one witnessing visit $s$.
If $s-a\le .8K$, extend the realization from $s$ onwards by the
unforced population orbit and set the corresponding controls to zero.
The same distance estimate holds by nonexpansiveness.
In this group $B^2r^2\le C K^{1/20}$, so $K\ge C'_\delta B^4$
for sufficiently large $k_*$. Apply \cref{cloud} at tolerance
$\delta\le .00005$, increasing the lower threshold on $r$ so the
error $C\sqrt K$ from \cref{entropy} is at most $.00005 r\sqrt K$.
Use the same $M=\lceil C_\delta B^2\rceil$ Gaussian vectors for every
lag in the group. For each lag separately, with probability at least
$\exp(-CB^2)$, the block values $\mathcal Z_i=Z_j$ for $i-1\in I_j$
follow the chosen realization (including its possible extension)
within $.0001r\sqrt K$ and satisfy the energy and risk bounds in
\cref{cloud}.
For the purpose of counting, call a lag matched if the path has the
energy, norm and risk bounds of \cref{cloud} and satisfies
\eqref{work} below. These tests depend just on the initial state,
the fixed bin, the lag and the Gaussian vectors. We now verify that
the matching probability is at least $\exp(-CB^2)$.

\paragraph{Work of a matched path.}
Write $S=Mm=K-m_0$. Since $m_0<.002K$, the approximation gives
\begin{equation}
 \frac1{Mr^2}\sum_{j=1}^M(f(Z_j)-L)
 =\frac1{Sr^2}\sum_{i=m_0+1}^K(f(\mathcal Z_i)-L)\ge .70 .
 \label{work}
\end{equation}
All states used in this calculation are within the ball in
\eqref{shared-floor}. Indeed, \eqref{grid-energy} and the control
energy bounds put all the block values within $CBr\sqrt K$ of $x_0$.
For the original unit steps compare to the unforced orbit from $W$
by nonexpansiveness and use the sum of the control norms. This
comparison also covers an unforced continuation from any such state.
Choose $C_3$ large enough for these bounds.

If $s-a>.8K$, for every relative index $.03K\le i\le.79K$ the
corresponding actual state $w=X_{a+i}$ satisfies
$\|w-T^N w\|>r\sqrt N$, $N=K-i$. Set $k=\lfloor .01 N\rfloor$.
By \eqref{popdescent}\ against $\mathcal Z_i$ for the first $k$ steps and proximal descent plus
Cauchy--Schwarz for the remainder,
\begin{align*}
 f(\mathcal Z_i)&\ge f(T^N w)+\frac{\|\mathcal Z_i-T^k w\|^2}{2k}
       +\frac{\|T^k w-T^N w\|^2}{N-k}
       -\frac{\|\mathcal Z_i-w\|^2}{2k}\\
 &\ge L-.005r^2+\frac{\|\mathcal Z_i-T^N w\|^2}{N+k}
       -\frac{\|\mathcal Z_i-w\|^2}{2k}\ \ge L+.96r^2 .
\end{align*}
The remaining terms are covered by \eqref{shared-floor}.
If $s-a\le .8K$, put $w=X_s$, $N=n-s$ and $k=\lfloor N/4\rfloor$.
Then $f(T^k w)\ge L-.005r^2+(\lfloor N/2\rfloor-k)(100r)^2/N$
by the high slope at the visit. For $0\le b\le\lfloor N/8\rfloor$
with $s-a+b>m_0$, use \eqref{popdescent} from $T^b w$ against
$\mathcal Z_{s-a+b}$ to get
$f(\mathcal Z_{s-a+b})\ge f(T^k w)-(.0001r)^2 K/(2(k-b))$.
Since $N\ge .2K$, at least $.02K$ such indices remain after the
initial segment. Together with \eqref{shared-floor} this gives \eqref{work}.

We justify the use of this match probability even though the list of
retained prefixes uses $x$. By $\|q-x_0\|\le2C_0\sqrt K$, we can first
increase $C_3$ in \eqref{shared-floor} so that the required lower bound
holds on the entire ball about $q$ used in the work estimate.
The assertion on that ball is measurable at the opening $a$ by
continuity and compactness. It suffices to prove the match probability
at every prefix satisfying this assertion. Conditional on the prefix,
intersect $E$ with the control and distance bounds of \cref{entropy}.
This has probability at least $p/2$. Given any such path, use independent
Gaussian vectors in \cref{cloud}. The work estimate gives joint
conditional probability at least $(p/2)e^{-CB^2}$ of $E$ and a match.
The match test depends only on the prefix and the auxiliary Gaussians,
whereas $E$ depends on the original trajectory. Conditional independence
therefore gives $p\,\PP_a\{\text{match}\}\ge(p/2)e^{-CB^2}$.
This proves the desired bound without selecting a witnessing path
measurably or conditioning the future observations on the retained list.

\paragraph{Counting paths under common forcing.}
Fix the common Gaussian vectors and index the matched paths in order of
decreasing lag, and let $P$ be their number. Write $S_i=Mm_i=K_i-m_{0,i}$,
with $m_i$ the block length of path $i$. For $0\le l\le M$ put
$d_{i,l}=(Z_{i,l}-x_0)/(r\sqrt{S_i})$. For $l\ge1$ let
$\Delta d_{i,l}=d_{i,l}-d_{i,l-1}$ and let $g_{i,l}$ be the support
given by the proximal step of length $m_i$. Then
\[
 b_{i,l}=\frac{\sqrt{S_i}}r g_{i,l}
         =\lambda\sqrt M\,G_l-M\Delta d_{i,l}.
\]
The same Gaussian term occurs for every path. \Cref{cloud},
$\|q_i-x_0\|\le2 C_0\sqrt{K_i}$ and the choice of $\gamma$ give
\begin{equation}
 \|d_{i,0}\|\le1.01,\qquad
 \max_l\|d_{i,l}\|^2+M\sum_l\|\Delta d_{i,l}\|^2+
       M^{-1}\sum_{l\ge1}\|b_{i,l}\|^2\le C B^2.       \label{paths}
\end{equation}
Here and below differences are summed from $1$ to $M$.
The support inequality at each block against $x_0$ and \eqref{work}
give $M^{-1}\sum_l b_{i,l}\cdot d_{i,l}\ge .70$.
For $i<j$, the support of path $j$ against the simultaneous block
value of path $i$ gives
\[
 b_{j,l}\cdot d_{i,l}
 \le\sqrt{S_j/S_i}
 \left(b_{j,l}\cdot d_{j,l}+
             \frac{f(Z_{i,l})-f(Z_{j,l})}{r^2}\right).
\]
By \eqref{paths}, \eqref{shared-floor} and the upper risk bound, its
average is at most $CB^2\sqrt{S_j/S_i}\le .02$ by the lag separation.

We have now checked all assumptions of \cref{aux:paths} with
$u_l=\lambda\sqrt M\,G_l$. It follows that any fixed Gaussian input
matches at most $\exp(CB^2)$ of these paths.

Integrating over the common Gaussian vectors and using the matching
probability $\exp(-CB^2)$ bounds the number of retained prefixes in
this residue class by $1+\exp(C'B^2)$. Restoring the residue classes,
level bins and the factor two for the typical-terminal test gives an
expected count at most $\exp(C''B^2)$ in the cost group.
Each prefix in that group contributes at most
$\exp(-c B^2 r^2)$ to the conditional probability of a visit.
Summation over the geometric groups proves the assertion.

\end{proof}

For clarity, if a stopping time $s$ has lag $N=n-s$ and
$\nu\le N/2$ is known at $s$, a sufficient condition for
\eqref{slope-entry} is $(2\nu/N)^\beta\sigma_s\le C$ with
$\beta=\ln2/\ln36$. Indeed \cref{aux:suffix} bounds the conditional
$L^p$ norm of $r_\nu(X_{n-\nu})/\sqrt\nu$ by $C'\sqrt p$ for $p\ge2$.
Apply \cref{aux:motion} and Markov's inequality.

\subsection{Record levels and episodes}\label{sweep-protocol}
We use \cref{slope2} to limit the number of levels skipped by the
following rule. Write $\xi_i=\E a-a(Z_i)$ and
$M_j(v)=\min_{u\in\mathcal H}\{f(u)+\|v-u\|^2/(2j)\}$ for $j>0$.
As in Appendix A, we assume $A^2\le d$ and $m=d+1$ sufficiently large.
Fix a large numerical slope threshold $z$, and then a large numerical
level spacing $H\ge 8$. Set
\[
      h=H\lceil C_h/H\rceil,
      \qquad L=H\lfloor m^4/H\rfloor ,
\]
with $C_h$ chosen last. From time $n-N_0$ use the global capped record
\[
        R_i=\min\{L,\max_{n-N_0\le l\le i}V_l\}.
\]
The record is never reset at a new opening. Here and below $H$
as a scalar denotes the inner spacing. The next target depends on the entire running record.
When the opening time is $s$, a candidate $w$ is accepted exactly when
\begin{equation}
                         |f(w)-V_s|\le h/8. \label{accept}
\end{equation}
A lag $j$ drawn at an opening supplies the candidate $w=X_{n-j}$.
At the closing append accepted candidates to a list initially empty.
The learner ignores all auxiliary draws and lists.
In Appendix G we control the number of skipped levels separately for
the two spacings.

\paragraph{Outer comparisons.}
Let $Q,\gamma$ be the ratio
and fraction of Theorem~\ref{sign:theorem}, and $N_{\rm bands}=\lceil C_1(1+d)\rceil$
with a sufficiently large numerical $C_1$. At an opening $s$ of
lag $N_s=n-s$, let $J_s$ be the largest power of two at most
$N_s/(C_2 z)^8$ and $t_s$ the largest power of two at most
$J_s/(2Q^{N_{\rm bands}-1})$, with $C_2$ sufficiently large. Choose a fixed
$C_d\ge1$ so $\log(N_s/t_s)\le C_d d$ for all openings.
The subscript in $C_d$ is just a label, and the constant is independent
of $d,C_h$. Use the cutoff $k=\lceil\exp(10^{50} C_d d)\rceil$ for
opening comparisons. Thus the closing lag satisfies
$t_s\ge\exp(10^{49} C_d d)$. If $N_0<k$, then
$\log n\le C(d+\log(1+A))$ and the horizon tail estimate of Appendix A suffices.

At entry, and after every outer closing or outer skip, take the
least multiple of $h$ at least $h$ above the current record.
Seek its first crossing by time $n-k$, provided the target is below $L$.
If the crossing has $\sigma_s>z$, skip it immediately.
Otherwise open at $s$, draw candidates at independent uniform
integer lags in $[t_s Q^l,2t_s Q^l)$ for $0\le l<N_{\rm bands}$ and close
at $b_s=n-t_s$, with the test \eqref{accept}. Stop if there is
no such crossing, if the target reaches or exceeds $L$, or after a closing
at or past $n-k$. Let $M$ count the outer openings. Write
$J_{\rm out}$ for the number of outer skips. Define
\[
      T_*=\max\big(\{n-k\}\cup\{b_s:s\text{ opened}\}\big),
      \qquad U=R_{T_*}.
\]
Here $T_*$ is known at time $n-k$, as the closing times are fixed at
opening. In particular it is a stopping time.

\paragraph{Timing convention.}
At each opening or inner start, the opening history is taken
immediately before drawing the fresh lag seeds. In particular,
expectations over a random candidate include that draw. Once
the seeds are drawn we can condition on them for the tests
of independent suffix observations. Auxiliary variables attached
to blocks of observations enter the history only after their
respective blocks end. The learner and the record rules ignore
all these auxiliary draws. This convention also applies to
simultaneous starts, taking fresh seeds together.

At an outer opening abbreviate $N=N_s$, $J=J_s$, $t=t_s$,
$D_s=\max_{s\le i\le b_s}|V_i-V_s|$. Call a comparison quiet if $D_s\le h/16$.

\paragraph{A projection from a quiet comparison.}
We give the geometric implication here. Section~\ref{hp-raw} verifies its hypotheses simultaneously at the quiet openings.
Suppose $f(x)\ge V_s-h/8$ and, for each $p=x-u$ with $f(u)\le V_s-h/2$, there is a passing candidate $w$ at lag $j$ such that
\[
 p\cdot(x-w)\le p\cdot\mathcal Z_j+Cm^5\|p\|,\qquad
 p\cdot\mathcal Z_j\le2\|p\|,\qquad
 \mathcal Z_j=\sum_{k=n-j}^{n-1}\xi_{k+1}.
\]
The candidate may depend on $p$. Suppose that the passing list is nonempty and its points satisfy the acceptance test \eqref{accept}.
There is then a single convex combination $w_s'$ of these candidates satisfying
\begin{equation}
 f(w_s')\le V_s+h/8,\qquad
 \|\Pi_{\mathcal D_s}(x-w_s')\|\le P_0=C_3 m^5,\qquad
 \mathcal D_s=\overline{\co}\{x-u:f(u)\le V_s-h/2\}.           \label{proj}
\end{equation}
The cone generated by an empty set is $\{0\}$.
Every element in the positive hull in \eqref{proj} is zero or a
positive multiple of some $x-u$ in the generating set by convexity.
Thus the minimum over passing candidates of $p\cdot(x-w)$ is at most
$P_0$ on the intersection of the cone with the closed unit ball, by
continuity. Bilinear minimax on this intersection and the convex hull
of the passing candidates gives \eqref{proj} by the minimax theorem of \citet{sion}, since the supremum over the unit ball of a closed convex cone is the norm of the projection onto it.

\paragraph{Counting quiet comparisons.}
Call a comparison successful if it is quiet and satisfies the preceding hypotheses. Successive
starting forecasts differ by at least $h-2$ in increasing order,
so every earlier successful combination lies in the old sublevel
of every later success. For $\|x-w_s'\|>4\sqrt d P_0$, the unit
directions of the chords have projections onto the cone generated
by their predecessors of norm at most $1/(4\sqrt d)$.
\Cref{aux:cones}\ allows at most $4d$ such successes.
For the others set $l=\lceil16dP_0^2\rceil\le n$, increasing the
cutoff constant as necessary. Testing the envelope at $w_s'$ gives
\[
 M_l(x)-h/8-1\le V_s\le f(x)+h/8 .
\]
Thus on $f(x)-M_l(x)\le Cd$ there are at most $C'd$ successes in total, by spacing. Section~\ref{hp-raw} proves this last estimate at the same confidence level. Only existence of the combinations is needed here.

\subsubsection{Pairing successive record increments}\label{gap-pair}

Use the outer comparisons, global capped record $R_i$, and final
cutoff of Section~\ref{sweep-protocol}, now with a constant
$h$ that is a sufficiently large multiple of $H$. A fixed increase
in the numerical constant in $\log k$ is harmless. Write $N_u=n-u$
and $K_\ell=\{w:f(w)\le\ell\}$. All logarithmic lengths below use
natural logarithms. We take $H$ integer and $h$ an integer
multiple of it. For a positive level $\ell$, a fixed countable
dense list in $\mathcal H$ restricted to $f<\ell$ is dense in
$K_\ell$, by first moving toward a minimizer and then using
continuity. At level zero use a separate dense list of minimizers.
This gives measurable descriptions of the sublevel tests even for
unbounded domains. For compact intersections with closed balls one
can also take limits of the same tests with ball radius enlarged
by $1/j$, since they then lie in a fixed bounded region.

\paragraph{Inner rule.}
Within an outer comparison $[s,b_s]$, put $u_0=s$. At $u_i$
write $S_i=V_{u_i}=R_{u_i}$, so $\sigma_{u_i}\le z$.
Fix a sufficiently large constant $J_0$. Wait up to time
\[
        d_i=\min\{b_s,n-\lfloor N_{u_i}e^{-J_0}\rfloor\}.
\]
If the window continues, seek the least multiple of $H$ at least
$H$ above $R_{d_i}$. On a crossing with slope larger than $z$,
count one inner skip and advance the target by $H$. The first
crossing with slope at most $z$ is $u_{i+1}$. Count one completed
gap and restart there if the window continues. As before crossings
are sought only below the cap $L$ and through $b_s$. Stop when
there is no such crossing. Each $u_i$ is a stopping time. For
completed gaps we have
\[
       J_0\le D_i:=\log(N_{u_i}/N_{u_{i+1}})\le C_d d,
       \qquad S_{i+1}\ge S_i+H.
\]
All these $(u_i,S_i)$ are global record crossings. A terminal
endpoint at $b_s$ with no following trial can be treated as a
start of a zero-length wait. Write $P$ for the total number
of completed gaps, $J_{\rm in}$ for the total number of inner
skips and $M$ for the number of outer comparisons.
There are at most $P+M$ inner starts, including all such endpoints.

Within each outer comparison pair gaps $0,1$, then $2,3$, and so on.
An unpaired last gap is left aside. From each pair choose the
longer gap, breaking ties in favor of the first. If $P_{\rm pair}$
counts the pairs, then
\begin{equation}
                   P\le 2P_{\rm pair}+M.             \label{gap-number}
\end{equation}
All probabilistic tests for a gap will be prepared at its start
without knowing its length or whether that gap will be chosen.

\paragraph{Local scale and cones.}
Write $a,b,c$ for the three successive good times of a pair,
$S_a,S_b,S_c$ for their record values, and $u,v$ for the endpoints
of its chosen gap. Write $N=N_u$, $R=\sqrt N$, and use the dyadic
scale $J\in\{2^j J_0:j\ge0\}$ such that
\[
                J\le\log(N_u/N_v)<2J,\qquad B=4J.
\]
Thus $\log(N_a/N_c)\le B$. Put
\[
 C_\ell(x)=\{p:p\cdot(x-w)\ge0\ \forall w\in K_{\ell-H/2}\},
 \qquad
 p_-=\Pi_{C_{S_u}(x)}g,\qquad
 p_+=\Pi_{C_{S_c+H}(x)}g
\]
for an integrating standard Gaussian $g$. The latter cone is
well-defined even if $S_c+H>L$. It may be $\{0\}$. Color all
pairs in chronological order alternately in two colors. For
successive pairs of the same color, the preceding upper level
$S_c+H$ does not exceed the next lower level $S_u$, since one
whole pair intervenes and the record never resets. For cones $C'\subseteq C$ the projection inequality gives
$\|\Pi_C g-\Pi_{C'}g\|^2\le\|\Pi_C g\|^2-\|\Pi_{C'}g\|^2$.
Summing within each color gives
\begin{equation}
      \sum_{\rm pairs}\E_g\|p_+-p_-\|^2\le 2d.          \label{gap-cones}
\end{equation}
Thus a fixed positive threshold on this change costs $O(d)$
over all scales.

\clearpage
\section{Counting comparisons at long and short scales}\label{rev-f}
Each completed pair contributes one chosen gap. We will use two
predictions of the same terminal point $x=X_n$. In a long gap, many
ordinary probes must accept that prediction. On a short gap, we first
change the metric so that even one acceptance is unlikely. In both
cases \cref{affine-forecast} turns this probability into a bound on
the number of comparisons. The timing of the probability tests is
verified separately in \cref{hp-long,hp-short}.

\subsection{Probes and Gaussian approximation}
We now use $T=T_0=\Sigma^{1/2}$ for the noise map, where
$\xi_i=\E a(Z)-a(Z_i)$ and $\Sigma=\operatorname{Cov}(\xi_i)$ for the
normalized sample support at a minimizer. Thus $\|\xi_i\|\le2$ and
$\tr\Sigma\le1$. For a set $W$ write $h_W(q)=\sup_{w\in W}q\cdot w$.

\begin{prooflemma}[Gaussian scores on nested suffixes]\label{aux:couple}
Let $\xi_i$ be i.i.d.\ centered vectors in $\R^d$ of norm at most two
with covariance $\Sigma$ of trace at most one. Choose integer lags
$n\ge j_1>\cdots>j_b>0$ before drawing the suffix, with
$j_i/j_{i+1}\ge128$ for $i<b$. Put $j_{b+1}=0$ and
$S_i=j_i^{-1/2}\sum_{k=1}^{j_i}\xi_{n-k+1}$.
There is a coupling with independent standard Gaussian vectors $Z_i$
revealed at the ends of the blocks of lengths $j_i-j_{i+1}$, so that
the remaining Gaussian blocks at each block opening have the standard
product law conditionally on the entire past. For
$H_i=\sum_{k=i}^b\sqrt{(j_k-j_{k+1})/j_i}\,Z_k$ and $T_0=\Sigma^{1/2}$,
if $B\ge(\log(d+1))^2$, $b\le B\le C d$ and $j_b\ge e^{10^5 B}$,
then except with conditional probability at most $Ce^{-b}$,
\begin{equation}
            \max_i\|S_i-T_0 H_i\|\le e^{-150 B}.       \label{raw-clt}
\end{equation}
\end{prooflemma}
\begin{proof}
Use consecutive disjoint blocks in chronological order with lengths
$j_i-j_{i+1}$, $j_{b+1}=0$. For each block, couple its normalized
sum with $T_0 Z_i$ where $Z_i$ is standard Gaussian, using the
following smoothing argument with smoothing standard
deviation $e^{-300 B}$. For a normalized sum of $l$ vectors replace its summands one
at a time by centered Gaussians with the same covariance.
For each measurable test bounded by one, smoothing by an
isotropic Gaussian with standard deviation $\lambda$ bounds
the third derivative in any unit direction by $C\lambda^{-3}$
by one-dimensional differentiation under the integral. The first
two Taylor orders cancel, and the sum of absolute third moments
is at most $C/\sqrt l$ since the original vectors are bounded
and the Gaussian covariance before normalization has trace
at most one. Couple the two smoothed laws maximally, then lift
the coupling by the conditional distributions given each smoothed
value. In particular the probability of disagreement per block
is at most $C e^{900 B}/\sqrt{j_i-j_{i+1}}$ and the two smoothing
errors exceed $e^{-160 B}$ with probability at most
$C d e^{-280 B}$. Use independent auxiliary draws to implement
the coupling kernel given each block sum at the end of that block.
Then put
\[
 H_i=\sum_{k=i}^b\sqrt{(j_k-j_{k+1})/j_i}\ Z_k .
\]
Summing the block errors geometrically gives \eqref{raw-clt}.
The $H_i$ have covariance $M\otimes I_d$ with unit diagonal and
off-diagonal entries $\sqrt{\min(j_i,j_k)/\max(j_i,j_k)}$ in $M$.
In particular $\|M-I_b\|_{\rm op}\le2/(\sqrt{128}-1)<1/2$
by the off-diagonal row sums.
At the prefix of each block the future $Z_i$'s are independent
standard Gaussians conditionally on the enlarged past.
This construction conditions only on Euclidean block sums, and
does not require the original observations to have densities.
\end{proof}

\subsubsection{Raw comparisons for a pair of gaps}\label{paired-raw}

Use $a,b,c$ for the three good crossing times of a pair,
$u,v$ for the endpoints of its chosen gap, $N_t=n-t$,
and $S_t=V_t=R_t$ at a good crossing. Thus $u=a$ or $b$.
Write $J\le\log(N_u/N_v)<2J$, $B=4J$, with $J$ on the
dyadic grid beginning at $J_0$, so $\log(N_a/N_c)\le B$.
To avoid a conflict with the middle crossing, write
$b_*=\lfloor B^{.85}\rfloor$ for the batch size. For a raw
lag $j$ put
\[
     w=X_{n-j},\qquad s=\sqrt j,\qquad v^{\rm ch}=(x-w)/s,
       \qquad \Xi=j^{-1/2}\sum_{k=n-j}^{n-1}\xi_{k+1}.
\]
When a raw probe is indexed by $i$ we also write $v_i$ for
its chord and $S_i=T h_i$ for its Gaussian score. The symbols
$S_a,S_b,S_c,S_u,S_v$ always denote record levels.

\paragraph{Choice of lags.}
At every good start $t$ take the following fixed finite list.
Use one independent uniform integer lag in a dyadic band
$[l,2l)$ with $N_t/8\le l\le N_t/4$, to be used in particular
as the witness at $c$. Follow it by two groups of early anchors,
one for the lower dimensional projection and one for the weighted
projection. Each group has a sufficiently large fixed number $L'$
of independent uniform integer lags, one per dyadic band.
The initial band and these bands have successive ratio $Q'$,
a sufficiently large fixed power of two. Rounding is immaterial
since the initial $l$ can be taken dyadic and all lags are
exponentially large in $d$. Thus all early lags are at least
$c_1 N_t$ with a fixed $c_1>0$. Choose $J_0$ sufficiently
large that these bands have log distances $<J_0/8$ from $t$.
They are shared over all potential scales. Extra draws of this
list can be made at endpoints without a subsequent gap.

For each possible dyadic $J$ take $b_*$ independent uniform
integer lags in dyadic bands at log distances between
$J/4$ and $J/2$ from $t$, also independently of the early
anchors and the observations. The band ratio can be taken
$512$. Indeed $b_*=o(J)$, so one can place the bands between
$5J/16$ and $7J/16$ for $J_0$ sufficiently large. Hence
distinct batches can also be separated by a lag ratio at
least $128$. At the chosen gap these probes from $u$ all
precede $v$. We need only $J\le C_d d$ and can enlarge the
fixed exponential cutoff so every lag, including those of
potential tests, is at least $\exp(C_2d)$ with $C_2$ any
required fixed constant. The algorithm and the crossing rule
ignore the lag seeds and all the additional random variables.

\paragraph{Raw estimates.}
We need two signs for each retained probe. Its direction $Y$ must
separate $x$ from the old risk sublevel, and its chord must have
nonnegative product with the later cone. We state the precise
inequalities here so the geometry can be checked pathwise.
Section~\ref{hp-raw} establishes them and counts exceptions at the same time, taking account of the delay before an observation becomes available.
At a good time $t$ require the floor
\begin{equation}
       f(X_k)\ge S_t-C\qquad(k\ge t+\lceil N_t/2\rceil).
                                                     \label{pr-floor}
\end{equation}
For each member of the fixed list require
\begin{align}
   &\|v^{\rm ch}\|+\|\Xi\|+\|Y\|\le C,\qquad
     f(w)\le S_t+H/4,                                  \label{pr-anchor}\\
   &\|Y+v^{\rm ch}-\Xi\|\le C m^5/s,\qquad
     Y\cdot(x-y)\ge Hs/4\quad (y\in K_{S_t-H/2}).
                                                       \label{pr-margin}
\end{align}
For each potential batch require these bounds on all but
an arbitrarily small fixed fraction of its indices, replacing
the risk test by
\begin{equation}
                     f(w_i)\le S_v+C                 \label{pr-batch}
\end{equation}
when the gap completes at this scale. Fix the constants before taking $H$ sufficiently large.
To see how the vector $Y$ is obtained, write $p=x-y$ with $y\in K_{S_t-H/2}$.
The endpoint comparison in Section~\ref{hp-raw}, divided by $s_i=\sqrt{j_i}$, gives
\[
   (\Xi_i-v_i)\cdot p\ge s_i(H/2-C)-Cm^5\|p\|/s_i .
\]
At every convex combination of comparison points a correction
of norm at most $Cm^5/s_i$ suffices to remove the last error.
Minimax on finite lists and compactness of the correction
ball yield a single correction for all points, which proves
\eqref{pr-margin}. The correction can be chosen as a measurable
function of the observations and the lag, for instance by
minimum norm in the compact set of admissible corrections,
using a countable dense list of comparison points.

\paragraph{Consequences for the pair.}
For clarity, $K_s=\{y:f(y)\le s\}$ and $C_\ell(x)$ consists of
vectors with nonnegative product with $x-y$ for all $y\in K_{\ell-H/2}$.
Here $H$ is the inner risk spacing and $s_i=\sqrt{j_i}$ is a spatial
scale. We write $C^*=\{v:v\cdot p\ge0\text{ for all }p\in C\}$.
Use a low anchor from $a$ and a weighted anchor from $u$.
The former is earlier even if $u=a$. All the retained $Y$'s
including the witness at $c$ satisfy the margin against
$K_{S_a-H/2}$. All except the possibly earlier anchor at $a$
satisfy the margin against $K_{S_u-H/2}$. Every chord
on these tests is nonnegative against the entire cone
$C_{S_c+H}(x)$, since its raw point has risk at most
$S_c+H/2$. If $u=a$, let $Y_c$ denote the correction from
the witness band at $c$. The batch and weighted anchor points
have risks at most $S_b+H/4\le S_c-H/2$, so
\begin{equation}
         Y_c\cdot v_i\ge Hs_c/(4s_i)
                         \ge (H/16)e^{-B/2}.           \label{pr-width}
\end{equation}
Here $s_c$ is the square root of the witness lag, so
$s_c\ge\sqrt{N_c}/4$. We take $H\ge4C$ for \eqref{pr-batch}.
If $u=b$, the low anchor $w_a$ has
$f(w_a)\le S_a+H/4\le S_b-H/2$, is known before the weighted
anchor, and $\|x-w_a\|\le C\sqrt{N_a}$. Each weighted anchor
and retained batch probe therefore satisfies
\begin{equation}
    Y_i\cdot (x-w_a)/\sqrt{N_a}\ge Hs_i/(4\sqrt{N_a})
                                   \ge (H/4)e^{-B/2}.   \label{pr-shift}
\end{equation}
Thus the added residual may use $w_a$ in place of $q_a$.
The same bounds apply in a transformed pairing, using
$M^{1/2}Y_c$ against $M^{-1/2}v_i$, and $M^{1/2}Y_i$
against $M^{-1/2}(x-w_a)/\sqrt{N_a}$, respectively.
The norm bounds in that metric are checked separately.

\paragraph{Gaussian blocks and observability.}
At each good time, condition on the lag seeds and order its
early list and its potential batches by decreasing lag.
The same independent block coupling as in \eqref{raw-clt}
works on this whole grid. There are at most $C d$ lags and
each block has length at least $\exp(C_2d)/2$. For any fixed
$C_3$, increasing $C_2$ sufficiently yields score error
$\|\Xi_i-T h_i\|\le e^{-C_3 d}$ simultaneously outside
conditional probability $e^{-C_3d}$. Indeed use Gaussian
smoothing of scale $e^{-3(C_3+1)d}$ in that proof, then sum
the block errors geometrically. The Gaussian $h_i$'s have
standard marginals and cross covariances
$\sqrt{\min(j_i,j_l)/\max(j_i,j_l)}I$. A block Gaussian is
revealed only at its end. At any of the grid prefixes, the
future blocks in that grid are conditionally independent
standard Gaussians. Use separate auxiliary draws for the
couplings at different good times. Their histories contain
only finished blocks and independent lag seeds. Thus an
unseen future sample is not revealed by another coupling.
On any prescribed subgrid combine successive block Gaussians
by the square roots of their relative lengths. At each subgrid
prefix its future combined blocks still have the same conditional
product law. In particular the extra batches in the grid do
not affect a prediction test on one batch.

When only short scales $B\le C_4\log d$ are required, use
instead the grid of the early list and all such short batches,
and truncate at remaining lag
$j_*=\lceil N_t d^{-C_5}\rceil$ for a sufficiently large
fixed $C_5$. Shorten the last observed block accordingly and
generate an independent standard Gaussian for the final
$j_*$ steps at the truncation time. Give it its usual weight
$\sqrt{j_*/j_i}$ in $h_i$. The Gaussian array law is unchanged.
For any fixed $K$ we have
\begin{equation}
             \max_i\|\Xi_i-T h_i\|\le d^{-K}
                                                        \label{pr-truncate}
\end{equation}
except with conditional probability $d^{-K}$ at the start
by increasing $C_5$ after $K,C_4$. Indeed $j_i\ge N_t d^{-C_4}$
for large $d$, and both the omitted raw contribution and its
Gaussian replacement after applying $T$ have second moment
at most $2d^{C_4-C_5}$. Use Markov and the polynomial number
of probes. These approximation errors, the raw tests and
the opening floors do not depend on the prescribed metric and center,
so their expected failure counts can be bounded directly.
Only score tests using such predictions require observation
by the truncation time. For those tests use the actual Gaussian
array just constructed, without conditioning on the success
of \eqref{pr-truncate}. In particular a sign test can be made
on the Gaussian itself, even when its variance is extremely
small. The transfer to the raw comparison uses the absolute
vector error times polynomially bounded norms. The full and
truncated arrays may be realized separately. One uses the
entire short array, including its early anchors and witness,
for a short pair.

\paragraph{The two signs at early anchors.}
Fix the metric and center instructions temporarily. At each early
anchor prefix the vector to be tested must be known before
drawing the next block, given those instructions. In the
first group this is the lower dimensional mean $b_0$ from
that anchor at $a$. In the second group this is the weighted
mean $\mu_w$ at $u$, computed for each possible earlier low
anchor. In the unweighted long-scale argument the latter group
can instead use $\mu_w=\E_g\Pi_{C_{S_u}(w)}g$ with a full
standard Gaussian. Use fixed defaults when the prefix cannot
be used.
No earlier anchor is chosen on the basis of its eventual
success before making the subsequent tests.

For any one such group with predictable vectors $b_l$, use
the unit vector $T^\top b_l/\|T^\top b_l\|$, or a fixed
unit vector if it vanishes. The scalar product of the next
fresh standard block with this vector is in $[-3,-1]$
with a fixed positive conditional probability. The probability
that none of the $L'$ trials succeeds is at most $(1-c)^{L'}$.
The remaining normalized Gaussian contributions after each
of these blocks have scalar variance at most $2/Q'$ for
the next early anchor, or a smaller bound at the transition
to the batch grid by taking $J_0$ large. The same conclusion
holds at the last anchor with an artificial last block by
taking $d$ large. Thus except with probability $C L'/Q'$
all such scalar tails are bounded by $1/2$ in absolute value.
The multiplier of the current block is at least
$\sqrt{1-2/Q'}$. Hence there exists an anchor in the group
with
\[
               -4\|T^\top b_l\|\le b_l\cdot S_l\le-\tfrac14\|T^\top b_l\| .
\]
For the weighted group it suffices to use the weaker upper
bound $1$. Take a union bound over the possible earlier
anchors, using the conditional estimate at $b$ for a group
there, or conditioning at the first weighted prefix when
the groups are at the same start. The factor $L'$ is
absorbed by taking $L'$ large and then $Q'$ large. These
bounds are uniform for every fixed set of instructions.
The first group is shared over all short scales and so is
the second group when the prescribed weighted data do not
depend on the prospective scale. If a test varies with scale
it requires a summable bound or its own simultaneous argument.

\paragraph{Later scalar tests.}
For each possible lower dimensional anchor at $a$ keep its
predictable vector $b_0$. Conditional at the batch prefix at
$u$, the Gaussian scalar tests on the ordinary probes satisfy
\[
   \min_{i\ {\rm retained}} b_0\cdot S_i
           \le -c\|T^\top b_0\|,\qquad
   \max_i |b_0\cdot S_i|\le C\sqrt{b_*}\|T^\top b_0\|
\]
except with probability $Ce^{-c b_*}$. Indeed for nonzero
variance standardize the scalar array. Its covariance has
operator norm at most two by geometric summation. Apply
Gaussian concentration to the sum of a fixed Lipschitz
function in $[0,1]$ equal to one below $-2c$ and zero above
$-c$. Its mean is at least a positive constant times $b_*$
and its Lipschitz constant in independent standard normals
is $O(\sqrt{b_*})$. This gives the first test after arbitrary
deletion of a sufficiently small fraction. The second follows
by the scalar tail bound and a union bound. Zero variance
requires no test. The same absolute upper bound holds on
the later weighted anchors and on the witness at $c$ by
a finite union bound and conditioning at their own prefixes.
At the earlier anchor itself use the bounded signed test
already imposed. The witness at $c$ is thus included even when
the later gap is much shorter than the chosen one.

If the low anchor was at $a$ and the chosen batch starts
from $b$, each of the finitely many low vectors is known at
$b$ since the first gap lasted at least $J_0$. Apply the
batch bounds conditionally at $b$ and then the tower property,
without conditioning on the gap lengths or success of any
earlier tests. Likewise $B$ is known at $c$ when checking
the additional witness. Tests needed only on short pairs
can ignore a preceding gap of length larger than $C_4\log d$,
since such a pair is not short. For a fixed instruction
all sign and scalar failures used here are measurable within
the respective truncation delays. They can be charged at
the start where the array is drawn, including $c$ for a
witness. Each start enters only a bounded number of pairs.
Over the potential batch scales,
$\sum_{J=2^j J_0} C\exp(-c\lfloor(4J)^{.85}\rfloor)$ can be
made arbitrarily small by fixing $J_0$ sufficiently large.
Together with the shared early events this gives the
per-start probability required in \eqref{mask-fail}.
The same summation applies directly to the unlabelled raw
estimates by conditional expectation at their starts.

\subsection{Balancing and predicting Gaussian scores}
A large set of successful comparisons will force the Gaussian scores
to be close to predictable vectors in a seminorm. We choose the scale
of this seminorm before seeing the scores. The first part of
\cref{balance} controls the average error after deleting a few rows.
The two small-ball bounds in its second part are the inputs to
\cref{predict}, where the predictions can use earlier blocks.

\begin{lemma}[Balancing the Gaussian scores]\label{balance}
There exist numerical constants $c,c_0>0$ and $C<\infty$
with the following property for all sufficiently large integers $b$.
Fix $b\le B\le b^{6/5}$. Let $G$ be standard Gaussian in a
Euclidean space $F$ of dimension $m$. Write $p=p(G)$ for a
square integrable $F$-valued vector and put $r=p-G$.
The notation allows $p$ and $p'$ below to depend also on auxiliary
random variables independent of $G$, integrated in $\E_G$.
In particular $G$ may be the projection onto $F$ of a larger
standard Gaussian, with its remaining coordinates used as these
auxiliary variables. Let $T:\R^d\to F$ be linear.
Set
\[
   \phi(w)=\E_G|r\cdot w|,\qquad
   \psi(h)=\phi(Th),\qquad X=T^\top r .
\]
There is a deterministic number $a\ge0$, depending only on
$b,T,p$, with the following properties.

Let $H_1,\ldots,H_b$ be jointly Gaussian, centered, with covariance
$M\otimes I_d$, $\|M-I_b\|_{\mathrm{op}}\le1/2$.
Outside an event of probability $Ce^{-cb}$, the following implication
holds simultaneously for all $I\subseteq\{1,\ldots,b\}$ of size
at least $(1-c_0)b$, vectors $Y_i,V_i$ for $i\in I$, and square
integrable $p'=p'(G)$, which may all depend on the scores.
With $\eta_0=e^{-100B}$ suppose
\begin{align}
  \phi(Y_i+V_i-TH_i)&\le\eta_0, &
  \E_G(r\cdot Y_i)_-+\E_G(p'\cdot V_i)_-&\le\eta_0
                               &&(i\in I),\label{ba-tests}\\
  \big(\E_G\|p'-p\|^2\big)^{1/2}&\le\tfrac18,&
  \dist(0,\operatorname{conv}\{V_i:i\in I\})&\ge e^{-10B}.
                                                        \label{ba-width}
\end{align}
Then $a\ge c e^{-10B}$ and
\begin{equation}
                   \frac1b\sum_{i\in I}\phi(Y_i)\le C a .
                                                        \label{ba-small}
\end{equation}
If $a>0$, for every fixed $C_*>0$, every $w\in F$,
and every Gaussian $H$ of arbitrary mean with covariance at
least $I_d/2$,
\begin{equation}
              \PP\{\phi(TH-w)\le C_* a\}
                         \le e^{-c\sqrt b}.             \label{ba-atom}
\end{equation}
More precisely, one of the following two alternatives is fixed
by $p,T,b$ whenever $a>0$.
\begin{enumerate}
\item There are a deterministic subspace $E$ of dimension at most
$\alpha b$ for a small fixed $\alpha>0$ and a number $A>0$ such
that, writing $Q=I-\Pi_E$,
\[
 a\le2b^{-1/4}A,\qquad
 \E_G\|QX\|=A,\qquad
 \sup_{\|u\|\le1}\psi(Qu)\le b^{-1/4}A .
\]
For every $w$ and $H$ as above
\begin{equation}
    \PP\{\phi(TQH-w)\le A/4\}\le e^{-c\sqrt b}.
                                                      \label{ba-high}
\end{equation}
For standard Gaussian $H$ one also has
$\PP\{\psi(QH)\ge 2A\}\le e^{-c\sqrt b}$.
\item The small-ball estimate improves to
\begin{equation}
       \PP\{\phi(TH-w)\le e^{c\sqrt b} a\}
                      \le e^{-c b^{3/2}} .            \label{ba-low}
\end{equation}
\end{enumerate}
The lower threshold on $b$ in \eqref{ba-atom} can depend on
$C_*$. Multiplying $\eta_0$ by a numerical constant does not
affect the assertions.
\end{lemma}

\begin{proof}
For a subspace $E\subseteq\R^d$ put $Q=I-\Pi_E$ and define
\[
     A(E)=\E_G\|QX\|,\qquad
     L(E)=\sup_{\|u\|\le1}\E_G|u\cdot QX|.
\]
Fix a small numerical $\alpha>0$.
Start from $E=\{0\}$ and stop if $L(E)\le b^{-1/4}A(E)$ or
$\dim E=\lfloor\alpha b\rfloor$. Otherwise enlarge $E$ by a
unit vector $u\in E^\perp$ attaining the supremum. At each
enlargement the decrease of $A$ is at least
\[
  \tfrac12\E_G\frac{|u\cdot QX|^2}{\|QX\|}
       \ge \frac{L(E)^2}{2A(E)}
       \ge \frac{A(E)}{2\sqrt b},
\]
by the difference of squares and Cauchy--Schwarz, taking the
ratio to be zero at $QX=0$. If all dimensions have been used
the first stopping condition holds. Write $E$ for the final
space, $A=A(E)$, $L=L(E)$ and set
\[
                         a=L+A/\sqrt b.
\]
All choices can be made before drawing the scores. Maximizers may be chosen measurably by the measurable maximum theorem on unit spheres, using a measurable orthonormal basis of each subspace.

\paragraph{Small balls.}
Let $H_0$ be standard Gaussian in $\R^d$. For $t>0$ the probability
of $\phi(TH-w)\le t$ is at most that of $\psi(H_0)\le\sqrt2 t$.
Indeed represent $H$ as a sum of $H_0/\sqrt2$ and an independent
Gaussian with the remaining covariance and prescribed mean.
At a fixed translation the centered Gaussian measure of the
translated seminorm ball is largest at zero, by evenness and
log-concavity of that measure as a function of the translation.
This argument applies also to translations in the output space.
Conditioning on $\Pi_E H_0$ and using the same argument shows
that we can bound the latter probability by
$\PP\{\psi(Q H_0)\le\sqrt2 t\}$.

If $L\le b^{-1/4}A$ and $a>0$, the mean of $\psi(QH_0)$
is $\sqrt{2/\pi}\,A$, and its Lipschitz constant is $L$.
The same translation argument with $TQ$ in place of $T$
and Gaussian concentration give \eqref{ba-high} and the
stated upper tail. For large $b$, $C_*a\le A/4$, so
\eqref{ba-atom} follows as well, using the reduction
to $\psi(QH_0)$.

In the other case write $k=\lfloor\alpha b\rfloor$ and
$E_j$ for the space after $j$ enlargements. Write
$u_j$ for the maximizing unit vector selected at $E_j$,
$0\le j<k$. For every $j<k/2$ one has
\[
  L(E_j)>b^{-1/4}A(E_j)
      \ge b^{-1/4} e^{c_4\sqrt b}A
      \ge e^{c_5\sqrt b} a
\]
for fixed $c_4>c_5>0$ and large $b$. Form the vector
$z_j=\E_G[X\operatorname{sign}(u_j\cdot X)]$. For each unit
vector $v\perp E_j$ one has $|z_j\cdot v|\le L(E_j)$, with
equality and positive sign for $v=u_j$. It follows that
$z_j-L(E_j)u_j\in E_j$. The event in \eqref{ba-low} implies
\[
   |z_j\cdot H-\E_G[(r\cdot w)\operatorname{sign}(u_j\cdot X)]|
                   \le e^{c\sqrt b} a
             \quad(0\le j<k/2).
\]
Conditioned on $\Pi_{E_j}H$, the scalar $z_j\cdot H$ is
Gaussian with variance at least $L(E_j)^2/2$. This follows
by minimizing the variance of $(z_j-v)\cdot H$ over $v\in E_j$.
Every preceding scalar constraint is already known under
this conditioning. Taking $c$ sufficiently small compared to
$c_5$, scalar Gaussian anti-concentration gives conditional
probability at most $e^{-c_6\sqrt b}$ at each test.
Their product proves \eqref{ba-low}, decreasing $c$ once more.
This implies \eqref{ba-atom}.

\paragraph{A simultaneous choice of weights.}
With probability at least $1-Ce^{-cb}$, for every admissible
$I$ there exist weights $\lambda_i$, $i\in I$, satisfying
\begin{equation}
 \sum_{i\in I}\lambda_i=1,\qquad
       c/b\le\lambda_i\le C/b,\qquad
       \sum_{i\in I}\lambda_i\Pi_E H_i=0 .            \label{ba-mix}
\end{equation}
Here is a verification. For $E=\{0\}$ use equal weights.
Otherwise the matrix with rows $(\Pi_E H_i)^\top$ has
operator norm at most $C\sqrt b$ except with probability
$Ce^{-cb}$, by a fixed-mesh net on the unit sphere in $E$
and the Gaussian norm bound. Also with this confidence
\[
       \sum_{i=1}^b (u\cdot H_i)_-\ge c_1 b
                   \qquad(u\in E,\ \|u\|=1).
\]
In fact for fixed $u$ its expectation is at least $c_2 b$
and the sum is $C\sqrt b$-Lipschitz in the underlying independent
standard Gaussians. Use Gaussian concentration on a sufficiently
fine constant mesh of the sphere, then extend using the matrix
norm bound, choosing $\alpha$ sufficiently small.
Removing $c_0 b$ rows costs at most $C\sqrt{c_0}\,b$ in the
last display. The upper bound on $\sum_{i\in I}|u\cdot H_i|$
is $Cb$ by the same matrix norm estimate. Thus for a fixed
sufficiently small $c_3>0$ the minimum of
$\sum_{i\in I}t_i u\cdot H_i$ over $c_3\le t_i\le1$ is
nonpositive for every unit $u\in E$. By separation the image of
this box under $t\mapsto\sum_{i\in I}t_i\Pi_E H_i$ contains zero.
Normalize such weights to obtain \eqref{ba-mix}.

For each fixed sign vector $\sigma\in\{-1,1\}^b$ the Gaussian
$\sum_i\sigma_i H_i$ has the law of $H_0$ multiplied by
a scalar at most $C\sqrt b$. The preceding mean and Lipschitz
estimates for $\psi(QH_0)$, Gaussian concentration and a
union bound over the $2^b$ sign choices imply
\[
 \sup_{|t_i|\le1}\psi\left(Q\sum_i t_i H_i\right)
                  \le C(\sqrt b A+bL)
\]
except with probability $Ce^{-cb}$. The extension from signs
uses convexity. Thus $\bar H=\sum_{i\in I}\lambda_i H_i$
satisfies $\psi(\bar H)\le Ca$ simultaneously for the weights
in \eqref{ba-mix}.

\paragraph{Positivity and centering.}
Use bars for the same weighted averages of the other vectors.
The random variable
\[
 Z=r\cdot\bar Y+p'\cdot\bar V
    =G\cdot\bar V+(p'-p)\cdot\bar V
             +r\cdot T\bar H+r\cdot(\bar Y+\bar V-T\bar H)
\]
has $\E_G Z_-\le\eta_0$. Hence
\[
   \frac{\|\bar V\|}{\sqrt{2\pi}}
     =\E_G(G\cdot\bar V)_-
     \le 2\eta_0+Ca+\tfrac18\|\bar V\|.
\]
In particular $\|\bar V\|\le C(a+\eta_0)$, which by
\eqref{ba-width} implies $a\ge c e^{-10B}$. Since
$\E_G G\cdot\bar V=0$, the same identity now gives
$\E_G Z\le Ca$. The negative-part tests imply
\[
 \sum_{i\in I}\lambda_i\phi(Y_i)
       \le \E_G Z+3\eta_0\le Ca.
\]
The lower weight bound proves \eqref{ba-small}.
\end{proof}

\subsubsection{Freezing a vertex using a strict comparison}

\begin{prooflemma}[Changing the vertex in the Euclidean metric]\label{aux:freeze}
Work in
a Euclidean space with nonempty closed convex $K$, points $x,w_0$
outside $K$, $s_0>0$ and $v_0=(x-w_0)/s_0$. For $z=x,w_0$ put
\[
   C(z)=\{q:q\cdot(z-w)\ge0\text{ for all }w\in K\},\qquad
   p_z=\Pi_{C(z)}g,\quad r_z=p_z-g,\quad b_z=\E_g p_z ,
\]
where $g$ is standard Gaussian. Use subscripts $0,-$ for $w_0,x$.
Suppose $\|Y_0\|,\|v_0\|\le K_0$ and
\begin{equation}
 Y_0\cdot(x-w)\ge H s_0/4\quad(w\in K),\qquad
 b_0\cdot(Y_0+v_0)\le2.                              \label{sv-fresh}
\end{equation}
Suppose also that $p_+$ satisfies $p_+\cdot v_0\ge0$ and
$\|p_+-p_-\|_{L^2(g)}\le1/32$. For $H$ sufficiently large
depending on $K_0$, one has
\begin{equation}
   \|p_0-p_-\|_{L^2(g)}\le C_{K_0}/\sqrt H,\qquad
   \|s_0\sigma_z\|_{L^2(g)}\le C_{K_0}/H\quad(z=x,w_0),\label{sv-move}
\end{equation}
where $\sigma_z$ are coefficients in the conic representations of
$r_z$ as limits of $\sigma_{z,k}(z-y_k)$ with $y_k\in K$
and $\sigma_{z,k}\ge0$ tending to $\sigma_z$. The coefficients at $w_0$ may be chosen using only $w_0,K,g$.
\end{prooflemma}
\begin{proof}
This is the unweighted
case of the vertex comparison in Section~\ref{weighted-vertex} below.
Indeed, take $W=I$, $\alpha=0$, $t=1/32$ and just the distinguished
row in \eqref{wv-geometry}--\eqref{wv-change}, enlarging $K_0$ by a
fixed factor. Equation~\eqref{sv-fresh} gives the required sign, the
mean penalty vanishes and \eqref{wv-sigma} and its proof give
\eqref{sv-move} at both vertices. The coefficients at $w_0$ use
only data at that anchor. In particular $p_0+\sigma_0(x-w_0)$
is within $1/8$ of $p_+$ in $L^2(g)$ for sufficiently large $H$.
\end{proof}

\subsubsection{One batch with a distinguished anchor}\label{commonbalance}
We must keep one row of a batch at a prescribed weight, since that
row will control the cost of moving the vertex.
\begin{prooflemma}[Weights with a distinguished row]\label{aux:weights}
Let $H_0,H_1,\ldots,H_b$ be jointly centered Gaussian vectors in
$\R^d$ with covariance $M\otimes I_d$ and
$\|M-I_{b+1}\|_{\rm op}\le1/2$. Let $\mathcal D\subseteq\R^d$
be a fixed subspace of dimension at most $4\alpha b+10$, for a
sufficiently small numerical $\alpha>0$. For sufficiently large $b$,
except with probability $Ce^{-cb}$, simultaneously for every
$I\subseteq\{1,\ldots,b\}$ of size at least $(1-c_0)b$ there are
weights indexed by $\{0\}\cup I$ satisfying
\begin{equation}
 \sum\lambda_i=1,\qquad \lambda_0=c_7/\sqrt b,\qquad
 c_8/b\le\lambda_i\le C_8/b\quad(i\ne0),\qquad
 \Pi_{\mathcal D}\bar H=0,\quad \bar H=\sum\lambda_i H_i .
 \label{singleweights}
\end{equation}
Here $c_0,c_7,c_8,C_8$ are positive numerical constants. For a fixed
finite number of prescribed seminorms $\chi$ with mean at most $A_\chi$
on a standard Gaussian and Lipschitz constant at most $L_\chi$, we
may require simultaneously
\begin{equation}
 \chi(\bar H)\le C(A_\chi/\sqrt b+L_\chi).              \label{singlesign}
\end{equation}
All inputs may be fixed conditionally on an initial history for which
the stated Gaussian law holds.
\end{prooflemma}
\begin{proof}
In the argument for
\eqref{ba-mix}, applied on $\mathcal D$ to the ordinary rows,
the minimum over the box is at most $-c_9 b$ for every unit direction,
by reducing $c_3$. Normalize each such choice of weights to sum to one.
The convex hull of their projected means contains the ball of
radius $c_9$ by separation. Convex combinations preserve the
coordinate bounds. Since $\|\Pi_{\mathcal D}H_0\|\le C\sqrt b$
outside probability $Ce^{-cb}$, we may prescribe the ordinary
normalized mean $-\lambda_0\Pi_{\mathcal D}H_0/(1-\lambda_0)$
by fixing $c_7>0$ sufficiently small.

For the ordinary rows the sign-vector estimate in the proof of
\cref{balance} bounds the supremum over the entire box of admissible
weights by $C(A_\chi/\sqrt b+L_\chi)$, since each weight is at most
$C_8/b$.
For the distinguished term use concentration at
$A_\chi+C\sqrt b L_\chi$ before multiplying by $\lambda_0$.
\end{proof}
In particular if $\|T\|_F\le C$ and we include the first
$\lfloor\alpha b\rfloor$ right singular directions of $T$ in
$\mathcal D$ (or all if fewer), then $\|T\bar H\|\le C/\sqrt b$.
Use \eqref{singlesign} on the complementary part of $T$,
whose operator norm is $O(1/\sqrt b)$ by the Frobenius bound.
No independence of retention and the Gaussian rows is assumed.

\paragraph{Centering.}
Suppose a residual has the form $r_0+\sigma(x-w_0)$ where $r_0$ and
the nonnegative scalar $\sigma$ are square-integrable functions of
an auxiliary standard Gaussian $g$, known at the prefix of the
distinguished anchor $w_0$. In the application these are the residual
$p_0-g$ and its coefficient from \cref{aux:freeze}, possibly augmented,
respectively, by a vector and a nonnegative scalar fixed at that prefix.
Let $P_F$ be an orthogonal projection known at the same prefix.
Write $r_0$ and $\sigma$ for the resulting quantities, $r_{0F}=P_F r_0$ and
\[
      r=P_F(r_0+\sigma(x-w_0)),\qquad \phi(y)=\E_g|r\cdot y|.
\]
Here $x$ need not be known at the prefix. Set $r_c=r_{0F}-\E_g r_{0F}$,
$Z=\sigma-\E_g\sigma$, $D=Z/\E_g|Z|$ with value zero if the
denominator vanishes, and $v_D=\E_g[r_c\operatorname{sign}Z]$.
Put
\[
       r^\circ=r_c-Dv_D,\qquad
       \phi^\circ(y)=\E_g|r^\circ\cdot y|.
\]
The operation $U\mapsto U-\E_g U-D\E_g[(U-\E_g U)
\operatorname{sign}Z]$ annihilates constants and $\sigma$,
and has $L^1$ operator norm at most four. Thus $\phi^\circ\le4\phi$.
For the second-moment bound, suppose that
$\E_g r_c r_c^\top\preceq \nu I$. In the application above we may
take $\nu=1$: with the prefix data fixed, the map $g\mapsto p_0-g$
is $1$-Lipschitz by firm nonexpansiveness of projection. Adding a
constant vector and applying $P_F$ do not increase this Lipschitz
constant, so Gaussian Poincar\'e gives the claimed covariance bound.
By Cauchy--Schwarz, $\|v_D\|^2\le\nu$. Change the integration law for
the seminorm alone by the density $W=(1+|D|)/(1+\E_g|D|)$.
Then $r^\circ/W$ represents the same seminorm. Since $\E_g|D|\le1$
and $D^2/(1+|D|)\le |D|$, for every unit vector $y$,
\[
 \E_g\frac{(r^\circ\cdot y)^2}{W}
 \le 4\E_g(r_c\cdot y)^2+4(v_D\cdot y)^2\E_g|D|
 \le 8\nu .
\]
Thus the second moment matrix under the new law is bounded by $8I$
for $\nu=1$, and by $32I$ for $\nu=4$.

\paragraph{The estimate for long gaps.}
Let $T=P_F T_0$, $G=P_Fg$, $Y'_i=P_FY_i$,
$V_i=P_Fv_i$ and $p'=P_Fp_+$. Apply the scale construction of
\cref{balance} to $T$ and $\phi^\circ$, using residual
$r^\circ$ (equivalently set the lemma's $p$ equal to $G+r^\circ$).
Call the resulting scale $a_{\rm sc}$.
Include its greedy space $E$ in $\mathcal D$, along with the
leading right singular directions of $T$ and the two vectors
$T^\top\E_g r_{0F}$ and $T^\top v_D$.
Equations \eqref{singleweights}--\eqref{singlesign} then imply
\[
 \phi(T\bar H)\le \phi^\circ(T\bar H)+
   \E_g\sigma\,\|x-w_0\|\|T\bar H\|
 \le C a_{\rm sc}+C K_0 s_0\E_g\sigma/\sqrt b .
\]
Indeed the seminorm $h\mapsto\phi^\circ(T(I-\Pi_E)h)$
has mean $\sqrt{2/\pi}A$ and Lipschitz constant $L$ in the
notation of that construction.

For all retained rows suppose
\[
 \E_g(r\cdot Y'_i)_-+\E_g(p'\cdot V_i)_-
       +\phi(Y'_i+V_i-TH_i)\le \eta_0,\qquad
 \phi(Y'_0)\ge Hs_0\E_g\sigma/4-\eta_0 ,
\]
and $\|p'-G-r\|_{L^2(g)}\le1/8$. Here $H$ as a scalar denotes
the level spacing. With $x_1=\|\bar V\|$ and
$x_2=\sum\lambda_i\phi(Y_i')$, form
\[
 Z_1=r\cdot\bar Y'+p'\cdot\bar V
   =G\cdot\bar V+(p'-G-r)\cdot\bar V
                +r\cdot T\bar H+r\cdot(\bar Y'+\bar V-T\bar H).
\]
Then $\E_g(Z_1)_-\le\eta_0$, $\E_g Z_1\ge x_2-3\eta_0$
and
\[
 \E_g|Z_1-G\cdot\bar V|
  \le x_1/8+C a_{\rm sc}+C\eta_0+(C K_0/H)x_2
\]
by the distinguished weight. The left side dominates both
$x_1/\sqrt{2\pi}-\eta_0$ and $x_2-3\eta_0$.
Thus for $H$ sufficiently large,
\begin{equation}
   \|\bar V\|+\sum\lambda_i\phi(Y'_i)\le C(a_{\rm sc}+\eta_0).
   \label{gap-bal}
\end{equation}
In particular, if either a bounded witness has inner product
at least $c e^{-B/2}$ with every $V_i$ or every $\phi(Y'_i)$
is at least $c e^{-B/2}$, and $\eta_0\le e^{-10B}$, this forces
$a_{\rm sc}\ge e^{-2B}$ for all sufficiently large $B$.
The data defining $\phi^\circ$, the canceled space and
the scale precede the Gaussian array. The weights, the retained
set, and the quantities used only in the verification of the
inequalities may depend on the entire trajectory.

We now give the conditional test used on long intervals. Its two
hypotheses are precisely the alternatives obtained in \cref{balance}.
The predicted vectors may change from one block to the next.

\begin{lemma}[Tests against predictable vectors]\label{predict}
Let $\mathcal G_0\subseteq\cdots\subseteq\mathcal G_b$ be a filtration.
Suppose $Z_i\in\R^d$ is $\mathcal G_i$-measurable and, conditionally
on $\mathcal G_{i-1}$, $Z_i,\ldots,Z_b$ are independent standard
Gaussians. Fix $j_1>\cdots>j_b>j_{b+1}=0$ with
$j_i/j_{i+1}\ge128$ for $i<b$, and set
$H_i=\sum_{k=i}^b\sqrt{(j_k-j_{k+1})/j_i}\,Z_k$.
Fix a map $T:\R^d\to F$ linear into a Euclidean space, a seminorm
$\phi^\circ$ on $F$, $a>0$ and constants $c_0,C_*>0$ at time zero.
Suppose one of the following holds for every $w\in F$ and every
Gaussian $H$ of arbitrary mean and covariance at least $I_d/2$.
\begin{enumerate}
\item For a fixed orthogonal projection $Q$ and $A>0$,
$a\le2 b^{-1/4} A$, $h\mapsto\phi^\circ(TQh)$ is
$b^{-1/4}A$-Lipschitz with mean at most $\sqrt{2/\pi} A$ under
a standard Gaussian, and
$\PP\{\phi^\circ(TQH-w)\le A/4\}\le e^{-c_0\sqrt b}$.
\item $\PP\{\phi^\circ(TH-w)\le e^{c_0\sqrt b}a\}
       \le e^{-c_0 b^{3/2}}$.
\end{enumerate}
For any $\mathcal G_{i-1}$-measurable $z_i\in F$ and sufficiently
large $b$ depending only on $c_0,C_*$,
\[
 \PP\left\{\#\{i:\phi^\circ(TH_i-z_i)\le C_*a\}\ge 3b/4
        \ \middle|\ \mathcal G_0\right\}
       \le C e^{-c b^{3/2}} .
\]
\end{lemma}

\begin{proof}
In the second alternative condition at each individual prefix and
use the union bound. In the first put $E=\ker Q$ and reveal
all $\Pi_E Z_i$ in advance. Given the past and these revealed
variables, the current $QZ_i$ is still standard on the orthogonal
complement and independent of the earlier history. This follows
by the conditional product law of future block Gaussians at
each prefix and independence of their orthogonal components.
Thus
\[
 \phi^\circ\big(T\Pi_E H_i+
        \sqrt{1-j_{i+1}/j_i}\ T QZ_i-z_i\big)\le A/4
\]
has conditional probability at most $e^{-c\sqrt b}$ by
the first hypothesis, since $1-j_{i+1}/j_i\ge1/2$ and
$QZ_i$ has the law of the projection of a standard Gaussian.
This includes the last block. The event is known
by the end of the block in this enlargement.
The probability that it occurs for at least $b/4$ indices
is at most $2^b e^{-c b^{3/2}/4}$ by iterating conditional
expectations at any specified subset of indices.

For the remainders $TQ\sqrt{j_{i+1}/j_i}\ H_{i+1}$, take
the last remainder to be zero. The sum of their seminorms
has mean at most $\sqrt{2/\pi}\, b A/\sqrt{128}$.
As a function of the independent Gaussian blocks it is
$\sqrt{2b/128}\, b^{-1/4} A$-Lipschitz, by the covariance
norm and Cauchy--Schwarz. With failure probability at most
$e^{-c b^{3/2}}$ the sum is at most $0.09 b A$ by Gaussian
concentration. Hence fewer than $b/2$ remainders exceed
$0.19 A$. Since $C_*a\le0.05 A$ for sufficiently large $b$,
the claimed number of full tests would imply at least $b/4$
of the truncated tests. This proves the lemma.
\end{proof}

\subsection{A common geometric test for all scales}\label{contact-geometry}

We work separately on the two parity classes of pairs from
Section~\ref{gap-pair}. We call $B$ short if $B<c_*\log d$ and long
otherwise, where $c_*=10^{-17}$. Use one decreasing set of directions
$\mathcal B_0$ for all short scales and one set $\mathcal B_B$ for each
long dyadic scale. They all start at $\R^d$. Write $\mathcal B$ for the
set in use, $\gamma_d$ for standard Gaussian measure and
$\Lambda(\mathcal B)=-\log\gamma_d(\mathcal B)$. The precision parameter is
\[
 L_*=\log d\quad\text{on short scales},\qquad
 L_*=B'=10^{22}B\quad\text{on long scales}.
\]
In particular $L_*\ge\log d$. All statements below are for sufficiently
large $d$. The directions integrated against $\gamma_d$ here are
auxiliary variables separate from the scores and the Gaussian used for
cone projections.

\paragraph{Recording and activating contacts.}
At each prospective gap start $t$ let $N_t=n-t$ and
$R'_t=8(1+K_0)\sqrt{N_t}$. For the short set and for every possible long
scale, take respectively
\[
 j_t^*=\lceil N_t d^{-3000}\rceil
 \quad\text{or}\quad
 j_t^*=\lceil N_t e^{-12000B'}\rceil,\qquad
 t^*=n-j_t^*,\quad x_t^*=q_{t^*},\quad k_t=\lceil f(x_t^*)\rceil .
\]
For long scales we also write $t_B(t)=t^*$ and $x_c=x_t^*$.
All these times are available by the cutoff specified in
Section~\ref{gap-long}. At $t^*$ store the compact set
\[
 \mathcal W_t=K_{k_t}\cap\overline B(x_t^*,3R'_t)
\]
if $0\le k_t\le 2(d+1)^4$. At the first later opening $a'$ of a pair
in the same class with $a'\ge t^*$ and $S_{a'}-H/2\ge k_t$, intersect
$\mathcal B$ with
\begin{equation}
 \{q:h_{\mathcal W_t-x_t^*}(q)\le R'_t e^{-120L_*}\}.
                                                        \label{contact-cut}
\end{equation}
Here $h_A(q)=\sup_{y\in A}q\cdot y$. The class of a prospective
pair is determined by the number of completed pairs. Use both possible
members as starts, even if the prospective pair remains incomplete.
Activate all eligible entries before the first anchor and keep the
sets fixed within the pair. At a shared endpoint the two roles are
processed in their chronological order. The decision to store a
contact uses neither the eventual length nor the designation of a gap.

The following proxy estimates will be justified in
Sections~\ref{hp-long} and~\ref{hp-short}:
\begin{align}
 \|x_t^*-x\|&\le \sqrt{N_t}\,d^{-1000}\quad\text{on short scales},
                                                        \label{app-contact}\\
 \|x_t^*-x\|&\le \sqrt{N_t}\,e^{-5000B'}\quad\text{on long scales}.
                                                        \label{long-proxy}
\end{align}
We use them only in pathwise implications. Each cut contains the
ball of radius $e^{-120L_*}/3$ about zero. Integrating the Gaussian
density on an inscribed cube gives $\Lambda(\mathcal B)\le C d L_*$.
For $g$ standard Gaussian define the common potential at the true vertex
\begin{equation}
 \mathcal V=\tfrac12\E_g\|g-\Pi_C g\|^2+
 \frac{\Lambda(\mathcal B_0)}{1+\log d}
       +\sum_{B\ {\rm long}}B^{-9/8}\Lambda(\mathcal B_B).
                                                        \label{common-potential}
\end{equation}
Here $C$ runs through the cones at $S_a,S_b,S_c+H$ for the completed
pairs of the class. All components are nondecreasing and
$\mathcal V\le Cd$ since $\sum_B B^{-1/8}$ is bounded on the dyadic
grid. Section~\ref{weighted-vertex} compares the first component
with a version in a local metric.

\paragraph{Directions visible at the anchor.}
At a prospective start $u$ write $R'=R'_u$, $K^-=K_{S_u-H/2}$
and let $w$ be a distinguished anchor. Put
\[
 \mathcal A=\{q:\|q\|\le1,\ h_{K^--w}(q)\le R'/2\}.
\]
On the retained comparisons $\|w-x\|\le K_0\sqrt{N_u}$. Hence the unit
sections of $C_{S_u}(x)$ and $C_{S_u}(w)$ lie in $\mathcal A$.
Moreover, if $\mathcal B^-$ is the current set at this opening, then
\begin{equation}
                 \mathcal A\subseteq\mathcal B^-.       \label{old-inclusion}
\end{equation}
Indeed $\mathcal W_t\subseteq K^-$ for every active entry of that set,
and for $q\in\mathcal A$,
\[
 h_{\mathcal W_t-x_t^*}(q)
       \le R'/2+\|w-x\|+\|x-x_t^*\|.
\]
The age condition $u\ge t^*$ gives $\sqrt{N_u/N_t}\le2d^{-1500}$ or
$2e^{-6000B'}$, respectively. After division by $R'_t$ the last
display is at most $e^{-120L_*}$ by the proxy estimates.

For a predictable symmetric positive definite matrix $W$, assume
\[
 \chi=\max\{1,\|W\|_{\rm op},\|W^{-1}\|_{\rm op}\}\le e^{10^{-13}L_*}.
\]
We use $W=I$ on long scales. In the transformed coordinates choose a
subspace $F$, its orthogonal projection $P_F$ and $a_F\in W\mathcal A$
such that
\begin{equation}
 a_F+e^{-30L_*}(\mathbb B_2^d\cap F)\subseteq W\mathcal A,\qquad
 \sup_{q\in\mathcal A}\|(I-P_F)Wq\|\le e^{-23L_*}.
                                                        \label{long-thick}
\end{equation}
To see this, take in $W\mathcal A$ a simplex of volume at least
half the supremum in its affine span of dimension $j$ and let $a_F$
be its centroid. Replacing one vertex shows that all barycentric
coordinates of points of $W\mathcal A$ have absolute value at most
two. On the space of increments of sum zero, the linear map from
barycentric increments to displacements from $a_F$ therefore maps a
ball of radius $3\sqrt{j+1}$ onto a set covering $W\mathcal A-a_F$.
The image of the ball of radius $1/(j+1)$ lies in $W\mathcal A-a_F$.
Keep the left singular directions with singular value at least
$e^{-25L_*}$. The inner radius is at least $e^{-25L_*}/(j+1)$
and the discarded norm is at most $6\sqrt{j+1}e^{-25L_*}$, using
$0\in W\mathcal A$. This proves \eqref{long-thick}, including the
case $j=0$ with $F=\{0\}$.

All choices can be made at the anchor. For example project a countable
dense set onto $\mathcal A$, apply $W$, and use the first simplex
reaching half the supremal volume in the maximal feasible dimension.
Use the spectral projection of its matrix. The projections onto
$\mathcal A$ are limits of projections obtained by imposing a countable
dense system of the defining halfspaces successively.

Our use of the inner ball in \eqref{long-thick} is deterministic.
A set of directions that nearly expose a point can be contracted
toward that ball. One regularized maximization then predicts the
projection of the point from every direction in the image.

\begin{lemma}[Prediction by an affine contraction]\label{affine-forecast}
Let $\gamma_d$ be standard Gaussian measure on $\R^d$ and let
$\mathcal B^+\subseteq\mathcal B^-$ be closed convex sets.
Let $W$ be symmetric positive definite, $F$ a linear subspace with
orthogonal projection $P_F$, $\chi\ge1$ and $\tau>0$. Suppose
\[
 a_F+\tau(\mathbb B_2^d\cap F)
       \subseteq W(\mathcal B^-\cap\mathbb B_2^d).
\]
Let $\mathcal Z\subseteq\chi\mathbb B_2^d$ be compact convex,
$z\in\mathcal Z$ and $\epsilon>0$. Assume that
\[
 (Wq)\cdot(v-z)\le\epsilon
       \quad(q\in\mathcal B^+,\ v\in\mathcal Z).
\]
For $0<\lambda<1$ and $r\in\R^d$ let
\begin{equation}
 \widehat z(r)=\argmax_{v\in\mathcal Z}
 \left\{(Wr-\lambda a_F)\cdot v-
        \frac{\lambda\tau}{2\chi}\|P_Fv\|^2-\epsilon\|v\|^2\right\}.
                                                        \label{affine-estimate}
\end{equation}
There is an affine map $T_z$ with $T_z(\mathcal B^+)\subseteq\mathcal B^-$
such that
\begin{align*}
 \gamma_d(T_z(\mathcal B^+))&\ge
       (1-\lambda)^d e^{-\lambda/2}\gamma_d(\mathcal B^+),\\
 \|P_F(\widehat z(T_z q)-z)\|^2&\le
       \frac{2\chi\epsilon(1+\chi^2)}{\lambda\tau}
                           \qquad(q\in\mathcal B^+).
\end{align*}
\end{lemma}
\begin{proof}
Strict concavity and compactness give a unique maximizer. Put
$b=W^{-1}(a_F+\tau P_Fz/\chi)$, so $b\in\mathcal B^-$ and $\|b\|\le1$.
Take $T_zq=(1-\lambda)q+\lambda b$. Convexity gives the inclusion,
and $\|T_zq\|^2\le(1-\lambda)\|q\|^2+\lambda$. Integrating the Gaussian
density under this change of variables proves the mass bound.
For $v=\widehat z(T_zq)$ compare the objective with its value at $z$.
Substitute $WT_zq-\lambda a_F=(1-\lambda)Wq+\lambda\tau P_Fz/\chi$
and complete the square to obtain
\[
 \frac{\lambda\tau}{2\chi}\|P_F(v-z)\|^2
 \le (1-\lambda)(Wq)\cdot(v-z)+\epsilon(\|z\|^2-\|v\|^2)
 \le\epsilon(1+\chi^2).
\]
\end{proof}

\paragraph{Application at a contact.}
At the observed anchor $w$ put $\lambda=e^{-10L_*}$, $\tau=e^{-30L_*}$
and $\epsilon=e^{-120L_*}$. For each integer $0\le k\le 2(d+1)^4$ set
\[
 \mathcal Z_k=\{W^{-1}(y-w)/R':y\in K_k,\ \|y-w\|\le R'\}.
\]
Skip empty sets. The predictor $\widehat z_k$ is \eqref{affine-estimate}
with $\mathcal Z=\mathcal Z_k$. It is measurable by compact approximation
as in \cref{gap-pair} and uniqueness. All predictors are fixed at $w$.

Suppose the contact at $u$ is in range and $\|x_u^*-w\|\le R'$.
Take $\mathcal B^+$ after activation, allowing intervening cuts, and
$z=W^{-1}(x_u^*-w)/R'\in\mathcal Z_{k_u}$. The inner ball hypothesis
of \cref{affine-forecast} follows from \eqref{old-inclusion} and
\eqref{long-thick}. Every $y$ defining $\mathcal Z_{k_u}$ is within
$2R'$ of $x_u^*$ and belongs to $\mathcal W_u$. Therefore
\eqref{contact-cut} gives the required bound on $(Wq)\cdot(v-z)$,
using symmetry of $W$. Since $d\lambda\le d^{-9}$ and
$\chi\le e^{10^{-13}L_*}$, the lemma gives
\begin{equation}
 \gamma_d(T_z(\mathcal B^+))\ge\tfrac12\gamma_d(\mathcal B^+),
 \qquad
 \|P_F(\widehat z_{k_u}(T_zq)-z)\|\le e^{-38L_*}
 \quad(q\in\mathcal B^+).                               \label{affine-applied}
\end{equation}

\paragraph{A common probability calculation.}
For a fixed $r$ and label $k$ the prediction at probe $i$ is
\begin{equation}
 z_{i,k}(r)=\frac{P_FW^{-1}(w-w_i)+R'P_F\widehat z_k(r)}{s_i}.
                                                        \label{score-predictor}
\end{equation}
Only $w_i$ needs to be observed after the distinguished anchor.
For $r\in T_z(\mathcal B^+)$ and $k=k_u$ its distance to
$P_FW^{-1}(x-w_i)/s_i$ is at most
\begin{equation}
             (R'e^{-38L_*}+\chi\|x_u^*-x\|)/s_i .        \label{score-error}
\end{equation}
The following lemma separates the probability calculation from the
geometric implication. In particular no conditional probability given
a successful future contact is required.

\begin{prooflemma}[Counting accurate predictions by Gaussian measure]\label{aux:mass}
Let $\mathcal G$ be a history and $\mathcal B^-\subseteq\R^d$ a
$\mathcal G$-measurable random Borel set with positive standard Gaussian
measure $\gamma_d(\mathcal B^-)$. For each of $m$ labels let
$E_k\subseteq\R^d$ be a random set with jointly measurable membership.
Suppose for each fixed $r$ and $k$,
$\PP\{r\in E_k\mid\mathcal G\}\le p$. Put
$E=\mathcal B^-\cap\bigcup_{k=1}^m E_k$. For $v>0$,
\begin{equation}
 \PP\{\gamma_d(E)>e^{-v}\gamma_d(\mathcal B^-)\mid\mathcal G\}
             \le m e^v p .                             \label{passing-mass}
\end{equation}
On the complement of the exceptional event, any Borel set $\mathcal B^+$
with $\gamma_d(\mathcal B^+)\le2\gamma_d(E)$ satisfies
\begin{equation}
 \Lambda(\mathcal B^+)-\Lambda(\mathcal B^-)\ge v-\log2,
 \qquad \Lambda(B)=-\log\gamma_d(B),\quad -\log 0:=+\infty. \label{charge-mass}
\end{equation}
\end{prooflemma}
\begin{proof}
Conditional Fubini and the union bound give
$\E[\gamma_d(E)\mid\mathcal G]\le mp\gamma_d(\mathcal B^-)$.
Apply conditional Markov and take negative logarithms.
\end{proof}

We use $m=2(d+1)^4+1$ and the history at the distinguished anchor.
Each $E_k$ is determined by the old data, the observed probe points
and the Gaussian scores, with empty tests for unavailable predictors.
On a successful comparison \eqref{score-error} gives
$T_z(\mathcal B^+)\subseteq E$. Only at this point do we use the
future contact. Equation~\eqref{affine-applied} gives the required
mass inequality even when further cuts precede activation.

\paragraph{Overlap of the charges.}
Measure time by $\log(n/(n-t))$. For a fixed long scale $B$ the
chosen starts of that scale are separated by at least $B/4$ and the
contact delay is at most $12000B'$. For the short set the separation
is at least $J_0$ and the delay at most $3000\log d$. After the delay
the first subsequent pair opening of the class has record at least
$V_{t^*}$, since the record is global. One further completed pair
suffices for rounding and the margin $H/2$. If the cap stops the
procedure there are no further openings to consider. Thus for each
set the charged intervals have multiplicity at most $C$ on a long
scale and $C(1+\log d)$ on the short scales together. This includes
an opening whose chosen member starts later in the pair, by allowing
one extra pair. At the ends of the two chains we may omit at most
these same numbers of chosen pairs for which activation is unavailable.
All intermediate cuts are included in the increase. In particular a
change of metric during the delay has no effect on this accounting.

\subsection{Counting long intervals}

\subsubsection{Prediction on a batch of probes}\label{gap-long}
We bound the number of chosen long gaps at all scales
\[
       B=4J\ge c_*\log d,\qquad c_*=10^{-17}.
\]
The statistical tests use $b_*=\lfloor B^{0.85}\rfloor$ ordinary
probes in a single batch in addition to one distinguished probe.
For the spatial tolerances in the geometric test put
$B'=10^{22} B$. In particular $\log(d+1)\le B'/1000$
for sufficiently large $d$. The time cost is still a fixed
multiple of $B$ in logarithmic lag. We use the cutoff
$k=\lceil\exp(10^{50} C_d d)\rceil$ in the outer protocol.
All delayed lags below are available since $B\le4 C_d d$,
up to an immaterial enlargement of $C_d$. The outer closing
may be later than the cutoff, but reduces the lag by at most
a factor $\exp(C_d d)$ from its opening.

\paragraph{Choices at a candidate prefix.}
Use the notation $a,b,c,u,v,S_u,N=N_u,R=\sqrt N$ of
Section~\ref{gap-pair} and the ordinary tests of \eqref{pr-margin}. We describe the
tests for a possible chosen gap beginning at $u$, for a prescribed
scale $B$, before conditioning on its length or its designation.
The parity within a pair is known at its start. In the case
$u=b$ the earlier record time $a$ is also known.
Take one distinguished candidate $w^0=w_0$ from the shared
early list, and write $V_i^{\rm ch}=(x-w_i)/s_i$ as in
Section~\ref{paired-raw}. Use the raw probe and coupling events
of that section. In particular on retained indices
\begin{equation}
 \|V_i^{\rm ch}\|+\|Y_i\|\le K_0,\qquad
 \|V_i^{\rm ch}+Y_i-T_0 H_i\|\le e^{-120B'},
                         \qquad T_0=\Sigma^{1/2},       \label{long-scores}
\end{equation}
where $H_i$ are the Gaussian scores.
For the geometric argument use Gaussian scores with the joint
law from \cref{aux:couple}. For the probability bound we use the
truncated realization in \cref{hp-long} with this same law.
The cutoff gives block
lengths at least $\exp(10^{48} C_d d)$, so we may take
$C_3=10^{30} C_d$ in that coupling. This exceeds
$200B'/d$ uniformly over the scales. The correction
$C(d+1)^5/s_i$ from the uniform comparison is also smaller
than $e^{-130B'}$. For prediction, use the same block coupling
revealing each block Gaussian only at its end. An initial
extra block between the distinguished lag and the batch thus
leaves the later Gaussian scores fresh at the batch prefix.
Sum the bounds over the fixed early candidates. When $u=b$, apply the argument
conditionally at $u$ for every fixed choice of the earlier
index at $a$, since its raw anchor is already known at $u$.

Use $K^-=K_{S_u-H/2}$ and the set $\mathcal A$ of
Section~\ref{contact-geometry} at $w^0$. By \eqref{long-scores},
$\|x-w^0\|\le K_0 R$, so \eqref{pr-margin} and nesting put the
normalized $Y_i$ and $p_+$ in $\mathcal A$, taking zero for a
zero vector. When $u=a$, the same holds for the final witness
$y_*=Y_c$ after normalization.

Take $W=I$, $w=w^0$ and the predictable subspace of \eqref{long-thick}.

\paragraph{The projected score test.}
Discard pairs with $\|p_+-p_-\|_{L^2(g)}>1/32$. There are
at most $2\cdot32^2d$ of them by \eqref{gap-cones}. At the
distinguished anchor the sign test and \eqref{long-scores} give
$b_0\cdot(Y_0+V_0^{\rm ch})\le1+\sqrt d e^{-120B'}\le2$,
so \eqref{sv-fresh} holds. Apply \eqref{sv-move} with $K=K^-$.
For $u=b$ include
the correction in \eqref{pr-shift}; for $u=a$ use the
ordinary transported residual. Denote the resulting residual
by $r_*=r_0+\sigma(x-w^0)$, with $r_0,\sigma$ known at
the distinguished prefix as functions of the integration
variable $g$. We work in the original coordinates with projection $P_F$.
When $u=b$, the correction is $\rho(x-w_a)$
with $\rho=\delta_*/\sqrt{N_a}$ for a sufficiently small
fixed $\delta_*>0$, adding $\rho(w^0-w_a)$ to $r_0$ and
$\rho$ to $\sigma$. Indeed $w_a$ belongs to the old sublevel
and $\|x-w_a\|\le C\sqrt{N_a}$. Use the distinguished-anchor
balance with
\[
   G=P_Fg,\quad T=P_F T_0,\quad
   V_i=P_F V_i^{\rm ch},\quad Y_i'=P_F Y_i,\quad
   r=P_F r_*,\quad p=G+r,\quad p'=P_Fp_+ .
\]
The remaining coordinates of $g$ may appear as auxiliary
integration variables. The old signed quantities are
$r_*\cdot Y_i\ge Hs_i\sigma/4$ and
$p_+\cdot V_i^{\rm ch}\ge0$.
The negative-part errors and the error in the strict
distinguished inequality on projection are at most
$C\sqrt d\,e^{-23B'}$ by \eqref{long-thick},
since $\E_g\|r_*\|+\E_g\|p_+\|\le C\sqrt d$.
In particular the triangle inequality and \eqref{sv-move} give
\[
  \|p'-G-r\|_{L^2(g)}
       \le 1/32+C_{K_0}/\sqrt H+C_{K_0}/H+C\delta_*<1/8
\]
for the indicated choices. The greedy scale is admissible since
$b_*\le B\le b_*^{6/5}$ for large $B$.
The score discrepancy costs at most
$C\sqrt d\,e^{-120B'}$ by \eqref{long-scores}.
For $u=a$, \eqref{pr-width} and \eqref{long-thick}
applied to $y_*$ give $P_F y_*\cdot V_i\ge e^{-B/2}/2$ for all retained
probes. For $u=b$ use the positive lower bound in
\eqref{pr-shift}, losing at most the same negligible
projection error. Thus the appropriate alternative in \eqref{gap-bal}
applies with ample slack.

Use the centered seminorm $\phi^\circ$ of that balance,
formed with $P_F r_0$ and $\sigma$, and denote its scale by
$a_{\rm sc}$. All these data are predictable at the
distinguished prefix. In particular a possibly small mean
coefficient does not affect the bound
$\phi^\circ(y)\le C\|y\|$ from centering and the bounded
second moment representation. The single-batch conclusion
and Markov's inequality on the ordinary probes give
\begin{equation}
 a_{\rm sc}\ge e^{-2B},\qquad
 \phi^\circ(T H_i-P_F V_i^{\rm ch})\le C_*a_{\rm sc}
           \quad\text{on at least }3b_*/4
             \text{ ordinary indices}.                 \label{long-fit}
\end{equation}
Here take the allowed deleted fraction small enough and
$C_*$ a sufficiently large fixed constant. We used the
score error once more to replace $P_FY_i$.
Only the common statistical dimension discards, shared early
and record tests, and ordinary scale-wise failures already
specified in the raw and balance estimates have been used.

\paragraph{Cost of a successful long gap.}
For each $r,k$ in \eqref{score-predictor} require
$\phi^\circ(TH_i-z_{i,k}(r))\le 2C_*a_{\rm sc}$ on at least $3b_*/4$
ordinary probes. Declare no pass if $a_{\rm sc}=0$. \Cref{predict}
bounds the conditional probability by $C\exp(-c b_*^{3/2})$ for each
fixed prediction, with the first anchor and any old correction fixed
at the distinguished prefix. Take $v=c b_*^{3/2}/2$ in
\eqref{passing-mass}. Since $\log(d+1)=O(B)$, its right side is
at most $C\exp(-c' b_*^{3/2})$ for sufficiently large $B$.

At a retained comparison the contact is in range and
$\|x_u^*-w^0\|\le R'$ by \eqref{hp-long-unif} and \eqref{long-scores}.
Using $R/s_i\le e^B$, the error \eqref{score-error} is
$O(e^{B-38B'})$. By the Lipschitz bound and \eqref{long-fit}, every
direction in the affine image passes. Thus \eqref{charge-mass}
charges at least $cB^{51/40}$ to $\Lambda(\mathcal B_B)$.
By bounded overlap and the $O(dB)$ budget this accounts for at most
$Cd B^{-11/40}+O(1)$ chosen pairs per scale. The sum is $O(d)$.
The probability of the exceptional tests along the realized sequence
is handled in Section~\ref{hp-long}.

\subsection{Separating directions of different variances}
The next sections give estimates for short intervals. We state
them locally, with their own matrix notation. A lower cone refers
to the cone at a lower risk level, so it contains the upper cone.
Test directions $Y$ lie in the lower cone and chords $v$ have
nonnegative product with the upper cone.

\subsubsection{The response on the large singular directions}

Here $T:\R^d\to\R^d$ has $\|T\|_F\le1$. Fix $a>0$ and
write $T=T_L+T_H$ by retaining in $T_L$ the singular values
at least $d^{-a}$. Let $E:\R^r\to\R^d$ be an isometry onto the
range of $T_L$. Then
\[
       r\le d^{2a},\qquad T_L=EE^\top T,\qquad
       \|T_H\|_{\rm op}\le d^{-a}.
\]
The formulas below include $r=0$, with empty matrices interpreted
as zero maps on their stated spaces.

For a closed convex cone $C$ in $\R^d$, use an integrating
$g\sim N(0,I_r)$, independent of all scores, and put
\[
   p_C(g)=\Pi_C(Eg),\qquad b_C=\E_g p_C(g),\qquad
   L_C=\E_g[p_C(g)g^\top],\qquad
   \delta_E(C)=\E_g\|p_C(g)\|^2 .
\]
For $C'\subseteq C$ the projection inequality gives
\begin{equation}
   \|b_C-b_{C'}\|^2+\|L_C-L_{C'}\|_F^2
     \le \E_g\|p_C-p_{C'}\|^2
     \le\delta_E(C)-\delta_E(C').                    \label{met-nest}
\end{equation}
The first bound is Bessel's inequality for the constant and
linear Gaussian functions. Thus the sum of squared changes of
the responses on disjoint nested intervals is at most $r$.
For example, there are at most $r/\zeta^2$ such intervals with
$L^2(g)$ change larger than $\zeta$. One may also mark a new
reference cone as soon as the dimension has dropped by
$\zeta^2$ since the last marked cone. This takes at most
$1+r/\zeta^2$ marks and before the next mark all responses
are within $\zeta$ of the reference response. This observation
is pathwise. When a reference response must be known at a prefix,
the estimate comparing that prefix response with the nested one
is imposed separately.

For any reference cone $C_0$ put $L=L_{C_0}$, $A=E^\top L$,
$D=E-L$. Then
\begin{equation}
                0\preceq L^\top L\preceq A\preceq I_r .
                                                        \label{met-A}
\end{equation}
Indeed the projection onto $C_0$ is the gradient of
$\|\Pi_{C_0}(\cdot)\|^2/2$, a convex function with
$1$-Lipschitz gradient. Convolve the projection with a centered
Gaussian of variance $t^2 I_d$. The resulting derivative is a
symmetric matrix between zero and identity everywhere. By
Gaussian integration by parts on $\R^r$ the smoothed response
has the form $P_t E$ with $0\preceq P_t\preceq I_d$, so
$E^\top P_t^2 E\preceq E^\top P_t E$. Let $t\downarrow0$
and use nonexpansiveness. This smoothing avoids any
differentiability assumption on the lower-dimensional input.
Also $D^\top D=I-2A+L^\top L\preceq I-A$.

\begin{lemma}[Two small scalar products from a low-dimensional response]
\label{met-low}
Let $E:\R^r\to\R^d$ be an isometry and $T:\R^d\to\R^d$ linear.
For each of three closed convex cones $C_0,C_-,C_+$ put
$p_C=\Pi_C(Eg)$, $b_C=\E_g p_C$ and $L_C=\E_g[p_Cg^\top]$ for
$g\sim N(0,I_r)$. Write $L=L_{C_0}$, $D=E-L$ and
$C^*=\{v:v\cdot y\ge0\ \forall y\in C\}$.
Suppose $C_+\subseteq C_-$ and
\[
 \|p_{C_+}-p_{C_-}\|_{L^2(g)}\le\zeta,\qquad
 \|b_{C_0}-b_{C_-}\|+\|L_{C_0}-L_{C_-}\|_F\le\zeta .
\]
For each index $i$ of a finite family of vectors $Y_i,V_i,H_i$
fixed independently of the integration variable $g$, suppose
\[
 Y_i\in C_-,\quad V_i\in C_+^*,\quad
 \|Y_i\|+\|V_i\|+\|S_i\|\le K,\qquad
 \|Y_i+V_i-S_i\|\le\eta ,\qquad S_i=T H_i .
\]
Write $b_0=b_{C_0}$, $\gamma=K\zeta+\sqrt r\,\eta$.
Assume that for some retained $i$,
$b_0\cdot S_i\le-c\|T^\top b_0\|$, and for all indices
$|b_0\cdot S_i|\le m\|T^\top b_0\|$, where $c>0$ and $m\ge1$.
Then for every retained $i$, for $K\ge1$,
\begin{equation}
   \|D^\top Y_i\|+\|L^\top V_i\|
     \le C_c\big(K\zeta+\sqrt{Km\gamma}+m\gamma\big).
                                                        \label{met-obs}
\end{equation}
\end{lemma}
\begin{proof}
Write $p_-=p_{C_-}$ and $p_+=p_{C_+}$ locally. By polarity
$p_--Eg\in C_-^*$. Hence for each retained $i$
\[
 Z_i=(p_--Eg)\cdot Y_i+p_+\cdot V_i\ge0,\qquad
 |\E_g Z_i-b_0\cdot S_i|\le 2K\zeta+\sqrt r\,\eta .
\]
The scalar sign therefore gives $\|T^\top b_0\|\le2\gamma/c$,
and both nonnegative summands of $Z_i$ have expectation
at most $C_c m\gamma$. Each summand, denoted by $Z$, is a
$K$-Lipschitz function of $g$ by nonexpansiveness of projection
and of the residual. For every unit $u\in\R^r$,
\[
  |\E_g[(u\cdot g)Z]|^2
      \le \E_g Z\ \E_g[(u\cdot g)^2 Z]
      \le C\E_g Z\,(K+\E_g Z)
\]
by Gaussian Poincar\'e and the fourth moment of a scalar normal.
The linear coefficients of the two summands are
$(L_{C_-}-E)^\top Y_i$ and $L_{C_+}^\top V_i$.
Now use \eqref{met-nest} and the reference error.
\end{proof}

When $b_0$ is fixed before the $b$ scores, the two scalar
requirements hold except on probability $Ce^{-c'b}$ with
$m=C\sqrt b$, uniformly under deletion of a sufficiently small
fixed fraction of the indices, for the Gaussian array of
\cref{balance}. For the negative sign, sum a piecewise
linear function bounded between zero and one, equal to one
on $(-\infty,-2c]$ and zero on $[-c,\infty)$, applied to
$b_0\cdot S_i/\|T^\top b_0\|$. Its expectation is at least
a positive constant times $b$, and its Lipschitz constant in
the independent standard inputs is $O(\sqrt b)$ by the
covariance bound. For the upper bound use the scalar Gaussian
tail and a union bound. If $T^\top b_0=0$ both tests are automatic.
If only $L$ is frozen at an earlier reference, one can use a
different predictable mean $b_0$ within the displayed tolerance
of $b_{C_-}$ throughout the proof.

\subsubsection{A metric for mixed spectra}
\begin{lemma}[Metric reduction]\label{met-mixed}
Let $E:\R^r\to\R^d$ be an isometry and $L:\R^r\to\R^d$ linear.
Suppose $A=E^\top L$ is symmetric and $L^\top L\preceq A\preceq I_r$.
Put $D=E-L$. Let $T_H$ be any matrix with $d$ rows and
$\|T_H\|_{\rm op}\le d^{-a}$ for some $a>0$.
For $0<\varepsilon\le1$ put
\[
 X=(A+\varepsilon I_r)^{-1},\quad
 R=I_d-EXL^\top,\qquad
 B=I_d-EXE^\top+(3/\varepsilon)DD^\top,\qquad H=B^{1/2}.
\]
Then
\begin{align}
 B&\succeq RR^\top+(\varepsilon/2)EX^2E^\top
                         +\varepsilon^{-1}DD^\top,\notag\\
 (\varepsilon/5)I_d&\preceq B\preceq(4/\varepsilon)I_d,
 \qquad \operatorname{rank}(B-I_d)\le2r.             \label{met-B}
\end{align}
The operator $U=H^{-1}R$ satisfies
\begin{equation}
      \|U\|_{\rm op}\le1,\qquad
      \|UE\|_{\rm op}\le\sqrt{2\varepsilon},\qquad
      \|UT_H\|_{\rm op}\le d^{-a}.                    \label{met-U}
\end{equation}
For $Y,V,S\in\R^d$ with
$\|D^\top Y\|+\|L^\top V\|\le\xi$ and
$\|S-Y-V\|\le\eta$, one has
\begin{equation}
 \|UY-HY\|+\|UV-H^{-1}V\|+
 \|US-HY-H^{-1}V\|\le C\varepsilon^{-3/2}\xi+\eta .
                                                        \label{met-fit}
\end{equation}
In particular $\|HY\|$ and $\|H^{-1}V\|$ are bounded by
the original norms plus this error.

Finally for $\alpha\ge3/\varepsilon$,
\begin{equation}
          H^2=B\preceq I_d+\alpha DD^\top=:M_0 .
                                                       \label{met-domination}
\end{equation}
\end{lemma}
\begin{proof}
Using $L=E-D$ and $L^\top L\preceq A$ gives
\[
 RR^\top\preceq I-EXE^\top+EXD^\top+DXE^\top
                             -\varepsilon EX^2E^\top .
\]
Bound the two cross terms by
$(\varepsilon/2)EX^2E^\top+(2/\varepsilon)DD^\top$.
This proves the first bound in \eqref{met-B}. Since
$X^2\succeq X/(1+\varepsilon)$,
$EXE^\top\preceq(4/\varepsilon)B$, while
$I\preceq B+EXE^\top$. The upper and rank bounds are immediate.
Next $RE=\varepsilon EX$ and
$\|H^{-1}EX\|_{\rm op}\le\sqrt{2/\varepsilon}$.
This proves \eqref{met-U}. Use
\[
       R-B=(EX-(3/\varepsilon)D)D^\top,\qquad
       R-I=-EXL^\top
\]
and \eqref{met-B} to obtain \eqref{met-fit}.

The last assertion follows directly from the formula for $B$.
\end{proof}

\paragraph{Endpoint probes.}
Here is why the metric also controls the two endpoints of a pair.
Write $C_-=C_{S_a}(x)$ and $C_+=C_{S_c+H_{\rm gap}}(x)$, where
$H_{\rm gap}$ denotes the scalar spacing. For every probe at $a$ or
$c$ satisfying \eqref{pr-anchor}--\eqref{pr-margin}, its direction
$Y_i$ belongs to $C_-$ and its normalized chord $v_i=(x-w_i)/s_i$
belongs to $C_+^*$. Thus in \cref{met-low} we can take a single
family consisting of these probes and the retained ordinary probes.
The required negative test can come from the ordinary probes. The
endpoints need only the absolute upper tests in the same reference
direction. In particular if $\|D^\top Y_i\|+\|L^\top v_i\|\le\xi$
and $\|S_i-Y_i-v_i\|\le\eta$ for this family, then \eqref{met-fit}
bounds both $\|H^{-1}v_i\|$ and $\|HY_i\|$ by a constant whenever
$\varepsilon^{-3/2}\xi+\eta\le1$ and the original norms are bounded.
Here $H$ denotes the positive definite square root in \cref{met-mixed}.

The identity $(HY_i)\cdot(H^{-1}v)=Y_i\cdot v$ preserves the
lower bounds \eqref{pr-width} and \eqref{pr-shift}. In the first gap
we use the bounded vector $HY_c$ as a witness. In the second we use
the bounded old chord $H^{-1}v_a$, where $v_a=(x-w_a)/s_a$
is known up to its terminal point and $w_a$ is observed before the
distinguished probe at $b$.

\subsection{Weighted projections at an observed vertex}\label{weighted-vertex}

The same cone is used with two vertices. The terminal point $x$ gives
a nested sequence of cones. An observed point $w$ gives a predictable
projection for the statistical test. We first describe the projection
and then estimate the cost of moving the vertex.

The metric acts on the fluctuations of a Gaussian projection. A
separate quadratic penalty on its mean allows us to choose the
metric on the mean independently.

\begin{prooflemma}[A projection with a penalty on its mean]\label{aux:weighted}
Fix a closed convex cone $C\subseteq\R^d$, a symmetric positive
definite matrix $W$, a matrix $D\in\R^{d\times r}$ with
$\|D\|_{\rm op}\le2$, $c\in\R^r$ and $\alpha\ge0$. For
$G\sim N(0,I_d)$ minimize over square-integrable measurable functions
$p(G)$ taking values in $C$, with $\mu=\E_Gp(G)$,
\begin{equation}
 \mathcal P_{W,c}(C)=\min_{p(G)\in C}
 \left\{\tfrac12\E_G\|W(p-\mu)-G\|^2+
       \tfrac12\|\mu\|^2+\tfrac\alpha2\|D^\top\mu-c\|^2\right\}.
                                                        \label{wv-objective}
\end{equation}
We suppress $D,\alpha$ when fixed and write $\mathcal P_W$ for the
unpenalized value ($\alpha=0$). With $M_0=I+\alpha DD^\top$, define
\[
 \|h\|_{\mathcal H}^2=\E_G\|W(h-\E_Gh)\|^2+
                         \|M_0^{1/2}\E_Gh\|^2.
\]
In particular $\|\E_Gh\|\le\|h\|_{\mathcal H}$ and, whenever
$W^2\preceq M_0$, $\|Wh\|_{L^2(G)}\le\|h\|_{\mathcal H}$.

The minimizer exists and is unique up to Gaussian null sets. Write
\[
 d_\mu=\alpha D(D^\top\mu-c),\qquad
 r=W[W(p-\mu)-G]+\mu+d_\mu .
\]
Then $r\in C^*=\{v:v\cdot y\ge0\text{ for every }y\in C\}$,
$r\cdot p=0$ almost surely, and for the minimizer $p'$ on any
smaller closed convex cone $C'\subseteq C$ at the same parameters,
\begin{equation}
 \tfrac12\|p'-p\|_{\mathcal H}^2
        \le\mathcal P_{W,c}(C')-\mathcal P_{W,c}(C).
                                                        \label{wv-charge}
\end{equation}
Moreover, for every $y\in\R^d$,
\begin{equation}
 \operatorname{Cov}_G(Wp)\preceq I,\qquad
 \operatorname{Var}_G(r\cdot y)\le\|Wy\|^2 .             \label{wv-cov}
\end{equation}
\end{prooflemma}
\begin{proof}
We construct the optimizer by solving an equation in $\R^d$. Write
$A=W^{-1}M_0W^{-1}$, $b=\alpha W^{-1}Dc$ and
$P(v)=\E_G\Pi_{WC}(G+v)$. We seek $u$ satisfying
\[
 u=P((I-A)u+b).
\]
The map $2P-I$ is nonexpansive by firm nonexpansiveness of projection
and averaging. Put $\omega=(I+A)u-b$ and $S=(I-A)(I+A)^{-1}$.
The equation is equivalent to
\[
 \omega=(2P-I)\big(S(\omega+b)+b\big).
\]
As $A$ is positive definite, $\|S\|_{\rm op}<1$. Iteration from zero
therefore yields a unique solution and gives a measurable construction.
For the cones defined by sublevels one can compute projections onto $WC$
as limits of projections using finitely many halfspaces in the countable
description of Section~\ref{gap-pair}.

Set $v=(I-A)u+b$ and $Wp(G)=\Pi_{WC}(G+v)$. The fixed point
identity gives $W\mu=u$. The residual defined in the statement is
$r=W(\Pi_{WC}(G+v)-G-v)$, so the projection inequality gives
$r\in C^*$ and $r\cdot p=0$. Expanding the objective at any competing
square-integrable $p'$ gives its increase as
\[
  \E_G r\cdot(p'-p)+\tfrac12\|p'-p\|_{\mathcal H}^2 .
\]
The first term is nonnegative. This proves optimality, uniqueness
and \eqref{wv-charge}. Both projection and its residual are
$1$-Lipschitz in their input, so Gaussian Poincar\'e gives
\eqref{wv-cov}.
\end{proof}

\paragraph{Changing the metric.}
Suppose $\operatorname{rank}(W-I)\le2r_0$ and
$\max(\|W\|_{\rm op},\|W^{-1}\|_{\rm op})\le\chi$ with $\chi\ge1$.
Then
\begin{equation}
 |\mathcal P_W(C)-\mathcal P_I(C)|\le C_1 r_0\chi^2 .
                                                        \label{metric-cost}
\end{equation}
Only the centered squared error on the range of $W-I$ changes.
Its projection commutes with $W$. At either minimizer, the centered
response in its own metric has expected squared norm on this range at
most $2r_0$ by \eqref{wv-cov}. The projected Gaussian has the same
bound. Testing each objective at the other minimizer proves the claim.
Over a chain split into $m$ intervals of fixed metric, the sum of
the unpenalized increases is therefore at most $d/2+C_2 m r_0\chi^2$,
by comparison at just the two ends of each interval with the first
component of \eqref{common-potential}.

\paragraph{Moving the vertex.}
We need the following estimate because the cone at $x$ is unknown when
the prediction is made at $w$. The strict margin at a single probe
controls the displacement of the minimizing vectors.

\begin{prooflemma}[Moving a vertex in a fixed metric]\label{aux:vertex}
Let $K^-\subseteq\R^d$ be nonempty, closed and convex, $s=s_0>0$,
$x=w+s v_0$ and
$C_z=\{p:p\cdot(z-y)\ge0\text{ for every }y\in K^-\}$ for $z=w,x$.
Fix $W\succ0$ symmetric, $\|D\|_{\rm op}\le2$, $\alpha\ge0$ and $c$
in the coefficient space of $D$. Let $p_z$ minimize \eqref{wv-objective}
on $C_z$ for $G\sim N(0,I_d)$, $\mu_z=\E_G p_z$ and
$r_z=W[W(p_z-\mu_z)-G]+\mu_z+\alpha D(D^\top\mu_z-c)$.
For $h=h(G)$ put
$\|h\|_{\mathcal H}^2=\E_G\|W(h-\E_G h)\|^2+
\|\E_G h\|^2+\alpha\|D^\top\E_G h\|^2$.
Let $(Y_i,v_i,s_i)$ be a finite collection with $s_i>0$, including
row $0$, satisfying
\begin{equation}
 Y_i\cdot(x-y)\ge Hs_i/4\quad(y\in K^-),\qquad
 \|Y_i\|+\|v_i\|+\|WY_i\|+\|W^{-1}v_0\|\le K_0 .
                                                        \label{wv-geometry}
\end{equation}
Suppose a square-integrable $p_+=p_+(G)$ satisfies, for all these rows,
\begin{equation}
 p_+\cdot v_i\ge0,\qquad \|p_+-p_x\|_{\mathcal H}\le t\le1 .
                                                        \label{wv-change}
\end{equation}
Assume $\mu_w\cdot(Y_0+v_0)\le2$ and, for some $\epsilon_0\ge0$,
\begin{equation}
 \|D^\top Y_0\|\le\epsilon_0,\qquad
 \sqrt\alpha\,\epsilon_0\le1,\qquad
 \alpha\epsilon_0\|D^\top\mu_x-c\|\le1.                 \label{wv-second}
\end{equation}
For $H$ sufficiently large in terms of $K_0$, there are nonnegative
measurable coefficients $\sigma_z$, obtained as limits of coefficients
in representations of $r_z$ by positive multiples of $z-y$, $y\in K^-$.
Each choice uses only $z,K^-,r_z$. With $\Delta=\|p_w-p_x\|_{\mathcal H}$,
\begin{equation}
 \Delta\le C/\sqrt H,\quad
 s\max_{z=w,x}\|\sigma_z\|_{L^2(G)}\le C/H,\quad
 (r_w+s\sigma_wv_0)\cdot Y_i\ge Hs_i\sigma_w/4.          \label{wv-sigma}
\end{equation}
Also $|\mu_w\cdot v_0|\le C$, with $C$ depending only on $K_0$.
\end{prooflemma}
\begin{proof}
The mean part of the norm yields
$\mu_w\cdot v_0\ge-K_0(t+\Delta)$,
$|d_{\mu_x}\cdot Y_0|\le1$ and
$|(d_{\mu_w}-d_{\mu_x})\cdot Y_0|\le\Delta$.
For $H$ large, $Y_0$ has margin $Hs/8$ at both vertices.
Thus $0\le\E_G r_z\cdot Y_0=(\mu_z+d_{\mu_z})\cdot Y_0$.
Using $\mu_w\cdot(Y_0+v_0)\le2$ and comparing the two means gives
\[
 |\mu_w\cdot v_0|+\sum_{z=w,x}\E_G r_z\cdot Y_0\le C(1+\Delta).
\]
By \eqref{wv-cov} and \eqref{wv-geometry} the $L^2(G)$ norms of
$p_z\cdot v_0$ and $r_z\cdot Y_0$ are also at most $C(1+\Delta)$.

By polarity, $r_z$ is a limit of vectors $\sigma_z(z-y_z)$ with
$y_z\in K^-$ and $\sigma_z\ge0$. The strict margin lets us take a
convergent subsequence of coefficients, with limiting coefficient
$s\sigma_z\le 8r_z\cdot Y_0/H$. These coefficients can be selected
measurably by taking the lower limit of coefficients of the first
approximations within $1/k$ from countable dense lists. In particular
the choice at $w$ only uses $w,K^-$ and $r_w$, independently of the
margin used to bound it. Use defaults if $\dist(w,K^-)<s$, a case
excluded by the margin for sufficiently large $H$.
Then $r_w+s\sigma_wv_0\in C_x^*$ and
$r_x-s\sigma_xv_0\in C_w^*$. Complementarity gives
\[
 \Delta^2=\E_G(p_w-p_x)\cdot(r_w-r_x)
 \le s\E_G(\sigma_w p_x-\sigma_x p_w)\cdot v_0
 \le (C/H)(1+\Delta)^2 .
\]
Taking $H$ sufficiently large gives $\Delta\le C/\sqrt H$. This gives
the asserted bounds on the coefficients and $\mu_w\cdot v_0$.
For the last inequality in \eqref{wv-sigma} apply the margin at $x$
to the approximating vectors after transport and pass to the limit.
\end{proof}

In the application the sign assumption follows from
$\mu_w\cdot S_0\le1$ and $\|\mu_w\|\,\|Y_0+v_0-S_0\|\le1$.

\subsection{Accounting for choices made after observation}
\subsubsection{Predicting a center over an interval of comparisons}
\label{mask-epochs}

The center of the mean penalty will be chosen using only the
unpenalized mean at the right endpoint. This suffices because we
bound an increase of the optimal value.

\begin{prooflemma}[Centering at the right endpoint]\label{aux:center}
Fix $W\succ0$, $\|D\|_{\rm op}\le2$, $\alpha>0$ and a decreasing chain
of closed convex cones. Write $\mathcal P_W$ and $\mathcal P_{W,c}$
for the values in \eqref{wv-objective} without and with the penalty
$\alpha\|D^\top\mu-c\|^2/2$, and $\bar\mu,\mu$ for the corresponding
means. Suppose $\mathcal P_W$ increases by at most $R_2$ on this
chain. Let $\bar\mu_b$ be the unpenalized mean at the right endpoint.
Choose a single $c$ throughout the interval with
$\|c-D^\top\bar\mu_b\|\le d^{-10}$. Then $\mathcal P_{W,c}$
increases by at most the increase of $\mathcal P_W$ plus
$\alpha d^{-20}/2$. At every cone in the chain,
\begin{equation}
 \|D^\top\mu-c\|\le\|D^\top\bar\mu-c\|
                  \le2\sqrt{2R_2}+d^{-10} .             \label{center-bound}
\end{equation}
\end{prooflemma}
\begin{proof}
At the right endpoint $C_b$ test the penalized objective at the
unpenalized minimizer. Then
\[
 0\le\mathcal P_{W,c}(C_b)-\mathcal P_W(C_b)\le\alpha d^{-20}/2.
\]
At the left endpoint nonnegativity of the difference suffices.
At an intermediate cone $C$ the difference of values lies between
$\alpha\|D^\top\mu-c\|^2/2$ and $\alpha\|D^\top\bar\mu-c\|^2/2$
by testing each objective at the other minimizer. Finally
$\|\bar\mu-\bar\mu_b\|\le\sqrt{2R_2}$ by \eqref{wv-charge} without
the penalty. This proves \eqref{center-bound}.
\end{proof}
As $\|\bar\mu_b\|\le\sqrt d$ by testing at zero, for $D$ with $r$
columns we may prescribe a $d^{-10}$-net of the coefficient ball
of radius $2\sqrt d$ with at most $\exp(Cr\log d)$ points.
Use $\{0\}$ for $r=0$. This is the only discretization of the center.

\paragraph{A finite collection of instructions.}
Let $0<s<1$ be fixed. There are at most $n_0\le d^{K_4}$ potential
starts in their chronological order. Use any partition of the
realized list into at most $1+C d^{1-s}$ consecutive intervals.
One center label in an alphabet of size at most $\exp(Cd^{s/2})$
is assigned per interval. For example the preceding net suffices
when $r\log d\le C d^{s/2}$. The endpoints and labels may depend on
the entire path, the final iterate and all auxiliary draws.
To describe them prescribe cuts in $\{0,\ldots,n_0\}$ and the
successive symbols, extending the last interval through the
unused indices. The resulting number $|\mathcal P|$ of possible
instructions is bounded by
\begin{equation}
   \log|\mathcal P|\le C(1+d^{1-s})(\log(n_0+1)+d^{s/2})
                   = O(d^{1-s/2}).                    \label{mask-code}
\end{equation}
The same count permits one unused index after each cut, or a
fixed number of further symbols per interval. A polynomial in
$\log d$ number of such lists increases the right side by at
most the same factor. The cuts are by start index, never by
absolute sample time. If a list uses only some starts, its cuts
and labels can be extended to the other starts in their order.
The filtration tests below must be implementable for prescribed
instructions without knowing whether a start will be used.
In particular any other inputs at a prescribed test must be
predictable there, or handled by a separate uniform argument.

\paragraph{Events that can be tested by a fixed delay.}
Let $u_1,\ldots,u_N$ be the actual potential starts, with
$N\le n_0$, determined by the learner and the outer and inner
rules independently of the choice of instructions. For a fixed
$\pi\in\mathcal P$ suppose one has a failure event $F_i^\pi$
for each such start, measurable by time
\begin{equation}
     t_i=n-\lceil(n-u_i)d^{-K_5}\rceil,\qquad
          \PP(F_i^\pi\mid\mathcal F_{u_i})\le\epsilon.
                                                        \label{mask-fail}
\end{equation}
The filtration may include the auxiliary random variables
revealed up to the indicated time. Future draws are fresh.
The assertion may be used with any earlier observation time.
A test specified at a later anchor prefix also satisfies this
bound by the tower property if its failure probability is
uniformly bounded there. Inputs that are unavailable can use a
default whenever this cannot affect a retained test.

If there are multiple possible scales, $F_i^\pi$ is the union
of the relevant failure events at this start. For example, one
may have shared events of total conditional probability
$\epsilon/2$ and, for $B=4J_0 2^j$, additional conditional
failure probabilities $C\exp(-cB^\rho)$, with $\rho>0$ fixed.
Choose $J_0$ so that their sum is at most $\epsilon/2$.
This probability bound precedes any conditioning on the actual
duration of a gap. A constant bound per possible scale, used
separately, would not justify the union. An alternative is a
single event of the stated probability that dominates all
actually selected failures at the start.

For starts in the paired rule the overlap over this delay is
at most $L=C(1+\log d)$. More precisely choose an integer
$L$ so that $u_{i+L}\ge t_i$ whenever both exist.
Inside a single outer window successive starts are separated
by at least $J_0$ in the coordinate $\log(n/(n-u))$.
Every full outer window has length at least $J_0$ in that
coordinate for sufficiently large $d$. For two steps along
the start list there is either an adjacent pair within a window,
or an intervening full outer window. In either case the elapsed
length is at least $J_0$, including a possible start at the
preceding closing endpoint. Thus one can use
$L=2\lceil K_5\log(d)/J_0\rceil+4$. More generally only the
stated bound on the overlap is needed.

\paragraph{Exponential estimate and arbitrary selection.}
We give the counting lemma for a general delay $L_0$. For each fixed
instruction the test is specified before the observations used to
evaluate it. The conclusion then allows selection of the instruction
after seeing the entire path.

\begin{lemma}[Delayed counts]\label{hp-mgf}
Let $\mathcal G_1\subseteq\cdots\subseteq\mathcal G_{m+1}$
be histories at successive openings, with a final history at $m+1$.
Let $N_{\rm st}\le m$ count actual starts, so
$\{i\le N_{\rm st}\}\in\mathcal G_i$. Fix a finite set $\mathcal P$
of instructions, $q\in[0,1]$ and an integer $L_0\ge1$.
For every fixed $\pi\in\mathcal P$ and $1\le i\le m$ suppose
\[
 F_i^\pi\subseteq\{i\le N_{\rm st}\},\quad
 F_i^\pi\in\mathcal G_{\min(i+L_0,m+1)},\quad
 \PP(F_i^\pi\mid\mathcal G_i)\le q\,\mathbf1_{\{i\le N_{\rm st}\}} .
\]
For any fixed $\lambda,v>0$, simultaneously for all $\pi\in\mathcal P$,
the counts $Z=\sum_{i=1}^m\mathbf1_{F_i^\pi}$ satisfy
\begin{equation}
   Z\le\frac{q(e^\lambda-1)}{\lambda}N_{\rm st}
       +\frac{L_0}{\lambda}(\log|\mathcal P|+v)
   \quad\text{outside probability }e^{-v}.             \label{hp-mgf-bd}
\end{equation}
\end{lemma}
\begin{proof}
For a fixed $\pi$ the conditional expectation given $\mathcal G_i$ of
$\exp(\lambda\mathbf1_{F_i^\pi}-q(e^\lambda-1)\mathbf1_{\{i\le N_{\rm st}\}})$
is at most one. In any residue class modulo $L_0$ every preceding
factor is measurable at the next index in that class. Thus the product
in each class has expectation at most one. H\"older's inequality on
the $L_0$ products gives
\[
 \E\exp\{(\lambda Z-q(e^\lambda-1)N_{\rm st})/L_0\}\le1 .
\]
Markov's inequality and the union bound over $\pi$ prove the claim.
\end{proof}

For the tests in \eqref{mask-fail} take the successive opening histories,
$N_{\rm st}=N$, $L_0=L$, $\lambda=t$ and $q=\epsilon$.
The conclusion of \cref{hp-mgf} applies also to any realized choice
$\hat\pi$, including the one determined by the right endpoint means.
Thus for $Z_{\hat\pi}=\sum_{i=1}^N\mathbf1_{F_i^{\hat\pi}}$,
\begin{equation}
  \PP\{tZ_{\hat\pi}>\epsilon(e^t-1)N+
             L(\log|\mathcal P|+v)\}\le e^{-v}\quad(v>0).
                                                        \label{mask-tail}
\end{equation}

\subsection{Small scales and a common sequence of minimizations}\label{short-app}

We now apply the preceding estimates. We give the details since
the dimensions in the changes of metric and the timing of the
measurements are important. In this section $H$ denotes the
fixed spacing of the inner levels. The matrix called $H$ in
\cref{met-mixed} is written $W=B_{\rm met}^{1/2}$,
and its square is the centered metric in \eqref{wv-objective}.
We use $B$ for the scale $4J$ of a gap, $T=\Sigma^{1/2}$,
and $l=\lfloor B^{.85}\rfloor$ for the number of ordinary probes.
All matrix inequalities involving coordinate projections allow
zero-dimensional spaces.

Here are simultaneous choices of constants. Their sizes are only
used to simplify the separation of powers.
\[
\begin{array}{c|c|l}
 a_0&10^{-5}& \text{cutoff for singular values of }T\\
 \kappa&10^{-13}& \text{metric regularization exponent}\\
 c_*&10^{-17}& \text{cutoff on the scale } B/\log d\\
 s_*&0.0002&\text{length of an interval in units of potential increase}\\
 h_*&0.003&\text{precision of the low dimensional observations}
\end{array}
\]
We work here with $B<c_*\log d$, so in particular
$e^{-3B}\gg d^{-\kappa/4}$.
Use $a=a_0$ in the decomposition of $T$,
$\varepsilon=d^{-\kappa}$ in \cref{met-mixed}, and
$\alpha=100/\varepsilon$. Hence
$\|W\|_{\rm op},\|W^{-1}\|_{\rm op}\le d^\kappa$
for large $d$. In this section $S_i=T h_i$ denotes the Gaussian
approximation to a raw score. Levels at gap endpoints are denoted
by $S_t$ with the time as subscript. We take coupling and raw
comparison errors at most $d^{-100}$ for the small scales.

Use the two parity classes and the short set $\mathcal B_0$ of
Section~\ref{contact-geometry}. Work on each chain of completed pairs
at the true vertex, with the levels $S_a,S_b,S_c+H$ in that order.
All starts, including incomplete trials, retain their prescribed tests.
The choices below have no effect on the learner or the record process.

\subsubsection{Fixing the metric for several pairs}

Use the auxiliary projection with Gaussian input $Eg$ in
\cref{met-low}. Its total decrease is at most $r\le d^{2a_0}$.
Break the chain into consecutive intervals on each of which the
total decrease, from the first lower level through the final upper
level, is at most $d^{-0.04}$. One may omit each pair that would
first exceed the threshold and restart after it. An intervening
drop by itself can also cause a restart. Disjointness gives at
most $C(1+r d^{0.04})$ intervals and omissions.

Here is how to obtain a reference cone known at the probes.
At $a$, take a passing early low-dimensional anchor $w_{00}$
as in the raw tests, so with $C_0=C_{S_a}(w_{00})$ we have
$b_{C_0}\cdot S_{00}\le0$.
Use the calculation below only when the tests at this anchor
pass. Otherwise the pair may be lost. In each interval start
the reference at the first short pair with such a passing anchor,
omitting this pair itself. The index and choice of anchor will
be included in the finite instructions below. Short pairs before
that reference are either already discarded or fail the
early tests. We use $L=L_{C_0}$ from this one reference for the
rest of the interval.

We verify the accuracy without imposing a sign test at an
unknown vertex. Locally write $p_0=\Pi_{C_0}Eg$,
$p_-=\Pi_{C_{S_a}(x)}Eg$, and $p_+$ for the projection at
the upper level. At the reference pair $\|p_--p_+\|_2\le d^{-.02}$.
Use $s=s_{00}$, $v=v_{00}$ and $Y=Y_{00}$.
For each $g$ set
\[
   A_g=(p_0-Eg)\cdot Y\ge0,\quad U_g=p_-\cdot v,\quad
   D_g=\|p_0-p_-\|.
\]
The two residuals have representations by old chords,
by polarity as in \cref{aux:vertex}. Their coefficient sums times $s$
are bounded by $C(A_g+D_g)/H$ at the two vertices.
Transporting both residuals and adding the projection
inequalities as in \cref{aux:vertex} gives
\[
   D_g^2\le (C/H)(A_g+D_g)(|U_g|+D_g),\qquad
   D_g\le(C/\sqrt H)(A_g+|U_g|).
\]
Since $p_+\cdot v\ge0$,
$\E_g(U_g)_-\le C d^{-.02}$. The sign test and the score
approximation imply
$\E_g(A_g+U_g)\le C\E_g D_g+Cd^{-90}$.
By absorption $\E_g D_g\le C d^{-.02}$.
The interpolation inequality
$\|D_g\|_2\le\|D_g\|_1^{1/3}\|D_g\|_4^{2/3}$
and $D_g\le2\|g\|$ give
$\|D_g\|_2\le C(d^{-.02} (1+r))^{1/3}\le d^{-.0065}$
for sufficiently large $d$.
The remaining true cones in this interval are nested between the
first lower and last upper cones. Their $L^2$ projection distances
from the true cone at the reference therefore do not exceed
$d^{-.02}$. Bessel's inequality for the constant and linear functions
of $g$ now bounds the combined errors of $b$ and $L$ by
$\sqrt2(d^{-.0065}+d^{-.02})\le d^{-.0064}$, even though the
observed reference cone need not be nested with the true cones.
Thus the hypotheses of \cref{met-low} hold with $\zeta=d^{-.0064}$.

Use $b_{C_0}$ in the scalar tests of \cref{met-low}. At a later
pair this vector is known at the start. Take the negative test from
the ordinary batch, after allowed deletions, and use the upper test
with multiplier $\log d$ on all specified rows including the early
and final anchors. The upper tests alone cost $o(d^{-10})$ per start
for each prescribed choice. For the negative test we use the
$Ce^{-cl}$ bound of \cref{paired-raw} at the batch scale.
For large $d$ the raw error in \eqref{pr-margin} and the coupling
error in \eqref{pr-truncate} can each be taken at most $d^{-101}$
on the short scales, by the minimum lag and the truncation estimate
below. Their sum is then at most $d^{-100}$. Thus in \cref{met-low}
we take $K$ fixed, $m=\log d$ and $\eta=d^{-100}$.
The right side of \eqref{met-obs} is
$O(d^{-.0032}\sqrt{\log d})\le d^{-h_*}$. Thus on the retained
probes and endpoints, writing $V_i$ for the normalized chord,
\begin{equation}
        \|D^\top Y_i\|+\|L^\top V_i\|\le d^{-h_*}.       \label{app-observe}
\end{equation}
The lower cone for this use of the lemma is the one at $S_a$,
even when the chosen gap starts at $b$. All tests can be
prepared for both possibilities. The upper tests at a later
start, for example at $c$, use the same reference as at $a$.
The resulting bounds \eqref{met-fit} include the end anchors.
For clarity, the negative row can always be taken in the batch
after arbitrary allowed deletions, by the scalar estimates of
Section~\ref{paired-raw}. The upper tests at $a$ are performed
for the prescribed reference at that start, even if the batch
eventually used starts at $b$. At $c$ they are performed for
the preceding pair. This needs no selection using future
knowledge in any of the Gaussian probability estimates.

\subsubsection{Controlling the change of the weighted projections}

Use $\mathcal P_W$ in each metric interval. By \eqref{metric-cost} the
total increase is $O(d)$, since $r\le d^{2a_0}$, $\chi\le d^\kappa$
and there are at most $C(1+r d^{.04})$ intervals. Make the comparison
with the identity metric only at the ends of these intervals.
Subdivide each at increases $d^{s_*}$ of $\mathcal P_W$, discarding
a threshold-crossing pair when necessary. There are at most
$Cd^{1-s_*}$ subintervals and such discards. In each subinterval use
$D=E-L$ and the center from Section~\ref{mask-epochs}, denoted here
by $c_{\rm m}$ to distinguish it from the last time of a pair.
The total increase of $\mathcal P_{W,c_{\rm m}}$ within the subintervals
is still $O(d)$, since only the right endpoint costs an extra
$\alpha d^{-20}/2$ per subinterval. By \eqref{center-bound},
$\|D^\top\mu_x-c_{\rm m}\|\le d^{s_*}$ throughout for large $d$.
Thus \eqref{wv-second} holds with $\epsilon_0=d^{-h_*}$ by
\eqref{app-observe}. For fixed small $t_0>0$ discard pairs with
increase greater than $t_0^2/2$. This costs $O(d)$ and gives
\eqref{wv-change} by \eqref{wv-charge}. These partitions and discards
are pathwise. The geometric sets in Section~\ref{contact-geometry}
continue across all interval boundaries.

Use the weighted anchor $w=w_0$ of lag $s_0^2$ at $u$,
where $u$ starts the chosen gap. It is selected among the
fixed candidates by the test $\mu_w\cdot S_0\le1$.
For a fixed reference and center label the cone and metric are known
at this anchor. The sign uses the minimizing mean of \eqref{wv-objective}
at $w$. Testing at zero gives
$\|\mu_w\|^2\le d+\alpha\|c_{\rm m}\|^2$, with
$\|c_{\rm m}\|\le2\sqrt d+1$. The score error $d^{-100}$ times
$\|\mu_w\|$ is therefore negligible. The low observations
\eqref{app-observe} and \eqref{met-fit} give \eqref{wv-geometry}.
Apply \cref{aux:vertex} with $s=s_0$ and let
$p_w,p_x,p_+$ be the minimizers at the anchor, at the true lower
vertex and at the upper level, respectively. Write $\sigma=\sigma_w$.
With any prescribed small numerical $\delta_1$, choosing $t_0$
small and then $H$ large gives
\begin{equation}
 \|p_+-p_w\|_{\mathcal H}\le\delta_1,\qquad
 \|s_0\sigma\|_{L^2(G)}\le C/H,\qquad
 |\mu_w\cdot v_0|\le C .                               \label{app-transfer}
\end{equation}
Here $\sigma$ represents the full residual $r_w$ and $G$
is used for integration only. In particular
$\|D^\top\mu_w-c_{\rm m}\|\le2d^{s_*}$ by \eqref{app-transfer}.
Use defaults for unavailable data or if $\dist(w,K^-)<s_0$.
The sign test and the subsequent tests are prepared for every fixed
candidate before using the selected one.

\subsubsection{The directions used for prediction}

At $w$ use the subspace of \eqref{long-thick} with $L_*=\log d$ and
the prescribed $W$. Write $P=P_F$, $Q=I-P$,
$\widehat v=W^{-1}v$ and $\widehat Y=WY$.
The unit sections of the cones containing $p_+$ and $p_w$ belong
to $\mathcal A$. The same holds for each normalized $Y_i$ by
\eqref{pr-margin}, including the witness $Y_c$ when $u=a$.
Thus $\|QWp_z\|\le d^{-23}\|p_z\|$ for $z=w,+$ and
$\|QWY_i\|\le d^{-23}\|Y_i\|$. At the right endpoint the penalized value is at most
$d/2+\alpha d^{-20}/2$. By monotonicity and the centered squared error,
$\|p_+\|_{L^2(G)}\le C\chi\sqrt d$,
and the same bound for $p_w$ follows from \eqref{app-transfer} and
\eqref{met-domination}. Consequently
\begin{align}
 \|QW(p_+-\mu_w)\|_{L^2(G)}&\le d^{-20},                 \label{app-thinp}\\
 \|Q\widehat Y_i\|&\le d^{-20}.                          \label{app-thiny}
\end{align}

\subsubsection{A small residual and a nonzero diffuse score}

For the second gap add the old chord
$z_a=\delta_2(x-w_a)/s_a$ with $\delta_2>0$ a sufficiently
small fixed number, where $w_a$ is an accepted early anchor
at $a$ and $s_a$ is the square root of its lag. Use $z_a=0$
for the first gap. Write
\[
 r_* =r_w+\sigma s_0 v_0+z_a,\qquad
 R_0=W(p_w-\mu_w)-G,\qquad
 \phi(y)=\E_G |r_*\cdot y|.
\]
By \eqref{pr-margin} and the residual representation,
\[
   r_*\cdot Y_i\ge Hs_i\sigma/4+z_a\cdot Y_i\ge0 .
\]
In the second gap $z_a\cdot Y_i\ge c\delta_2 e^{-B/2}$
by \eqref{pr-shift}. We also have
$\|W^{-1}z_a\|\le C\delta_2$ by \eqref{met-fit}.
In the first gap the transformed witness
$\widehat Y_c$ has bounded norm and satisfies
$\widehat Y_c\cdot\widehat v_i\ge c e^{-B/2}$
by \eqref{pr-width}, including at the distinguished row.

In the centering operation of Section~\ref{commonbalance}
apply the removal of the two scalar functions $1,\sigma$
to $P R_0$. Precisely, set
$Z=\sigma-\E_G\sigma$, $D_Z=Z/\E_G|Z|$ with the zero convention,
$u_Z=\E_G[P R_0\operatorname{sign}Z]$ and
$R^\circ=P R_0-D_Zu_Z$. Write
$\psi(y)=\E_G|R^\circ\cdot y|$.
By the projection formula preceding \eqref{wv-cov}, the centered map
$R_0$ is $2$-Lipschitz. The change of integration law in
Section~\ref{commonbalance} gives
a representation of $\psi$ with second moment matrix at
most $32I$ and support in the range of $P$.
In particular $\psi$ is $C$-Lipschitz. Annihilation of the
constant and the moving coefficient gives, by \eqref{app-thiny},
\begin{equation}
      \psi(\widehat Y_i)\le 4\phi(Y_i)+C d^{-20}.
                                                        \label{app-center}
\end{equation}
Here the operator is applied first to $r_*\cdot Y_i$.
Only the centered part $R_0\cdot Q\widehat Y_i$ needs
to be discarded. Its first absolute moment is at most
$2\|Q\widehat Y_i\|$.

Define the predictable quantity
\[
              A_*=\E_G\|(UT_H)^\top R^\circ\| .
\]
The expectation is unchanged by the reweighting when
$R^\circ$ is divided by the new density.
Apply \cref{aux:weights} with the subspace spanned by the transposes
of the two rows $\mu_w^\top T$ and $u_Z^\top UT_H$ and the leading
$\lfloor c_7 l\rfloor$ right singular vectors of $UT$. These directions
are known at the distinguished prefix. We take $c_7$ sufficiently
small to meet the dimension condition. We obtain
\begin{align}
  \lambda_0&=c_8/\sqrt l,\quad c_9/l\le\lambda_i\le C/l
                 \quad(i\ne0\ \text{retained}),\notag\\
  \|UT\bar h\|&\le C/\sqrt l,\qquad
  \psi(UT_H\bar h)\le C(A_*/\sqrt l+d^{-a_0}) .
                                                        \label{app-weights}
\end{align}
The last estimate uses the sign-vector bound with Gaussian
mean $\sqrt{2/\pi}A_*$ and Lipschitz constant at most
$C d^{-a_0}$. We can further require
$\max_i\|UT_L h_i\|\le d^{-\kappa/3}$
by \eqref{met-U} and Gaussian concentration, including at the
anchor. As usual the exceptional probabilities are at most
$C e^{-c l}$ per possible batch. For the low part the
exceptional probability is even smaller for large $d$.
Use bars for the averages with these weights.

We spell out the resulting inequality. By nonnegativity
$Z_*=r_*\cdot\bar Y+p_+\cdot\bar v\ge0$ pointwise in $G$.
Write $x_1=\|P\bar{\widehat v}\|$ and $x_2=\sum_i\lambda_i\phi(Y_i)$.
To compare the two products we subtract the same mean $\mu_w$
from both terms. In fact, with $d_{\mu_w}=\alpha D(D^\top\mu_w-c_{\rm m})$,
\begin{align*}
 r_w\cdot\bar Y+p_+\cdot\bar v
 &=\mu_w\cdot(\bar Y+\bar v)+d_{\mu_w}\cdot\bar Y\\
 &\quad +R_0\cdot\bar{\widehat Y}
            +W(p_+-\mu_w)\cdot\bar{\widehat v}.
\end{align*}
The term $W(p_+-\mu_w)$ includes the change of mean. By
\eqref{app-thinp}, \eqref{app-thiny} and \eqref{wv-cov}, up to
$O(d^{-20})$ in $L^1(G)$ the last two products sum to
\[
 G\cdot P\bar{\widehat v}
 +R_0\cdot P(\bar{\widehat Y}+\bar{\widehat v})
 +[W(p_+-p_w)]\cdot P\bar{\widehat v}.
\]
Indeed these terms sum to $R_0\cdot P\bar{\widehat Y}
+[W(p_+-\mu_w)]\cdot P\bar{\widehat v}$.
The last term in the display has $L^1$ norm at most $\delta_1 x_1$
directly by \eqref{met-domination} and \eqref{app-transfer}.
For the middle term use \eqref{met-fit}, the small low-score norm,
the canceled $u_Z$ row and \eqref{app-weights}. Its $L^1$ norm is
at most $C(A_*/\sqrt l+d^{-\kappa/3})$.
The remaining mean term $\mu_w\cdot(\bar Y+\bar v)$ is negligible by
cancellation of $\mu_w\cdot\bar S$ and the raw score error. The derivative
of the mean penalty on $\bar Y$ costs at most $2\alpha d^{s_*-h_*}$.

For the transport term use
$\bar{\widehat Y}=PUT\bar h-P\bar{\widehat v}+O(d^{-20}+d^{-h_*}\varepsilon^{-3/2})$
by \eqref{met-fit} and \eqref{app-thiny}. Thus the contribution of
$\sigma s_0 v_0$ is at most
$Cs_0\E_G\sigma(x_1+1/\sqrt l+d^{-h_*}\varepsilon^{-3/2})$.
When $u=b$, also cancel the predictable row
$[W^{-1}(w_0-w_a)]^\top P UT$ in the choice of weights.
In $W^{-1}z_a$ the part $\delta_2 W^{-1}(w_0-w_a)/s_a$ has norm
$O(\delta_2)$ by the two anchor estimates and $s_0/s_a\le c_1^{-1}e^{-J_0/2}\le1$ and now has zero product
with $PUT\bar h$. Only $\delta_2(s_0/s_a)W^{-1}v_0$ contributes
a term of order $\delta_2(s_0/s_a)/\sqrt l$ in addition to
$O(\delta_2 x_1+d^{-\kappa/3})$. The distinguished weight and
\eqref{pr-margin} give
\[
 x_2\ge\frac{cH}{\sqrt l}
 \left(s_0\E_G\sigma+\mathbf1_{\{u=b\}}\delta_2 s_0/s_a\right).
\]
Hence the two terms containing $1/\sqrt l$ from these corrections
cost at most $Cx_2/H$.

Combining the estimates, we have bounded
$\E_G|Z_*-G\cdot P\bar{\widehat v}|$ by
\[
  C(A_*/\sqrt l+d^{-\kappa/3})+
  C(\delta_1+\delta_2+1/H)x_1+(C/H)x_2 .
\]
Here $C$ is fixed before the small tolerances and $H$.
Since $Z_*\ge0$ and $\E_G Z_*\ge x_2$, this same quantity
dominates both $x_1/\sqrt{2\pi}$ and $x_2$.
Taking the tolerances small enough yields
\begin{equation}
          x_1+x_2\le C(A_*/\sqrt l+d^{-\kappa/3}).       \label{app-small}
\end{equation}
In the first gap use the witness $\widehat Y_c$ and
\eqref{app-thiny} to obtain $x_1\ge c e^{-B/2}$.
In the second use the added term to get
$x_2\ge c\delta_2 e^{-B/2}$. Thus for large $d$
$A_*\ge d^{-\kappa/5}$, since $B<c_*\log d$. By \eqref{app-center} and
the lower weight bound, making $J_0$ large ensures that
at least half the ordinary probes have
\begin{equation}
       \psi(\widehat Y_i)\le A_*/1000 .                \label{app-fit}
\end{equation}
The ratio $d^{-\kappa/3}/A_*$ tends to zero uniformly in
these scales. No logarithm of the dimension has been charged
for the number of short scales.

\subsubsection{A single prediction on a short interval}

Use the same predictor \eqref{score-predictor} as for long intervals.
For fixed $r,k$ declare a pass if $A_*\ge d^{-\kappa/5}$ and at least
one ordinary row satisfies
\begin{equation}
          \psi(UT_Hh_i-z_{i,k}(r))\le A_*/100 .           \label{short-pred}
\end{equation}
For each such row all the parameters are known at its prefix. The
truncated score $h_i$ is conditionally standard Gaussian there.
By symmetry and convexity of the seminorm,
\[
 \E\psi(UT_Hh_i-z_{i,k}(r))\ge\E\psi(UT_Hh_i)
                                =\sqrt{2/\pi}\, A_* ,
\]
where the expectations are conditional at this prefix. By \eqref{met-U}
and the bounded second moment representation of $\psi$, the Lipschitz
constant in $h_i$ is at most $C d^{-a_0}$. Gaussian concentration gives
an upper bound $\exp(-c A_*^2 d^{2a_0})$ for this row. The tower
property and a union over the $l$ ordinary rows give a bound
$\exp(-2d^{a_0})$ for passage at the distinguished prefix, since
$2a_0-2\kappa/5>a_0$. Taking $v=d^{a_0}$ in \eqref{passing-mass}
bounds the exceptional probability, including all candidate levels,
by $\exp(-c d^{a_0})$.

On a retained comparison the true label is in range and
$\|x_u^*-w\|\le R'$ by \eqref{app-contact}. Since $\sqrt{N_u}/s_i\le e^B$,
\eqref{score-error} is at most $d^{-36}$ for all the relevant rows.
Also $\|\widehat Y_i+\widehat v_i-UT_Hh_i\|\le C d^{-\kappa/3}$
by \eqref{met-fit} and the low-score bound. As $\psi$ is supported
on $F$ and is $C$-Lipschitz, \eqref{app-fit} implies
\eqref{short-pred} for every direction in the affine image with
$k=k_u$. By \eqref{charge-mass}, outside the exceptional test each
such comparison costs at least $c d^{a_0}$ in $\Lambda(\mathcal B_0)$.
The short-scale budget and delay bound of Section~\ref{contact-geometry}
therefore account for at most
\begin{equation}
      C d^{1-a_0}(1+\log d)^2=o(d)                       \label{short-success}
\end{equation}
such comparisons, including any end omissions. The geometric test uses
the metric at the original anchor, even when the contact is activated
in a different metric interval.

To see the two counts together, let $n_{\rm s}$ and $n_B$ count the
short and long comparisons, respectively, to which
\eqref{charge-mass} applies, within one parity class. Divide the short
charges by their overlap bound $C(1+\log d)$, and the long charges
by their constant overlap bound. Multiplying by the weights in
\eqref{common-potential} and summing gives
\[
 \frac{d^{a_0}}{(1+\log d)^2}\,n_{\rm s}
       +\sum_{B\ {\rm long}}B^{3/20} n_B
 \le C(\mathcal V_{\rm final}-\mathcal V_{\rm initial})\le C'd .
\]
Here $3/20=51/40-9/8$. The two statistical tests thus use the same
geometric estimate, with their different success probabilities entering
only through the choice of $v$ in \eqref{passing-mass}.

\subsubsection{Uniformity over the choices depending on the path}
Index starts in chronological order before making any selection.
Each metric interval uses as instructions its initial and final
indices, the reference pair and which one of its fixed early
anchors was used. Once this anchor is observed, $L$ and the
metric are known with no discretization in ambient dimension.
The subinterval instructions specify the center label in the
coefficient space. All lists can be specified
on the entire prospective start list, giving default inputs
on inconsistent prescriptions. Tests at the second gap start
can use the first start and the set of directions already known
there. A witness test at $c$ for its preceding pair uses
the instructions for that pair. The parity and the positions
within pairs are known when needed, independently of later
designation. If two positions coincide at a window boundary,
retain their order in the start list.

The two interval counts and $r\log d=O(d^{s_*/2})$ meet
\eqref{mask-code}. For each fixed instruction impose the following failure
tests at the indicated starts, with arbitrary fixed defaults
whenever required prefix data are missing.
\begin{enumerate}
\item At $a$ test the early sign for the low-dimensional
reference and the scalar upper bounds for the previously
prescribed reference, when applicable.
\item At each potential $u$ test the weighted anchor group,
using the known lower level and prescribed center. For each possible
anchor test the reference signs, the weights in \eqref{app-weights},
the small low-score norm and the passing fraction in
\eqref{passing-mass} for \eqref{short-pred}. Perform these tests
at every prospective short scale, irrespective of the eventual
completion or designation.
\item At $c$ test the scalar upper bounds for the witness,
using the prescribed previous reference and all relevant
earlier weighted candidates.
\end{enumerate}
No scalar test requires the actual terminal cone. At each
prefix the vectors for that test are determined, and summing
over candidate indices incurs a constant factor. The shared
early sign estimates are applied once per group. Batch failure
bounds $Ce^{-c l}$ sum over dyadic scales. The passing-fraction
bounds also sum to $o(1)$ over the short scales and fixed choices. Thus
the union of the indicated failures at one start satisfies
the conditional probability bound in \eqref{mask-fail}.
Use the Gaussian array truncated at $N_t d^{-5000}$ at the
respective start, rounding as in \eqref{pr-truncate}. For
short scales take the grid through the last potential dyadic
short scale. At an additional witness use its own fixed list.
The scores for a later test are always coupled at their
respective block ends, never using a coupling that reveals
a future Gaussian at an earlier test. The independent artificial
last block and the shared early sign tests have the properties
in Section~\ref{paired-raw}. Only the fraction computed with the old
set of directions and the truncated scores enters the prediction
test. For a prescribed label all these tests
are therefore measurable by the delay. The estimates comparing
the coupled Gaussian and proxy quantities to the actual
endpoint, as well as the raw estimates and elementary
record tests, do not involve the instructions. Section~\ref{hp-short} controls these separately, using \eqref{mask-tail} for the delayed tests. In particular no test involving the unknown vertex is included in the conditional Bernoulli argument.

\paragraph{Order of the constants.}
Choose
a target small skip coefficient in advance, then the slope
threshold $z$. Fix the error probabilities for the counts, the
required fractions and the early group sizes, and then the band
ratios and the raw bounds. Fix the transfer tolerances and $H$
sufficiently large for all the strict inequalities, with the
tolerances small where required. Increase $J_0$ for the batch
bounds. The outer spacing $h$ is chosen last. Lower thresholds
on $d$ are allowed to depend on all these numerical choices.

\section{The terminal risk with exponential confidence}\label{rev-g}
\subsection{An exponential tail with linear dimension cost}\label{hp-start}

We prove \cref{aux:diagonal}. Let $X_i=W_i/(\eta G)$,
$x=X_n$, $f(v)=\Delta_\mu(\eta Gv)/(\eta G^2)$ and
$A=D/(\eta G\sqrt n)$, where we may take $D=\|W_0-w^\star\|$.
The normalized iterates satisfy \eqref{normalized-step}. Write
$T=\prox_f$ for the population proximal map in this opening reduction,
$q_i=T^{n-i}X_i$ and $V_i=f(q_i)$. We need, for sufficiently large
$d$ and $A^2\le d$,
\begin{equation}
             \PP\{f(x)>C_0 d\}\le C_1 e^{-c_1 d}.
                                                        \label{hp-diag}
\end{equation}
Here $c_1,C_0,C_1$ are numerical, independent of $n$.
Appendix~\ref{app:main-proof} gives the embedding argument and the complementary estimate
\begin{equation}
       \PP\{f(x)>C(A^2+1+\log n+p)\}\le e^{-p}          \label{hp-horizon}
\end{equation}
for $p\ge1$, by \eqref{general-tail}.

The proof has three steps. First we bound skipped levels and failed
tests on the realized path, allowing for overlapping observations.
Next we count completed comparisons using those bounds. Finally,
\cref{hp-end} bounds the largest forecast up to the cutoff and
controls the last suffix by \eqref{popsufvar}. Call a conclusion
valid with exponential confidence if
its failure probability is at most $C e^{-cd}$ for some numerical
$c>0$. This allows a polynomial number of bounds with common
constants. Use the record protocol of Section~\ref{sweep-protocol}
with $m=d+1$, inner spacing $H$, outer spacing $h$ a multiple of
$H$, cap $L=H\lfloor m^4/H\rfloor$, and $k=\lceil\exp(10^{50}C_d d)\rceil$.
Here $C_d$ is a numerical bound on the logarithmic length of each
outer window divided by $d$. Set $N_0=\max\{1,\lfloor n/(1+A)^8\rfloor\}$.
If $N_0<k$, then $\log n=O(d)$ and \eqref{hp-horizon}
already gives \eqref{hp-diag}. Otherwise all tested starts have
lag at least $\exp(10^{49}C_d d)$ and the deterministic cap
allows at most $C m^4$ of them, irrespective of $n$.
In particular the number of openings along any one path is
polynomial in $d$ even if $n$ is arbitrarily large.
No union bound over all deterministic sample times will be used.

\subsubsection{Counting failures revealed after a delay}\label{hp-count}
Let $N_{\rm st}$ count prospective inner starts, including an
endpoint in the start list even if it has no subsequent trial.
A common endpoint of two pairs is included once. Thus
$N_{\rm st}\le M+P$, using the number $M$ of outer openings
and the number $P$ of completed gaps.
The same arguments apply to sublists selected by rules known at
their starts. A test at a start is specified before designating
a gap as the longer member of a pair. It may be read later.
Any extra instruction $\pi$ from Section~\ref{mask-epochs}
is prescribed in advance for the probability calculation.
In particular, with the choices of Section~\ref{short-app},
$\log|\mathcal P|=o(d)$. For clarity, $P_{\rm gaps}$ always
denotes the number of completed gaps even where $P$ locally
denotes a projection.

We apply \cref{hp-mgf}. Its inputs are a bound $q$ on the conditional
failure probability at each opening for each prescribed instruction,
and a bound $L_0$ on the number of subsequent openings needed to
observe the failure indicator. Its simultaneous conclusion is essential
because the reference anchor and the penalty center can be selected
using the actual path.

In our application take $\mathcal G_i$ immediately before the new lag
seeds at the $i$th start, padding missing starts by the terminal history.
In a tie, reveal block Gaussians ending now and independent artificial
endings scheduled for this time before drawing new seeds. Thus all
completed tests are available and the future observations remain fresh.

For later use we spell out three consequences. In each case the
total count is at most $\epsilon N_{\rm st}+C_\epsilon d$
with exponential confidence, for a prescribed small $\epsilon>0$.
\begin{enumerate}
\item With $L_0=O(1)$ it suffices to take $q$ a sufficiently small
constant and use $\lambda=1,v=d$.
\item With $L_0=O(1+\log d)$ it suffices that $q\le d^{-\gamma}$
for any fixed $\gamma>0$. Use $\lambda=(\gamma/2)\log d$,
$v=d$. Thus the logarithmic delay costs only a constant in
front of $d$. This case covers the exceptional passing fraction
in \eqref{passing-mass} for the short-interval test \eqref{short-pred}.
\item Suppose tests are indexed by $j\ge1$, with delay at most
$C(1+j)$ starts and probability at most $q_0 C e^{-c j^2}$.
Group $2^a\le j<2^{a+1}$ into a single union at each start.
Its probability is at most $q_0 C' e^{-c'4^a}$ and the delay
is at most $C'2^a$. Use
$\lambda=c'4^a/2$ and $v=d+a+1$ in \eqref{hp-mgf-bd}.
We count starts with at least one such failure. Each dyadic
group contributes at most one charge per start.
The contributions to the coefficient of $N_{\rm st}$ sum to
$O(q_0)$, and the additive terms sum to at most
$C\sum_{a\ge0}2^{-a}(d+a+1)\le C'd$.
Choose $q_0$ small. Faster tails, including $C\exp(-c e^{cj})$,
also suffice if the prefactor can be taken small.
\end{enumerate}
The constants in these consequences are allowed to depend on
the fixed tolerances, independently of the outer spacing $h$.
If a test is charged only when a prefix of length $J$ in
logarithmic lag contains no subsequent start, an observation at
logarithmic distance $J+j$ then has delay at most $C(1+j)$
starts. Indeed when a start occurs too early the charge is
already zero. Otherwise apply the two-start separation in \cref{mask-epochs} from the end of the prefix. With a fixed
prefix length the same bound holds without the proviso.

We also use the version for nonnegative costs $Y_i$ observed
by the next start. If $\E_i e^{aY_i}\le C$ for some fixed $a>0$,
iteration with the factors $e^{aY_i}/C$ gives
\begin{equation}
                 \sum_i Y_i\le C'(N_{\rm st}+d)
                                                        \label{hp-cost}
\end{equation}
except with probability $e^{-d}$. The proof uses the same padding
by unit factors, and works with the outer opening count in place
of $N_{\rm st}$.

\subsection{High slopes and raw sample comparisons}
\subsubsection{An exponential bound for skipped levels}\label{hp-slopes}

We use the conditional form of \cref{slope2}. Throughout this
subsection one can take any integer $m\ge\max\{d+1,A+1\}$,
$k_*\ge C_*m^{60}$, $N_0=\max\{1,\lfloor n/(1+A)^8\rfloor\}$
and $L\le m^4$. Indeed the slope lemma applies after embedding the
problem isometrically into dimension $m-1$ (extend the feasible set
by zero coordinates). The entry estimate is unchanged, also in the
conditional version of the lemma. We assume $N_0\ge k_*$.

\begin{lemma}[Large slopes on a grid]\label{hp-grid}
Let $X_i$ be an adapted trajectory satisfying \eqref{normalized-step}
for i.i.d.\ convex one-Lipschitz losses of finite mean $f$ on a closed
convex domain in $\R^d$, with minimum zero at $w_*$. Assume
$\|X_0-w_*\|\le A\sqrt n$ and put $T=\prox_f$,
$V_i=f(T^{n-i}X_i)$, $\sigma_i=\sqrt{n-i}\,s_f(T^{\lfloor(n-i)/2\rfloor}X_i)$,
where $s_f$ is the least constrained subgradient norm.
Take $m\ge\max(d+1,A+1)$ an integer, $0<L\le m^4$ and
$N_0=\max\{1,\lfloor n/(1+A)^8\rfloor\}\ge k_*\ge C_*m^{60}$.
For every $0<\varepsilon<1$ there exist $z_\varepsilon,C_\varepsilon$
with the following property.
Fix a grid spacing $t\ge4$ and $z\ge z_\varepsilon$. On the interval
$I=[n-N_0,n-k_*]$ put
\[
 R_i=\min\{L,\max_{n-N_0\le v\le i}V_v\},\qquad
 \tau_j=\inf\{i\in I:V_i\ge jt\},\qquad 1\le j\le\lfloor L/t\rfloor .
\]
Use $\inf\varnothing=+\infty$. Count a level as bad if $\tau_j$
is finite, $V_{\tau_j}\le jt+2$ and $\sigma_{\tau_j}>z$.
For every $p\ge1$, except on a set of probability at most $e^{-p}$,
simultaneously at every $i\in I$,
\begin{equation}
 t\,\#\{j:\tau_j\le i,\ j\text{ bad}\}
       \le \varepsilon R_i+C_\varepsilon t p .       \label{hp-grid-bound}
\end{equation}
In particular the choice of $z_\varepsilon$ is independent of $t$.
\end{lemma}

\begin{proof}
For any stopping time $s$ in $I$ let $N=n-s$ and put
\[
  \nu_s=\left\lfloor\frac{N}{(4(1+\sigma_s))^8}\right\rfloor,
  \qquad \theta_s=n-\max\{\nu_s,k_*\},\qquad
  \omega_s=\max_{s\le i\le \theta_s}|V_i-V_s|.
\]
The endpoint $\theta_s$ is known at $s$. For a numerical $C_0$ and a small
numerical $a>0$,
\begin{equation}
   Z_s=(\omega_s-C_0(1+\sigma_s^2))_+,
       \qquad \E_s e^{a Z_s}\le C .                    \label{hp-burn}
\end{equation}
Indeed $\log(N/(n-\theta_s))\le\log 2+8\log(4(1+\sigma_s))$,
including when $\nu_s=0$. \Cref{aux:variation}\ gives for every $q\ge2$
a conditional $L^q$ bound $C(1+\sigma_s^2+q)$ for $\omega_s$, using
$\sigma_s\sqrt q\le(\sigma_s^2+q)/2$. Markov's inequality at
$e$ times this bound and integration give \eqref{hp-burn}.

For any fixed grid index $j$, conditionally at $s$, we also have
\begin{equation}
 \E_s\left[\mathbf{1}_{\{j\text{ bad},\ \theta_s<\tau_j<\infty\}}
            e^{a\sigma_{\tau_j}^2}\right]\le C e^{-c z^2}
                                                        \label{hp-reset}
\end{equation}
after decreasing $a$. Here and below a term restricted to a finite
crossing is zero if the crossing is absent. If $\nu_s\le k_*$ the
event is empty. Otherwise $\nu_s\le N/2$ and
$(2\nu_s/N)^\beta\sigma_s\le C$ since $8\beta>1$. By \cref{aux:suffix}\ the conditional entry estimate for \cref{slope2} holds
at lag $\nu_s$. For $y\ge z$, the probability conditional at $s$ of any
visit to $[jt,jt+2]$ with slope at least $y$ between $n-\nu_s$ and
$n-k_*$ is therefore at most $Ce^{-cy^2}$. Integrating this bound
gives \eqref{hp-reset}. The unconditional counterpart for the first
crossing, without a lower restriction $\theta_s<\tau_j$, follows from the
original slope lemma.

Fix $1\le j_1<\cdots<j_r\le\lfloor L/t\rfloor$, and abbreviate
$s_l=\tau_{j_l}$. Let $E_l$ denote the event that the first $l$
indices are bad and $s_{i+1}>\theta_{s_i}$ for $1\le i<l$, with $E_0$
the sure event. Two separate iterations of conditional expectation give
\begin{align}
 \E\left[\mathbf{1}_{E_r}\exp\left(a\sum_{l=1}^r\sigma_{s_l}^2\right)\right]
     &\le (Ce^{-c z^2})^r,\nonumber\\
 \E\left[\mathbf{1}_{E_r}\exp\left(a\sum_{l=1}^r Z_{s_l}\right)\right]
     &\le C^r .                                          \label{hp-two-products}
\end{align}
For the first, condition at $s_{r-1}$ on $E_{r-1}$ and apply
\eqref{hp-reset}, iterating down to the first index. For the second,
condition at $s_r$. On $E_r$ all earlier $Z_{s_l}$ are known there,
since their intervals have ended. Apply \eqref{hp-burn}, drop the
last crossing and separation restrictions, and iterate. Formally $E_r$
is measurable at $s_r$ because crossing times are nondecreasing, and
the earlier variables multiplied by $\mathbf{1}_{E_r}$ can be read from
the history there. This uses no conditional independence across
intervals. In particular, no estimate conditional on the path up to
$\theta_s$ is needed in \eqref{hp-reset}.

A crossing at $s_l$ with $V_{s_l}\le j_l t+2$ can be followed through
$\theta_{s_l}$ by crossings of at most $(2+\omega_{s_l})/t$ higher grid levels.
Thus a bound for the size of this group, including its first crossing,
is $W_{s_l}=1+(2+\omega_{s_l})/t$. Since $t\ge4$,
$W_s\le C_1(1+\sigma_s^2+Z_s)$, with numerical $C_1$.
By Cauchy--Schwarz and \eqref{hp-two-products}, for fixed numerical
$\lambda>0$ sufficiently small,
\begin{equation}
 \E\left[\mathbf{1}_{E_r}\exp\left(\lambda\sum_{l=1}^r W_{s_l}\right)\right]
        \le (C_2 e^{-c_2 z^2})^r.                      \label{hp-clusters}
\end{equation}

Let $B_q$ be the number of bad indices among $1,\ldots,q$. Group them
greedily in order, starting with the first bad index and including all
subsequent bad indices through its endpoint $\theta_s$, then repeating with
the first uncovered bad index. The selected initial indices form one
of the lists in \eqref{hp-clusters}, and $B_q$ is at most the sum of
its $W_s$. Summing over all lists from $1,\ldots,q$, including the
empty list, gives
\[
       \E e^{\lambda B_q}\le(1+C_2e^{-c_2 z^2})^q .
\]
Choose $z_\varepsilon$ so $C_2e^{-c_2 z_\varepsilon^2}
\le\lambda\varepsilon/2$. Then
\[
 \PP\{\exists q\ge1:\ B_q>\varepsilon q+C_\varepsilon p\}
   \le e^{-\lambda C_\varepsilon p}
        \sum_{q\ge1} e^{-\lambda\varepsilon q/2}\le e^{-p}
\]
for $C_\varepsilon$ sufficiently large, where $q$ ranges over grid
prefixes in the event. Use $q=\lfloor R_i/t\rfloor$ and $B_0=0$.
\end{proof}

In the outer and inner record rules, every skipped target is a first
crossing on its grid, with overshoot at most two. Indeed each target
is above the running record when the search for it starts, also when
one advances by $H$ after an inner skip. No grid level is skipped
twice on the same grid. Apply \cref{hp-grid} at spacings $h,H$
with $\varepsilon/2$ and $p+\log 2$. As all visits used by the rules
are through $T_*\le n-k_*$, this gives, for $h\ge H$,
\begin{equation}
     hJ_{\rm out}+H J_{\rm in}
       \le\varepsilon U+C_\varepsilon h p
       \qquad\text{except with probability at most }e^{-p}.
                                                         \label{hp-skip}
\end{equation}
The bound also holds if the rules are terminated earlier and $U$
is the corresponding capped record. The slope threshold can be fixed
before choosing either spacing.

In particular, for the padded dimension $d$ with $A^2\le d$,
take $m=d+1$ and $p=d$. The cost on the right of
\eqref{hp-skip} is then $\varepsilon U+C_\varepsilon h d$
with exceptional probability at most $e^{-d}$.

\subsubsection{Local certificates for ordinary sample estimates}
\label{hp-raw}

The next lemma supplies the sample comparisons for both uses of the
geometry. Recall that $x=X_n$ and that the forecast at time $t$ is
$V_t=f((\prox_f)^{n-t}X_t)$. We use $\xi_i=\E a-a(Z_i)$ from a fixed
unit sample support at a population minimizer with nonnegative mean
pairing. The deterministic inequalities required of each point are
\eqref{pr-floor}--\eqref{pr-batch}.

\begin{prooflemma}[Counts for the sample comparisons]\label{aux:raw}
Let $X_t$ be adapted and satisfy \eqref{normalized-step} for i.i.d.\
convex one-Lipschitz losses on a closed convex domain in $\R^d$ with
finite population risk $f$ of minimum zero and
$\|X_0-w_*\|\le\sqrt{nd}$ for some minimizer $w_*$. Use the record
rule of \cref{sweep-protocol,gap-pair}, with outer spacing $h$, inner
spacing $H$, and the independent lag choices of \cref{paired-raw}.
Write $M$ for the number of outer windows $[s,b_s]$, $P$ for the
number of completed inner gaps and $P_{\rm raw}$ for the number of
pairs failing the following requirements. At the three starts of
a pair require \eqref{pr-floor} and \eqref{pr-anchor}--\eqref{pr-margin}
on the fixed lists. At the start of its longer gap also require
\eqref{pr-margin}, the norm bounds of \eqref{pr-anchor}, and
\eqref{pr-batch} on all but a prescribed small fraction of its batch.
For any fixed $\epsilon>0$, with the constants chosen in the order
specified at the end of \cref{short-app}, outside probability $Ce^{-cd}$,
\begin{align*}
 \#\{s:\max_{s\le i\le b_s}|V_i-V_s|\le h/16\}&\le C d,\\
 P_{\rm raw}&\le C_\epsilon d+\epsilon(M+P).
\end{align*}
Here $C_\epsilon$ in the second bound is independent of $h$.
\end{prooflemma}

\noindent
We first prove a bound for one collection of bands. We then apply it
to whole windows and to inner gaps, with different observation delays.
Throughout this proof $m=d+1$, $A^2\le d$ and $d$ is sufficiently large.
Use the cutoff and the spacing of
Section~\ref{sweep-protocol}. In particular at every relevant start
$t$ we have
\[
 N_t\ge\exp(10^{49}C_d d),\quad \sigma_t\le z,\quad
 S_t=V_t\le m^4.
\]
There are $O(m^4)$ starts, since their record levels increase
by at least $H$ within a window and by at least $h$ at the
transition to a new window. We count a shared endpoint only once.
The estimates below are conditional on the history immediately
before drawing the lag seeds. We use $\epsilon>0$ for an arbitrarily
small fixed tolerance.

For an integer lag $j$ write $w=X_{n-j}$,
$s=\sqrt j$, $v=(x-w)/s$, $\mathcal Z_j=\sum_{k=n-j}^{n-1}\xi_{k+1}$
and $\Xi=\mathcal Z_j/s$. For a comparison point $y$ known
by the beginning of this suffix put
\[
 U_k(y)=\ell(X_k,Z_{k+1})-\ell(y,Z_{k+1})-f(X_k)+f(y).
\]
With the prefix through time $k$ fixed, integration over the fresh
sample $Z_{k+1}$ gives mean zero, and $|U_k(y)|\le2\|X_k-y\|$.
Equivalently, for every $m>0$, the variable
$U_k(y)\mathbf{1}_{\{\|X_k-y\|\le m\}}$ is integrable and has
conditional mean zero at time $k$.

\paragraph{A simultaneous empirical test.}
For each raw lag use $y=w$ for the fixed early list.
For a band $[L_i/2,L_i)$ in a batch or outer window use
$a_i=n-L_i$ and $y=y_i=\prox_{L_i f}X_{a_i}$.
When $y\in K_{2m^4}$, require
\begin{equation}
 \left|\sum_{k=n-j}^{n-1}(B_{Z_{k+1}}(y)-B_{Z_{k+1}}(u)
              -\E[B_Z(y)-B_Z(u)])\right|
 \le C j+C m^5\|y-u\|\qquad (u\in K_{2m^4}).
 \label{hp-emp}
\end{equation}
The expectation here integrates a fresh $Z$ with the points held
fixed. Apply \cref{bennett} at $n-j$ given the lag,
with confidence parameter $d$. There are polynomially many
prospective rows in all, including every possible batch at a
start. A union bound, conditioning separately at each indexed
start and each row, gives simultaneous validity except on
probability $Ce^{-cd}$. This is the only empirical test in
this subsection that uses the full suffix without localization.

\paragraph{Estimates over bands.}
We will need a test observable by a specified time $e$. The observation
time can precede the end of the sample even though the proof uses the
whole trajectory.

\begin{prooflemma}[Uniformly sampled lags]\label{aux:bands}
Let $X_0,\ldots,X_n$ be adapted to the observations and independent
initial randomization and satisfy \eqref{normalized-step} for i.i.d.\ convex one-Lipschitz
losses with finite population risk $f$ of minimum zero. Let
$T=\prox_f$, $V_a=f(T^{n-a}X_a)$ and
$\rho_a=\|X_a-\prox_{(n-a)f}X_a\|/\sqrt{n-a}$.
At a stopping time $t<n$ with $N_t=n-t$ assume
$\sqrt{N_t}\,s_f(T^{\lfloor N_t/2\rfloor}X_t)\le z$,
where $s_f$ is the least constrained subgradient norm.
Take centered i.i.d.\ scores $\xi_k=\xi(Z_k)$ of norm at most two
and second moment at most one. Write
$U_k(y)=\ell(X_k,Z_{k+1})-\ell(y,Z_{k+1})-f(X_k)+f(y)$.
Suppose the $b$ band endpoints $L_i$ are even integers known at $t$,
in decreasing order with successive ratios
in $[128,Q_1]$ for a fixed $Q_1$, $L_1\le N_t/2$,
$L_b\ge(d+1)^{20}$. Fix $n-L_b/2\le e\le n$ at $t$. Draw integer
lags $j_i$ independently and uniformly in $[L_i/2,L_i)$ by fresh seeds
independent of the trajectory. Put $a_i=n-L_i$,
$y_i=\prox_{L_i f}X_{a_i}$ and $w_i=X_{n-j_i}$.
For any fixed $0<\alpha<1$, except with probability $Ce^{-cb}$
conditional at $t$ before these draws, all but $\alpha b$ rows satisfy
\begin{align}
 &\rho_{a_i}
 +L_i^{-1/2}\max_{a_i\le k\le e}\|X_k-X_{a_i}\|
 +j_i^{-1/2}\left\|\sum_{k=n-j_i}^{e-1}\xi_{k+1}\right\|
 +j_i^{-1}\left|\sum_{k=n-j_i}^{e-1} U_k(y_i)\right|\le C,
 \notag\\
 & f(w_i)\le V_{a_i}+C.                                      \label{hp-band}
\end{align}
The constants depend only on $\alpha,z,Q_1$. These tests are observable
by time $e$.
\end{prooflemma}
\begin{proof}
By \cref{aux:suffix} the conditional moments of $\rho_{a_1}$ are bounded by
$C_z\sqrt p$. We prove the first line along with the corresponding bound on the unweighted scalar sum from $a_i$ to $n$ and on the motion up to $n$. For these last two tests the seeds need not be drawn.

Condition first on the lag seeds. Set $a_{b+1}=n$ and let $e_l$ denote the tracking error on $[a_l,a_{l+1}]$ divided by $\sqrt{L_l}$. Let $B_l$ be the sum of the norms of the two score sums on this block up to $e$, one starting at $a_l$ and the other at $n-j_l$, divided by $\sqrt{L_l}$. Both $e_l$ and $B_l$ have bounded conditional exponential moments of a small multiple of their squares at $a_l$, by \cref{aux:tracking} and bounded differences since $\tr\Sigma\le1$. For $l<b$, as in \cref{aux:variation},
\[
 \rho_{a_{l+1}}\le\tfrac12\rho_{a_l}+\sqrt{Q_1}e_l.
\]
Indeed by \cref{aux:motion} and residual monotonicity the coefficient of $\rho_{a_l}$ can be taken to be $3\sqrt{L_l L_{l+1}}/(L_l-L_{l+1})\le1/2$.
By \cref{aux:motion}, $R_i=L_i^{-1/2}\max_{a_i\le k\le n}\|X_k-X_{a_i}\|$ is bounded by $\sum_{l\ge i}\sqrt{L_l/L_i}(3\rho_{a_l}+e_l)$. The normalized score norm $S_i$ in \eqref{hp-band} is at most $\sqrt2\sum_{l\ge i}\sqrt{L_l/L_i}B_l$.

Consider on each block $l\ge i$
the centered sample differences between $X_k$ and $y_i$, summed
over $a_l\le k<a_{l+1}$ with weights either $1$ or $\mathbf{1}_{n-j_i\le k<e}$.
Both sums are bounded in absolute value by
\[
 C\sqrt{L_i L_l}\big[1+R_i^2+\rho_{a_i}^2+(l-i)^2+A_l\big]
\]
where $\E[\exp(cA_l)\mid\cF_{a_l}]\le C$ also conditionally on the lag seeds.
Indeed, stop before $\|X_k-y_i\|>r\sqrt{L_i}$ for an integer
$r\ge1$. Conditional Azuma gives threshold
$C r\sqrt{L_iL_l}\sqrt{r+l-i+z}$ at failure cost
$2e^{-r-(l-i)-z}$. Union over $r\ge1$, $1\le i\le l$
and both weights, then take $r=\lceil1+R_i+\rho_{a_i}\rceil$.
The bound follows from $2rs\le r^2+s^2$, taking $A_l$ to be
the least admissible nonnegative $z$ for the stopped tests.
By geometric summation, the sum over $i$ of both absolute suffix
errors divided by $L_i$, together with the sum of the squares of
$R_i,\rho_{a_i},S_i$, is at most $Cb$ outside conditional
probability $Ce^{-cb}$. In fact the total is bounded by a constant
times $b+\rho_{a_1}^2$ plus the sum of the block variables just
shown to have bounded conditional exponential moments. Iterate those
bounds and use the opening hypothesis. Discarding at most $\alpha b$
indices makes each term bounded by $C_\alpha$.

For the second line of \eqref{hp-band}, retain first the rows passing the unweighted tests alone. This selection is independent of the seeds. On each such row,
$|f(y_i)-V_{a_i}|\le C$. To see this, apply proximal descent against $y_i$
and use the support at $y_i$ of norm $\rho_{a_i}/\sqrt{L_i}$
together with \cref{aux:motion}. The same support gives
$f(X_k)\ge V_{a_i}-C$ for $a_i\le k\le n$.
Summing \eqref{normalized-step} against $y_i$, using the unweighted
scalar error and this lower bound, gives
\[
   \sum_{k=a_i}^{n-1}(f(X_k)-V_{a_i})_+\le C L_i .
\]
Consequently, conditionally on the trajectory, independent
uniform draws give the second line of \eqref{hp-band} on all
but the prescribed fraction, by Markov's inequality per band
and a Bernoulli tail bound. These arguments can use smaller
deletion fractions before taking the union. Although this
proof used the trajectory through $n$, the tests in
\eqref{hp-band} themselves require only the observations through
$e$. When $e=n$, on every row retained in \eqref{hp-band}
the same support argument gives
\begin{equation}
    |f(y_i)-V_{a_i}|\le C,\qquad
    f(X_k)\ge V_{a_i}-C\quad(a_i\le k\le n).
                                                        \label{hp-local-floor}
\end{equation}
\end{proof}

\begin{proof}[Proof of \cref{aux:raw}]
We first apply the band estimate to an outer window, and then
truncate the tests for inner gaps so that their failures can be
counted at a controlled delay.

\paragraph{Outer windows.}
Use \cref{aux:bands} with $e=n$ and $L_i$ twice the left
endpoints of the outer bands, in decreasing order.
If necessary split the bands into three residue classes for
this estimate, since the ratio $Q$ of \cref{sign:theorem} is at
least eight. Each class has order $d$ members. Keep all
bands together for Theorem~\ref{sign:theorem}\ itself. Except with conditional
probability $Ce^{-cd}$, fewer than $\gamma N_{\rm bands}/2$
candidates fail \eqref{hp-band}, and for every $p$ at least
$\gamma N_{\rm bands}$ of the candidates satisfy
$p\cdot\mathcal Z_j\le 2\|p\|$ by applying \cref{sign:theorem} to
the reversed suffix, with direction $-p$ and
$b_\xi(-p)\le2\|p\|$. These two
conclusions hold simultaneously at all outer openings
except with probability $Ce^{-cd}$.

In a window with $D_s\le h/16$, we have
$|V_{a_i}-V_s|\le h/16$. Every retained candidate passes
\eqref{accept}, by \eqref{hp-band} and \eqref{hp-local-floor}
for $h$ sufficiently large. The latter floor includes $k=n$,
giving $f(x)\ge V_s-h/8$. Also $f(y_i)\le2m^4$.
Split the comparison of sample losses at $y_i$ in place of
$w_i$, using the scalar test and \eqref{hp-emp}. This gives
the same projection \eqref{proj}, as verified below.
Thus, outside a single exceptional event of probability
$Ce^{-cd}$, every quiet outer comparison succeeds.

The count of short chords in that projection argument
also holds with this confidence. For the deterministic
$l=\lceil16dP_0^2\rceil$, \cref{aux:tracking,aux:suffix}\ give
$\rho_{n-l}+\|x-q_{n-l}\|/\sqrt l\le C\sqrt d$
except with probability $Ce^{-cd}$, since $A\le\sqrt d$.
A support at $q_{n-l}$ has norm at most
$3\rho_{n-l}/\sqrt l$. Minimizing the affine support plus
the envelope quadratic gives $M_l(x)\ge V_{n-l}-Cd$.
By \eqref{popsufvar}\ with moment order $d$,
$(V_n-V_{n-l})_+\le C(1+\log l+d+\sqrt d A)\le Cd$
with the same confidence. Hence
$f(x)-M_l(x)\le Cd$, and spacing and \cref{aux:cones}\
bound the total number of quiet windows by $Cd$.

\paragraph{Inner estimates up to a deterministic delay.}
Use delay $D=J_0/4$ for the common floor and fixed early
list, and $D=J$ for a prospective batch at scale $B=4J$.
For $k\ge0$ put
\[
          r_k=\lfloor N_t e^{-D-k}\rfloor,\qquad
          e_k=n-r_k .
\]
The original probe lags and $r_0$ exceed $m^{20}$ for
large $d$ since $J\le C_d d$ and the initial lag is at least
$\exp(10^{49} C_d d)$. The additional lags $r_k$ may decrease
all the way to zero. For an actual completion of that
scale the endpoint $v$ has $N_v\le r_0$, hence $e_0\le v$.
For a batch count a failure only when no subsequent start in
the entire chronological list occurs strictly before $e_0$.
This restriction is observable at $e_0$ and preserves all
failures needed at an actual completion. For the common
floor and early list there is no such restriction, including
when a terminal endpoint is followed quickly by the opening
of a different outer window.

At delay $e_0$ the shared tests are
\begin{align*}
  &\max_{t+\lceil N_t/2\rceil\le k\le e_0}
                     \|X_k-q_t\|\le C\sqrt{N_t},\\
  & f(w)\le S_t+C,\quad
     \max_{n-j\le k\le e_0}\|X_k-w\|\le C\sqrt j,\quad
     \left\|\sum_{k=n-j}^{e_0-1}\xi_{k+1}\right\|\le C\sqrt j,
     \quad\left|\sum_{k=n-j}^{e_0-1}U_k(w)\right|\le Cj
\end{align*}
for every early row. Their total failure probability at $t$
is at most $\epsilon/4$ for a fixed large $C$.
For the first test use tracking from $t$ and the unforced
displacement after the midpoint, at most $z\sqrt{N_t}$ by
monotonicity of the support norm. For the motion and score
use \cref{aux:suffix}\ and second moments. Stop the centered
scalar sum before violating the motion threshold and use
Azuma. For the risk test, the conditional expected total positive excess above
$S_t$ in the second half of the horizon is at most $C_z N_t$
by summing \eqref{normalized-step} against $q_t$ and using tracking and
the midpoint slope for the expected deficits. All early
bands have length at least $c_1 N_t$ with $c_1>0$ fixed
before $J_0$. Thus this choice of $C$ does not depend on $J_0$.

For the batch at $D=J$ impose \eqref{hp-band} at $e=e_0$,
with $b=\lfloor(4J)^{.85}\rfloor$ and the specified small
deletion fraction. Its hypotheses hold since even the
smallest batch lag exceeds $N_t e^{-J/2}$. The sum of the
conditional failure probabilities over all possible dyadic
$J$ is below $\epsilon/4$ for $J_0$ large.

\paragraph{Extension through the actual last sample.}
For every $k\ge1$ with $r_{k-1}>0$ impose the following
additional tests on the block $[e_{k-1},e_k)$.
\begin{align*}
 &\max_{e_{k-1}\le l\le e_k}\|X_l-X_{e_{k-1}}\|
 +\left\|\sum_{l=e_{k-1}}^{e_k-1}\xi_{l+1}\right\|
                 \le C_1(D+k)\sqrt{r_{k-1}},\\
 &\left|\sum_{l=e_{k-1}}^{e_k-1}
       U_l(y)\mathbf{1}_{\{\|X_l-y\|\le C_2\sqrt j\}}\right|
                 \le C_1 C_2(D+k)\sqrt{j r_{k-1}}
                     \quad\text{for every row.}
\end{align*}
Use $y=w$ for early rows and $y=y_i$ for batch rows.
Take $C_2$ large enough that the first-stage motion and
residual bounds imply $\|X_{e_0}-y\|\le (C_2-2)\sqrt j$
for every retained row. The indicator in the second test
is predictable. By \cref{aux:suffix}\ at $t$ with lag
$r_{k-1}\le N_t/2$, the motion has conditional moments bounded
by $C_z\sqrt{p r_{k-1}}$ for $p\ge2$. Use bounded differences
for the score and Azuma for the scalar test, the latter
conditionally at the start of the block. With $C_1$ sufficiently
large the conditional failure probability at $t$ is bounded by
\[
 C(1+\#\text{rows})\exp(-4(D+k)^2)
\]
for each list or batch. Their union at fixed $k\ge1$ costs
at most $\epsilon e^{-k^2}$ after increasing $J_0$.
The batch restriction concerning $e_0$ is imposed also on
these additional failures.

For either value of $D$ we have
\[
 \sum_{k\ge1}(D+k)\sqrt{r_{k-1}}
      \le C(1+D)e^{-D/2}\sqrt{N_t}.
\]
For the early rows $j\ge c_1N_t$, and for the batch rows
$j\ge N_t e^{-D/2}$. Consequently $J_0$ can be chosen so
large that the last sum times $C_1$ is at most $\sqrt j$
for every row and at most $\sqrt{N_t}$ for the floor.
All scalar indicators are then one for retained rows.
This extends their motion and score estimates to time $n$
and bounds the additional scalar error by $C_2 j$.
It extends the shared distance bound from $q_t$ to the
entire second half, so its support of norm at most
$z/\sqrt{N_t}$ gives \eqref{pr-floor} through time $n$.
On a completed gap of the prescribed scale, $a_i\le v$
and $V_{a_i}\le S_v$. Thus \eqref{pr-batch} holds and the
bounded $\rho_{a_i}$ gives $f(y_i)\le2m^4$ as before.
The early test $f(w)\le S_t+C$ gives the same sublevel bound
and \eqref{pr-anchor} after taking $H$ sufficiently large.

\paragraph{Comparison at the true endpoint.}
For every retained row of either type we now have
$\|x-y\|+\|x-w\|+\|\mathcal Z_j\|\le C\sqrt j$
and $|\sum_{k=n-j}^{n-1}U_k(y)|\le Cj$.
Write $p=x-u$ with $u$ in the relevant lower sublevel.
If $f(X_k)\ge F_0$ on the suffix, splitting sample
differences at $y$ and using \eqref{hp-emp} gives
\[
 j(F_0-f(u)-C)-p\cdot\mathcal Z_j-Cm^5\|p\|
 \ \le\ \sum_{k=n-j}^{n-1}
           [\ell(X_k,Z_{k+1})-\ell(u,Z_{k+1})]
 \ \le\ -p\cdot(x-w)+Cj .
\]
Indeed replacing $y-u$ by $p$ costs at most
$Cj+C m^5\sqrt j\le C'j$. The upper bound follows from
\eqref{normalized-step}. Use $F_0=V_s-h/16-C$ in a quiet outer
window, and $F_0=S_t-C$ at an inner start. These yield,
respectively, the directional estimate used in \eqref{proj}
and the estimate leading to \eqref{pr-margin}. In the latter
case the single correction of norm at most $Cm^5/s$ is
obtained by the same finite minimax and compactness argument.
The endpoint in all these comparisons is $x=X_n$.

\paragraph{Observation delays.}
For a fixed $k\ge0$ combine the indicated failures over
the common tests and all possible batches at the start.
The conditional probability is at most $\epsilon e^{-k^2}$.
For a batch, a subsequent start strictly before $e_0$
immediately cancels its failure certificate, regardless of
the later observations. From $e_0$ to $e_k$ the delay
crosses at most $C(k+1)$ starts. To see this, while a
subsequent start $t'$ is strictly before $e_k$, it satisfies
$N_{t'}>N_t e^{-D-k}$ by integrality. If $t'\ge e_0$
then $N_{t'}\le N_t e^{-D}$. Thus these starts occupy a
logarithmic interval of length $k$. Every two successive
steps in the start list span at least $J_0$ in logarithmic
time, including transitions across windows. For the shared
early list simply use the total length $J_0/4+k$. Hence
the combined event is known by the $C(k+1)$-st subsequent
start, taking missing starts at time $n$. This proves
the conditional probability and delay hypotheses for
the exponential counting argument.
Apply the bounded-delay and increasing-delay consequences of
\cref{hp-mgf} to the initial tests and their extensions. At most
two pairs use each start, so reducing the per-start tolerances gives
$P_{\rm raw}\le C_\epsilon d+\epsilon(M+P)$ by $N_{\rm st}\le M+P$.
The inner tests use only $z,H,J_0$ and the band parameters. The outer
spacing affects neither these bounds nor the delay estimates.
\end{proof}

\subsection{Confidence for long and short intervals}
We can now state the two counts needed to finish the dimension
estimate. The preceding sample tests determine which comparisons
are available. We bound the number that can pass by using the same
Gaussian measure estimate \eqref{charge-mass} in both ranges.

\begin{prooflemma}[Counts of pairs passing the sample tests]\label{aux:pairs}
Under the hypotheses and with the sample tests of \cref{aux:raw},
let $M$ count outer windows and $P$ completed gaps. For each completed
pair passing those tests take the longer gap $[u,v]$, breaking ties
in favor of the first. Choose the unique $J\in\{2^jJ_0:j\ge0\}$
with $J\le\log((n-u)/(n-v))<2J$ and put $B=4J$.
Let $P_{\rm long}$ count these pairs with $B\ge10^{-17}\log d$
and $P_{\rm short}$ the others. For every fixed $\epsilon>0$, with
the prescribed choices of constants, except with probability $Ce^{-cd}$,
\begin{equation}
 P_{\rm long}\le C_\epsilon d+\epsilon(M+P),\qquad
 P_{\rm short}\le C_\epsilon d+\epsilon(M+P).
                                                        \label{pair-counts}
\end{equation}
The constants on the right are independent of the outer spacing $h$.
\end{prooflemma}

\subsubsection{The realized count at long scales}\label{hp-long}
\begin{proof}[Proof of the long-interval bound in \cref{aux:pairs}]
There are $N_{\rm st}\le M+P$ prospective starts, including endpoints
with no subsequent trial. We prove the stronger estimate
\begin{equation}
 P_{\rm long}\le C_\epsilon d+\epsilon N_{\rm st}.       \label{hp-long-count}
\end{equation}
Each tested scale uses $b_*=\lfloor B^{.85}\rfloor$ ordinary probes.
The early sign can be shared across scales. The remaining tests have
probabilities which can be summed over the dyadic grid.

\paragraph{A count with a delayed test.}
Fix one scale $B=4J$. At a prospective start $u$ consider a test
$F_u$ of conditional failure probability at most $q$ given its
opening history. Suppose the result is known by
\[
     t_B(u)=n-\left\lceil(n-u)e^{-12000B'}\right\rceil,
               \qquad B'=10^{22}B .
\]
Use defaults for unavailable inputs. We score a failure only
when the gap actually completes at this scale. There is no test
for whether its pair will choose it. Let $Z_B$ be the number
of scored failures. For every $t>0$ one has
\begin{equation}
 \E\exp\{(t Z_B-q(e^t-1)N_{\rm st})/l\}\le1,
              \qquad l=\lceil10^7\cdot10^{22}\rceil .   \label{hp-long-mgf}
\end{equation}

Indeed assign prospective colors by the number of preceding
completed gaps at this scale modulo $l$. These colors serve only to
account for delayed observations. At the next prospective start of the same
color, the score at the current start is known. If the gap did
not complete in this scale, its zero score is known by the next
start. Otherwise at least $l$ completed gaps of length at least
$J$ in logarithmic time separate the current opening from the
next prospective opening of this color, including the current
gap. Hence $lJ>12000B'+1$ gives the assertion. If there is no
further start of this color, use time $n$ to read the score.
For a fixed color and its successive starts multiply the factors
\[
  \exp\{t\mathbf{1}_{\{\text{completion at this scale}\}}
                    \mathbf{1}_{F_u}-q(e^t-1)\}.
\]
At each start the conditional expectation of its factor is at
most one, since the joint probability is bounded by that of
$F_u$ without conditioning on completion. Every earlier factor
of that color is already known. Pad missing starts by time $n$
with unit factor and iterate conditional expectations up to the
deterministic bound. H\"older's inequality across the $l$ colors
now gives \eqref{hp-long-mgf}. The same argument works for any
mark determined by the next start such that consecutive marked
openings have logarithmic separation at least $J/2$. In that
case use the number of previous marks modulo $l$ and
$(l-1)J/2>12000B'+1$.

\paragraph{Making the Gaussian tests observable.}
Keep the common lag seeds from Section~\ref{paired-raw}.
For a fixed scale keep the early list and the ordinary batch
for that scale. Couple the Gaussian blocks on this subgrid
as before, stopping the final observed block at lag
$j_c=\lceil(n-u)e^{-12000B'}\rceil$. Supply a fresh independent
standard Gaussian for the last $j_c$ observations at time
$t_B(u)$. For the final block of original length $j_{b_*}$,
combine its observed and artificial Gaussians with coefficients
$\sqrt{1-j_c/j_{b_*}}$ and $\sqrt{j_c/j_{b_*}}$.
Use separate auxiliary draws for different scales and starts,
always revealing an observed block's Gaussian only at its end.
The observations on overlapping blocks may be shared. At every
subgrid prefix the future blocks on that subgrid still have the
conditional product law, since other arrays have revealed only
functions of past observations and independent randomness.
The combined final block is available at $t_B(u)$ and has its
original conditional Gaussian law. In particular both the joint
test for the weights and the successive tests of
\cref{predict} have exactly the same probability bounds,
and every test using these scores is known by $t_B(u)$.

Write $H_i^{(B)}$ for the resulting rows, including the early
anchors. With the stated exceptional probability we have
simultaneously for every prospective long scale and start
\begin{equation}
   \max_i\|\Xi_i-T_0H_i^{(B)}\|\le e^{-130B'},\qquad
   \|x-x_c\|\le \sqrt{n-u}\, e^{-5000B'},\qquad
   f(x_c)\le2(d+1)^4 .                                \label{hp-long-unif}
\end{equation}
For the observed blocks use the full accuracy in the proof of
\eqref{long-scores}, with $C_3=10^{30}C_d$ in
Section~\ref{paired-raw}. The last observed block still has
at least half its original length. In each raw row the omitted
part and its Gaussian replacement have multiplier
$\sqrt{j_c/j_i}\le 2e^{-6000B'+B}$ on their normalized sums.
The norm of either normalized sum, after applying $T_0$ for the
Gaussian, is at most $C\sqrt d$ except with probability $Ce^{-cd}$.
For the raw sum use bounded differences and its second moment
at most one, and for the Gaussian use concentration and
$\|T_0\|_F\le1$. This proves the first bound, since
$\log(d+1)\le B'/1000$. Likewise \cref{aux:tracking}\ at
$t_B(u)$ gives the second bound except with conditional
probability at most $C\exp(-c e^{2000B'})$, by
$j_c\le 2(n-u)e^{-12000B'}$. For the level bound use
\cref{aux:variation}. At the
opening $V_u\le(d+1)^4$ and $\sigma_u\le z$. Taking moment order $d$
with logarithmic delay $O(d)$ makes the
conditional probability of exceeding $2(d+1)^4$ at most $Ce^{-cd}$.
Sum the opening
estimates over the polynomial number of possible tests.
These comparisons with the actual terminal point are used
only for a simultaneous exceptional event. No conditional
probability calculation assumes that event has succeeded.

\paragraph{One early sign for all long scales.}
If there are any long scales, let $B_{\min}=4J_{\min}$ be
the smallest. At every start run the early sign procedure on
the single array for $B_{\min}$, with the unweighted vector
$b_w=\E_g\Pi_{C_{S_u}(w)}g$ at each weighted anchor $w$.
It is fixed at the anchor prefix and does not depend on the
future designation or scale. With conditional failure probability
at most any prescribed $q_0>0$, one of these anchors satisfies
$b_w\cdot T_0 H_0^{(B_{\min})}\le0$ by the fresh block
and scalar tail argument of Section~\ref{paired-raw}.
For the same anchor on \eqref{hp-long-unif},
\[
        b_w\cdot T_0 H_0^{(B)}
            \le2\sqrt d\, e^{-130B_{\min}'}\le1
                 \qquad(B\ge B_{\min}),
\]
since $\|b_w\|\le\sqrt d$ and the underlying raw lag is
the same. Thus the required test holds on every array.

To count failures of the single sign procedure, mark an opening
if the next start is at logarithmic distance at least
$J_{\min}/2$, with infinite distance if there is no next start.
Every opening of an actual completed long gap is marked.
The mark is determined by the next start and the marked
openings have the separation required in the variant of
\eqref{hp-long-mgf} with $B_{\min}$. Taking $t=1$ there
shows that, outside probability $e^{-d}$, the number of
marked failures is at most
$q_0(e-1) N_{\rm st}+ld$. This avoids a fixed probability
charge on every potential scale.

\paragraph{The scale-dependent failures.}
For each $B$ take $F_u$ to be the union, over the fixed
early choices, of failures of the Gaussian weights and
seminorm estimates of Section~\ref{commonbalance} and of
the passing-fraction bound in Section~\ref{gap-long}.
This fraction integrates the auxiliary direction against Gaussian
measure restricted to the current $\mathcal B_B^-$ of the prospective
parity class. All the inputs are fixed at the appropriate prefixes.
The active set uses every eligible earlier entry, independently of
the colors in \eqref{hp-long-mgf} and of the chosen early candidate.
The inclusion \eqref{old-inclusion} is only used pathwise.
The bound for the passing fraction is by conditional Fubini
and Markov, before any conditioning on success, completion
or the earlier sign. With the truncated scores all these
failure tests are known at $t_B(u)$. Their conditional
failure probability at opening is bounded by
\[
       q_B\le C\exp(-c b_*),\qquad b_*=\lfloor B^{.85}\rfloor.
\]
Indeed the passing-fraction bound is even
$C\exp(-c b_*^{3/2})$ since $\log(d+1)=O(B)$.
The same calculation can include any other failures with
this conditional bound and delay.

Take $t_B'=c b_*/2$ in \eqref{hp-long-mgf}. Except with
probability $e^{-d}$ for the given scale,
\[
       Z_B\le \frac{2}{c b_*}
                 \left(Ce^{-c b_*/2}N_{\rm st}+ld\right).
\]
There are $O(1+\log d)$ scales, so the union still costs
$C e^{-c'd}$. Summing the bounds costs at most
$\epsilon N_{\rm st}/2+Cd$ by increasing $J_0$,
since $\sum_B 1/b_*$ converges over the dyadic grid.
Take $q_0(e-1)\le\epsilon/2$ for the early sign.

On the resulting event, every remaining chosen long gap
passing the raw comparisons and the cone change test has
\eqref{long-fit} with the corresponding truncated scores.
All old contacts obey \eqref{hp-long-unif}. Consequently the
affine prediction argument in Section~\ref{gap-long} applies pathwise
to those same scores. The mass charges account for at most
$C d B^{-11/40}+O(1)$ such gaps per
scale. Sum over scales and add the $O(d)$ common cone discards
to obtain \eqref{hp-long-count}.
\end{proof}

\subsubsection{Confidence for the Gaussian choices and the delayed short tests}
\label{hp-short}
\begin{proof}[Proof of the short-interval bound in \cref{aux:pairs}]
There are three kinds of failures. Errors that can be tested after
a bounded number of starts have small constant probability. Errors
in restoring the Gaussian scores have probabilities that decrease
with the delay. Finally we can afford the entire logarithmic delay
for events of polynomially small probability. We first show that,
except on an event of probability at most $C e^{-cd}$, the number
of prospective starts charged with at least one of these failures is at most
\[
                C_\epsilon d+\epsilon(M+P_{\rm gaps})
\]
simultaneously for all instructions in \eqref{mask-code}. We assign
the tests to the bounded-delay, increasing-delay and polynomially
rare classes of the exponential estimate. All probabilities below are for fixed
instructions before the simultaneous estimate is applied. Data that
will be needed only for a successful test use predictable defaults.
In particular the choice of the distinguished anchor is handled by
testing every one of the fixed candidates.

\paragraph{Tests observed after a logarithmic delay.}
We retain the Gaussian truncation at remaining lag
$j_*=\lceil N_t d^{-5000}\rceil$ at a start $t$, with $N=N_t=n-t$.
The contact itself uses the earlier time $t^*=n-j_t^*$ with
$j_t^*=\lceil N_t d^{-3000}\rceil$ and $x_t^*=q_{t^*}$.
By \cref{aux:tracking}, since $N_t\ge d^{3000}$,
\[
 \big\|\|X_n-x_t^*\|\big\|_{d\mid t^*}
 \le C\sqrt{d j_t^*}\le C\sqrt{2N_t}\,d^{-2999/2}.
\]
Markov's inequality at $\sqrt{N_t}\,d^{-1000}$ therefore bounds the
conditional failure probability by $(C\sqrt2\,d^{-999/2})^d$.
A union over the polynomially many starts gives \eqref{app-contact}
with exponential confidence. The error in \eqref{pr-truncate} is
at most $d^{-100}$ over all the short arrays
with the same confidence. For the omitted raw and artificial Gaussian
terms divided by $\sqrt{j_*}$, the expected norms are bounded by
a constant and the tails at $C\sqrt d$ are at most $C e^{-cd}$.
Use bounded differences for the raw independent scores and Gaussian
concentration after application of $T$ for the artificial term.
Their coefficients are at most $C d^{(c_*-5000)/2}$ by the minimum
lag of a short probe. The coupling errors on the observed blocks
have the exponential bound of Section~\ref{paired-raw}. There are
only polynomially many starts and blocks in these assertions, and
the approximations themselves do not use the instructions.

An out-of-range short contact is ignored and charged as a failure at
its own start. Its conditional probability is at most $d^{-12}$ by
\cref{aux:variation} with moment order $C\log d$, since $S_t\le(d+1)^4$,
the slope at the opening is bounded and the logarithmic delay is
$O(\log d)$. This failure is known at $t^*$. Every retained entry is
activated according to the global record, independently of any score test.

The upper scalar tests with multiplier $\log d$ at all prescribed
short rows and the bounds $\|UT_L h_i\|\le d^{-\kappa/3}$ have
conditional failure probability at most $d^{-12}$ in total for
large $d$. Indeed for the latter the Frobenius and operator norms
are both bounded by $\sqrt{2\varepsilon}$, by \eqref{met-U}.
Condition at the prefix where the parameters are known and use
the tower property, charging a witness to its own start.
The exceptional event in \eqref{passing-mass} for \eqref{short-pred}
has probability at most $\exp(-c d^{a_0})$ per short scale and anchor,
hence at most $d^{-12}$ in total for large $d$. These tests are
observable within $C(1+\log d)$ starts and belong to the polynomially
rare class. For example, \eqref{mask-tail} with $t=\log d$ pays
$O(d+\log|\mathcal P|)$ at confidence $1-e^{-d}$ and a coefficient
$o(1)$ on the number of starts. No test depends on the eventual activation.

\paragraph{Earlier versions of the same Gaussian scores.}
For the remaining signs and weight choices we use earlier
observation times. We describe the construction at one start,
conditionally on the lag seeds. Let $J$ range over the possible
short scales and set
\[
          k(J)=\lfloor 3J/4\rfloor,\qquad
          k_0=k(J_0),\qquad K=\lfloor5000\log d\rfloor-1 .
\]
For $k_0\le k\le K$ insert an observation cut
$r_k=\lceil N\exp(-k-\tau_k)\rceil$ in the remaining lags, with
$\tau_k$ either $0$ or $1/3$. Put $r_{K+1}=j_*$. Choose the shift so that
$k+\tau_k$ stays at least $1/10$ away from the log distances of the
original probes. This is possible by their geometric separation,
including the early groups. Consecutive cuts are separated by at
least $2/3$ before rounding, including the last cut. The merged
grid still has all block lengths exponentially large in $d$, and
has $O(1+\log d)$ blocks. Reapply the block couplings on that
grid, revealing the Gaussian on each block only at its end.
Combining subblocks by square roots of relative lengths gives
the original joint Gaussian law and the same error bounds. In
particular no information on unobserved samples is used at a
new cut.

At time $n-r_k$ generate a fresh standard Gaussian $g_k^*$ independent
of everything else, using the original artificial ending at $K+1$.
For each $j_i\ge r_k$ let $h_i^{(k)}$ be the sum of block Gaussians
on the observed part of this suffix with weights
$\sqrt{\text{block length}/j_i}$, plus
$\sqrt{r_k/j_i}\,g_k^*$. Thus $h_i^{(K+1)}=h_i$. For any such
subarray the joint law conditionally at its earliest prefix is
exactly the prescribed Gaussian law. In particular a batch and
its distinguished row have their full joint law at $k(J)$.
Adding cuts does not change freshness of a probe conditional on
its own prefix. Any other grid reveals only completed blocks and
independent auxiliary randomness.

\paragraph{Local tests and when to count them.}
At $k_0$ test both early sign groups, with a fixed strict margin in
standard deviation units when the variance is positive. In the
proof of the early sign test in Section~\ref{paired-raw} the
fresh normalized block lies in $[-3,-1]$, its multiplier tends to
one as the band ratio increases, and the remaining normalized
contribution has absolute value at most $1/2$. Hence one can
require an upper bound $-1/4$ in these units, with the required
arbitrarily small fixed failure probability. For this argument
combine all subdivisions of the block before the next early
prefix. For the last early row use the portion up to the first
ordinary probe or the cut, whichever comes first. Its remaining
variance can also be made arbitrarily small. Only the preceding
history is used in choosing each scalar direction.

At $k(J)$ test the negative scalar requirement for the reference
mean on the ordinary rows, with a fixed margin $-2c_0'$ in standardized
units after all
allowed deletions. This follows from the same Lipschitz function
argument as in Section~\ref{paired-raw}, taking $c_0'>0$
sufficiently small. A zero variance direction needs no test.
At this same cut use the following tests from
Section~\ref{commonbalance}, with $l=\lfloor(4J)^{.85}\rfloor$.
Let $\mathcal D$ contain all the linear forms canceled in
\eqref{app-weights}, including the additional row from the old
chord for the second gap. It has at most the prescribed number
of leading singular directions plus five dimensions. Its choice
and the seminorms are known at the distinguished prefix.
In particular the coefficient $\sigma$ defining the $u_Z$ row
is chosen by the countable approximation to $r_w$ using only
$w,K^-$ and the old data, as in \eqref{wv-sigma}. The margin
at the true endpoint is used only to verify the resulting
inequality. We require the following two tests.
\begin{itemize}
\item for every allowed remaining set $I$ of ordinary indices
and every unit $u\in\mathcal D$,
\[
 \min_{c_3\le t_i\le1}
          \sum_{i\in I}t_i u\cdot h_i^{(k(J))}\le-c_9 l,
          \qquad
 \|\Pi_{\mathcal D}h_0^{(k(J))}\|\le C\sqrt l ,
\]
where the projection bound also applies for $\mathcal D=\{0\}$,
\item the sign-vector and distinguished-row bounds giving
\eqref{singlesign} uniformly over the box of weights there, for
\[
   \chi_1(h)=\|UT(I-\Pi_{\mathcal D})h\|,\qquad
   \chi_2(h)=\psi(UT_H h).
\]
\end{itemize}
In the second test use Gaussian mean and Lipschitz upper bounds
$(A_1,L_1)=(1,C/\sqrt l)$ and
$(A_2,L_2)=(C A_*,C d^{-a_0})$, respectively. The first operator
bound follows by removal of the leading singular directions.
For clarity the sign-vector estimates only need the coordinate
upper bounds on the weights, so they apply to any weights
subsequently selected. The conditional probability of any of
these local batch failures is at most $C e^{-cl}$ per scale
after the finite union over candidates.

Index all prospective starts chronologically by $i$, padding
missing starts by $n$. Count a local failure at a given cut
only if that cut has been observed by start $i+2$. This is
measurable at $i+2$ whether or not the cut has been reached.
Separation of the starts ensures that the early cut has
been reached by then, also for a start at the end of its window. For an actual completed gap of scale $J$ its batch cut
is reached even by the end of that gap since
$k(J)+1/3<J$. Thus the restriction retains all necessary tests.
The conditional probability of a charge at a start is at most
the early failure probability plus $\sum_J C e^{-cl}$, by the
union bound without conditioning on the duration. It can be
made arbitrarily small by the choices of constants. These are
the bounded-delay tests.

\paragraph{Restoring the scores through all later cuts.}
For $k_0\le k\le K$ consider
$\Delta h_i^{(k)}=h_i^{(k+1)}-h_i^{(k)}$ for every early row
and for every batch with $k(J)\le k$, including its distinguished
row. For any direction or seminorm fixed at the requisite prefix,
this increment is conditionally a standard Gaussian multiplied
by $\sqrt{2r_k/j_i}$. Indeed the new observed blocks and the
new ending have total variance $r_k/j_i$, and the old artificial
ending was independent with this variance. The prefix in this
assertion precedes both cuts. We never condition on the result
of a local test. Since $\log(N/j_i)\le J/2$ for an ordinary
row and is at most $J_0/8$ for the early rows, we have
\[
          \sqrt{2r_k/j_i}\le C e^{-k/6}.
\]
At level $k$ require the following quantities on the corresponding
increments to be at most $e^{-k/20}$.
\[
 |u\cdot\Delta h_i^{(k)}|,\qquad
 \|\Pi_{\mathcal D}\Delta h_i^{(k)}\|,\qquad
 \frac{\chi_j(\Delta h_i^{(k)})}{A_j+L_j}\quad (j=1,2).
\]
Here $u$ runs over the prescribed standardized scalar directions
for each sign test, using $T^\top b/\|T^\top b\|$ for a mean
$b$ of positive score variance. The last two tests concern each
fixed batch prescription, including the distinguished row.
A zero denominator with identically zero seminorm can be omitted.
The means on standard Gaussians are at most $C\sqrt{k+1}$, and
the Lipschitz constants are bounded by a numerical constant.
There are only polynomially many in $1+k$ tests at this level
for fixed instructions. Thus Gaussian concentration at the
respective prefixes and the tower property give conditional
failure probability at most
\[
                 \epsilon'\exp\{-c\exp(ck)\}
\]
at the start, for any prescribed small $\epsilon'>0$ by increasing
$J_0$. These events are observed at $n-r_{k+1}$, within
$C(k+1)$ starts. They fall into the increasing-delay class
of \cref{hp-mgf} and its consequences.
For levels below $k_0$ these tests are empty.

On their complement, the sums of all incremental errors from the
relevant local cut onward are bounded by $C e^{-k(J)/20}$ in
the displayed units, or $C e^{-k_0/20}$ for an early sign.
This leaves the required strict signs. For the batch, the box
minimum changes by at most $C l e^{-k(J)/20}$, so stays below
$-c_9 l/2$ for every unit direction. The distinguished projection
remains bounded by $C'\sqrt l$. The separation argument giving
\eqref{singleweights} now chooses weights for the final rows
with exact cancellation of all the required linear forms,
taking the distinguished coefficient sufficiently small.
For either seminorm and these final nonnegative normalized weights,
the error in its value on the average is at most
\[
          C e^{-k(J)/20}(A_j+L_j)
                    \le C'(A_j/\sqrt l+L_j) .
\]
Consequently \eqref{app-weights} holds with its original orders
of magnitude. In particular no absolute lower bound on $A_*$
or on a scalar variance is needed for this restoration.
This proves the stated count for all the indicated short tests.

\paragraph{The short count with exponential confidence.}
Use the geometric bounds \eqref{app-fit} and \eqref{short-success}
with the realized choice of instructions.
On the simultaneous event, \eqref{app-contact} gives the inclusion
\eqref{old-inclusion} for all retained anchors. Out-of-range labels
are already charged at their own starts. The geometric sets are
updated independently of the choice of instructions.

The bounds on the numbers of metric intervals, subintervals,
and pairs discarded for a large change in a potential are
pathwise on this simultaneous event. All the terms there of
order $o(d)$, including the end omissions in \eqref{short-success},
are deterministic upper estimates. Before
the first reference of an interval a short pair either
supplies that reference or is covered by a failed early test
or an earlier discard. All tests for the reference itself are
included in the fixed candidate lists. Thus one can take
the realized instructions for all remaining pairs in the
simultaneous bounds of Section~\ref{hp-short}.

Now \eqref{app-fit} produces a retained ordinary row in each
remaining short pair. Either the exceptional passing fraction has
already been counted, or \eqref{short-success} counts this pair.
Consequently for any prescribed $\epsilon>0$,
apart from the ordinary sample failures of Section~\ref{hp-raw},
the number of short pairs is, with exponential confidence,
\begin{equation}
              P_{\rm short}\le C_\epsilon d+
                              \epsilon(M+P).
                                                        \label{hp-short-count}
\end{equation}
We have adjusted the per-start error budgets to allow for
the at most two pairs using each start.
\end{proof}

\subsection{From the realized counts to the terminal risk}\label{hp-end}
\begin{proof}[Proof of \cref{aux:diagonal}]
The case $N_0<k$ was settled by \eqref{hp-horizon}. Otherwise, recall
that $X_i=W_i/(\eta G)$, $f(v)=\Delta_\mu(\eta Gv)/(\eta G^2)$ and
$V_i=f((\prox_f)^{n-i}X_i)$. Our goal is \eqref{hp-diag}.
Let $M$ count outer windows, $P$ completed inner gaps, and
$J_{\rm out},J_{\rm in}$ the numbers of skipped targets at spacings
$h,H$, respectively. Let $R_i$ be the running maximum of $V_i$
from time $n-N_0$, capped at $L$. We first show $P\le C(d+M)$,
then bound the record increase inside and between windows.

\paragraph{Counting completed gaps.}
Use
\cref{aux:raw,aux:pairs} with the same $\epsilon>0$. A completed
pair either fails the sample tests or is counted in exactly one
of the two scale ranges. Thus
$P_{\rm pair}=P_{\rm raw}+P_{\rm long}+P_{\rm short}$ and each term is
at most $C_\epsilon d+\epsilon(M+P)$ with exponential confidence.
These events can be intersected. The sample estimates are for
the common raw lags, and the two kinds of Gaussian couplings may
use separate auxiliary seeds on the same observations.
Using \eqref{gap-number} we have
\[
    P\le 2P_{\rm pair}+M
      \le C_\epsilon d+6\epsilon(M+P)+M .
\]
Take $\epsilon$ small enough that $6\epsilon<1/2$. Thus
\begin{equation}
                 P\le C(d+M)                            \label{hp-pairs}
\end{equation}
with exponential confidence, with $C$ independent of $h$.

\paragraph{The excursions within windows.}
For the initial wait at an inner start $u_i$ of a window $[s,b_s]$
the endpoint $d_i=\min\{b_s,n-\lfloor(n-u_i)e^{-J_0}\rfloor\}$ is known
at $u_i$. Write $N_{u_i}=n-u_i$. The remaining lag at $d_i$ is at least
$N_{u_i}e^{-J_0}/2$. By \cref{aux:variation}, the conditional
$L^q$ norm of $R_{d_i}-R_{u_i}$ is at most $C_{z,J_0}q$
for $q\ge2$. This gives a uniformly bounded conditional
exponential moment at a small fixed parameter. The wait ends
by the next start. Apply \eqref{hp-cost} to all waits.
From the end of a wait until the next start or the window end
the increase is at most $2H+2$ plus $H$ times the number of
inner skips in that part of the window. This follows directly
from the target rule, including when the cap is attained.
Using \eqref{hp-pairs}, with exponential confidence,
\begin{equation}
 D^+:=\sum_s(R_{b_s}-R_s)
                  \le C_4(d+M)+H J_{\rm in}.             \label{hp-plus}
\end{equation}

The negative excursion $Y_s=\max_{s\le i\le b_s}(V_s-V_i)_+$
is measurable at the outer closing. We record the conditional
moment estimate
\begin{equation}
                \|Y_s\|_{q\mid s}\le C_z q
                       \qquad(q\ge2).                  \label{hp-minus}
\end{equation}
Put $N=n-s$ and $j=\lfloor N/2\rfloor$. Until $n-j$ use
\cref{aux:variation}\ at $s$. Subsequently the support at $q_s$
gives
\[
     V_s-V_i\le\frac{z}{\sqrt N}
                    \big(\|x-q_s\|+\|x-q_i\|\big).
\]
The first distance has conditional $L^q$ norm at most
$C\sqrt{qN}$ by \cref{aux:tracking}. By \cref{aux:motion}, monotonicity
of the residual in the lag and nonexpansiveness of the residual
map, for $n-j\le i<n$,
\[
  \|X_i-q_i\|\le 3r_{n-i}(X_i)
       \le3r_j(X_{n-j})+3\|X_i-X_{n-j}\|.
\]
\cref{aux:suffix}\ controls this bound and $\|x-X_i\|$ uniformly
in this suffix by $C_z\sqrt{qN}$ in conditional $L^q$.
This proves \eqref{hp-minus}. Although the estimate uses $x$,
the variable $Y_s$ itself involves only forecasts through $b_s$.
Thus \eqref{hp-cost} applies with the outer opening count $M$.
For complete windows, those where $R_{b_s}<L$, the positive
excursion is just the record increase. There is at most one
incomplete window. We conclude that with exponential confidence
\begin{equation}
          \sum_{s\ {\rm complete}}D_s
                    \le C_5(d+M)+H J_{\rm in}.           \label{hp-variation}
\end{equation}
Both $C_4,C_5$ are independent of $h$.

\paragraph{Closing the inequalities.}
Call a window complete if $R_{b_s}<L$, with excursion
$D_s=\max_{s\le i\le b_s}|V_i-V_s|$. By \cref{aux:raw} at most
$Cd$ windows have $D_s\le h/16$, and at most one window is incomplete.
Using \eqref{hp-variation} on the other windows gives
\[
       hM\le C h d+16C_5(d+M)+16H J_{\rm in}.
\]
Choose $h$ a fixed multiple of $H$ with
$h\ge\max\{32C_5,C_4\}$ and large enough for all the quiet
comparison estimates. Then $hM\le C h d+32H J_{\rm in}$.
Let $T_*=\max(\{n-k\}\cup\{b_s:s\text{ opened}\})$ and put
$U=R_{T_*}$. Between windows, the next target is at most $2h$
above the current record, and its overshoot is at most two.
The final search can add at most $2h$. Hence pathwise
\[
   U\le V_{n-N_0}+2h+(2h+2)(M+J_{\rm out})+D^+ .
\]
The initial forecast $V_{n-N_0}$ is at most $C d$ with
exponential confidence by \cref{aux:variation}, using $A^2\le d$,
$\rho_0\le A$ and $\log(n/N_0)\le C(1+\log(1+A))$.
By \eqref{hp-plus} and the preceding estimate for $hM$,
\[
    U\le C h d+200(hJ_{\rm out}+H J_{\rm in}).
\]
The numerical multiplier $200$ does not depend on any choice
of thresholds. Hence in \eqref{hp-skip} we can and do take
$\varepsilon=1/400$ and $p=d$, fixing $z$ before the other
constants. Absorption proves $U\le C h d$ with exponential
confidence. All the constants are fixed before taking the
lower threshold on $d$. For such $d$, $C h d<L$, so the cap was
not reached through $T_*$ and $V_{n-k}\le U$.
Finally \eqref{popsufvar}\ with moment order $d$ gives
\[
       (V_n-V_{n-k})_+\le C(1+\log k+d+\sqrt d A)\le C'd
\]
with exponential confidence. This proves \eqref{hp-diag}.
The learner ignores the extra draws, so the probability of
the terminal risk event is the same under the enlarged law
and the original sample and learner law.
\end{proof}

\clearpage

\section{Two limits of the last-iterate guarantees}\label{app:learning-algorithms}

Section~\ref{sec:paradigm} imposes a lower bound on the approximation $M_t$, controlling how much it may decrease away from the current iterate.
The first example shows what can happen when this condition is relaxed at the boundary of a closed interval.
Section~\ref{sec:specific-problems} applies the general theorem to the squared loss.
The second example establishes the exact worst-case order of the excess risk for the two classical updates on the same bounded scalar problem and compares it with the statistical minimax rate for that problem.

\subsection{Why a touching convex lower approximation needs a slope bound}\label{app:boundary}

The lower inequality in \eqref{model} bounds how quickly the lower approximation $M_t$ may decrease away from the current hypothesis. On an interval, an arbitrarily steep supporting slope at the boundary can send the learner away from a population minimizer at every return to that point.

\begin{prooflemma}[Failure without the lower approximation bound]\label{aux:boundary-example}
For every integer $k\ge2$, there is a deterministic instance on $\cH=[-1,1]$ with initialization $W_0=0$ and a convex one-Lipschitz loss, together with a time-independent rule for touching convex lower models, such that the updates \eqref{update} with $\eta=1/k$ satisfy
\[
 \Delta_\mu(W_{k^2})=1-1/k.
\]
Thus requiring the approximation to lie below the loss and coincide with it at the current iterate is not sufficient to guarantee a uniform vanishing last-iterate bound at $\eta=1/\sqrt n$ when the lower inequality in \eqref{model} is omitted.
\end{prooflemma}

\begin{proof}[Proof of \Cref{aux:boundary-example}]
Take $\cH=[-1,1]$, $W_0=0$, a singleton observation space $\cZ=\lcb{z_0}$, and $\ell(v,z_0)=v$.
For an integer $k\ge2$, set $\eta\ceq 1/k$ and use the loss itself whenever the current iterate $x$ satisfies $x>-1$.
At $x=-1$, use the deterministic affine lower approximation
\[
    a_{-1}(v)=-1-k(v+1).
\]
All these approximations are convex, lie below $\ell(\cdot,z_0)$ on $\cH$, and coincide with it at the current iterate.
The steps using the loss itself move the iterate to the left by $1/k$ until it reaches $-1$.
At $-1$, the affine approximation yields a step to the right by one, returning the iterate to zero.
This deterministic trajectory has period $k+1$.
Since $k^2\equiv1\pmod{k+1}$, at $n=k^2$ the excess risk of the last iterate is $1-1/k$, even though the loss is one-Lipschitz and $\eta\ceq 1/\sqrt n$.
For each horizon, the rule for choosing the approximation is time-independent.
The example rules out a vanishing last-iterate bound that holds uniformly over such rules with constants depending only on the Lipschitz constant of the loss.
The affine approximation at $-1$ has slope of magnitude $k$.
\end{proof}
\subsection{Constant stepsizes for bounded scalar least squares}
\label{app:squared-last}

\begin{proposition}[Last and averaged iterates for bounded scalar regression]
\phantomsection\label[proposition]{prop:squared-last}
Fix the scalar regression problem with
\[
    \cH=[-1,1],\qquad \cZ=[-1,1]^2,\qquad W_0=1,\qquad
    \ell(w,(x,y))=\tfrac12(wx-y)^2.
\]
Use either projected stochastic gradient descent with the derivative of the sample loss or the exact stochastic proximal point method. For each $\eta>0$ held constant during the run and each $n\ge1$,
\[
    \sup_{\mu}\E\lsb{\Delta_\mu(W_n)}
    \asymp
    \min\lcb{1,\frac{1}{n\eta}}+\min\lcb{1,\eta},
\]
where the supremum is over all probability laws on $\cZ$ and the
comparison constants are numerical. Consequently,
\[
    \inf_{\eta>0}\sup_{\mu}\E\lsb{\Delta_\mu(W_n)}
    \asymp \frac{1}{\sqrt n}.
\]
Both comparisons also hold with $\overline W_n=n^{-1}\sum_{t=0}^{n-1}W_t$ in place of $W_n$.
\end{proposition}
\begin{proof}[Proof of \Cref{prop:squared-last}]
\leavevmode\par
\paragraph{Upper bound.}
Every sample loss takes values in $[0,2]$ and is $2$-Lipschitz on
$[-1,1]$. Its population risk attains its minimum within distance two of
$W_0$. Thus \eqref{main:expected} in dimension one for the last iterate and
\cref{avg} for the averaged iterate give the upper bounds, since both
excess risks are at most two and
$\min\lcb{1,a+b}\le\min\lcb{1,a}+\min\lcb{1,b}$ for $a,b\ge0$.

\paragraph{Bias lower bound.}
First take a deterministic observation $(X,Y)=(a,0)$, where
\[
    a^2=\min\lcb{1,\frac{1}{2n\eta}}.
\]
The minimizer is zero.
The explicit update multiplies the preceding iterate by
$1-\eta a^2$, and the implicit update divides it by $1+\eta a^2$.
Both updates stay in $[0,1]$. Since $(1+\eta a^2)^{-1}\ge1-\eta a^2$,
Bernoulli's inequality gives, for both methods,
\[
    W_n\ge (1-\eta a^2)^n\ge 1-n\eta a^2\ge\tfrac12.
\]
Since the iterates are nonincreasing, $\overline W_n\ge W_n$.
Thus both outputs incur excess risk at least $a^2/8$.

\paragraph{Lower bound at the boundary.}
Take $X=1/2$ and let $Y$ take values $-1$ and $1$ with probabilities
$3/16$ and $13/16$, respectively. Since $R_\mu'(1)=-1/16$,
convexity gives $\Delta_\mu(w)\ge(1-w)/16$ for $w\in[-1,1]$.
On $\{Y_t=-1\}$ the sample derivative is $(w+2)/4\ge1/4$
throughout the interval. Hence for both updates
\[
    W_t\le\max\{-1,W_{t-1}-\eta/4\}.
\]
The implicit update satisfies the same inequality because on this event
it either reaches $-1$ or solves $W_{t-1}-W_t=\eta(W_t+2)/4$.
Thus $\E[1-W_t]\ge(3/16)\min\{2,\eta/4\}$ for every $t\ge1$.
Applying the population bound to each output gives
\[
 \E\lsb{\Delta_\mu(W_n)}\ge\frac{3}{256}\min\{2,\eta/4\},
 \qquad
 \E\lsb{\Delta_\mu(\overline W_n)}
 \ge\frac{3(n-1)}{256n}\min\{2,\eta/4\}.
\]
For $n=1$ use $(X,Y)=(1,0)$ in the first construction. This gives the
average $W_0=1$ excess risk $1/2$ for every $\eta$ and the last iterate
excess risk at least $1/8$ for $\eta\le1/2$. For $\eta>1/2$ the second
construction already gives a constant lower bound for the last iterate.

\paragraph{Combining the two laws and optimizing the step.}
Taking the worse of the two laws proves the fixed-step claim.
The choice $\eta\ceq n^{-1/2}$ attains order $n^{-1/2}$.
For any smaller step the first term is at least $n^{-1/2}$,
and for any larger step the second term is at least $n^{-1/2}$.
\end{proof}
\paragraph{Relation to earlier least-squares analyses.}
For the bounded regression problem in \Cref{prop:squared-last}, the worst-case expected excess risk of both constant-step methods is of order $1/\sqrt n$ after tuning. The statistical minimax rate for the same problem is $1/n$.
The expected last-iterate upper bound for the explicit update also follows
from \citet[Theorem~1]{oracle}, since the gradients of the observed
losses are bounded and unbiased for a population subgradient.
For the implicit update, apply the same result to the rescaled loss
\[
    \ell_\eta(w,(x,y))\ceq\frac{\ell(w,(x,y))}{1+\eta x^2}.
\]
Indeed, in dimension one the metric projection in the squared-loss
proximal step is the ordinary projection onto $[-1,1]$. Its argument
is precisely the explicit step on $\ell_\eta$. This loss is also
convex and $2$-Lipschitz, and throughout the domain
$0\le\ell-\ell_\eta\le 2\eta$. Thus the excess risk for the original
loss is at most the excess risk for the rescaled loss plus $2\eta$.

In the two lower-bound constructions the feature is constant, say $X=a$. Whenever projection is inactive, the explicit update then satisfies the classical constant-covariance least-squares recursion described by \citet[Section~5.4.3, equation~(5.29) in the online edition]{bach-book}. The implicit update satisfies the same recursion with effective step $\eta/(1+\eta a^2)$.

\paragraph{Comparison with the statistical minimax rate.}
For comparison, \citet[Corollary~2]{square-koren-levy} give an
$O(1/n)$ upper bound for regularized empirical risk minimization on
this very domain and sample space. For the matching lower bound,
\citet[Theorem~3]{square-shamir} applies with predictor radius one
and response bound $1/2$, which restricts the data to a subset of
$\cZ$. The factor $1/2$ in our definition of the loss changes
only the numerical constant. The statistical minimax expected
excess risk on the problem of \cref{prop:squared-last} is therefore of
order $1/n$.

\section{Statistical lower bounds and sharpness for constant stepsizes}\label{app:sharpness}

We first give a statistical lower bound for every learning algorithm, including those that can inspect the entire sample. We then fix an update satisfying \eqref{step} and determine how its last iterate depends on the chosen stepsize. We use the same lower-bound mechanisms to show that, even for the averaged iterate, no confidence-independent constant stepsize attains the minimax PAC rates in general on the original hypothesis space. Finally, we establish the optimal multiplicative cost of choosing a constant stepsize independently of the confidence level for the last iterate on bounded domains.

\subsection{Two observation laws that are hard for every learner}\label{sharp:affine}

\begin{prooflemma}[Statistical lower bounds for all learners]\label{aux:statistical-lower}
Fix $d\ge1$, $D,G>0$, and $n\ge1$. For every possibly randomized learner $A$ over the instance class $\mathfrak C_d(D,G)$ defined in \cref{sec:minimax},
\[
 \mathcal E_n(A)\ge c\frac{DG}{\sqrt n}.
\]
For every $0<\delta\le1/8$, its worst-case upper quantile also satisfies
\[
 \mathcal Q_{n,\delta}(A)\ge cDG\min\lcb{1,\sqrt{\frac{\ln(e/\delta)}{n}}}.
\]
The constant $c>0$ is numerical. The learner may inspect the entire sample; its internal randomization is independent of the observations.
\end{prooflemma}

\begin{proof}[Proof of \Cref{aux:statistical-lower}]
For the lower bound over all learners we use Le Cam's two-point method.
The testing inequality below is the Hellinger form in \citet[Theorem~2.2(ii)]{tsybakov}.
Let $\cH=[-D,D]$ with prescribed initialization $W_0=0$, $\cZ=\lcb{-1,1}$, and $\ell(w,z)=Gzw$.
This segment embeds isometrically in every $\bbR^d$, $d\ge1$.
Consider two possible laws $\mu_+$ and $\mu_-$ on the same observation space, with means of $Z$ equal to $+\rho$ and $-\rho$, respectively, where, for a fixed $\delta\in(0,1/8]$, $\rho=c\min\lcb{1,\sqrt{\ln(1/\delta)/n}}$ and $c>0$ is a sufficiently small universal constant.
The learner is given the same hypothesis space, observation space, loss and prescribed initialization under both laws.
The two population minimizers are the opposite endpoints, each at distance $D$ from $W_0$.
An output hypothesis determines a test of the unknown law by the side of the midpoint it chooses, breaking a tie arbitrarily.
A testing error implies excess at least $DG\rho$.
The affinity $\sum_z\sqrt{\mu_+\lrb{\lcb{z}}\mu_-\lrb{\lcb{z}}}$ of the one-sample laws is $\sqrt{1-\rho^2}$, so the product affinity is $(1-\rho^2)^{n/2}$.
Factoring the difference of the two product masses into the difference and sum of their square roots and applying Cauchy--Schwarz bounds their total variation by $\sqrt{1-(1-\rho^2)^n}$.
The larger testing error is therefore at least $(1-\rho^2)^n/4$.
This exceeds $\delta$ throughout $0<\delta\le1/8$, for example by choosing $c=1/4$ and using $\ln(1-u)\ge-2u$ for $0\le u\le1/2$.
Independent learner randomization leaves the testing bound unchanged.
Taking $\delta=1/8$ yields the expectation lower bound.
\end{proof}
\subsection{Statistical lower bounds for hinge-loss learning}\label{sec:hinge-lower}

\begin{prooflemma}[Statistical lower bounds for hinge-loss learning]\label{aux:hinge-statistical-lower}
If $DG\le2$ or $d\ge2$, both lower bounds in \Cref{aux:statistical-lower} hold with the supremum over instances restricted to the subclass of $\mathfrak C_d(D,G)$ consisting of hinge-loss learning problems described in Section~\ref{sec:specific-problems}.
\end{prooflemma}

\begin{proof}
We adapt the preceding two-point experiment. First suppose $DG\le2$.
Indeed, consider $\cH=[-D/2,D/2]$, take $W_0=0$, and
let the feature vector be the constant $G$ and the label
take values in $\lcb{-1,1}$.
For every $h\in\cH$ and $y\in\lcb{-1,1}$,
\[
    \ell(h,(G,y))
=
    \lrb{1-yGh}_+
=
    1-yGh.
\]
The population risk is therefore affine, and the
two-point testing argument above applies without
modification, up to universal multiplicative constants.

For $d\ge2$ the same statistical lower bounds hold for all $D,G>0$.
It suffices to work in two dimensions. Take
$\cH=\{(w,D): -D\le w\le D\}$, $W_0=(0,D)$, fix the label $Y=1$,
and let $X=(G/\sqrt{2})(Z,-1)$, where $Z$ is the sign used in the preceding two-point experiment.
For every feasible hypothesis the hinge loss equals
\[
    1+\frac{G}{\sqrt{2}}(D-Zw).
\]
Its affine part has slope $-GZ/\sqrt{2}$, and its two possible population minimizers are each at distance $D$ from $W_0$. Observing $(X,Y)$ reveals exactly the sign $Z$, so the testing lower bounds transfer with the factor $1/\sqrt{2}$. These examples concern excess hinge risk.
\end{proof}

\subsection{Sharpness for every fixed-step update}
\label{sharp:smallsection}

\lastiteratesharpness*

\begin{proof}[Proof of \Cref{thm:sharp}]
\leavevmode\par

\paragraph{Upper bounds.}
First suppose that $n\eta G\le D$.
Then \eqref{eq:deterministic-risk-bound} gives
\[
    \Delta_\mu(W_n)\le DG+n\eta G^2\le2DG.
\]
Since in this regime $DG\le D^2/(n\eta)$, this proves both upper bounds.

Suppose instead that $n\eta G>D$.
Then $D^2/(n\eta)<DG$, and the upper bound on the expected excess risk follows directly from \eqref{main:expected}.

For the PAC guarantee, if $\ln(e/\delta)\le n$, the upper bound follows from \eqref{main:pac}.
Otherwise, \eqref{eq:deterministic-risk-bound} gives
\[
    \Delta_\mu(W_n)\le DG+n\eta G^2<2n\eta G^2,
\]
which yields the desired upper bound in this regime.

\paragraph{Lower bounds.}
We use two constructions with nonnegative sample losses on the half-line $\cH=[0,\infty)$.
The first shows that a small stepsize may prevent the iterates from approaching the population risk minimizer sufficiently quickly.
The second shows that a large stepsize makes the last iterate sensitive to unfavorable observations at the end of the sample.
Both constructions give lower bounds in any dimension $d\ge1$ by embedding the half-line in $\bbR^d$.

We first establish a property of any update satisfying \eqref{step} on this hypothesis space.
Write $x'=x+\eta v$ for the update from $x$ to $x'$.
Taking $u=x$ in \eqref{step} gives $\labs{v}\le G$.
If the observed loss is affine with slope $g$ on the interval joining $x$ and a comparison point $u$, expanding the squared distances in \eqref{step} and rearranging gives
\begin{equation}
    (g+v)(x-u)
\le
    \frac{\eta}{2}(G^2-v^2).
\label{eq:sharp-affine-displacement}
\end{equation}
In particular, if the observed loss is affine on the entire half-line, we can take $u$ arbitrarily large and deduce that $g+v\ge0$.
Consequently, if $g\ge0$, the iterate decreases by at most $\eta g$, whereas if $g=-G$, it increases by exactly $\eta G$.
These conclusions hold regardless of the past observations and the learner's internal randomness.

\emph{First construction.}
Following the construction in the proof of (E.2) of \citet[Appendix~E]{oracle}, take $W_0=D$ and the deterministic loss $\ell(w,z)=aw$, where
\[
    a\ceq\min\lcb{G,\frac{D}{2n\eta}}.
\]
The population risk is minimized at zero.
By the preceding argument, each update decreases the iterate by at most $\eta a$.
Hence,
\[
    W_n\ge D-n\eta a\ge D/2.
\]
It follows that, almost surely,
\[
    \Delta_\mu(W_n)
\ge
    \frac{aD}{2}
=
    \min\lcb{\frac{DG}{2},\frac{D^2}{4n\eta}}.
\]
This establishes the lower bound for the first term in both the expectation and the PAC guarantees.

\emph{Second construction.}
Take $W_0=0$, $\cZ=\lcb{-1,1}$, and $B\ceq(n+1)\eta G$, and define the sample losses
\[
    \ell(w,1)=Gw,
    \qquad
    \ell(w,-1)=G\max\lcb{B-w,0}.
\]
Both losses are convex, $G$-Lipschitz, and nonnegative on $\cH$.
Let $\mu\lrb{\lcb{1}}=3/4$ and $\mu\lrb{\lcb{-1}}=1/4$.
The population risk is
\[
    R_\mu(w)
=
    \frac{3}{4}Gw+\frac{1}{4}G\max\lcb{B-w,0}.
\]
Its minimizer is zero, since $R_\mu(w)-R_\mu(0)\ge Gw/2$ for every $w\ge0$, with equality on $[0,B]$.
Moreover, since each update moves the iterate by at most $\eta G$, every iterate satisfies $0\le W_t\le t\eta G<B$.

Whenever $Z_t=-1$, the observed loss is affine with slope $-G$ on the interval joining $x=W_{t-1}$ and $B$.
Taking $u=B$ and $g=-G$ in \eqref{eq:sharp-affine-displacement}, we obtain
\[
    (G-v)(B-x)
\le
    \frac{\eta}{2}(G-v)(G+v).
\]
If $v<G$, dividing by $G-v$ would give $B-x\le\eta(G+v)/2\le\eta G$.
But $x\le(t-1)\eta G$ and hence $B-x\ge2\eta G$.
Therefore $v=G$, meaning that every negative observation forces the iterate to increase by exactly $\eta G$.
For the terminal probability calculation we can equivalently use the auxiliary affine experiment with losses $Gw$ and $-Gw$ under the same two-point law. On the same trajectory the positive-observation comparisons are unchanged, and for a negative observation $g=-G$, $v=G$ makes \eqref{eq:sharp-affine-displacement} an equality for every comparator of that affine experiment. Its population excess is $Gw/2$, which agrees with the clipped experiment at every actual iterate. Thus the two experiments give the identical excess on this trajectory and the same probability calculation below; only the clipped losses enter the nonnegative instance.
In particular, on the event $\{Z_n=-1\}$, which has probability $1/4$, we have $W_n\ge\eta G$.
Therefore,
\[
    \E\lsb{\Delta_\mu(W_n)}
\ge
    \frac{\eta G^2}{8}.
\]

For the PAC lower bound, fix $\delta\in(0,1/8]$ and let
\[
    k\ceq\min\lcb{n,\lfl{\log_4\brb{1/(2\delta)}}}.
\]
With probability $4^{-k}\ge2\delta$, the last $k$ observations are all equal to $-1$.
On this event, $W_n\ge k\eta G$, and hence
\[
    \Delta_\mu(W_n)
\ge
    \frac{k\eta G^2}{2}.
\]
Since $k$ is at least a universal constant times $\min\lcb{n,\ln(e/\delta)}$, this establishes the lower bound for the second term in the PAC guarantee.

Taking the worse of the two constructions establishes the claimed lower bounds, since the maximum of two nonnegative quantities is at least half their sum.
Both constructions use only nonnegative sample losses, so the lower bounds hold even when the algorithm is defined only on instances with nonnegative sample losses.
The upper bounds apply unchanged on this restricted class.
\end{proof}

\paragraph{A consequence for decreasing stepsizes.}
Consider the Lipschitz case of \citet[Section~7]{harvey}.
On $[0,1]$ take $\ell(w,Z)=Zw/2$ with the same sign probabilities as above.
Then $\Delta_\mu(w)=w/4$ and the absolute oracle noise is at most $3/4$.
For projected stochastic subgradient steps $\eta_t=1/\sqrt t$,
if the final $k$ signs are negative, then $W_n\ge\min\{1,k/(2\sqrt n)\}$.
Thus, with probability at least $4^{-k}$,
\[
    \Delta_\mu(W_n)\ge \tfrac18\min\{1,k/\sqrt n\}.
\]
Taking $k=\lceil\sqrt n\rceil$ and $\delta=4^{-k}/2$ gives a positive
constant lower bound with probability greater than $\delta$, whereas
$(\ln n+\sqrt{\ln(1/\delta)})/\sqrt n$ tends to zero.

\subsection{A trajectory with a constant gain per coordinate pair}
\label{det-path}
Here and in the next construction the step and Lipschitz bound are normalized
as specified locally. We adapt the geometric stages of the
deterministic lower bound of \citet{det}. We give the details
because the next construction requires control of the entire path.
For $m\ge1$ use coordinates $(x_i,y_i)_{i=1}^m$, set
$T_i=8^{m-i}$, $a_i=1/(4\sqrt{T_i})$, $v=1/2$ and define
\[
 H_i=\sum_{j\le i}a_j x_j,\quad H_0=0,\qquad
 B_i^\pm=H_{i-1}-a_i x_i\pm v y_i,\qquad
 f=\max\{0,H_i,B_i^\pm:1\le i\le m\}.
\]
The slopes have squared norm at most $1/4+1/14<1$. The origin minimizes
$f$. With unit steps use $N=\sum_i(T_i+2)\le(24/7)8^{m-1}$ active
steps and wait at zero before them using the zero support.
At stage $i$ the earlier $x_j$ are nonnegative and all other coordinates
vanish. Both $H_i$ and $B_i^+$ are active. Use the mean of their slopes
once, so $x_i=0$, $y_i=-v/2$. Then take $T_i$ steps using
$B_i^{\operatorname{sign}(y_i)}$. After $r$ of these steps we have $x_i=r a_i$,
$|y_i|=v/2$ and the current signed face exceeds $H_i$ by
$v^2/2-2r a_i^2=(1-r/T_i)/8\ge0$. Earlier faces are bounded by
$H_{i-1}$, and later ones equal $H_i$.
At $r=T_i$ average the tied signed slope and the slope of $H_i$ to
reset $y_i$ to zero, leaving $x_i=T_i a_i$. Each later step subtracts
$a_i$ from $x_i$, for at most $\sum_{j>i}(T_j+2)\le3T_i/7$ steps.
This proves nonnegativity throughout and
\[
                 H_m(x_{\rm end})\ge m/28 .
\]
The squared norm increases by at most one per active step since each
chosen slope has nonnegative pairing with its base point. Every position
therefore has norm at most $\sqrt N$. Homogeneity scales the whole path
linearly with the step.

\subsection{Forcing a prescribed trajectory with unique gradients}
\begin{lemma}\label[lemma]{rev-clock}
Let $n\ge64$, $d\ge4$ and $\tau_0,\epsilon>0$. There is a single
nonnegative convex $C^\infty$ function $F$ on $\R^d$, of Lipschitz
constant at most one, with $F(0)\le\epsilon$ and a minimizer within
distance $\epsilon$ of zero, such that for \emph{every} constant step
$\tau\ge\tau_0$ the ordinary gradient iterates from zero satisfy
\[
 \max_{j\le n}\|W_j\|\le \tfrac12\tau n^{1/4},
 \qquad F(W_n)-F(0)\ge c\tau \min\{d,1+\ln n\}.
\]
No common bound on smoothness constants is imposed.
\end{lemma}
\begin{proof}
Reserve two coordinates for a strictly changing sequence of directions.
Set $m=\lfloor\min\{(d-2)/2,\log_8\sqrt n\}\rfloor\asymp \min\{d,1+\ln n\}$.
In the remaining coordinates use Section~\ref{det-path} for $n-1$ steps,
which fit because $N\le(3/7)\sqrt n$. Index the positions by $p_1=0,\ldots,p_n$
and let $g_i$ be the prescribed slopes, with $p_{i+1}=p_i-g_i$.
Take a terminal active slope $g_n$. Then $g_i\cdot p_i=f(p_i)$ and
$g_j\cdot p_i\le f(p_i)$ for every $j$.

In two auxiliary coordinates $c=(u,v)$ set $a=1/4$, $\lambda=a/4$,
$\phi(c)=\lambda(\|c\|-u)$, $c_1=(a,a)$ and
$c_{i+1}=c_i-\nabla\phi(c_i)$. The first coordinate increases and the
positive second coordinate decreases strictly, as $\lambda<\|c_i\|$.
Also
\[
 \|c_{i+1}\|^2-\|c_i\|^2
   =-2\lambda(\|c_i\|-\lambda)(1-u_i/\|c_i\|)\le0 .
\]
Consequently all directions are distinct, and the linear forms
$\nabla\phi(c_j)\cdot c_i$ have unique maximum $\phi(c_i)>0$ at $j=i$.
Take the maximum of the following affine functions on $(x,c)$,
\[
 0,\qquad e-a(u+v),\qquad
       \tfrac14 g_j\cdot x+\nabla\phi(c_j)\cdot c\quad(1\le j\le n),
\]
where $e>0$ will be small. At zero the second plane wins strictly. Its
first step leads to $(0,\tau c_1)$. At
$(\tau p_i/4,\tau c_i)$ the $i$th indexed plane wins strictly for all
$\tau\ge\tau_0$ when $e<a^2\tau_0$. Indeed the second plane is negative
there and the directional terms distinguish all the indexed planes.
Thus the trajectory is exactly the one displayed. All slopes have norm
at most one. The path norm is at most
$\tau\sqrt{N/16+2a^2}\le\tfrac12\tau n^{1/4}$, and the terminal
value is at least $\tau m/448$.

To ensure compact sublevels, include the additional convex branch
$\beta\|(x,c)\|-e$, where $0<\beta<1$ is less than
$\min_i\phi(c_i)/(2\max_i\|(p_i/4,c_i)\|)$. This changes none of the
strict winners. The margins at all the indicated points are uniformly
positive for $\tau\ge\tau_0$ by homogeneity of the indexed planes and
the lower cutoff $\tau_0$. Convolve with a centered symmetric smooth
probability density supported on a ball smaller than a quarter of the
minimum margin. This preserves the affine formulas locally at every
visited point. Convexity, nonnegativity and the Lipschitz bound persist.
By Jensen's inequality every minimizer lies within $2e/\beta$ of zero,
since the value at zero is $e$. Choose
$e<\min\{a^2\tau_0,\epsilon\beta/2,\tau_0 m/896\}$ before this smoothing.
This proves the claim. Unused dimensions may be included in the norm of
the coercive branch.
\end{proof}

\subsection{Sharpness for SsGM and the three classes of approximations}
\label{mx-classes}

We now prove the lower bounds in \cref{rev-rates} for every admissible
choice of supporting vectors in SsGM. The same constructions give the
claims at the end of Section~\ref{sec:methods}. In particular, the
truncation level can be the exact sample minimum. The sample losses
need not share a minimizer with the population.

\begin{proposition}\label[proposition]{mx-fixed}
Fix $n,d\ge1$, $D,G,\eta>0$ and $0<\delta<1$.
For each class below, the fixed-step worst-case expectation and upper
$(1-\delta)$-quantile of $\Delta_\mu(W_n)$ are bounded below, respectively,
by universal multiples of
\[
 \begin{aligned}
 &B_\eta+\eta G^2\min\{d,1+\ln n\},\\
 &B_\eta+\eta G^2\big(\min\{d,1+\ln n\}+\min\{n,\ln(1/\delta)\}\big).
 \end{aligned}
\]
The classes are SsGM with differentiable sample losses, truncated
linearizations with the exact sample minimum, finite bundles as in Section 5.2
and partial linearization as in Section 5.3. The bounds already
hold on $\R^d$ with nonnegative $C^\infty$ sample losses and no common bound
on their gradient Lipschitz constants. In the first two constructions the gradient
is unique. For bundles and composite objectives we take the worst case over
the allowed models and decompositions.
\end{proposition}

\begin{proof}
Write $\phi(r)=\E|r-Z|-\E|Z|$ where $Z$ has a symmetric smooth density
supported on $[-1,1]$ and positive on $(-1,1)$. Set $a=\E|Z|\in(0,1)$
and $\phi_e(r)=e\phi(r/e)$ for $e>0$. This is a smooth convex
one-Lipschitz function, minimized at zero with minimum zero. It is
$|r|-ae$ for $|r|\ge e$ and is bounded below by $|r|-e$ everywhere.
All scalar examples may ignore the other coordinates.

\paragraph{Small steps and adverse final observations.}
Starting at $D$, use the deterministic loss $g\phi_e(w)$ with
$g=\min\{G,D/(2n\eta)\}$ and $e\le D/4$. Neither method moves more than
$\eta g$ per step, giving terminal risk at least $gD/4$.
For the confidence term start at zero and take losses $G\phi_e(w)$ and
$G\phi_e(w-B)$ with probabilities $3/4$ and $1/4$, where
$B=(n+3)\eta G$ and $0<e\le\min\{D,\eta G/10\}$. A population minimizer
lies in $[0,e]$. The second loss always moves the iterate by $+\eta G$
because $|W_{t-1}|\le (t-1)\eta G$ and the tangent at the full step is
positive. The first loss cannot move a positive iterate below $-\eta G$,
and moves a negative iterate towards the right. Thus $k\ge2$ final samples
of the second type imply $W_n\ge(k-1)\eta G$ and
$\Delta_\mu(W_n)\ge GW_n/2-Ge\ge c k\eta G^2$.
If $n\ge2$ and $r=\ln(1/\delta)\ge4\ln4$, use
$k=\min\{n,\lfloor r/(2\ln4)\rfloor\}$, for which $4^{-k}>\delta$.
In the remaining cases a constant multiple of $\eta G^2$ suffices
for the confidence term.

\paragraph{An almost sure lower bound in one dimension.}
For ordinary gradients use the deterministic loss $G\phi_e(w)$, with
$0<e\le\min\{D,\eta G/10\}$, and start at $w_0\in(0,e)$ satisfying
$\phi'_e(w_0)=1/2$. The iterates alternate between $w_0-\eta G/2$
and $w_0+\eta G/2$ from the first step onward, giving excess at least $3\eta G^2/10$.

For exact truncation put $m=\phi'(a)>0$, $e=m\eta G/4$, $B=2e$, and
use equiprobable losses $G\phi_e(w-\xi B)$, $\xi\in\{-1,1\}$. The
population minimum is attained at the starting point zero. The iterates
stay in $[-B,B]$ because convexity gives $\phi_e(r)/\phi'_e(r)\le r$
at distance $r>0$ from the sample minimizer. Every update ends within
$ae$ of that minimizer. Indeed this is automatic for $r\le ae$.
Otherwise the full displacement $\eta G\phi'_e(r)$ is at least
$\eta Gm=2B$, and the truncated displacement leaves residual
$r-\phi_e(r)/\phi'_e(r)$. This residual is nondecreasing by convexity
and equals $ae$ for $r\ge e$. By evenness and convexity of the risk,
\[
 \Delta_\mu(W_n)\ge\Delta_\mu(B-ae)
     =\tfrac12 G e\,\phi(a)\ge c\eta G^2
\]
on every path. These examples cover the dimension term if $d\le4$ or $n<64$.

\paragraph{The dimension term with exact truncation.}
Suppose $d\ge5$ and $n\ge64$. Put $\lambda=G/4$. In $d-1$ coordinates take
the smooth function $F$ of the construction in Lemma~\ref{rev-clock}, with
minimum within distance $D$ of zero, and with step $\eta\lambda$.
For ordinary gradients use $\lambda F(x)$, starting at zero. For exact
truncation add the coordinate $u$, start at $(0,0)$ and take
\[
 \ell((x,u),\xi)=\lambda\big[F(x)-\min F+\phi_{\eta G}(u-\xi B)\big],
 \qquad B=(n+10)\eta G ,
\]
with independent fair signs. Every sample minimum equals zero, and
the mean of the second term is minimized at $u=0$. Since $|u|\le n\eta G$
along the path, every observed loss exceeds $\eta G^2$. Its tangent
is therefore positive at the ordinary gradient step, so the truncation
never changes that step. The terminal population excess is at least
$\lambda(F(x_n)-F(0))\ge c\eta G^2 \min\{d,1+\ln n\}$ on every path, since replacing $d$
by $d-1$ changes $\min\{d,1+\ln n\}$ by at most a universal factor.

\paragraph{Bundles and partial linearization.}
In each example for truncation the constant zero plane is a supporting plane
at a sample minimizer. Thus a bundle containing that plane and the current
tangent suffices. For partial linearization use the ordinary gradient
examples with Lipschitz budget $G/2$. An additional nonconstant convex
regularizer of Lipschitz constant at most $G/2$ may be chosen smooth,
nonnegative and zero on a ball containing all iterates and a population
minimizer. For example, convolve a positive multiple of the distance to
a slightly larger ball with a smooth compactly supported probability density
of sufficiently small radius. Its proximal map fixes every ordinary gradient
proposal on the path. All lower bounds consequently transfer.
\end{proof}

\subsection{Confidence-independent tuning for the averaged iterate}
\label{app:average-confidence}

\begin{proposition}[Impossibility of confidence-independent tuning on an unbounded domain]
\label[proposition]{prop:average-confidence}
Fix $D,G>0$ and $n\ge2$, and consider the learning problem with $\cH=[0,\infty)$, $\cZ=[-1,1]$, $\ell(w,z)=Gzw$, and initialization $W_0=D$.
Consider any adapted sequence of hypotheses satisfying \eqref{step} with a possibly randomized constant stepsize $\eta>0$ chosen independently of $\mu$, the sample, and $\delta$.
There exists a probability law $\mu$ on $\cZ$ for which zero is a population risk minimizer, and a confidence parameter $\delta\in\{1/8,4^{-n}\}$, such that
\[
    \Pb\lsb{\Delta_\mu(\overline W_n)>c n^{1/4}DG\min\lcb{1,\sqrt{\frac{\ln(e/\delta)}{n}}}}>\delta,
\]
where $c>0$ is a universal constant.
In particular, even if $D$ is known, no such choice of constant stepsize attains the minimax PAC rate simultaneously at every confidence level when returning the averaged iterate on this hypothesis space.
\end{proposition}

\begin{proof}
We use the same two lower-bound mechanisms as in the proof of \cref{thm:sharp}, now with a common learning problem and initialization.
Recall from the displacement argument in that proof that an update satisfying \eqref{step} on the half-line decreases the iterate by at most $\eta g$ when the observed loss is affine with slope $g\ge0$, and increases it by exactly $\eta G$ when the observed slope is $-G$.

Let
\[
    \eta_*\ceq\frac{D}{Gn^{3/4}}.
\]
If $\Pb\lsb{\eta\le\eta_*}\ge1/2$, take the observation law concentrated at $a/G$, where $a\ceq D/(2n\eta_*)=G/(2n^{1/4})$.
The population risk is $R_\mu(w)=aw$, minimized at zero.
On the event $\eta\le\eta_*$, every iterate satisfies
\[
    W_t\ge D-t\eta a\ge D/2,
    \qquad t=0,\ldots,n.
\]
Consequently, on an event of probability at least $1/2$,
\[
    \Delta_\mu(\overline W_n)\ge\frac{aD}{2}=\frac{DG}{4n^{1/4}}.
\]
Taking $\delta=1/8$ gives the desired bound for a sufficiently small universal constant $c>0$.

Otherwise, $\Pb\lsb{\eta>\eta_*}>1/2$.
Take the observation law with $\Pb(Z=1)=3/4$ and $\Pb(Z=-1)=1/4$, so that $R_\mu(w)=Gw/2$, again minimized at zero.
By independence of the stepsize and the sample, with probability greater than $4^{-(n-1)}/2$, we have both $\eta>\eta_*$ and $Z_1=\cdots=Z_{n-1}=-1$.
On this event, $W_t=D+t\eta G$ for $t=0,\ldots,n-1$, and hence
\begin{align*}
    \Delta_\mu(\overline W_n)
=
    \frac G2\lrb{D+\frac{n-1}{2}\eta G}
\ge
    \frac{n-1}{4}\eta_*G^2
\ge
    \frac{DGn^{1/4}}{8}.
\end{align*}
Taking $\delta=4^{-n}$, we have $\ln(e/\delta)\ge n$, and the probability of this event is greater than $\delta$.
This concludes the proof.
\end{proof}

\subsection{The cost of confidence-independent constant stepsizes}
\label{app:constant-confidence}

For $0<\delta\le1/8$, let
\[
    r_n(\delta)
\ceq
    DG\min\lcb{1,\sqrt{\frac{\ln(e/\delta)}{n}}}
\]
be the minimax rate at confidence level $1-\delta$, up to universal constants.

\begin{proposition}[The cost of confidence-independent constant stepsizes]
\leavevmode\phantomsection\label[proposition]{prop:constant-confidence}\ignorespaces
Consider either the projected stochastic subgradient method or the stochastic proximal point method, returning its last iterate.
Restrict attention to instances in $\mathfrak C_d(D,G)$ with hypothesis spaces of diameter at most $2D$.
The constant stepsize may depend on the learning problem, the initialization, the bounds $D$ and $G$, and the horizon $n$, and may be randomized, but it must be chosen independently of $\mu$, the sample, and $\delta$.

For each of the two methods and each confidence range $I\subseteq(0,1/8]$, let $K(I)$ denote the infimum of all factors $K$ for which such a choice of stepsize guarantees
\[
    \Pb\lsb{\Delta_\mu(W_n)\le K r_n(\delta)}\ge1-\delta
\]
uniformly over the instances under consideration and every $\delta\in I$.
Then, for all sufficiently large $n$,
\[
    K([1/n,1/8])
\asymp_d
    (\ln n)^{1/4}
    \qquad\text{and}\qquad
    K((0,1/8])
\asymp_d
    n^{1/6}.
\]
For the subgradient method, the guarantee is required to hold uniformly over admissible supporting vectors.
Both lower bounds hold on the same bounded interval with affine sample losses, using the affine slopes for the subgradient method.
\end{proposition}

\begin{proof}
\leavevmode\par
\paragraph{Upper bounds.}
Let $L\ceq\ln(e/\delta)$ and $\alpha\ceq\eta G/D$.
Since $R_\mu$ is $G$-Lipschitz and the diameter of $\cH$ is at most $2D$, we have $\Delta_\mu(W_n)\le2DG$ deterministically.
Combining this with \eqref{main:pac}, we obtain, with probability at least $1-\delta$,
\[
    \frac{\Delta_\mu(W_n)}{DG}
\le
    C_d\min\lcb{1,\frac{1}{n\alpha}+\alpha L},
\]
where $C_d$ depends only on $d$.
For $1/n\le\delta\le1/8$, choose $\alpha\ceq1/(\sqrt n(\ln n)^{1/4})$.
Dividing by $r_n(\delta)/(DG)=\sqrt{L/n}$, we obtain
\[
    \frac{\Delta_\mu(W_n)}{r_n(\delta)}
\le
    C_d\lrb{\frac{(\ln n)^{1/4}}{\sqrt L}+\frac{\sqrt L}{(\ln n)^{1/4}}}
\le
    C'_d(\ln n)^{1/4}.
\]
For $0<\delta\le1/8$, instead choose $\alpha\ceq n^{-2/3}$.
If $L\le n^{2/3}$, then
\[
    \frac{\Delta_\mu(W_n)}{r_n(\delta)}
\le
    C_d\lrb{\frac{n^{1/6}}{\sqrt L}+n^{-1/6}\sqrt L}
\le
    2C_d n^{1/6}.
\]
If $L>n^{2/3}$, we use the deterministic bound to obtain
\[
    \frac{\Delta_\mu(W_n)}{r_n(\delta)}
\le
    2\max\lcb{1,\sqrt{n/L}}
\le
    2n^{1/6}.
\]

\paragraph{Lower bounds.}
Consider the fixed learning problem with $\cH=[0,D]$, $\cZ=[-1,1]$, and $\ell(w,z)=Gzw$, and initialize at $W_0=D$.
We may embed this interval in any dimension $d\ge1$.
For both methods (using the affine slopes for the subgradient method), the update is
\[
    W_t=\Pi_{[0,D]}(W_{t-1}-\eta GZ_t).
\]
Fix an integer $1\le k\le n^{2/3}$ and let
\[
    \eta_*\ceq\frac{D}{G\sqrt n\,k^{1/4}}.
\]
We allow $\eta$ to be random, with the same distribution under every observation law on this fixed learning problem.

If $\Pb\lsb{\eta\le\eta_*}\ge1/2$, take the deterministic observation law concentrated at $a/G$, where $a\ceq D/(2n\eta_*)\le G$.
The population risk is $aw$, minimized at zero.
On the event $\eta\le\eta_*$, we have $W_n\ge D-n\eta a\ge D/2$, and hence
\[
    \Delta_\mu(W_n)\ge\frac{aD}{2}
    =\frac{DGk^{1/4}}{4\sqrt n}.
\]
At $\delta=1/16$, this is at least $c k^{1/4}r_n(\delta)$ with probability at least $1/2$, for a numerical constant $c>0$.

Otherwise, $\Pb\lsb{\eta>\eta_*}>1/2$.
Take the observation law with $\Pb(Z=1)=3/4$ and $\Pb(Z=-1)=1/4$, so that the population risk is $Gw/2$.
By independence of the stepsize and the observations, with probability greater than $4^{-k}/2$, we have both $\eta>\eta_*$ and $Z_{n-k+1}=\cdots=Z_n=-1$.
On this event,
\[
    \Delta_\mu(W_n)
\ge
    \frac{G}{2}\min\lcb{D,k\eta G}
\ge
    \frac{DGk^{3/4}}{2\sqrt n},
\]
where the last inequality uses $k\le n^{2/3}$.
At $\delta=4^{-k}/4$, we have $\ln(e/\delta)\le C k$ for a numerical constant $C$, so the excess risk is again at least $c k^{1/4}r_n(\delta)$ with probability greater than $\delta$.

Choosing $k=\lfl{\ln(n/4)/\ln4}$ for sufficiently large $n$ ensures that both confidence parameters used above belong to $[1/n,1/8]$ and yields the first lower bound.
Choosing $k=\lfl{n^{2/3}}$ yields the second one.
\end{proof}

\end{document}